\documentclass[reqno,11pt]{amsart}
\usepackage[margin=1in]{geometry}
\usepackage{amsmath,amssymb,amsthm,mathtools}
\usepackage{graphicx}
\usepackage{xcolor}

\usepackage{etoolbox}
\usepackage{iftex}
\ifPDFTeX
  \IfFileExists{lmodern.sty}{\usepackage[T1]{fontenc}\usepackage{lmodern}}{}
\else
  \usepackage[no-math]{fontspec}
\fi
\usepackage[hidelinks]{hyperref}

\allowdisplaybreaks
\makeatletter
\def\@settitle{\begin{center}\baselineskip14\p@\relax\bfseries\@title\end{center}}
\patchcmd{\@setauthors}{\MakeUppercase{\authors}}{\authors}{}{}
\def\author@andify{%
  \nxandlist {\unskip ,\penalty-1 \hspace{1.5em}\ignorespaces}%
    {\unskip \hspace{1.5em}\@@and\hspace{1.5em}}%
    {\unskip ,\penalty-2 \hspace{1.5em}\@@and\hspace{1.5em}}%
}
\patchcmd{\@setaddresses}{\scshape}{\normalfont}{}{}
\patchcmd{\abstract}{\scshape\abstractname}{\bfseries\abstractname}{}{}
\def\@captionheadfont{\normalfont\bfseries}
\def\section{\@startsection{section}{1}%
  \z@{.7\linespacing\@plus\linespacing}{.5\linespacing}%
  {\normalfont\bfseries\centering}}
\def\ps@headings{\ps@empty
  \def\@evenhead{\normalfont\scriptsize\rlap{\thepage}\hfil Zhen-Qing Chen, Kang Dai and Jian Wang\hfil}%
  \def\@oddhead{\normalfont\scriptsize\hfil Heat Kernel Estimates for Symmetric Diffusions with Jumps\hfil\llap{\thepage}}%
  \let\@mkboth\@gobbletwo}
\makeatother

\newtheorem{theorem}{Theorem}[section]
\newtheorem{lemma}[theorem]{Lemma}
\newtheorem{corollary}[theorem]{Corollary}
\newtheorem{proposition}[theorem]{Proposition}
\theoremstyle{definition}
\newtheorem{example}[theorem]{Example}
\newtheorem{remark}[theorem]{Remark}

\numberwithin{equation}{section}

\newcommand{\R}{\mathbb R}
\newcommand{\N}{\mathcal N}
\renewcommand{\d}{\mathrm d}

\def\sC{\mathcal C}

\begin{document}
\raggedbottom

\title{{\large{Two-Sided Heat Kernel Estimates for Symmetric Diffusions}} \\
{\large{with General Polynomial Jump Tails}}}

\author{Zhen-Qing Chen}
\address{Zhen-Qing Chen: Department of Mathematics, University of Washington, Seattle, WA 98195, USA}
\email{zqchen@uw.edu}

\author{Kang Dai}
\address{Kang Dai: School of Mathematics and Statistics, Fujian Normal University, 350117 Fuzhou, P.R. China}
\email{kangdaimath@163.com}

\author{Jian Wang}
\address{Jian Wang: School of Mathematics and Statistics \& Key Laboratory of Analytical Mathematics and Applications (Ministry of Education) \& Fujian Provincial Key Laboratory of Statistics and Artificial Intelligence, Fujian Normal University, 350117 Fuzhou, P.R. China}
\email{jianwang@fjnu.edu.cn}

\begin{abstract}
We establish global two-sided heat kernel estimates for symmetric Dirichlet forms on $\R^d$ with a bounded measurable uniformly elliptic diffusion matrix and a jump kernel comparable to $(|x-y|^d\phi_j(|x-y|))^{-1}$.
The weak scaling indices of $\phi_j$ take values in $(0,2)$ at small scales and in $(0,\infty)$ at large scales.
The effective scale appearing in the two-sided heat kernel estimates is the minimum of the diffusion scale and
the effective jump scale of the jump kernel.
The estimates are expressed by a single formula valid for all times and all pairs of points, and the curve separating the Gaussian-type regime from the regime governed by a single large jump is determined explicitly.
We also obtain the parabolic Harnack inequality, H\"older estimates and Green function estimates
for these Dirichlet forms.

\medskip


\medskip

\end{abstract}

\maketitle

\setcounter{tocdepth}{1}
\tableofcontents

\section{Introduction and Main Results}\label{sec:introduction}

The study of heat kernel estimates has a long history and remains an active area of research in partial differential equations, probability theory and analysis.
In the theory of partial differential equations, heat kernels are the fundamental solutions to the heat equations associated with some operators.
From the probabilistic viewpoint, they are the transition density functions (whenever they exist) of the corresponding strong Markov processes.
In particular, heat kernels also have important applications in mathematical finance; see, for example, \cite{CGMY,KirAA,Wu,XG}.
However, except in a few special cases, obtaining explicit expressions for heat kernels is usually impossible.
Therefore, studying sharp heat kernel estimates is a fundamental problem in both probability theory and analysis.
Such estimates provide quantitative information on the small-time and large-time behavior of the corresponding processes.
We first review some existing results on heat kernel estimates for diffusions, pure-jump processes and diffusions with jumps.

For diffusions (or uniformly elliptic second-order differential operators) on Euclidean spaces, the celebrated two-sided Gaussian-type heat kernel estimates were established in \cite{Ar}.
Since then, many important studies have been devoted to heat kernel estimates for more general differential operators on Euclidean spaces, complete manifolds and metric measure spaces; see \cite{Gr2,Sa02,Sa10} for further references.

For pure-jump processes, early results including the two-sided heat kernel estimates on $\R^d$ were presented in \cite{Kol} for certain stable-like processes under suitable regularity assumptions on the coefficients.
Symmetric stable-like processes with measurable coefficients on $d$-sets were studied in \cite{CK0}, where sharp two-sided heat kernel estimates, the parabolic Harnack inequality and H\"older regularity of parabolic functions were established.
These results were extended to jump processes of mixed types on metric measure spaces in \cite{CK}, allowing the jump behavior to be described by more general scale functions.

Heat kernel estimates have also been studied for symmetric jump processes beyond the stable-like setting.
Symmetric finite range jump processes with measurable jump kernels were investigated in \cite{BBCK,CKiK1}.
Global two-sided heat kernel estimates for a class of symmetric jump processes whose jump kernels have exponential or super-exponential decay at infinity were established in \cite{CKiK2}, including relativistic stable processes and certain tempered stable-like processes.

For symmetric jump processes on $\R^d$ with general mixed polynomial growths, two-sided heat kernel estimates were established in \cite{BKKL}, allowing large-scale weak scaling indices that are not necessarily strictly smaller than $2$.
In this setting, the scale governing the heat kernel may differ from the scale function of the jump kernel, and
the effective jump scale function
plays an essential role in determining the effective scale.
Stability of heat kernel estimates and the parabolic Harnack inequality for symmetric pure-jump Dirichlet forms on metric measure spaces was investigated in \cite{CKW,CKW-Mem}, and heat kernel estimates for general symmetric pure-jump Dirichlet forms, including jump kernels with light polynomial tails, which can have finite second moments, were obtained in \cite{CKW-Pisa}.
Further heat kernel estimates and stability results for general mixed polynomial growths were obtained in \cite{BKKL2}.

Compared with the literature on diffusions and pure-jump processes, heat kernel estimates for processes having both diffusion and jump components have received limited attention.
One of the main difficulties is that the diffusion and jump components generally have different scaling properties, and their contributions to the heat kernel vary across different space-time regions.
For the independent sum of a Brownian motion and a rotationally symmetric stable process, upper and lower bounds for the heat kernel, together with the parabolic Harnack inequality, were obtained in \cite{SoV}.
The bounds in \cite[Theorem 2.13]{SoV} are stated separately in several space-time regions.
A much larger class of symmetric diffusions with mixed stable-like jumps on $\R^d$ was considered in \cite{CK1}, namely, diffusions with bounded measurable uniformly elliptic coefficients and jump kernels satisfying global weak scaling conditions with upper index strictly smaller than $2$.
For this class, sharp two-sided heat kernel estimates, the parabolic Harnack inequality and H\"older regularity of parabolic functions were established in \cite{CK1}.
For the independent sum considered in \cite{SoV}, \cite[Theorem 1.4]{CK1} gives a single expression valid throughout space-time.
For symmetric Dirichlet forms containing both strongly local and mixed stable-like jump parts, the stability of heat kernel estimates and of the parabolic Harnack inequality on general metric measure spaces was developed in \cite{CKW-Adv}.
Sharp two-sided heat kernel estimates for reflected diffusions with jumps on inner uniform domains were established in \cite{CKKW2022}, including cases in which the jump kernels have exponential or super-exponential decay at infinity.
An overview of these developments can be found in \cite{CKKW2022book}.

Processes with both a diffusion component and a jump component arise naturally whenever a quantity is driven by continuous small fluctuations together with occasional large displacements.
In mathematical finance, jump-diffusion and L\'evy models with a Brownian component are used to describe asset returns which have both continuous variation and sudden jumps; see \cite{CGMY,Wu}.
Analytically, the operator $\mathcal L$ in \eqref{operator-L} below is the natural non-local perturbation of a uniformly elliptic operator in divergence form, and its heat kernel is the fundamental solution of the corresponding integro-differential heat equation.

In many such situations, the jump kernel has a polynomial tail which is lighter than that of any non-Gaussian stable law, so that the jumps may have a finite second moment.
Such jump kernels lie outside the stable-like framework of \cite{CK1}, which requires the weak scaling exponents of the jump kernels
near infinity to be strictly smaller than $2$.
They are also not covered by the exponentially decaying jump kernels considered in \cite{CKKW2022}.
The study of jump kernels with such lighter tails is important both in theory and in applications.
In applications, heavy-tailed data with finite variance are common.
For example, the tails of the distribution of standardized stock log returns are well described by a power law with a cumulative tail exponent of about $3$---the so-called inverse cubic law; see \cite{GMAS,GGPS}.
Such returns have finite variance, and their tail exponent lies well outside the range $(0,2)$ of stable laws.
We refer to \cite{CSN} for power-law data in many other fields.
In theory, these kernels with lighter tails lie between the two classical regimes.
The space-time scaling can be diffusive at large scales, as for a process with finite variance, yet Gaussian heat kernel bounds fail, since the probability of a large displacement decays only polynomially.
Thus neither the Aronson-type estimates for diffusions nor the estimates for stable-like processes apply.
When $\phi_j(r)$ is comparable to $r^\beta$ at infinity, the second moment of the jump kernel is finite exactly when $\beta>2$.
Below this threshold, large jumps determine the large-scale behavior.
Above it, the process behaves diffusively at large scales, but the far off-diagonal behavior of the heat kernel is still governed by single large jumps.
When $\phi_j(r)$ is comparable to $r^2$ at infinity, the effective jump scale function grows more slowly than $r^2$ by a logarithmic factor.
For a general jump kernel, the effective jump scale function $\phi_{jc}$ is given by \eqref{definition-phijc}.
A complete description of the heat kernel across these regimes therefore requires determining, at every space-time scale, which of the diffusion part, the accumulation of moderate jumps and a single large jump dominates.
This is the central question addressed in this paper; see Figure \ref{fig:heat-kernel-regimes} below.

The aim of this paper is to establish sharp two-sided heat kernel estimates for symmetric diffusions with jumps on $\R^d$, allowing general polynomial decay of the jump kernels at infinity.
More precisely, we consider symmetric diffusions with jumps whose generator has the following formal expression:
\begin{equation}\label{operator-L}
    \mathcal L u(x)
    =\frac{1}{2}\sum_{i,j=1}^d\frac{\partial}{\partial x_i}\left(a_{ij}(x)\frac{\partial u(x)}{\partial x_j}\right) +\lim_{\varepsilon\to0}\int_{\{y\in\R^d:\,|y-x|>\varepsilon\}}\bigl(u(y)-u(x)\bigr)J(x,y)\,\d y,
\end{equation}
where $A(x)=(a_{ij}(x))_{1\le i,j\le d}$ is a symmetric $d\times d$ matrix-valued measurable function on $\R^d$ which is uniformly elliptic and bounded, i.e., there exists a constant $c_1\ge1$ such that for every $x\in\R^d$ and $\xi=(\xi_1,\ldots,\xi_d)\in\R^d$,
\begin{align}\label{u-c}
    c_1^{-1}\sum_{i=1}^d\xi_i^2\le\sum_{i,j=1}^d a_{ij}(x)\xi_i\xi_j\le c_1\sum_{i=1}^d\xi_i^2.
\end{align}
The jump kernel $J$ is a symmetric non-negative measurable function on $\R^d\times\R^d\setminus\mathrm{diag}$ (where $\mathrm{diag}:=\{(x,x):x\in\R^d\}$) such that there exists a constant $c_2\ge1$ so that
\begin{align}\label{jump-kernel}
    \frac{c_2^{-1}}{|x-y|^d\phi_j(|x-y|)}\le J(x,y)\le\frac{c_2}{|x-y|^d\phi_j(|x-y|)}
\end{align}
for every $x,y\in\R^d$ with $x\ne y$.
Here $\phi_j:[0,\infty)\to[0,\infty)$ is a strictly increasing continuous function with $\phi_j(0)=0$ and satisfying possibly different scaling behaviors at zero and at infinity.
More precisely, there exist constants $0<\alpha_1\le\alpha_2<2$ and $c_3,c_4>0$ such that
\begin{align}\label{phij-small}
    c_3\left(\frac{R}{r}\right)^{\alpha_1}\le\frac{\phi_j(R)}{\phi_j(r)}\le c_4\left(\frac{R}{r}\right)^{\alpha_2},\quad 0<r\le R\le1,
\end{align}
and there exist constants $0<\beta_1\le\beta_2<\infty$ and $c_5,c_6>0$ such that
\begin{align}\label{phij-large}
    c_5\left(\frac{R}{r}\right)^{\beta_1}\le\frac{\phi_j(R)}{\phi_j(r)}\le c_6\left(\frac{R}{r}\right)^{\beta_2},\quad 1\le r\le R<\infty.
\end{align}
With merely measurable coefficients, the generator $\mathcal L$ in \eqref{operator-L} is understood in the weak sense through \eqref{DF0} below.

Heat kernel estimates for diffusions with jumps were obtained in \cite{CK1,CKW-Adv} for jump kernels whose scaling index
$\beta_2$ is strictly smaller than $2$,
while heat kernel estimates for pure-jump processes whose jump kernels have light polynomial tails were obtained in \cite{CKW-Pisa}.
To the best of our knowledge, however, two-sided heat kernel estimates for diffusions with jumps on $\R^d$ have not been
studied
 before for jump kernels with arbitrary polynomial decay, that is, for all large-scale indices $0<\beta_1\le\beta_2<\infty$ in \eqref{phij-large}, where the effective jump scale $\phi_{jc}$
 need not be comparable to $\phi_j$ at infinity.

Throughout the paper, we use $:=$ to denote a definition. For $a,b\in\R$, we write $a\vee b:=\max\{a,b\}$, $a\wedge b:=\min\{a,b\}$ and $a^+:=a\vee0$. For non-negative functions $f$ and $g$, we write $f\asymp g$ if there exists a constant $c_0\ge1$ such that $c_0^{-1}g\le f\le c_0g$ throughout the domain under consideration.

The main contributions of this paper are as follows.
\begin{enumerate}
    \item[(i)] \emph{Sharp global estimates for all polynomial tails.} We establish sharp two-sided heat kernel estimates, valid for all $t>0$ and $x,y\in\R^d$, for the full range $0<\beta_1\le\beta_2<\infty$ of large-scale indices; see Theorem \ref{HK-main}.
    The estimates are expressed by a single formula, valid for all times and all pairs of points, and not by separate statements for small and large times.
    An equivalent description with two explicit regimes is given in Corollary \ref{HK}.
    The estimates in Theorem \ref{HK-main} contain the results of \cite[Theorem 1.4]{CK1} for diffusions with mixed stable-like jumps as a special case; see Example \ref{ex:diffusion-stable}.

    \item[(ii)] \emph{Identification of the effective scale.} We show that the space-time scale of the process is $\phi=\phi_c\wedge\phi_{jc}$, where $\phi_c(r)=r^2$ is the diffusion scale and
$\phi_{jc}$ is the effective jump scale of the jump kernel; see \eqref{definition-phijc}.
 The diffusion part determines the near-diagonal scale at small times.
There is a phase transition in the scaling exponents at infinity.
If $\beta_2<2$, then $\phi(r)\asymp\phi_j(r)$ for $r\ge1$.
    If $\beta_1>2$, then $\phi(r)\asymp r^2$ for all $r>0$, so that the process is diffusive at all scales, although its heat kernel has polynomial off-diagonal tails; see Example \ref{ex:finite-second-moment}.
    In the critical case $\beta_1=\beta_2=2$, we obtain $\phi(r)\asymp r^2/\log r$ for large $r$; see Example \ref{ex:critical}.

    \item[(iii)] \emph{The transition between the Gaussian-type and the jump regimes.} We determine explicitly the boundary $t=t_*(r)$ between the regime where the heat kernel has a Gaussian-type profile at the effective scale and the regime where it is given by
    $tJ(x,y)$, the contribution of a single large jump; see \eqref{definition-tstar}.
    This boundary involves the logarithmic factor $H_\phi(r)=\log(4\phi_j(r)/\phi(r))$, which measures the separation between $\phi_j$ and $\phi$.
    At small times, it reduces to the curve $|x-y|\asymp\sqrt{t\log(1/t)}$; see Figure \ref{fig:heat-kernel-regimes}.

    \item[(iv)] \emph{Methods for the upper bounds.} We combine a Nash-type inequality for the Dirichlet form having both diffusion and jump components
    with the generalized Davies' method of \cite{CKKW2021} and Meyer's construction.
    The main difficulty is that the diffusion and jump contributions to Davies' exponent must be balanced simultaneously, at a scale which is not comparable to $\phi_j$ in general.
    For large times, we adapt the argument of \cite{CZH} for Markov chains, and
     derive the assumption imposed in \cite{CZH} from the weak scaling conditions on $\phi_j$ instead of assuming it; see Lemma \ref{lem:CZH-assumption}.

    \item[(v)] \emph{Methods for the lower bounds.} We establish a new weighted Poincar\'e inequality for Dirichlet forms with both diffusion and jump parts,
    which holds uniformly in the scale $r>0$; see Proposition \ref{prop:mixed-weighted-poincare}.
    By the comparison \eqref{J-and-Jdelta} of jump kernels, it applies to approximating Dirichlet forms with a constant independent of the approximation parameter $\delta\in(0,1)$.
    This gives near-diagonal lower bounds for the Dirichlet heat kernels at all space-time scales, and not just for small times as in \cite{CK1}.
    The off-diagonal lower bounds then follow from exit time estimates, the L\'evy system formula and a chaining argument.

    \item[(vi)] \emph{Applications.} We establish the parabolic Harnack inequality at the effective scale $\phi$ (Theorem \ref{thm:PHI}), the H\"older continuity of bounded parabolic functions and the joint continuity of the heat kernel (Theorem \ref{thm:holder-continuity}),
 as well as the elliptic Harnack inequality and the H\"older continuity of bounded harmonic functions (Corollary \ref{cor:EHI}).
 We also derive sharp two-sided Green function estimates in every dimension $d\ge1$, together with a criterion for the transience of $X$ (Theorem \ref{thm:green-function}).

    \item[(vii)] \emph{The pure-jump case.} Although $A$ is assumed to be uniformly elliptic in our main results, the method also applies when $A=0$. In this case, Theorem \ref{prop:pure-jump} combines the bounds of \cite[Theorem 1.2]{BKKL} with our chaining argument and yields two-sided estimates with a Gaussian-type term for all $t>0$; see \eqref{eq:pure-jump-revised1}.
\end{enumerate}

We now introduce the Dirichlet form and the associated process in order to state our main results.
For $f,g\in C_c^1(\R^d)$ (the space of continuously differentiable functions on $\R^d$ with compact support), define
\begin{equation}\mathcal E(f,g):=\mathcal E^{(c)}(f,g)+\mathcal E^{(j)}(f,g) \label{DF0}\end{equation} with
\begin{align}
        \mathcal E^{(c)}(f,g)&:=\frac12\int_{\R^d}\sum_{i,j=1}^d a_{ij}(x)\frac{\partial f(x)}{\partial x_i}\frac{\partial g(x)}{\partial x_j}\,\d x,\notag\\
    \mathcal E^{(j)}(f,g)&:= \frac12\iint_{\R^d\times\R^d\setminus\mathrm{diag}}(f(x)-f(y))(g(x)-g(y))J(x,y)\,\d x\,\d y,\notag
\end{align}
and let
\begin{equation}\label{DF1}
    \mathcal F := \overline{C_c^1(\R^d)}^{\,\mathcal E_1},
\end{equation}
where, for $\alpha>0$, $\mathcal E_\alpha(f,g):=\mathcal E(f,g)+\alpha\int_{\R^d} f(x)g(x)\, \d x$.
By Lemma \ref{Z-domain}, $\mathcal F$ is the Sobolev space $W^{1,2}(\R^d)$, and $(\mathcal E,\mathcal F)$ is a regular symmetric Dirichlet form on $L^2(\R^d;\d x)$, where $\d x$ denotes the Lebesgue measure on $\R^d$, which is $\sigma$-finite.
The term $\mathcal E^{(c)}$ is the strongly local part of $(\mathcal E,\mathcal F)$, and $\mathcal E^{(j)}$ is the pure-jump part.
In terms of the Beurling--Deny decomposition, the symmetric jumping measure is the $\sigma$-finite measure $\frac12J(x,y)\,\d x\,\d y$ on $\R^d\times\R^d\setminus\mathrm{diag}$, and there is no killing term for $(\mathcal E,\mathcal F)$.
Here and in what follows, a function in $\mathcal F$ is always represented by its quasi-continuous version.

Let $(\mathcal L,\mathcal D(\mathcal L))$ denote the non-positive self-adjoint generator associated with $(\mathcal E,\mathcal F)$ on $L^2(\R^d;\d x)$.
Its formal expression is given by \eqref{operator-L}.
More precisely, the domain $\mathcal D(\mathcal L)$ consists of all $f\in\mathcal F$ for which there exists $u\in L^2(\R^d;\d x)$ such that $\mathcal E(f,g)=-\langle u,g\rangle_{L^2(\R^d;\d x)}$ for every $g\in\mathcal F$.
For such $f$, we set $\mathcal L f=u$.
Let $\{P_t\}_{t\ge0}$ be the strongly continuous symmetric contraction semigroup on $L^2(\R^d;\d x)$ generated by $\mathcal L$,
or equivalently, by $(\mathcal E,\mathcal F)$ on $L^2(\R^d;\d x)$.
Associated with the regular Dirichlet form $(\mathcal E,\mathcal F)$ is a symmetric Hunt process
\[X=\left(\Omega,\mathcal M,\{\mathcal M_t\}_{t\ge0},\{X_t\}_{t\ge0},\{\mathbb P_x\}_{x\in\R^d\setminus\N}\right).\]
Here $\Omega$ is the space of right-continuous paths with left limits from $[0,\infty)$ to $\R^d_\partial:=\R^d\cup\{\partial\}$, the one-point compactification of $\R^d$, where $\partial$ serves as the cemetery point, $X_t(\omega)=\omega(t)$ for $\omega\in\Omega$, $\{\mathcal M_t\}_{t\ge0}$ is the minimal augmented admissible filtration with $\mathcal M=\mathcal M_\infty$,
and each $\mathbb P_x$ is a probability measure on $(\Omega,\mathcal M)$ with $\mathbb P_x (X_0 =x)=1$.
The set $\N\subset\R^d$ is properly exceptional for $(\mathcal E,\mathcal F)$; that is, $\N$ is a Borel set of zero Lebesgue measure, and $\mathbb P_x(X_t\in\N\text{ or }X_{t-}\in\N\text{ for some }t>0)=0$ for every $x\in\R^d\setminus\N$.
The symmetric Hunt process $X$ is unique up to a properly exceptional set; see \cite[Theorem 4.2.8]{FOT}.
We fix such a process $X$ and such a properly exceptional set $\N$, and we will enlarge $\N$ if necessary and keep the same notation.
We denote by $\mathbb E_x$ the expectation with respect to $\mathbb P_x$.
By Lemma \ref{lem:X-conservative}, $X$ is conservative.
For every bounded Borel measurable function $f$ on $\R^d$, a pointwise version of the semigroup is given by
\[P_tf(x)=\mathbb E_x[f(X_t)],\quad t\ge0,\;x\in \R^d\setminus\N.\]

The heat kernel associated with the semigroup $\{P_t\}_{t\ge0}$, if it exists, is a non-negative measurable function $p(t,x,y):(0,\infty)\times (\R^d\setminus\N) \times (\R^d\setminus\N) \longrightarrow [0,\infty)$ such that
\[ \mathbb E_x[f(X_t)]=P_tf(x)=\int_{\R^d}p(t,x,y)f(y)\,\d y,\quad t>0,\; x\in \R^d\setminus\N \]
for every bounded Borel measurable function $f$ on $\R^d$,
\[ p(t,x,y)=p(t,y,x),\quad t>0, \; x,y\in \R^d\setminus\N, \]
and
\[ p(s+t,x,z)=\int_{\R^d}p(s,x,y)p(t,y,z)\,\d y,\quad s,t>0,\;x,z\in \R^d\setminus\N. \]
The function $p(t,x,y)$ is also called the transition density function of $X$ with respect to the Lebesgue measure.
In some arguments below, we extend, without further mention, $p(t,x,y)$ to all $x,y\in\R^d$ by setting $p(t,x,y)=0$ whenever $x\in\N$ or $y\in\N$.

Note that the condition $\alpha_2<2$ in \eqref{phij-small} guarantees that
\[
\int_0^r\frac{s}{\phi_j(s)}\,\d s<\infty \quad \hbox{for every } r>0.
\]
Hence, as in \cite[(1.10)]{BKKL}, we define the effective jump scale function by
\begin{align}\label{definition-phijc}
    \phi_{jc}(r):=\frac{r^2}{2\displaystyle\int_0^r\frac{s}{\phi_j(s)}\,\d s}, \quad r>0,
\end{align}
while the diffusion scale function is
\[\phi_c(r):=r^2 \quad \hbox{for } r\geq 0.
\]
The effective jump scale function $\phi_{jc}(r)$ is strictly increasing in $r>0$
(see Proposition \ref{prop:phijc-scaling}(1)), and
$\lim_{r\to 0+} \phi_{jc}(r) =0$ under \eqref{phij-small}.
We set $\phi_{jc}(0):=0$.
We note that \eqref{phij-small} implies that $\phi_{jc}(r)\asymp\phi_j(r)$ for $0<r\le1$ (see Proposition \ref{prop:phijc-scaling}(2) for details).
As will be shown below, for $r\ge1$, we have $\phi_{jc}(r)\asymp\phi_j(r)$ when $\beta_2<2$, and $\phi_{jc}(r)\asymp r^2$ when $\beta_1>2$.
In the critical case $\beta_1=\beta_2=2$, we have $\phi_j(r)\asymp r^2$ and $\phi_{jc}(r)\asymp r^2/\log(1+r)$ for $r\ge1$.
The effective space-time scale of the process $X$ is defined by
\begin{align}\label{definition-phi}
    \phi(r):=\phi_c(r)\wedge\phi_{jc}(r),\quad r\ge0,
\end{align}
and, in particular, $\phi(r)\asymp r^2$ for $0<r\le1$.

We next introduce inverse functions. For a non-decreasing function $f$ on $(0,\infty)$, we denote by $f^{-1}$ its generalized inverse
\[f^{-1}(r):=\inf\{s>0:f(s)\ge r\}.\]
In particular, when $f$ is continuous and strictly increasing, the generalized inverse coincides with the usual inverse of $f$.
Both $\phi_c$ and $\phi_{jc}$ are continuous and strictly increasing on $(0,\infty)$, with limits $0$ and $\infty$ at $0$ and $\infty$, respectively.
Thus, they admit usual inverse functions, denoted by $\phi_c^{-1}$ and $\phi_{jc}^{-1}$.
Since $\phi=\phi_c\wedge\phi_{jc}$, the function $\phi$ is also continuous and strictly increasing
on $[0, \infty)$, and its inverse is given by
\[\phi^{-1}(r)=\phi_c^{-1}(r)\vee\phi_{jc}^{-1}(r).\]
In particular, we have $\phi^{-1}(0)=\phi_{jc}^{-1}(0)=0$.
For $r>0$, define $\bar\phi_{jc}(r):=\phi_{jc}(r)/r$ and
\[\bar\phi(r):=\frac{\phi(r)}r=r\wedge\bar\phi_{jc}(r).\]

Throughout this paper, unless otherwise stated, the dimension $d\ge1$ is arbitrary, and we assume that the diffusion matrix $A$ satisfies \eqref{u-c}, that the jump kernel $J$ satisfies \eqref{jump-kernel}, and that $\phi_j$ satisfies the weak scaling conditions \eqref{phij-small} and \eqref{phij-large}.
No regularity of $A$ or $J$ beyond measurability is assumed.

To state the main result, we define for $t>0$, $r\ge0$ and $a>0$,
\begin{equation}\label{hk-terms}
    p^{(c)}_a(t,r):=\left(\phi^{-1}(t)\right)^{-d}\exp\left(-\frac{a\,r^2}{(\phi^{-1}(t))^2}\right),\qquad
    p^{(j)}(t,r):=\frac{t}{r^d\phi_j(r)},
\end{equation}
where $p^{(j)}(t,0):=\infty$.
We call these functions the diffusion term and the jump term, respectively.
The diffusion term $p^{(c)}_a$ uses the effective scale and may include the cumulative effect of jumps.

The main result of this paper is as follows.
\begin{theorem}\label{HK-main}
    The process $X$ has a jointly continuous heat kernel $p(t,x,y)$ on $(0,\infty)\times\R^d\times\R^d$.
    Moreover, there exist positive constants $C_1$, $C_2$, $C_3$ and $C_4$ such that for every $t>0$ and $x,y\in\R^d$, with $r:=|x-y|$,
    \begin{equation}\label{HK-unified}
    \begin{split}
        C_1\left[(\phi^{-1}(t))^{-d}\wedge\left(p^{(c)}_{C_2}(t,r)+p^{(j)}(t,r)\right)\right]&\le p(t,x,y)\\
        &\le C_3\left[(\phi^{-1}(t))^{-d}\wedge\left(p^{(c)}_{C_4}(t,r)+p^{(j)}(t,r)\right)\right].
    \end{split}
    \end{equation}
\end{theorem}

Theorem \ref{HK-main} implies, in particular, that the heat kernel $p(t,x,y)$ defines a Feller process $\widetilde X$ on $\R^d$ which has the strong Feller property.
Since $X$ and $\widetilde X$ have the same law for every starting point in $\R^d\setminus\N$, the Hunt process $X$ can be refined to be the Feller process $\widetilde X$, and so the properly exceptional set $\N$ can be taken to be empty; see Remark \ref{rmk:holder}(i).

\smallskip

The estimate \eqref{HK-unified} is similar in form to the estimate for diffusions with mixed stable-like jumps in \cite[Theorem 1.4]{CK1}, but it is not identical to it.
In \cite{CK1}, the Gaussian term is written at the diffusive scale $\sqrt t$, while the diffusion term in \eqref{HK-unified} is written at the effective scale $\phi^{-1}(t)$; see Example \ref{ex:diffusion-stable} for the relation between the two forms.
Note that the estimate \eqref{HK-unified} implies that $C_1 \left(\phi^{-1}(t)\right)^{-d} \leq p(t, x, x) \leq C_3 \left(\phi^{-1}(t)\right)^{-d}$
for all $t>0$ and $x\in \R^d$. Hence we call $\left(\phi^{-1}(t)\right)^{-d}$ the on-diagonal estimate for the heat kernel $p(t, x, y)$.

\smallskip

The estimate \eqref{HK-unified} does not show explicitly which of its terms is dominant. This is described by the next result. For a constant $C_*>0$ and $r>0$, define
\begin{equation}\label{definition-tstar}
    H_\phi(r):=\log\frac{4\phi_j(r)}{\phi(r)},\qquad t_*(r):=C_*\,r\,\bar\phi\Big(\frac{r}{H_\phi(r)}\Big)=C_*H_\phi(r)\,\phi\Big(\frac{r}{H_\phi(r)}\Big).
\end{equation}
Since $\phi\le\phi_{jc}\le\phi_j$ (see Proposition \ref{prop:phijc-scaling}(1)), we have $H_\phi(r)\ge\log4>1$ for every $r>0$. We also set $t_*(0)=0$.

\begin{corollary}\label{HK}
    There exists a constant $C_5>0$ such that, for every $C_*\in(0,C_5]$, there exist constants $C_6\ge1$ and $C_7\ge C_8>0$ such that, with $t_*$ defined by \eqref{definition-tstar}, for every $t>0$ and $x,y\in\R^d$ with $r:=|x-y|$,
    \begin{equation}\label{HK-global}
    \begin{aligned}
        C_6^{-1}p^{(c)}_{C_7}(t,r)&\le p(t,x,y)\le C_6\,p^{(c)}_{C_8}(t,r)
         \quad &&\text{if } t\ge t_*(r),\\
        C_6^{-1}p^{(j)}(t,r)&\le p(t,x,y)\le C_6\,p^{(j)}(t,r)
           &&\text{if } 0<t\le t_*(r).
    \end{aligned}
    \end{equation}
\end{corollary}

Figure \ref{fig:heat-kernel-regimes} shows which term of the heat kernel estimates in
Corollary \ref{HK} is dominant in each region, with $r:=|x-y|$.
The figure shows the general situation, and the regimes are determined up to structural constants.
In special cases, some transition curves have the same order and can be represented by a single curve.
\begin{figure}[!htbp]
    \centering
    \includegraphics[width=0.92\textwidth]{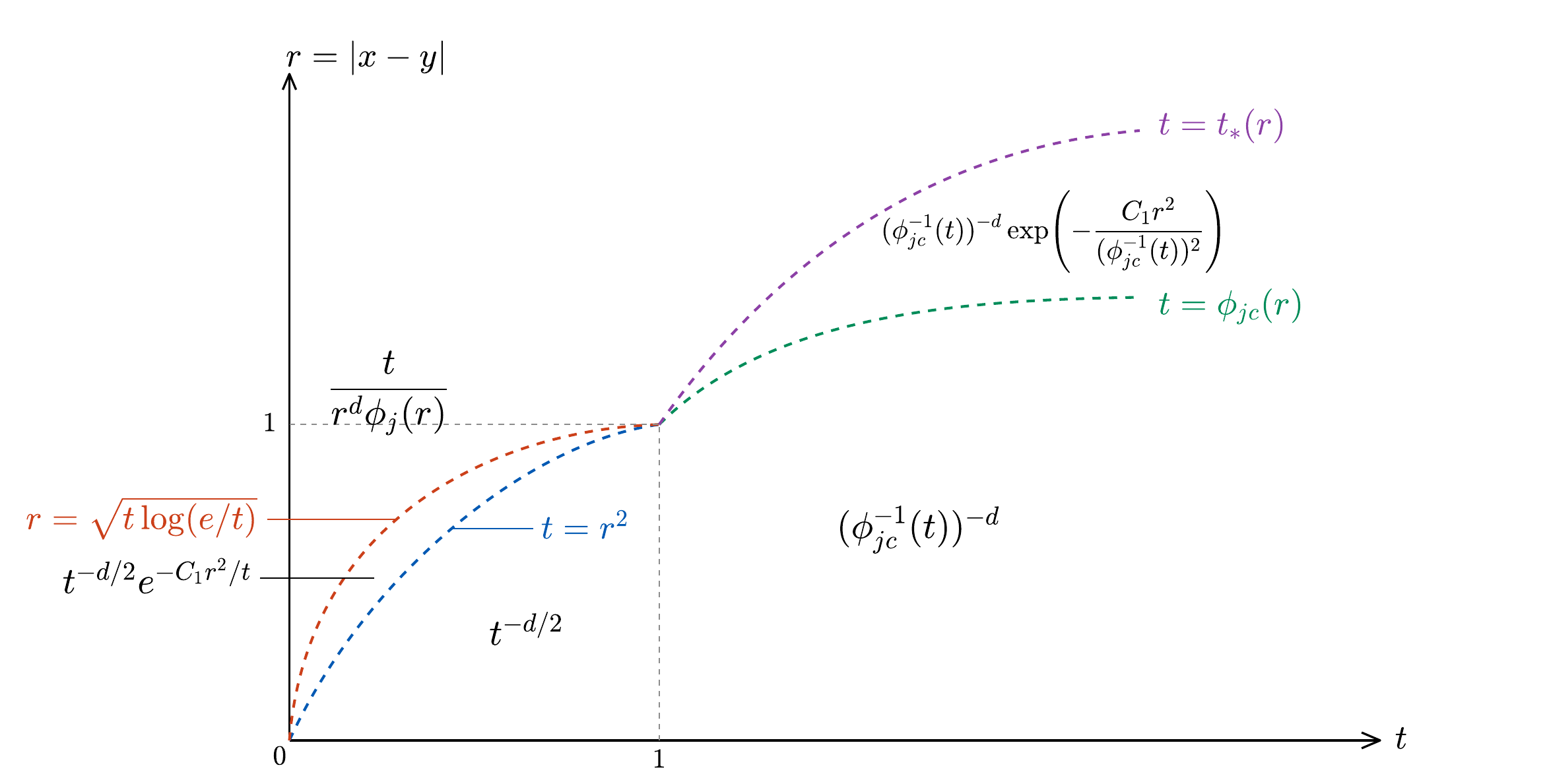}
    \caption{The dominant term of the heat kernel estimates in each space-time region, with time $t$ on the horizontal axis and $r=|x-y|$ on the vertical axis.
    The curves are schematic and indicate orders of magnitude as in Corollary \ref{HK}.
    Their common point $(1,1)$ is a drawing convention.
   The symbol $C_1$ in the figure stands for either of the two constants $C_7$ and $C_8$ in the exponents in \eqref{HK-global}, after a change of scale.
        The lower curve, drawn as $t=r^2$ for $t\le1$ and as $t=\phi_{jc}(r)$ for $t\ge1$, represents $t=\phi(r)$, since $\phi(r)\asymp r^2$ for $r\le1$ and $\phi(r)\asymp\phi_{jc}(r)$ for $r\ge1$.
    The upper curve represents $t=t_*(r)$; for $t\le1$ it is drawn as $r=\sqrt{t\log(e/t)}$, since $t_*(r)\asymp r^2/\log(e/r)$ for small $r$.
    Below the lower curve, the near-diagonal term $(\phi^{-1}(t))^{-d}$ dominates, where $\phi^{-1}(t)\asymp\sqrt t$ for $t\le1$ and $\phi^{-1}(t)\asymp\phi_{jc}^{-1}(t)$ for $t\ge1$.
    Between the two curves, the diffusion term dominates, and above the upper curve, the jump term $t/(r^d\phi_j(r))$ dominates.}
    \label{fig:heat-kernel-regimes}
\end{figure}

\begin{remark}\label{rmk:HK} We make some comments on Theorem \ref{HK-main} and Corollary \ref{HK}.
\begin{enumerate}
    \item[(i)] The constants $C_7$ and $C_8$ in the exponents of the lower and upper bounds in \eqref{HK-global} may differ, so that the two exponential profiles need not be comparable to each other. At $t=t_*(r)>0$, both lines of \eqref{HK-global} hold. In Theorem \ref{HK-main}, the two constants in the exponents are displayed explicitly as $C_2$ and $C_4$.

    \item[(ii)] The estimate \eqref{HK-global} describes the different roles of diffusion and jump components.
    At small times, $\phi^{-1}(t)\asymp\sqrt t$, and so the diffusion always determines the near-diagonal scale and gives rise to a Gaussian regime, while the far off-diagonal estimates are determined by the jump kernel.
    At large times, the near-diagonal term is comparable to $(\phi_{jc}^{-1}(t))^{-d}$. The diffusion term reflects the cumulative effect of jumps, with its form determined by the effective scale $\phi_{jc}$.
    In particular, for the finite-second-moment case (see Example \ref{ex:finite-second-moment}), this term has a Gaussian form at the level of two-sided estimates.
    It also includes the critical case $\beta_1=\beta_2=2$ (see Example \ref{ex:critical}).
    The far off-diagonal estimates remain determined by the jump kernel.

    \item[(iii)] The estimate \eqref{HK-global} holds for every sufficiently small $C_*>0$, with $C_6$, $C_7$ and $C_8$ depending on $C_*$.
    Thus, the transition curve $t=t_*(|x-y|)$ between the exponential regime and the polynomial regime is determined up to a multiplicative constant.
\end{enumerate}
\end{remark}

To illustrate the power of Theorem \ref{HK-main} and Corollary \ref{HK}, and their connections with existing results, we present the following examples.

\begin{example}[Diffusions with Mixed Stable-Like Jumps]\label{ex:diffusion-stable}
	Suppose that the diffusion matrix $A$ satisfies \eqref{u-c} and the jump kernel $J$ satisfies \eqref{jump-kernel}, where $\phi_j$ satisfies
	\[C_9^{-1}\left(\frac{R}{r}\right)^{\alpha_1}\le\frac{\phi_j(R)}{\phi_j(r)}\le C_9\left(\frac{R}{r}\right)^{\alpha_2},\quad 0<r\le R<\infty\]
	for some constants $C_9\ge1$ and $0<\alpha_1\le\alpha_2<2$.
	Thus, the large-scale scaling condition holds with $\beta_1=\alpha_1$ and $\beta_2=\alpha_2$, so $0<\beta_1\le\beta_2<2$.
	In this case,
	\[\phi_{jc}(r)\asymp\phi_j(r),\quad \phi(r)\asymp r^2\wedge\phi_j(r),\quad r>0.\]
	Since $\alpha_2<2$, it follows that $\phi^{-1}(t)\asymp\sqrt t$ for $0<t\le1$, that $\phi^{-1}(t)\asymp\phi_j^{-1}(t)$ and $\phi_j^{-1}(t)\ge C_{10}\sqrt t$ for $t\ge1$, and that $(\phi^{-1}(t))^{-d}\asymp t^{-d/2}\wedge(\phi_j^{-1}(t))^{-d}$ for all $t>0$.
	We claim that Theorem \ref{HK-main} yields the following estimates: there exist positive constants $C_{11},\ldots,C_{14}$ such that, for every $t>0$ and $x,y\in\R^d$,
	\begin{align*}
		C_{11}\left[\left(t^{-d/2}\wedge\left(\phi_j^{-1}(t)\right)^{-d}\right)\wedge\left(t^{-d/2}\exp\left(-\frac{C_{12}|x-y|^2}{t}\right)+\frac{t}{|x-y|^d\phi_j(|x-y|)}\right)\right]\le p(t,x,y)&\\
		\le C_{13}\left[\left(t^{-d/2}\wedge\left(\phi_j^{-1}(t)\right)^{-d}\right) \wedge\left(t^{-d/2}\exp\left(-\frac{C_{14}|x-y|^2}{t}\right)+\frac{t}{|x-y|^d\phi_j(|x-y|)}\right)\right]&.
	\end{align*}
	This recovers the two-sided heat kernel estimates in \cite[Theorem 1.4]{CK1}.
	
	To prove the claim, let $x\ne y$ and write $r=|x-y|$.
	Suppose first that $0<t\le1$.
	Since $\phi^{-1}(t)\asymp\sqrt t$, for every $a>0$ the term $p^{(c)}_a(t,r)$ is bounded from above and from below by constant multiples of $t^{-d/2}\exp(-a'r^2/t)$ with possibly different positive values of $a'$ in the two bounds.
	Hence, for $0<t\le1$, the estimates above coincide with \eqref{HK-unified}.
	Now, we consider the case that $t\ge1$.
	Recall that $\phi^{-1}(t)\asymp\phi_j^{-1}(t)$ and $\phi_j^{-1}(t)\ge C_{10}\sqrt t$.
	If $r\le\phi_j^{-1}(t)$, then $r^d\phi_j(r)\le(\phi_j^{-1}(t))^dt$, that is, $p^{(j)}(t,r)\ge(\phi_j^{-1}(t))^{-d}$.
	Suppose that $r>\phi_j^{-1}(t)$.
	By the upper scaling condition on $\phi_j$, we have $\phi_j(r)/t\le C_9(r/\phi_j^{-1}(t))^{\alpha_2}$.
	Hence, for every $a>0$,
	\[
	\frac{(\phi_j^{-1}(t))^{-d}}{p^{(j)}(t,r)}\exp\left(-\frac{ar^2}{(\phi_j^{-1}(t))^2}\right)\le C_9\left(\frac r{\phi_j^{-1}(t)}\right)^{d+\alpha_2}\exp\left(-\frac{ar^2}{(\phi_j^{-1}(t))^2}\right)\le c_1(a)\]
	and \[
	\frac{t^{-d/2}}{p^{(j)}(t,r)}\exp\left(-\frac{ar^2}{t}\right)\le c_2\left(\frac r{\sqrt t}\right)^{d+\alpha_2} \exp\left(-\frac{ar^2}{t}\right) \le c_3(a).
	\]
	Thus, for $t\ge1$, \eqref{HK-unified} and the estimates above both reduce to the mixed stable-like form
	\[p(t,x,y)\asymp\left(\phi_j^{-1}(t)\right)^{-d}\wedge\frac{t}{|x-y|^d\phi_j(|x-y|)},\quad t\ge1,\ x,y\in\R^d.\]
	In terms of Corollary \ref{HK}, we have $t_*(r)\asymp\phi_j(r)\asymp\phi(r)$ for $r\ge1$, so that the exponential regime is not visible at large scales; see also Remark \ref{rmk:long-time-regimes}(i).
\end{example}

\begin{example}[The Finite-Second-Moment Case $\beta_1>2$] \label{ex:finite-second-moment}
    Suppose that $A$ satisfies \eqref{u-c} and $J$ satisfies \eqref{jump-kernel}, with $\phi_j$ satisfying \eqref{phij-small} and \eqref{phij-large} with $\beta_1>2$.
    Then $\phi_{jc}(r)\asymp r^2$ for $r\ge1$, and consequently $\phi(r)\asymp r^2$ for all $r>0$.
    By \eqref{HK-unified}, we obtain the following estimates: there exist positive constants $C_{15},\ldots,C_{18}$ such that, for every $t>0$ and $x,y\in\R^d$,
    \begin{align*}
        C_{15}\left[t^{-d/2}\wedge\left(t^{-d/2}\exp\left(-\frac{C_{16}|x-y|^2}{t}\right)+\frac{t}{|x-y|^d\phi_j(|x-y|)}\right)\right]\le p(t,x,y)&\\
        \le C_{17}\left[t^{-d/2}\wedge\left(t^{-d/2}\exp\left(-\frac{C_{18}|x-y|^2}{t}\right)+\frac{t}{|x-y|^d\phi_j(|x-y|)}\right)\right]&.
    \end{align*}
    In this case, the jump kernel has a finite second moment in the sense that
    \[\sup_{x\in\R^d}\int_{\R^d}|x-y|^2J(x,y)\,\d y<\infty.\]
    This is consistent with the quadratic scale.
\end{example}

\begin{example}[The Critical Case $\beta_1=\beta_2=2$]\label{ex:critical}
    Suppose that the diffusion matrix $A$ satisfies \eqref{u-c} and the jump kernel $J$ satisfies \eqref{jump-kernel}, with $\phi_j$ satisfying \eqref{phij-small} and \eqref{phij-large} and $\beta_1=\beta_2=2$. Then
    \[\phi_j(r)\asymp r^2,\quad \phi_{jc}(r)\asymp\phi(r)\asymp\frac{r^2}{\log(1+r)},\quad r\ge1.\]
    Consequently, $\phi_{jc}^{-1}(t)\asymp\phi^{-1}(t)\asymp\sqrt{t\log(1+t)}$ for $t\ge1$.
    By \eqref{HK-unified}, there exist positive constants $C_{19},\ldots,C_{22}$ such that, for every $t\ge1$ and $x,y\in\R^d$ with $r:=|x-y|$,
    \begin{align*}
        C_{19}\left[\bigl(t\log(1+t)\bigr)^{-d/2}\wedge\left(\bigl(t\log(1+t)\bigr)^{-d/2}\exp\left(-\frac{C_{20}r^2}{t\log(1+t)}\right)+\frac{t}{r^d\phi_j(r)}\right)\right]\le p(t,x,y)&\\
        \le C_{21}\left[\bigl(t\log(1+t)\bigr)^{-d/2}\wedge\left(\bigl(t\log(1+t)\bigr)^{-d/2}\exp\left(-\frac{C_{22}r^2}{t\log(1+t)}\right)+\frac{t}{r^d\phi_j(r)}\right)\right]&.
    \end{align*}
\end{example}

\begin{example}[Jump Kernels with Logarithmic Corrections]\label{ex:logarithmic}
	Suppose that the diffusion matrix $A$ satisfies \eqref{u-c} and the jump kernel $J$ satisfies \eqref{jump-kernel}, with $\phi_j$ satisfying \eqref{phij-small} and,
for some $\theta\in\R$,
\[
 \phi_j(r)\asymp\frac{r^2}{(1+\log r)^\theta},\qquad r\ge1.
\]
For $1\le r\le R$, we have
\[
 1\le\frac{1+\log R}{1+\log r}\le 1+\log(R/r),\qquad
 \sup_{s\ge1}\frac{(1+\log s)^{|\theta|}}s<\infty.
\]
Hence there exist positive constants $C_{23},C_{24}$ such that
\[
 C_{23}\frac Rr\le\frac{\phi_j(R)}{\phi_j(r)}\le C_{24}\left(\frac Rr\right)^3.
\]
Thus \eqref{phij-large} holds with $\beta_1=1$ and $\beta_2=3$. For $r\ge1$, set
\[
 L_\theta(r):=1+\int_1^r\frac{(1+\log s)^\theta}{s}\,\d s
 \asymp\begin{cases}
 (1+\log r)^{1+\theta},&\theta>-1,\\[2pt]
 1+\log(1+\log r),&\theta=-1,\\[2pt]
 1,&\theta<-1.
 \end{cases}
\]
By \eqref{phij-small}, \eqref{definition-phijc} and \eqref{definition-phi},
\[
 \int_0^r\frac{s}{\phi_j(s)}\,\d s\asymp L_\theta(r),\qquad
 \phi_{jc}(r)\asymp\phi(r)\asymp\frac{r^2}{L_\theta(r)},\qquad r\ge1.
\]
For $t\ge1$, let $s=\phi^{-1}(t)$. Since $s\ge\sqrt t$ and $\sup_{r\ge1}L_\theta(r)/r<\infty$,
\[
 t\asymp\frac{s^2}{L_\theta(s)},\qquad \sup_{t\ge1}\frac{\phi^{-1}(t)}t<\infty,
 \qquad 1+\log s\asymp1+\log t.
\]
Hence $L_\theta(s)\asymp L_\theta(t)$, and there exist positive constants $C_{25},C_{26}$ such that
\[
 C_{25}\sqrt{tL_\theta(t)}\le\phi^{-1}(t)\le C_{26}\sqrt{tL_\theta(t)},\qquad t\ge1.
\]
By Theorem~\ref{HK-main}, there exist positive constants $C_{27},\ldots,C_{30}$ such that, for every $t\ge1$ and $x,y\in\R^d$ with $r=|x-y|$,
\begin{align*}
 C_{27}\left[(tL_\theta(t))^{-d/2}\wedge
 \left((tL_\theta(t))^{-d/2}\exp\left(-\frac{C_{28}r^2}{tL_\theta(t)}\right)
       +p^{(j)}(t,r)\right)\right] \le p(t,x,y)&\\
\le C_{29}\left[(tL_\theta(t))^{-d/2}\wedge
\left((tL_\theta(t))^{-d/2}\exp\left(-\frac{C_{30}r^2}{tL_\theta(t)}\right)
       +p^{(j)}(t,r)\right)\right]&,
\end{align*}
where $p^{(j)}(t,r)\asymp t(1+\log r)^\theta/r^{d+2}$ for $r\ge1$.
The constants may also depend on $\theta$ and the comparison constants for $\phi_j$ on $[1,\infty)$.
For $\theta=0$ we recover Example~\ref{ex:critical}. For $\theta=1$ we have $L_1(t)\asymp\log^2(1+t)$ and hence $\phi^{-1}(t)\asymp\sqrt t\log(1+t)$ for $t\ge1$.
For $\theta<-1$, we have $L_\theta(r)\asymp1$ for $r\ge1$. Hence, as in Example~\ref{ex:finite-second-moment}, the jump kernel has a finite second moment and $\phi(r)\asymp r^2$ for $r\ge1$. However, the transition curves in Corollary~\ref{HK} have different orders at infinity. More precisely, by \eqref{definition-tstar} and Lemma~\ref{rmk:t-star-comparison} below, for all sufficiently large $r$,
	\[ H_\phi(r)\asymp\log\log r,\qquad t_*(r)\asymp\frac{r^2}{\log\log r}. \]
	In Example~\ref{ex:finite-second-moment}, by \eqref{phij-large} with $\beta_1>2$, we have
	\[ H_\phi(r)\asymp\log r,\qquad t_*(r)\asymp\frac{r^2}{\log r} \]
	for all sufficiently large $r$. Thus, even when the jump kernel has a finite second moment, the order of $\phi$ alone does not determine that of $t_*$.
\end{example}

We conclude this section by considering the pure-jump case $A=0$, which is excluded by the uniform ellipticity condition \eqref{u-c} in Theorem \ref{HK-main}.

\begin{theorem}[Pure-Jump Processes with General Polynomial Tails]\label{prop:pure-jump}
	Assume that $J$ satisfies \eqref{jump-kernel} and that $\phi_j$ satisfies \eqref{phij-small} and \eqref{phij-large}.
	Then the semigroup associated with the closure of $(\mathcal E^{(j)},C_c^1(\R^d))$ on $L^2(\R^d;\d x)$ has a jointly continuous heat kernel $p_j(t,x,y)$, and there exist positive constants $C_{31},\ldots,C_{34}$ such that for every $t>0$ and $x,y\in\R^d$ with $r=|x-y|>0$,
	\begin{align}\label{eq:pure-jump-revised1}
		\begin{split}
			C_{31}\left[(\phi_{jc}^{-1}(t))^{-d}\wedge\left( \frac{t}{r^d\phi_j(r)} +(\phi_{jc}^{-1}(t))^{-d} \exp\left(-\frac{C_{32}r^2}{(\phi_{jc}^{-1}(t))^2}\right)\right)\right]
			\le p_j(t,x,y)&\\
			\le C_{33}\left[(\phi_{jc}^{-1}(t))^{-d}\wedge\left( \frac{t}{r^d\phi_j(r)} +(\phi_{jc}^{-1}(t))^{-d} \exp\left(-\frac{C_{34}r^2}{(\phi_{jc}^{-1}(t))^2}\right)\right)\right]&.
		\end{split}
	\end{align}
\end{theorem}

The proof of Theorem \ref{prop:pure-jump} is given in Subsection \ref{subsec:proof-pure-jump}; its new ingredient is the local quadratic comparison of Lemma \ref{lem:local-quadratic-comparison}, which makes the chaining argument work without any additional scaling assumption on $\phi_{jc}$.
We note that the upper bound in \eqref{eq:pure-jump-revised1} follows from \cite[Theorem 1.2, (1.11)]{BKKL}, while the lower bound improves upon \cite[(1.12)]{BKKL} by including an additional Gaussian-type term in the off-diagonal regime.
Moreover, the two-sided heat kernel estimates in \eqref{eq:pure-jump-revised1} hold for all $t>0$ without the additional assumption in \cite[Theorem 1.4]{BKKL} that $\phi_{jc}$ has a weak lower scaling index greater than $1$ at zero or at infinity.
In particular, under \eqref{jump-kernel}--\eqref{phij-large}, we obtain the estimate in \cite[Corollary 1.5]{BKKL} for all $t>0$ without the additional assumptions that $\phi_{jc}$ has a global weak lower scaling index greater than $1$ and that $r\mapsto1/\phi_{jc}(r^{-1/2})$ is a Bernstein function.

For subordinated diffusions on $\R^d$, the estimate in \cite[(3.17)]{Liu} takes the same form as \eqref{eq:pure-jump-revised1}. As pointed out in \cite[p.~26]{Liu}, for general jump kernels, the chaining argument used there does not yield the corresponding lower bound without the additional lower scaling assumption in \cite[Theorem 1.4]{Liu}. In our setting, this difficulty is overcome by the local quadratic comparison established in Lemma \ref{lem:local-quadratic-comparison}.

The rest of the paper is organized as follows.
Section \ref{Heat-kernel-upper-bounds} first describes some basic properties of the scale functions and derives on-diagonal heat kernel upper bounds from a mixed Nash-type inequality.
We then apply Davies' method and Meyer's decomposition to obtain off-diagonal upper bounds for all $t>0$.
Section \ref{Heat-kernel-lower-bound-estimates} is devoted to the heat kernel lower bounds.
We first establish exit time estimates and a weighted Poincar\'e inequality involving both the diffusion and jump parts.
These estimates, together with an approximation argument and Mosco convergence, yield near-diagonal lower bounds, while the off-diagonal lower bounds follow from the L\'evy system and chaining arguments.
The proof of Theorem \ref{prop:pure-jump} is given in Subsection \ref{subsec:proof-pure-jump}.
Section \ref{Applications-of-heat-kernel-estimates} establishes the parabolic Harnack inequality, H\"older estimates for bounded parabolic functions, joint H\"older continuity of the heat kernel, the elliptic Harnack inequality, and sharp two-sided Green function estimates in every dimension.
The proofs of Theorem \ref{HK-main} and Corollary \ref{HK} are also given in Section \ref{Applications-of-heat-kernel-estimates}, after the joint continuity of the heat kernel has been established.
The appendix contains auxiliary results on the approximating processes, the conservativeness of $X$ and the domain of the Dirichlet form.

\medskip

\noindent\textit{Notation.} Unless otherwise specified, all constants are positive and finite.
We number the constants $C_1,C_2,\ldots$ in the statements of results consecutively within each section. When a result is invoked, its constants retain their original indices. Unindexed constants may vary from line to line. Unless otherwise indicated, the constants may depend on dimension $d$, the constants and exponents in \eqref{u-c}--\eqref{phij-large}, the value $\phi_j(1)$ and the fixed auxiliary scaling exponents.
In each proof, we denote the new constants by $c_1,c_2,\ldots$, starting afresh with $c_1$. We write $c_i=c_i(a,b,\ldots)$ for constants depending on $a,b,\ldots$. The constants appearing in \eqref{u-c}--\eqref{phij-large} are referred to by the corresponding equation numbers.
We denote $B(x,r):=\{y\in\R^d:|x-y|<r\}$ for $x\in\R^d$ and $r>0$, and use $|D|$ to denote the Lebesgue measure of a measurable set $D\subset\R^d$.
For $1\le p\le\infty$, we write $\|f\|_p:=\|f\|_{L^p(\R^d;\d x)}$. In particular, $\|f\|_\infty$ denotes the essential supremum of $|f|$. For a kernel $K$, we use $\|K\|_\infty:=\|K\|_{L^\infty(\R^d\times\R^d;\d x\,\d y)}$.
The inner product in $L^2(D;\d x)$ is denoted by $\langle\cdot,\cdot\rangle_{L^2(D;\d x)}$.
We write $\mathbf 1_A$ for the indicator function of a set or an event $A$, $\nabla f$ for the gradient of $f$, $C_b^\infty(\R^d)$ for the space of bounded smooth functions on $\R^d$ with bounded derivatives of all orders, and $W^{1,2}(\R^d)$ for the Sobolev space of functions $f\in L^2(\R^d;\d x)$ whose distributional first derivatives all belong to $L^2(\R^d;\d x)$. For an open set $D\subset\R^d$, $W^{1,2}_0(D)$ denotes the closure in $W^{1,2}(\R^d)$ of the smooth functions with compact support in $D$.
We set $\omega_d:=|B(0,1)|$.
For a process $Z$ with right-continuous paths with left limits, $Z_{s-}:=\lim_{t\uparrow s}Z_t$ denotes the left limit at time $s>0$.
For a random variable $\xi$ and an event $A$, we write $\mathbb E_x[\xi;A]:=\mathbb E_x[\xi\mathbf 1_A]$.

We use the standard terminology of the theory of symmetric Dirichlet forms and Hunt processes from \cite{FOT}; this includes regular and strongly local Dirichlet forms, the Beurling--Deny decomposition, exceptional and properly exceptional sets, nests, quasi-continuous functions, and the killed (part) process and its Dirichlet form on an open set.
Convergence of Dirichlet forms in the sense of Mosco is understood as in \cite{BBCK}.
By Meyer's construction we mean the procedure which constructs a new Hunt process from a given one by adding, or by removing, the jumps governed by a bounded kernel with bounded total mass; see \cite{BarGK} and \cite[Remarks 3.4 and 3.5]{BBCK}.
The conditions \eqref{phij-small} and \eqref{phij-large} are called weak scaling conditions, and $\alpha_1,\alpha_2$ (respectively, $\beta_1,\beta_2$) are the lower and upper weak scaling indices of $\phi_j$ at small (respectively, large) scales.
An estimate of $p(t,x,y)$ is called near-diagonal if it concerns $|x-y|\le c_1\,\phi^{-1}(t)$ for a fixed $c_1>0$, and off-diagonal otherwise.

\section{Heat Kernel Upper Bounds} \label{Heat-kernel-upper-bounds}

In this section, we establish the following heat kernel upper bound.
\begin{theorem}\label{UHK}
    There exist constants $C_1>0$ and $C_2\in(0,1]$ such that, for every $C_*\in(0,C_1]$, there exist positive constants $C_3$ and $C_4$ such that, with $t_*$ defined by \eqref{definition-tstar}, we have $t_*(r)\le C_2\phi(r)$ for all $r>0$, and, for every $x,y\in\R^d\setminus\N$ and $t>0$,
    \begin{align}\label{UHK-global}
        p(t,x,y)
        \le
        \begin{cases}
            C_3\left(\phi^{-1}(t)\right)^{-d},
            & C_2\phi(|x-y|)\le t, \\[1mm]
            C_3\left(\phi^{-1}(t)\right)^{-d}\exp\left(-\dfrac{C_4|x-y|^2}{(\phi^{-1}(t))^2}\right),
            & t_*(|x-y|)\le t\le C_2\phi(|x-y|), \\[4mm]
            C_3\dfrac{t}{|x-y|^d\phi_j(|x-y|)},
            & 0<t\le t_*(|x-y|).
        \end{cases}
    \end{align}
\end{theorem}

We outline the proof of Theorem \ref{UHK}.
We first show some basic properties of $\phi_{jc}$ and of the other scale functions in Subsection \ref{subsec:scale}, and obtain on-diagonal heat kernel upper bounds from Nash-type inequalities.
We then apply Davies' method to the processes with the truncated jump kernel, estimating both the diffusion and jump contributions, and use Meyer's decomposition to obtain heat kernel upper bounds for $X$.
The short-time and large-time cases are treated separately.

\subsection{Properties of the Scale Functions}\label{subsec:scale}
We begin by collecting some basic properties of $\phi_{jc}$ that will be used frequently throughout the paper.

\begin{proposition}\label{prop:phijc-scaling}
    Under \eqref{phij-small} and \eqref{phij-large}, $\phi_{jc}$ has the following properties.
    \begin{enumerate}
        \item[\textup{(1)}] The function $\phi_{jc}$ is strictly increasing, and $r\mapsto \phi_{jc}(r)/r^2$ is strictly decreasing. Moreover,
        \[ \phi_{jc}(r)\le \phi_j(r),\quad r>0. \]
    In particular, there exist constants $C_5,C_6>0$ so that
        \begin{align} \label{phijc-and-order-2}
            r^2\le C_5\phi_{jc}(r),\; 0<r\le1;
            \quad
            \phi_{jc}(r)\le C_6 r^2,\; r\ge1.
        \end{align}

        \item[\textup{(2)}] On the small scale, $\phi_{jc}$ is comparable with $\phi_j$. More precisely,
        \begin{align} \label{phijc=phi-small}
            \phi_{jc}(r)\asymp \phi_j(r), \quad 0<r\le1.
        \end{align}

        \item[\textup{(3)}] On the large scale, for every $\gamma_1\in(0,\beta_1\wedge2)$, there exists a constant $C_7(\gamma_1)>0$ so that
        \begin{align} \label{phijc-large-scaling}
            C_7(\gamma_1)\left(\frac{R}{r}\right)^{\gamma_1} \le \frac{\phi_{jc}(R)}{\phi_{jc}(r)} \le \left(\frac{R}{r}\right)^2, \quad 1\le r\le R.
        \end{align}
Furthermore, the scaling behavior of $\phi_{jc}$ can be described more precisely as follows.
        \begin{enumerate}
            \item[\textup{(i)}] If $0<\beta_1<2$, then there exist constants $C_8,C_9>0$ so that
            \begin{align} \label{beta1<2-large-scaling}
                C_8\left(\frac{R}{r}\right)^{\beta_1} \le \frac{\phi_{jc}(R)}{\phi_{jc}(r)} \le C_9\left(\frac{R}{r}\right)^{\beta_2\wedge2}, \quad 1\le r\le R.
            \end{align}
            If additionally $0<\beta_1\le\beta_2<2$, then
            \begin{align} \label{beta<2-large-scaling}
                \phi_{jc}(r)\asymp\phi_j(r),\quad r\ge1.
            \end{align}

            \item[\textup{(ii)}] If $\beta_1=2$, then there exists a constant $C_{10}>0$ so that
            \begin{align} \label{beta1=2-large-scaling}
                C_{10} \frac{(R/r)^2}{1+\log(R/r)} \le \frac{\phi_{jc}(R)}{\phi_{jc}(r)} \le \left(\frac{R}{r}\right)^2, \quad 1\le r\le R.
            \end{align}
    If additionally $\beta_1=\beta_2=2$, then
            \begin{align} \label{beta=2-large-scaling}
                \phi_{jc}(r)\asymp\frac{r^2}{1+\log r},\quad r\ge1.
            \end{align}

            \item[\textup{(iii)}] If $\beta_1>2$, then
            \begin{align} \label{beta1>2-large-scaling}
                \phi_{jc}(r)\asymp r^2,\quad r\ge1.
            \end{align}
        \end{enumerate}
        \end{enumerate}
\end{proposition}

\begin{proof}
    Recall that $\phi_j$ is strictly increasing and satisfies \eqref{phij-small} and \eqref{phij-large}. Set
    \[ I(r):=\int_0^r \frac{s}{\phi_j(s)}\,\d s,\quad r>0. \]
    Then $\phi_{jc}(r)=r^2/(2I(r))$.

(1) By \cite[Section~2.1, (2.1)--(2.3)]{BKKL}, $\phi_{jc}(r)$ is strictly increasing on $[0,\infty)$ and $\phi_{jc}(r)\le\phi_j(r)$ for all $r\ge0$.
Since $\phi_{jc}(r)/r^2=1/(2I(r))$ is strictly decreasing, \eqref{phijc-and-order-2} holds with $C_5=1/\phi_{jc}(1)$ and $C_6=\phi_{jc}(1)$.

    (2) It suffices to prove that $\phi_{jc}(r)\ge c_1\phi_j(r)$ for $0<r\le1$.
    By \eqref{phij-small}, for $0<s\le r\le1$, $\phi_j(s)\ge c_2\phi_j(r)\left(s/r\right)^{\alpha_2}$.
    Thus, since $\alpha_2<2$,
    \begin{align*}
        I(r) =\int_0^r\frac{s}{\phi_j(s)}\,\d s
        \le c_2^{-1}\frac{r^{\alpha_2}}{\phi_j(r)}
        \int_0^r s^{1-\alpha_2}\,\d s
        \le c_3\frac{r^2}{\phi_j(r)},
    \end{align*}
    which yields the desired assertion.

    (3) Let $1\le r\le R$. Since $I(R)\ge I(r)$,
    \begin{align} \label{general-upper-bound}
        \frac{\phi_{jc}(R)}{\phi_{jc}(r)} =\left(\frac{R}{r}\right)^2\frac{I(r)}{I(R)} \le \left(\frac{R}{r}\right)^2.
    \end{align}
    On the other hand, recalling that $\phi_j$ is increasing,
    \begin{align} \label{Ir-low}
        I(r)= \int_0^r\frac{s}{\phi_j(s)}\,\d s \ge \frac{r^2}{2\phi_j(r)}.
    \end{align}
    By \eqref{phij-large}, for $1\le r\le s\le R$,
    \[ \frac{s}{\phi_j(s)} \le c_4\frac{r}{\phi_j(r)} \left(\frac{s}{r}\right)^{1-\beta_1}. \]
    Therefore,
    \begin{align*}
        I(R)-I(r)
        =\int_r^R\frac{s}{\phi_j(s)}\,\d s \le c_5\frac{r^2}{\phi_j(r)}
        \int_1^{R/r}u^{1-\beta_1}\,\d u\le c_6I(r)\int_1^{R/r}u^{1-\beta_1}\,\d u,
    \end{align*}
    and so
    \[ \frac{I(R)}{I(r)} \le c_7\left(1+\int_1^{R/r}u^{1-\beta_1}\,\d u\right). \]
    Hence,
    \begin{align} \label{r0}
        \frac{\phi_{jc}(R)}{\phi_{jc}(r)} =\left(\frac{R}{r}\right)^2\frac{I(r)}{I(R)} \ge \frac{c_8(R/r)^2} {1+\int_1^{R/r}u^{1-\beta_1}\,\d u}.
    \end{align}

    We now distinguish three cases.
    If $0<\beta_1<2$, then
    \[ 1+\int_1^{R/r}u^{1-\beta_1}\,\d u \le c_9\left(\frac{R}{r}\right)^{2-\beta_1}. \]
    This along with \eqref{r0} yields that $\phi_{jc}(R)/\phi_{jc}(r) \ge c_{10}\left(R/r\right)^{\beta_1}$.
    Suppose further that $\beta_2<2$.
    By \eqref{phij-large}, for $1\le s\le r$, $\phi_j(s)\ge c_{11}\phi_j(r)\left(s/r\right)^{\beta_2}$.
    Therefore,
    \begin{align*}
        I(r)&=I(1)+\int_1^r\frac{s}{\phi_j(s)}\,\d s \le I(1)+c_{12}\frac{r^{\beta_2}}{\phi_j(r)}\int_1^r s^{1-\beta_2}\,\d s \\
        &\le I(1)+c_{13}\frac{r^2}{\phi_j(r)} \le c_{14}\frac{r^2}{\phi_j(r)}.
    \end{align*}
    Together with \eqref{Ir-low}, we obtain $ I(r)\asymp r^2/\phi_j(r)$ for $r\ge1$. Thus
    \[ \phi_{jc}(r)\asymp\phi_j(r),\quad r\ge1,\]
    which proves \eqref{beta<2-large-scaling}. This, together with the lower bound above and \eqref{general-upper-bound}, also yields \eqref{beta1<2-large-scaling}.

    If $\beta_1=2$, then
    \[ 1+\int_1^{R/r}u^{-1}\,\d u =1+\log\frac{R}{r}. \]
    Therefore, by \eqref{general-upper-bound} and \eqref{r0},
    \[ c_{15}\frac{(R/r)^2}{1+\log(R/r)} \le \frac{\phi_{jc}(R)}{\phi_{jc}(r)} \le \left(\frac{R}{r}\right)^2, \]
    which proves \eqref{beta1=2-large-scaling}.
    If in addition $\beta_2=2$, then $\phi_j(r)\asymp r^2$ for all $r\ge1$.
    Therefore,
    \[I(r)=I(1)+\int_1^r\frac{s}{\phi_j(s)}\,\d s\asymp 1+\int_1^r\frac{1}{s}\,\d s\asymp 1+\log r.\]
    Hence,
    \[\phi_{jc}(r)=\frac{r^2}{2I(r)}\asymp\frac{r^2}{1+\log r},\quad r\ge1.\]
    This proves \eqref{beta=2-large-scaling}.

    Finally, suppose that $\beta_1>2$. By \eqref{phij-large}, for $s\ge1$, $ \phi_j(s)\ge c_{16}\phi_j(1)s^{\beta_1} $.
    Since $\beta_1>2$, it follows that
        \[ I(1)\le I(r) \le I(1)+c_{17}\int_1^\infty s^{1-\beta_1}\,\d s \le c_{18},\quad r\ge1.\]
    Hence $I(r)\asymp1$ for $r\ge1$, and so
    \[ \phi_{jc}(r)=\frac{r^2}{2I(r)}\asymp r^2,\quad r\ge1. \]
    This proves \eqref{beta1>2-large-scaling}.

    It remains to prove \eqref{phijc-large-scaling}. For $1\le r \le R$, if $0<\beta_1<2$, then, for every $\gamma_1\in(0,\beta_1)$,
    \[ \frac{\phi_{jc}(R)}{\phi_{jc}(r)} \ge c_{19} \left(\frac{R}{r}\right)^{\beta_1} \ge c_{19}\left(\frac{R}{r}\right)^{\gamma_1}. \]
    If $\beta_1=2$, then, for every $\gamma_1\in(0,2)$,
    \[ 1+\log\frac{R}{r} \le c_{20}\left(\frac{R}{r}\right)^{2-\gamma_1}, \]
    and so
    \[ \frac{\phi_{jc}(R)}{\phi_{jc}(r)} \ge c_{21} \frac{(R/r)^2}{1+\log(R/r)} \ge c_{22}\left(\frac{R}{r}\right)^{\gamma_1}. \]
    If $\beta_1>2$, then \eqref{beta1>2-large-scaling} gives
    \[ \frac{\phi_{jc}(R)}{\phi_{jc}(r)} \ge c_{23}\left(\frac{R}{r}\right)^2 \ge c_{23}\left(\frac{R}{r}\right)^{\gamma_1} \]
    for every $\gamma_1\in(0,2)$. Combining all the estimates above, we obtain \eqref{phijc-large-scaling}.
\end{proof}

As a direct consequence of Proposition \ref{prop:phijc-scaling} and
$\phi=\phi_c\wedge\phi_{jc}$, we obtain the following scaling properties. For every
$\gamma_1\in(0,\beta_1\wedge2)$, there exists a constant $C_{11}>0$ such that
\begin{align}\label{phi-scaling}
    C_{11}\left(\frac{R}{r}\right)^{\gamma_1} \le\frac{\phi(R)}{\phi(r)} \le\left(\frac{R}{r}\right)^2, \quad 0<r\le R.
\end{align}
Indeed, the upper bound holds because $r\mapsto\phi(r)/r^2=1\wedge(\phi_{jc}(r)/r^2)$ is non-increasing.
The lower bound follows from \eqref{phijc-large-scaling} and \eqref{phijc-and-order-2}, since the latter gives $\phi(r)\asymp r^2$ for $0<r\le1$ and $\phi(r)\asymp\phi_{jc}(r)$ for $r\ge1$.
Similarly, by \eqref{phijc=phi-small}, \eqref{phij-small} and \eqref{phijc-large-scaling}, for every $\gamma_0\in(0,\alpha_1\wedge\beta_1)$, there exists a constant $C_{12}>0$ such that
\begin{align}\label{phijc-global-scaling}
    C_{12}\left(\frac{R}{r}\right)^{\gamma_0} \le\frac{\phi_{jc}(R)}{\phi_{jc}(r)} \le\left(\frac{R}{r}\right)^2, \quad 0<r\le R.
\end{align}
In particular, $\phi$ and $\phi_{jc}$ are strictly increasing, and $r\mapsto r^2/\phi(r)$ and $r\mapsto r^2/\phi_{jc}(r)$ are non-decreasing.

We next compare $\phi(r/\nu)$ with $\phi(r)/\nu^2$ for $\nu\ge1$. Recall that $H_\phi$ is defined in \eqref{definition-tstar}, and set
\begin{equation}\label{definition-H}
    H(r):=\log\frac{4\phi_j(r)}{\phi_{jc}(r)},\quad r>0.
\end{equation}
Since $\phi\le\phi_{jc}\le\phi_j$, we have $H_\phi(r)\ge H(r)\ge\log4$ for every $r>0$.
\begin{lemma}\label{lem:local-quadratic-comparison}
    There exists a constant $C_{13}>0$ such that for every $r>0$ and $\nu\ge1$,
    \begin{align}\label{eq:local-quadratic-defect}
        0\le1-\frac{\phi(r)}{\nu^2\phi(r/\nu)}\le C_{13}\frac{\phi(r)}{\phi_j(r)}\int_{1/\nu}^1u^{1-(\alpha_2\vee\beta_2)}\,\d u.
    \end{align}
    Furthermore, for every $K,m>0$, there exists $h_0>0$ such that
    \begin{align}\label{eq:local-quadratic-comparison}
        \frac{\phi(r)}{\nu^2}\le\phi(r/\nu)\le\frac{2\phi(r)}{\nu^2}
    \end{align}
    whenever $H_\phi(r)\ge h_0$ and $1\le\nu\le KH_\phi(r)^m$.
    Both assertions also hold with $\phi$ and $H_\phi$ replaced by $\phi_{jc}$ and $H$, respectively.
\end{lemma}

\begin{proof}
    Let $r>0$ and $\nu\ge1$. By \eqref{phij-small} and \eqref{phij-large}, there exists a constant $c_1>0$ such that
    \begin{equation}\label{phij-scaling}
        \frac{\phi_j(R)}{\phi_j(r)}\le c_1\left(\frac Rr\right)^{\alpha_2\vee\beta_2},\quad 0<r\le R.
    \end{equation}
    Indeed, when $r\le R\le1$ or $1\le r\le R$, this follows directly from the corresponding scaling condition. When $r<1<R$,
    \[\frac{\phi_j(R)}{\phi_j(r)}=\frac{\phi_j(R)}{\phi_j(1)}\frac{\phi_j(1)}{\phi_j(r)}\le c_1R^{\beta_2}r^{-\alpha_2}\le c_1\left(\frac Rr\right)^{\alpha_2\vee\beta_2}.\]
    Recall that, by the definitions of $\phi$ and $\phi_{jc}$,
    \[\frac{r^2}{\phi(r)}=\max\left\{1,2\int_0^r\frac{s}{\phi_j(s)}\,\d s\right\}.\]
    Therefore, for every $r>0$ and $\nu\ge1$,
    \begin{align*}
        0\le1-\frac{\phi(r)}{\nu^2\phi(r/\nu)}
        &=\frac{\phi(r)}{r^2}\left(\frac{r^2}{\phi(r)}-\frac{(r/\nu)^2}{\phi(r/\nu)}\right)\\
        &=\frac{\phi(r)}{r^2}\left(\max\left\{1,2\int_0^r\frac{s}{\phi_j(s)}\,\d s\right\}-\max\left\{1,2\int_0^{r/\nu}\frac{s}{\phi_j(s)}\,\d s\right\}\right)\\
        &\le\frac{2\phi(r)}{r^2}\int_{r/\nu}^r\frac{s}{\phi_j(s)}\,\d s
        =\frac{2\phi(r)}{\phi_j(r)}\int_{1/\nu}^1u\frac{\phi_j(r)}{\phi_j(ru)}\,\d u\\
        &\le2c_1\frac{\phi(r)}{\phi_j(r)}\int_{1/\nu}^1u^{1-(\alpha_2\vee\beta_2)}\,\d u.
    \end{align*}
    Here the first inequality follows from the fact that $r^2/\phi(r)$ is non-decreasing; in the second inequality we used $0\le\max\{1,a\}-\max\{1,b\}\le a-b$ for $a\ge b$, and the last inequality follows from \eqref{phij-scaling}.
    Thus, \eqref{eq:local-quadratic-defect} holds.

    Next, fix $K,m>0$. Since
    \[\int_{1/\nu}^1u^{1-(\alpha_2\vee\beta_2)}\,\d u\le \nu^{\alpha_2\vee\beta_2}\int_{1/\nu}^1u\,\d u\le\frac12\nu^{\alpha_2\vee\beta_2},\]
    it follows from \eqref{eq:local-quadratic-defect} that, for $1\le \nu\le KH_\phi(r)^m$ and $H_\phi(r)\ge h_0$,
    \begin{align*}
        0\le1-\frac{\phi(r)}{\nu^2\phi(r/\nu)}
        \le c_1\frac{\phi(r)}{\phi_j(r)}\nu^{\alpha_2\vee\beta_2}\le 4c_1K^{\alpha_2\vee\beta_2} e^{-H_\phi(r)} H_\phi(r)^{m(\alpha_2\vee\beta_2)}
        \le\frac12,
    \end{align*}
    where in the third inequality we used $\phi(r)/\phi_j(r)=4e^{-H_\phi(r)}$, and in the last inequality we chose $h_0$ sufficiently large. Hence,
    \[\frac12\le\frac{\phi(r)}{\nu^2\phi(r/\nu)}\le1,\]
    which proves \eqref{eq:local-quadratic-comparison}.

    Finally, since
    \[\frac{r^2}{\phi_{jc}(r)}=2\int_0^r\frac{s}{\phi_j(s)}\,\d s,\]
    we have
    \[1-\frac{\phi_{jc}(r)}{\nu^2\phi_{jc}(r/\nu)}=\frac{2\phi_{jc}(r)}{r^2}\int_{r/\nu}^r\frac{s}{\phi_j(s)}\,\d s.\]
    The same argument gives both assertions with $\phi$ replaced by $\phi_{jc}$. The proof is complete.
\end{proof}

The next lemma compares $r^2/(\phi^{-1}(t))^2$ with $\phi(r)/t$ in the range of times where the transition between the exponential and the polynomial regimes takes place.
\begin{lemma}\label{lem:phase-comparison}
    For every $a>0$, there exists a constant $C_{14}\ge1$ such that for every $r>0$ and $t>0$ with $a\phi(r)/H_\phi(r)\le t\le\phi(r)$,
    \begin{equation}\label{eq:phase-comparison}
        \frac{\phi(r)}t\le\frac{r^2}{(\phi^{-1}(t))^2}\le C_{14}\frac{\phi(r)}t.
    \end{equation}
    The assertion also holds with $\phi$ and $H_\phi$ replaced by $\phi_{jc}$ and $H$, respectively.
\end{lemma}

\begin{proof}
    Let $a>0$, and let $r>0$ and $t>0$ satisfy $a\phi(r)/H_\phi(r)\le t\le\phi(r)$.
    Set $\nu:=r/\phi^{-1}(t)$.
    Then $\nu\ge1$ and $\phi(r/\nu)=t$.
    The first inequality in \eqref{eq:phase-comparison} follows from the upper bound in \eqref{phi-scaling}.
    Fix $\gamma_1\in(0,\beta_1\wedge2)$.
    By the lower bound in \eqref{phi-scaling},
    \[\nu\le\left(\frac{\phi(r)}{C_{11}t}\right)^{1/\gamma_1}\le\left(\frac{H_\phi(r)}{aC_{11}}\right)^{1/\gamma_1}.\]
    Let $h_0$ be the constant in Lemma \ref{lem:local-quadratic-comparison} with $K=(aC_{11})^{-1/\gamma_1}$ and $m=1/\gamma_1$.
    If $H_\phi(r)\ge h_0$, then \eqref{eq:local-quadratic-comparison} gives $t=\phi(r/\nu)\le2\phi(r)/\nu^2$, that is, $\nu^2\le2\phi(r)/t$.
    If $H_\phi(r)<h_0$, then, since $\phi(r)/t\ge1$,
    \[\nu^2\le\left(\frac{h_0}{aC_{11}}\right)^{2/\gamma_1}\le\left(\frac{h_0}{aC_{11}}\right)^{2/\gamma_1}\frac{\phi(r)}t.\]
    This proves \eqref{eq:phase-comparison} with $C_{14}:=2\vee(h_0/(aC_{11}))^{2/\gamma_1}$.
    The proof for $\phi_{jc}$ and $H$ is the same, with \eqref{phijc-global-scaling} in place of \eqref{phi-scaling}. Taking the larger of the two constants gives a common $C_{14}$.
\end{proof}

We also need the following two-sided estimate of $t_*$.
\begin{lemma}\label{rmk:t-star-comparison}
    There exists a constant $C_{15}\ge1$, independent of $C_*$, such that for every $r>0$,
    \begin{align}\label{eq:t-star-comparison}
        C_*\frac{\phi(r)}{H_\phi(r)}\le t_*(r)\le C_{15}C_*\frac{\phi(r)}{H_\phi(r)}.
    \end{align}
\end{lemma}

\begin{proof}
    Let $r>0$. Recall from \eqref{definition-tstar} that $t_*(r)=C_*H_\phi(r)\phi(r/H_\phi(r))$ and $H_\phi(r)\ge\log4>1$.
    By the upper bound in \eqref{phi-scaling}, $\phi(r)\le H_\phi(r)^2\phi(r/H_\phi(r))$. This gives the first inequality in \eqref{eq:t-star-comparison}.
    By Lemma \ref{lem:local-quadratic-comparison} with $K=m=1$,
    there exists $h_0>\log4$ such that, when $H_\phi(r)\ge h_0$,
    \[ H_\phi(r)\phi\left(\frac{r}{H_\phi(r)}\right) \le\frac{2\phi(r)}{H_\phi(r)}. \]
    When $H_\phi(r)<h_0$, the monotonicity of $\phi$ gives
    \[
        H_\phi(r)\phi\left(\frac{r}{H_\phi(r)}\right) \le H_\phi(r)\phi(r) \le h_0^2\frac{\phi(r)}{H_\phi(r)}.
    \]
    Hence the second inequality in \eqref{eq:t-star-comparison} holds with $C_{15}:=2\vee h_0^2$.
\end{proof}

\subsection{On-Diagonal Heat Kernel Upper Bounds} \label{subsec:on-diag-UHK}
According to \cite[Theorem 3.4]{BKKL} with $J/2$ in the convention of \cite[(1.9)]{BKKL}, there is a constant $c_1>0$ such that
\[ \frac{\|f\|_2^2}{\phi_{jc}\left(\|f\|_2^{-2/d}\right)} \le c_1 \mathcal E^{(j)}(f,f) \le c_1 \mathcal E(f,f),\quad \|f\|_1=1,~f\in \mathcal F. \]
On the other hand, by Nash's inequality (see \cite[pp.~935--936]{Nash58}), \eqref{u-c}, and
the density of $C_c^\infty(\R^d)$ in $W^{1,2}(\R^d)\cap L^1(\R^d;\d x)$,
 there exists a constant $c_2>0$ such that
\begin{equation}\label{nash-diffusion}
    \|f\|_2^{2+4/d} \le c_2\mathcal E^{(c)}(f,f)\|f\|_1^{4/d}, \quad f\in \mathcal F\cap L^1(\R^d;\d x).
\end{equation}
In particular,
\[ \frac{\|f\|_2^2}{\phi_c\left(\|f\|_2^{-2/d}\right)} \le c_2\mathcal E^{(c)}(f,f) \le c_2 \mathcal E(f,f), \quad \|f\|_1=1,~f\in \mathcal F. \]
Recall that $\phi=\phi_c\wedge \phi_{jc}$. Hence, for any $f\in \mathcal F$ with $\|f\|_1=1$,
\begin{equation}\label{nash1}\begin{split}
    \frac{\|f\|_2^2}{\phi\left(\|f\|_2^{-2/d}\right)}
    &= \frac{\|f\|_2^2}{\phi_c\left(\|f\|_2^{-2/d}\right)\wedge \phi_{jc}\left(\|f\|_2^{-2/d}\right)} \\
    &\le \frac{\|f\|_2^2}{\phi_c\left(\|f\|_2^{-2/d}\right)}
    +\frac{\|f\|_2^2}{\phi_{jc}\left(\|f\|_2^{-2/d}\right)}
    \le c_3\mathcal E(f,f).\end{split}
\end{equation}

We next verify the assumptions of \cite[Theorem 1.2]{CKKW2021}. Set $F(t):=(\phi^{-1}(t))^{-d}$ for $t>0$. By \eqref{phi-scaling}, the function $1/F$ is doubling, and $F(\lambda t)\le \lambda^{-d/2}F(t)$ for all $t>0$ and $\lambda\ge1$.
Hence, there exists a strictly decreasing $C^1$ function $F_0$ on $(0,\infty)$, belonging to the class $\mathcal R$ of \cite[Definition 1.1]{CKKW2021}, such that $F_0\asymp F$ and $-tF_0'(t)\asymp F_0(t)$.
Indeed, we may take $F_0(t):=\int_t^\infty {F(s)}/{s}\,\d s$. By the monotonicity of $F$ and the preceding estimate,
\[ (\log 2)F(2t)\le F_0(t)=\int_1^\infty \frac{F(tu)}{u}\,\d u\le F(t)\int_1^\infty u^{-1-d/2}\,\d u=\frac{2}{d}F(t). \]
Since $1/F$ is doubling, we have $F_0\asymp F$ and $-tF_0'(t)=F(t)\asymp F_0(t)$. Thus $F_0\in\mathcal R$ by \cite[Definition 1.1 and Lemma 2.7]{CKKW2021}.
For $D\ge1$ with $D^{-1}F\le F_0\le DF$, we have
\[
 D^{-2/d}F^{-1}(u)\le F^{-1}(Du)\le F_0^{-1}(u)
 \le F^{-1}(u/D)\le D^{2/d}F^{-1}(u).
\]
Since $F^{-1}(u)=\phi(u^{-1/d})$, the function $u\mapsto-F_0'(F_0^{-1}(u))$ is comparable to $u/\phi(u^{-1/d})$, which is the function appearing in \eqref{nash1}.
For $0<a:=\|f\|_1\le1$ and $u:=\|f\|_2^2$, applying \eqref{nash1} to $f/a$ gives
\[
 \frac{u}{\phi(u^{-1/d})}\le\frac{u}{\phi(a^{2/d}u^{-1/d})}
 \le c_3 a^2\mathcal E(f/a,f/a)=c_3\mathcal E(f,f).
\]
The same function $F_0$ is used for the truncated forms below, where \eqref{form-comparison} produces an additional multiple of $\|f\|_2^2$. Consequently, by \cite[Theorem 1.2]{CKKW2021} and \cite[Theorem 3.1]{BBCK}, the Nash-type inequality \eqref{nash1} above yields the existence of a properly $\mathcal E$-exceptional set $\N \subset \R^d$
(enlarging the one fixed in Section \ref{sec:introduction} if necessary)
and a non-negative symmetric kernel $p(t,x,y)$ on $(0,\infty)\times(\R^d\setminus\N) \times(\R^d\setminus\N)$ so that
\[ \mathbb E_x[f(X_t)] = \int_{\R^d} p(t,x,y)f(y)\,\d y, \quad t>0,~ x\in \R^d\setminus\N,~ f\in L^1(\R^d;\d x)\]
and \[ p(t+s,x,y) = \int_{\R^d} p(t,x,z)p(s,z,y)\,\d z, \quad t,s>0,~ x,y\in \R^d\setminus\N. \]
Moreover, for all $t>0$ and $x,y\in \R^d\setminus\N$,
\begin{equation} \label{on-diag}
    p(t,x,y)\le c_4 \left(\phi^{-1}(t)\right)^{-d} \le
    \begin{cases} c_4 t^{-d/2},& 0<t\le 1,\\
    c_4\left(\phi_{jc}^{-1}(t)\right)^{-d},& t>1. \end{cases}
\end{equation}
Here the second inequality holds because $\phi=\phi_c\wedge\phi_{jc}$ implies $\phi^{-1}(t)\ge\sqrt t\vee\phi_{jc}^{-1}(t)$.
We refer the reader to \cite{BBCK,CKS,CKKW2021} and the references therein for the history of Nash-type inequalities.
We further note that there exists an $\mathcal E$-nest $\{F_k:k\ge1\}$ of compact subsets of $\R^d$ such that $\N=\R^d\setminus\bigcup_{k=1}^\infty F_k$, and, for every $t>0$ and $y\in\R^d\setminus\N$, the function $x\mapsto p(t,x,y)$ is continuous on each $F_k$.
Later, as a consequence of the H\"older continuity of parabolic functions (see Theorem \ref{thm:holder-continuity}), $p(t,x,y)$ admits a continuous version, and hence the exceptional set $\N$ can be taken to be empty; see Remark \ref{rmk:holder}(i).

\subsection{Short-Time Off-Diagonal Heat Kernel Upper Bounds}\label{subsec:short-time-UHK}
To estimate $p(t,x,y)$ off the diagonal for $0<t<1$, we first truncate the jumps at
size $\lambda >0$.
 Davies' method can then be applied to estimate the heat kernel of the process with truncated jump kernel,
  while Meyer's comparison
can be used to recover the contribution of the removed jumps. We will also use these two
 methods at large times.

For $\lambda>0$, let $(\mathcal E^{(\lambda)},\mathcal F)$ be the Dirichlet form defined by \eqref{DF0} with the jump kernel $J^{(\lambda)}(x,y):= J(x,y)\mathbf 1_{\{|x-y|\le \lambda\}}$ in place of $J(x,y)$.
That is,
\[ \mathcal E^{(\lambda)}(f,f) = \mathcal E^{(c)}(f,f) + \frac12\iint_{\{|x-y|\le \lambda\}} (f(x)-f(y))^2 J(x,y)\,\d x\,\d y. \]
Let $X^{(\lambda)}$ be the symmetric Hunt process associated with
$(\mathcal E^{(\lambda)},\mathcal F)$.
Since $\mathcal E^{(c)}\le\mathcal E^{(\lambda)}$, it follows from the Nash inequality \eqref{nash-diffusion} that $X^{(\lambda)}$ has a quasi-continuous transition density function $p^{(\lambda)}(t,x,y)$ defined on
$(0,\infty)\times(\R^d\setminus\N_\lambda)
\times(\R^d\setminus\N_\lambda)$
such that
\begin{align} \label{on-diag-short}
    p^{(\lambda)}(t,x,y) \le c_1 t^{-d/2}, \quad t>0,~ x,y\in\R^d \setminus\N_\lambda.
\end{align}
Here $\N_\lambda$ is a properly exceptional set for $(\mathcal E^{(\lambda)},\mathcal F)$, and the constant $c_1$ is independent of $\lambda$.
By \eqref{jump-kernel}, \eqref{phij-small}, \eqref{phij-large} and \cite[Lemma 2.3]{BKKL}, there exist constants $c_2,c_3>0$ such that, for every $\lambda>0$,
\begin{align}\label{r12}
    \sup_{x\in\R^d} \int_{\{|x-y|>\lambda\}}J(x,y)\,\d y
    \le c_2\int_\lambda^\infty \frac{1}{s\phi_j(s)}\,\d s
    \le \frac{c_3}{\phi_j(\lambda)},
\end{align}
and hence, by the inequality $(f(x)-f(y))^2\le2f(x)^2+2f(y)^2$ and the symmetry of $J$,
\begin{align}\label{form-comparison}
    0\le\mathcal E(f,f)-\mathcal E^{(\lambda)}(f,f)
    =\frac12\iint_{\{|x-y|>\lambda\}} (f(x)-f(y))^2J(x,y)\,\d x\,\d y
    \le \frac{2c_3}{\phi_j(\lambda)}\|f\|_2^2,\quad f\in\mathcal F.
\end{align}

The truncation level $\lambda$ will depend on $|x-y|$, and the Davies weight will depend on both endpoints. We therefore need estimates that hold at every pair of points outside a single exceptional set. It suffices to take $\lambda\in\mathbb Q_+:=\mathbb Q\cap(0,\infty)$, since each interval $[kr/2,kr]$ with $k,r>0$ contains such a $\lambda$.
	
Let $\operatorname{Cap}_1$ and $\operatorname{Cap}^{(\lambda)}_1$ be the $1$-capacities of the original and truncated forms, respectively, as in \cite[Section 2.1, (2.1.2)--(2.1.3)]{FOT}. For fixed $\lambda\in\mathbb Q_+$, put $a_\lambda:=1+2c_3/\phi_j(\lambda)$. By \eqref{form-comparison}, \begin{align*} \mathcal E^{(\lambda)}_1(f,f)&\le\mathcal E_1(f,f) \le a_\lambda\mathcal E^{(\lambda)}_1(f,f),\qquad f\in\mathcal F,\\ \operatorname{Cap}^{(\lambda)}_1(A)&\le\operatorname{Cap}_1(A) \le a_\lambda\operatorname{Cap}^{(\lambda)}_1(A),\qquad A\subset\R^d. \end{align*} Here the second line follows by taking infima over the same admissible functions on open sets and then using the outer regularity. In particular, $\operatorname{Cap}_1(\N_\lambda)=0$.

By \cite[Theorem 3.1 and the last part of its proof]{BBCK}, applied with \eqref{on-diag} and \eqref{on-diag-short}, there are increasing compact nests $(F_k)_{k\ge1}$ and $(G_k^\lambda)_{k\ge1}$, independent of $t>0$, on which the respective symmetric kernels $p(t,x,y)$ and $p^{(\lambda)}(t,x,y)$ are separately continuous outside their exceptional sets. We follow the proof of \cite[Proposition 2.1]{CK1} to pass from almost everywhere estimates to pointwise ones. For each compact set $D\subset\R^d$, \[ \operatorname{Cap}_1\big(D\setminus(F_k\cap G_k^\lambda)\big) \le \operatorname{Cap}_1(D\setminus F_k) +a_\lambda\operatorname{Cap}^{(\lambda)}_1(D\setminus G_k^\lambda), \] where the right-hand side converges to zero as $k\to\infty$. Regularizing this common nest as in \cite[Lemma 2.1.3]{FOT}, we obtain \[ K_k^\lambda:=\operatorname{supp}(\mathbf 1_{F_k\cap G_k^\lambda}\,\d x), \qquad N^\lambda:=\R^d\setminus\bigcup_{k\ge1}K_k^\lambda,\qquad \operatorname{Cap}_1(N^\lambda)=0 . \] Write $\N_0$ for the original exceptional set. Since \[ \operatorname{Cap}_1\Big(\N_0\cup\bigcup_{\lambda\in\mathbb Q_+} (\N_\lambda\cup N^\lambda)\Big) \le\operatorname{Cap}_1(\N_0)+\sum_{\lambda\in\mathbb Q_+} \big(\operatorname{Cap}_1(\N_\lambda)+\operatorname{Cap}_1(N^\lambda)\big)=0 , \] we may choose a single properly exceptional set $\N$ for $X$ containing this union by \cite[Theorems 4.1.1 and 4.2.1]{FOT}.

We now state the extension property that is used below.
Let $\lambda\in\mathbb Q_+$ and $t>0$, and consider an inequality between two functions of $(x,y)$, each of which is built from $p(t,x,y)$, $p^{(\lambda)}(t,x,y)$ and continuous functions of $(x,y)\in\R^d\times\R^d$.
Let $\Theta(x,y)$ denote the difference between its left-hand and right-hand sides, so that the inequality reads $\Theta\le0$.
For every $k\ge1$, the restriction of $\Theta$ to $(K_k^\lambda\setminus\N)\times(K_k^\lambda\setminus\N)$ is continuous in each variable when the other variable is fixed.
We claim that, if $\Theta\le0$ almost everywhere on $\R^d\times\R^d$, then $\Theta\le0$ on $(\R^d\setminus\N)\times(\R^d\setminus\N)$.
Indeed, by the Tonelli theorem, the set
\[ E:=\{x\in\R^d\setminus\N:\ \Theta(x,y)\le0\ \text{for almost every }y\in\R^d\} \]
has full Lebesgue measure.
By the definition of $K_k^\lambda$ as a support, for every $k\ge1$, $x\in K_k^\lambda$ and $\varepsilon>0$,
\[ |B(x,\varepsilon)\cap(K_k^\lambda\setminus\N)| =|B(x,\varepsilon)\cap F_k\cap G_k^\lambda|>0. \]
Hence every subset of $K_k^\lambda\setminus\N$ whose complement in $K_k^\lambda$ is Lebesgue null is dense in $K_k^\lambda\setminus\N$.
Moreover, since the sets $K_k^\lambda$ are non-decreasing in $k$ and $\R^d\setminus\N\subset\bigcup_{k\ge1}K_k^\lambda$, any two points of $\R^d\setminus\N$ lie in a common set $K_k^\lambda$.
By the continuity in $y$, we obtain $\Theta\le0$ on $E\times(\R^d\setminus\N)$.
By the continuity in $x$ and the same density property, it follows that $\Theta\le0$ on $(\R^d\setminus\N)\times(\R^d\setminus\N)$.
The set $E$ may depend on $t$, $\lambda$ and the inequality under consideration, but $\N$ does not.
We can therefore choose $\lambda$ and the Davies weight after fixing $x$ and $y$.

We apply this argument to the truncated kernel. By \eqref{on-diag-short}, \cite[Theorem 3.25]{CKS} and \cite[Theorem 3.2]{BBCK}, there exist constants $c_4,c_5>0$, which are independent of $\lambda$, such that
\begin{align}\label{mayer0}
    p^{(\lambda)}(t,x,y) \le c_4 t^{-d/2} \exp\left( -|\psi(y)-\psi(x)| + c_5\,\Lambda_\lambda(\psi)^2\,t \right)
\end{align}
for all $\lambda\in\mathbb Q_+$, $t>0$, $x,y\in\R^d\setminus\N$ and every Lipschitz function $\psi$ that is constant off a compact set.
	Here
\begin{align} \label{Lambda}
    \Lambda_\lambda(\psi)^2 := \bigl\|e^{-2\psi}\Gamma_\lambda[e^\psi]\bigr\|_\infty\vee \bigl\|e^{2\psi}\Gamma_\lambda[e^{-\psi}]\bigr\|_\infty,
\end{align}
where, for every bounded Lipschitz function $v$ on $\R^d$ and almost every $z\in\R^d$,
\[
    \Gamma_\lambda[v](z) :=\sum_{i,j=1}^d a_{ij}(z) \frac{\partial v}{\partial x_i}(z) \frac{\partial v}{\partial x_j}(z) + \int_{\{|z_1-z|\le \lambda\}} (v(z_1)-v(z))^2 J(z_1,z)\,\d z_1.
\]
The bound \eqref{mayer0} is first obtained for almost every $(x,y)\in\R^d\times\R^d$. Since its right-hand side is continuous in $(x,y)$, it holds for all $x,y\in\R^d\setminus\N$ by the extension property established above. The same argument applies to \eqref{large-davies0} below, since its right-hand side is also continuous in $(x,y)$ for fixed $t$, $\lambda$ and $\psi$.
For $x,y\in\R^d\setminus\N$ and $\sC_0>0$, take
\[ \psi(z):=\sC_0\bigl(|z-x|\wedge |x-y|\bigr), \quad z\in\R^d. \] Subtracting the constant $\sC_0|x-y|$ gives a compactly supported Lipschitz function in $\mathcal F$ and changes neither the increment of $\psi$ nor $\Lambda_\lambda(\psi)$.
We use this observation for all subsequent Davies weights.
Note that $|\psi(z_1)-\psi(z)|\le \sC_0|z_1-z|$ for all $z,z_1\in\R^d$.
Thus, for almost every $z\in\R^d$,
\begin{align*}
    e^{-2\psi(z)}\Gamma_\lambda[e^\psi](z)
    &\le c_6|\nabla\psi(z)|^2 + \int_{\{|z_1-z|\le \lambda\}}
    \bigl(1-e^{\psi(z_1)-\psi(z)}\bigr)^2 J(z_1,z)\,\d z_1 \\
    &\le c_6\sC_0^2 + \int_{\{|z_1-z|\le \lambda\}} (\psi(z_1)-\psi(z))^2
    e^{2|\psi(z_1)-\psi(z)|} J(z_1,z)\,\d z_1 \\
    &\le c_6\sC_0^2 + \sC_0^2\int_{\{|z_1-z|\le \lambda\}} e^{2\sC_0|z_1-z|}
    |z_1-z|^2 J(z_1,z)\,\d z_1 \\
    &\le c_6\sC_0^2 + c_6\sC_0^2\int_0^\lambda e^{2\sC_0s}\frac{s}{\phi_j(s)}\,\d s,
\end{align*}
where we used \eqref{u-c} in the first inequality and \eqref{jump-kernel} in the last one.
The same estimate holds for
$e^{2\psi(z)}\Gamma_\lambda[e^{-\psi}](z)$.
Consequently, by the definition of $\phi_{jc}$,
\begin{align} \label{Meyer1}
    \Lambda_\lambda(\psi)^2 \le c_6 \sC_0^2 \left(1 + \int_0^\lambda e^{2\sC_0s}\frac{s}{\phi_j(s)}\,\d s \right)
    \le c_6 \sC_0^2 \left(1 + e^{2\lambda \sC_0}\frac{\lambda^2}{\phi_{jc}(\lambda)} \right).
\end{align}

To compare the two jump
kernels, put $J_{>\lambda}=J-J^{(\lambda)}$. By \eqref{r12} and \eqref{jump-kernel},
\[
 \sup_x\int_{\R^d}J_{>\lambda}(x,z)\,\d z\le\frac{c_3}{\phi_j(\lambda)},
 \qquad \|J_{>\lambda}\|_\infty\le\frac{c_7}{\lambda^d\phi_j(\lambda)} .
\]
Meyer's construction adds these jumps to $X^{(\lambda)}$ without changing the diffusion part (see \cite[Remarks 3.4 and 3.5]{BBCK} and \cite[proof of Theorem 2.2]{CK1}). By \cite[Lemma 3.1(c)]{BarGK}, for each $t>0$,
\[
 p(t,x,y)-p^{(\lambda)}(t,x,y)\le t\|J_{>\lambda}\|_\infty
 \qquad\text{for a.e. }(x,y)\in\R^d\times\R^d .
\]
Applying the extension property established above to this inequality gives, for every $\lambda\in\mathbb Q_+$, $t>0$ and $x,y\in\R^d\setminus\N$,
\begin{align}\label{mayer1}
    p(t,x,y) \le p^{(\lambda)}(t,x,y) + \frac{c_7t}{\lambda^d\phi_j(\lambda)}. \end{align}

For $r=|x-y|>0$, we choose $\lambda\in\mathbb Q_+\cap[kr/2,kr]$ with $k\in(0,1)$. This choice makes the second term in \eqref{mayer1}
bounded by a constant multiple of $p^{(j)}(t,r)$.
By \eqref{phij-scaling} and \eqref{phijc-global-scaling}, for such $\lambda$,
\begin{equation}\label{lambda-doubling}
    \frac{1}{\lambda^d\phi_j(\lambda)}\le\frac{c_8(k)}{r^d\phi_j(r)},\qquad \frac{1}{\phi_{jc}(\lambda)}\le\frac{4}{\phi_{jc}(kr)}\le\frac{4}{k^2\phi_{jc}(r)}.
\end{equation}
Combining \eqref{mayer0}, \eqref{Meyer1}, \eqref{mayer1} and \eqref{lambda-doubling}, we obtain
\begin{align*}
 p(t,x,y)&\le c_4 t^{-d/2}
 \exp\left\{-\sC_0r+c_5c_6t\sC_0^2
 \left(1+e^{2\lambda\sC_0}\frac{\lambda^2}{\phi_{jc}(\lambda)}\right)\right\}
 +c_7c_8(k)\frac{t}{r^d\phi_j(r)} .
\end{align*}
The proof below chooses the weight and the truncation level according to the size of $r$ relative to $\sqrt t$ and $\sqrt{t\log(e/t)}$.

\begin{theorem} \label{Th-UHK-short-time} There exist constants $C_{16},C_{17}>0$ and $1\le C_{18}\le C_{19}$ such that for every $t\in (0,1)$ and $x,y\in\R^d\setminus \N$,
    \begin{equation}\label{UHK-short-time}
        p(t,x,y) \le
        \begin{cases}
            C_{16} t^{-d/2},
            & |x-y| \le C_{18} \sqrt{t},\\[4pt]
            C_{16} t^{-d/2}\exp\left(-\dfrac{C_{17} |x-y|^2}{t}\right),
            & C_{18} \sqrt{t}\le |x-y|\le C_{19} \sqrt{t\log(e/t)},\\[6pt]
            \dfrac{C_{16} t}{|x-y|^d\phi_j(|x-y|)},
            & |x-y|\ge C_{19} \sqrt{t\log(e/t)}.
        \end{cases}
    \end{equation}
    Moreover, for every $M_0\ge C_{19}$, there exist constants $C_{20}(M_0),C_{21}(M_0)>0$ such that for every $t\in(0,1)$ and $x,y\in\R^d\setminus\N$ with $C_{18}\sqrt t\le|x-y|\le M_0\sqrt{t\log(e/t)}$,
    \begin{equation}\label{UHK-short-time-M_0}
        p(t,x,y)\le C_{20}(M_0)\,t^{-d/2}\exp\left(-\frac{C_{21}(M_0)|x-y|^2}{t}\right).
    \end{equation}
\end{theorem}

\begin{proof}
    Recall that $A$ satisfies \eqref{u-c}, that $J$ satisfies \eqref{jump-kernel}, and that $\phi_j$ satisfies \eqref{phij-small} and \eqref{phij-large}.
    Let $t\in(0,1)$ and $x,y\in\R^d\setminus\N$, and write $r=|x-y|$.
    By \eqref{on-diag}, we only need to consider the case $r \ge C_{18} \sqrt{t}$.
    Note that $t\log(e/t)\le1$ for $t\in(0,1)$, so that the three cases below cover this range.
    Fix $\gamma_1\in(0,\beta_1\wedge2)$.

    (1) {\it Case: $r\ge C_{19}$.}\,\, Here $C_{19}\ge1$ is a constant chosen below. We prove that
    \begin{equation}\label{UHK-short-poly}
        p(t,x,y)\le \frac{C_{16}t}{r^d\phi_j(r)}.
    \end{equation}
    Define
    \begin{align}\label{s-choice1}
     {\sC_1} :=\frac{c_1}{r}\log\frac{r}{t}, \qquad {\sC_2}:=\frac{c_2(d+\beta_2)}{r}\log r,
    \end{align}
    where the positive constants $c_1$ and $c_2$ satisfy
    \begin{align}\label{choice1}
        \frac{c_1}{6}\ge 1+\frac{d}{2}, \qquad
        \frac{c_1}{6}+\frac{c_2(d+\beta_2)}{6}\ge d+\beta_2.
    \end{align}
    Set $\theta_1:=\frac23c_3c_1$ and $\theta_2:=\frac23c_3c_2(d+\beta_2)$, where $c_3\in(0,1)$ is so small that
    \begin{align}\label{k1}
        \theta_1+\theta_2\le \gamma_1 / 2.
    \end{align}
    Choose $\lambda\in\mathbb Q_+\cap[c_3r/2,c_3r]$, and let
    \[ \psi(z):= \frac{\sC_1+\sC_2}{3}\bigl(|z-x|\wedge r\bigr), \quad z\in\R^d. \]
    By \eqref{mayer0} and \eqref{Meyer1} with $\sC_0=(\sC_1+\sC_2)/3$,
    \begin{equation}\label{Davies--truncated}
        p^{(\lambda)}(t,x,y) \le c_4 t^{-d/2}\exp\left\{\frac{\sC_1+\sC_2}{3}r \left[ -1 +
        c_5(\sC_1+\sC_2)\left(1+e^{\frac{2}{3}(\sC_1+\sC_2)\lambda}\frac{\lambda^2}{\phi_{jc}(\lambda)}\right)\frac{t}{r} \right]\right\}.
    \end{equation}
    Since $\lambda\le c_3 r$ and $0<t<1\le r$, \eqref{s-choice1} gives
    \[ e^{\frac23(\sC_1+\sC_2)\lambda}\le\left(\frac rt\right)^{\theta_1}r^{\theta_2}. \]
    By \eqref{phijc-large-scaling}, \eqref{phijc-and-order-2} and $\lambda\ge c_3/2$, there exists a constant $c_6>0$ such that
    $\lambda^2/\phi_{jc}(\lambda)\le c_6r^{2-\gamma_1}$.
    Consequently,
    \begin{align*}
        &(\sC_1+\sC_2)\left(1+e^{\frac{2}{3}(\sC_1+\sC_2)\lambda}\frac{\lambda^2}{\phi_{jc}(\lambda)}\right)\frac{t}{r} \\
        &\le \left(c_1\log\frac{r}{t} + c_2(d+\beta_2)\log r\right)\left( \frac{t}{r^2} + c_6t^{1-\theta_1}r^{\theta_1+\theta_2-\gamma_1} \right)\\
        &\le c_7(1+\log r)\left(r^{-2}+r^{-\gamma_1/2}\right).
    \end{align*}
    Here, in the last inequality we used \eqref{k1}, $\theta_1<1$ and the elementary bounds
    \[ t\log\frac{r}{t}\le c_8(1+\log r),\quad
    t^{1-\theta_1}\log\frac{r}{t}\le c_8(1+\log r),
    \quad 0<t<1\le r. \]
    Therefore, we can choose $C_{19}\ge1$ so large that, for all $r\ge C_{19}$ and $0<t<1$,
    the expression in the square brackets in \eqref{Davies--truncated} is at most $-1/2$.
    By \eqref{Davies--truncated} and \eqref{s-choice1},
    \begin{align*}
        p^{(\lambda)}(t,x,y)&\le c_4 t^{-d/2}\exp\left(-\frac{1}{6}(\sC_1+\sC_2)r\right)
        = c_4 t^{-d/2} \left(\frac{t}{r}\right)^{c_1/6} r^{-c_2(d+\beta_2)/6}.
    \end{align*}
    Combining this with \eqref{choice1} and $0<t<1\le r$, we arrive at
    $p^{(\lambda)}(t,x,y) \le c_4 t\,r^{-d-\beta_2}$.
    By \eqref{phij-large}, $\phi_j(r)\le c_9r^{\beta_2}$ for $r\ge1$, and so
    \[
        p^{(\lambda)}(t,x,y) \le \frac{c_{10} t}{r^d\phi_j(r)}.
    \]
    This, together with \eqref{mayer1} and \eqref{lambda-doubling}, proves \eqref{UHK-short-poly}
    when $r\ge C_{19}$.

We next derive an estimate which is used in the two remaining cases. Let $r>0$ be arbitrary. Let $c_{11}\in(0,1)$ be a constant such that
    \begin{align} \label{k2}
        \frac{1}{6c_{11}}\ge1+\frac{d}{2},
    \end{align}
      and choose $\lambda\in\mathbb Q_+\cap[c_{11}r/2,c_{11}r]$. For $\sC_3>0$, take
    $ \psi(z):=\sC_3\bigl(|z-x|\wedge r\bigr)$ for $z\in\R^d$.
    It follows from \eqref{Meyer1}, \eqref{lambda-doubling} and the inequality $\sC_3^2 \lambda^2\le 2e^{\sC_3\lambda}$ that
    \begin{align*}
        \Lambda_\lambda(\psi)^2
        &\le c_{12} \left( \sC_3^2 + \sC_3^2\lambda^2 \frac{e^{2\sC_3\lambda}}{\phi_{jc}(\lambda)} \right)\le c_{13} \left( \sC_3^2 + \frac{e^{3c_{11}\sC_3r}}{\phi_{jc}(c_{11}r)} \right).
    \end{align*}
    Hence, \eqref{mayer0} gives
    \begin{align} \label{f2}
        p^{(\lambda)}(t,x,y) \le c_{14} t^{-d/2} \exp\left\{-\sC_3r + c_{15} t\left(\sC_3^2
        + \frac{e^{3c_{11}\sC_3r}}{\phi_{jc}(c_{11}r)}\right)\right\}.
    \end{align}
    The constants $c_{11}$, $c_{14}$ and $c_{15}$ are independent of $C_{18}$ and $C_{19}$.

    (2) {\it Case: $C_{19} \sqrt{t\log(e/t)}\le r \le C_{19}$.}\,\,
    We prove \eqref{UHK-short-poly} in this case.
    Let $C_{18}\ge1$ be such that $\phi_{jc}(C_{18})\ge e$, and increase $C_{19}$, if necessary, so that $C_{19}\ge C_{18}$.
    Recall that $r\ge C_{18}\sqrt{t}$.
    When $0<r\le C_{18}$, by the fact that $u\mapsto\phi_{jc}(u)/u^2$ is non-increasing,
    \begin{align*}
        \phi_{jc}(r)\ge \frac{\phi_{jc}(C_{18})}{C_{18}^2}r^2\ge \phi_{jc}(C_{18})t\ge et.
    \end{align*}
    When $C_{18}\le r\le C_{19}$, the monotonicity of $\phi_{jc}$ gives $\phi_{jc}(r)\ge\phi_{jc}(C_{18})\ge e>et$.
    Therefore, $L:=\log(\phi_{jc}(r)/t)\ge1$. Take
    \[
        \sC_3:=\frac{L}{3c_{11} r}
    \]
    in \eqref{f2}. Then $e^{3c_{11}\sC_3r}=\phi_{jc}(r)/t$, and so, by \eqref{phijc-global-scaling},
    \begin{equation}\label{r8}
         -\sC_3r+c_{15}t\left(\sC_3^2+\frac{e^{3c_{11}\sC_3r}}{\phi_{jc}(c_{11}r)}\right)
        = -\frac{L}{3c_{11}}+c_{15}t\sC_3^2
        +c_{15}\frac{\phi_{jc}(r)}{\phi_{jc}(c_{11}r)}
        \le -\frac{L}{3c_{11}}+c_{15}t\sC_3^2+\frac{c_{15}}{c_{11}^2}.
    \end{equation}
    We next estimate the term $t\sC_3^2$. Since $r\ge C_{19}\sqrt{t\log(e/t)}$, we have
    $t/r^2\le (C_{19}^2\log(e/t))^{-1}$.
    On the other hand, by \eqref{phijc-and-order-2} and $1\le C_{19}$, we have $\phi_{jc}(r)\le\phi_{jc}(C_{19})\le\phi_{jc}(1)C_{19}^2$. Since $\log(e+C_{19})\ge1$ and $\log(e/t)\ge1$, it follows that
    \begin{align} \label{r11}
        L
        \le \log\phi_{jc}(1)+2\log C_{19}+\log\frac1t
        \le c_{16}\log(e+C_{19})\log\frac{e}{t},
    \end{align}
    where $c_{16}:=3+|\log\phi_{jc}(1)|$ is independent of $C_{19}$. Therefore,
    \begin{align*}
        c_{15}t\sC_3^2
        &=\frac{c_{15}t}{9c_{11}^2r^2}L^2 \le \frac{c_{15}L^2}{9c_{11}^2C_{19}^2\log(e/t)}
        \le \frac{c_{15}c_{16}\log(e+C_{19})}{9c_{11}^2C_{19}^2}L\le\frac{L}{6c_{11}},
    \end{align*}
    where in the last inequality we increase $C_{19}$, if necessary, so that
    $3c_{11}C_{19}^2\ge 2c_{15}c_{16}\log(e+C_{19})$.
    Combining this with \eqref{r8} and \eqref{f2}, we obtain
    \begin{align*}
        p^{(\lambda)}(t,x,y)
        &\le c_{17}t^{-d/2}
        \exp\left\{-\frac{L}{6c_{11}}\right\} = c_{17}r^{-d}\left(\frac{r^2}{t}\right)^{d/2}
        \left(\frac{t}{\phi_{jc}(r)}\right)^{1/(6c_{11})} \\
        &\le c_{18}r^{-d}
        \left(\frac{t}{\phi_{jc}(r)}\right)^{1/(6c_{11})-d/2}\le \frac{c_{18}t}{r^d\phi_{jc}(r)} \le \frac{c_{19}t}{r^d\phi_j(r)}.
    \end{align*}
    Here the second inequality follows from $r^2\le C_{19}^2\phi_{jc}(r)/\phi_{jc}(C_{19})$ for $0<r\le C_{19}$, the third one follows from \eqref{k2} and $t\le\phi_{jc}(r)$, and the last one follows from \eqref{phijc=phi-small} and the fact that $\phi_{jc}$ and $\phi_j$ are bounded above and below by positive constants on $[1,C_{19}]$.
    Combining this estimate with \eqref{mayer1} and \eqref{lambda-doubling}, we obtain \eqref{UHK-short-poly}.

(3) {\it Case: $C_{18}\sqrt{t}\le r\le M_0\sqrt{t\log(e/t)}$.}\,\,
    We prove \eqref{UHK-short-time-M_0} for an arbitrary $M_0\ge C_{19}$. The middle bound in \eqref{UHK-short-time} is the special case $M_0=C_{19}$. Note that $r\le M_0$.
    Take $\sC_3:=r/(c_{20}t)$ in \eqref{f2}, where $c_{20}>0$ is so large that $c_{15}/c_{20}\le1/2$ and
    \begin{align} \label{K2'}
        \frac{3c_{11}M_0^2}{c_{20}}\le1-\frac{\alpha_2}{2}.
    \end{align}
    Then
    \[
        -\sC_3r+c_{15}\sC_3^2t =-\left(1-\frac{c_{15}}{c_{20}}\right)\frac{r^2}{c_{20}t}\le-\frac{r^2}{2c_{20}t},
    \]
    and \eqref{f2} becomes
    \begin{equation}\label{g1}
        p^{(\lambda)}(t,x,y) \le c_{14}t^{-d/2} \exp\left\{ -\frac{r^2}{2c_{20}t} +c_{15}\frac{t}{\phi_{jc}(c_{11}r)} \exp\left(\frac{3c_{11}r^2}{c_{20}t}\right) \right\}.
    \end{equation}
    We claim that there exists a constant $c_{21}=c_{21}(M_0)>0$ such that
    \begin{align} \label{f1}
        \frac{t}{\phi_{jc}(c_{11}r)}
        \exp\left(\frac{3c_{11}r^2}{c_{20}t}\right)
        \le c_{21}.
    \end{align}
    Indeed, since $r\le M_0\sqrt{t\log(e/t)}$, \eqref{K2'} gives
    \begin{align} \label{r9}
        \exp\left(\frac{3c_{11}r^2}{c_{20}t}\right)
        \le\exp\left(\frac{3c_{11}M_0^2}{c_{20}}\log\frac et\right)\le\left(\frac et\right)^{1-\alpha_2/2}.
    \end{align}
    On the other hand, by \eqref{phijc=phi-small}, \eqref{phij-small} and the monotonicity of $\phi_{jc}$, there exists a constant $c_{22}=c_{22}(M_0)>0$ such that
    $\phi_{jc}(c_{11}r)\ge c_{22}r^{\alpha_2}$ for $0<r\le M_0$.
    Using $r\ge C_{18}\sqrt t\ge \sqrt t$, we find that
    \begin{equation} \label{r10}
        \frac{t}{\phi_{jc}(c_{11}r)}\le\frac{t}{c_{22}r^{\alpha_2}}\le\frac{t^{1-\alpha_2/2}}{c_{22}}.
    \end{equation}
    The claim \eqref{f1} follows from \eqref{r9} and \eqref{r10}. By \eqref{g1} and \eqref{f1},
    \[p^{(\lambda)}(t,x,y)\le c_{23}t^{-d/2}\exp\left(-\frac{r^2}{2c_{20}t}\right).\]
    Finally, since $\lambda\ge c_{11}r/2\ge c_{11}\sqrt t/2$ and $\phi_j\ge\phi_{jc}$, it follows from \eqref{lambda-doubling} and \eqref{f1} that
    \begin{align} \label{g3}
        \frac{t}{\lambda^d\phi_j(\lambda)}
        \le \frac{c_{24}t^{-d/2}\,t}{\phi_{jc}(c_{11}r)}
        \le c_{24}c_{21}\,t^{-d/2}
        \exp\left(-\frac{3c_{11}r^2}{c_{20}t}\right).
    \end{align}
    By \eqref{mayer1}, the last two displays yield \eqref{UHK-short-time-M_0}. The proof is complete.
\end{proof}

We now rewrite the short-time upper bounds in terms of the functions $\phi$ and $t_*$.
\begin{corollary}\label{cor:UHK-short}
    There exist constants $C_{22}\in(0,1]$ and $C_{23}>0$ such that, for every $C_*\in(0,C_{23}]$, the following holds with $t_*$ defined by \eqref{definition-tstar}.
    We have $t_*(r)\le C_{22}\phi(r)$ for every $r>0$, and there exist constants $C_{24},C_{25}>0$ such that for every $t\in(0,1)$ and $x,y\in\R^d\setminus\N$ with $r=|x-y|>0$,
    \begin{align} \label{UHK-short-2}
        p(t,x,y)\le
        \begin{cases}
            C_{24}t^{-d/2},
            & C_{22}\phi(r)\le t,\\[3pt]
            C_{24}t^{-d/2} \exp\left(-C_{25}r^2/t\right),
            & t_*(r)\le t\le C_{22}\phi(r),\\[2pt]
            \dfrac{C_{24}t}{r^d\phi_j(r)},
            & 0<t\le t_*(r).
        \end{cases}
    \end{align}
\end{corollary}

\begin{proof}
    Let $C_{16}$, $C_{18}$ and $C_{19}$ be the constants in Theorem \ref{Th-UHK-short-time}, and let $C_{15}$ be the constant in Lemma \ref{rmk:t-star-comparison}.
    Set $C_{22}:=C_{18}^{-2}$, and let $C_{23}>0$ be so small that the three smallness conditions imposed on $C_*$ below hold for every $C_*\in(0,C_{23}]$.
    By \eqref{eq:t-star-comparison} and $H_\phi\ge\log4$, we have $t_*(r)\le C_{22}\phi(r)$ for all $r>0$ whenever $C_{15}C_*\le C_{22}\log4$.
    Let $t\in(0,1)$ and $x,y\in\R^d\setminus\N$ with $r=|x-y|>0$.
    The first bound in \eqref{UHK-short-2} follows from \eqref{on-diag}.

By \eqref{phij-small} and $\phi(s)\asymp s^2$ for $0<s\le1$, there exist constants $r_0\in(0,1)$ and $c_1\ge1$ such that
    $c_1^{-1}\log(e/s)\le H_\phi(s)\le c_1\log(e/s)$ for $0<s<r_0$. Hence, by \eqref{eq:t-star-comparison}, there exists a constant $c_2\ge1$, independent of $C_*$, such that
    \begin{equation}\label{tstar-small}
        \frac{C_*s^2}{c_2\log(e/s)}\le t_*(s)\le\frac{c_2C_*s^2}{\log(e/s)},\quad 0<s<r_0.
    \end{equation}
    Suppose that $0<r<r_0$ and $c_2C_*\le1$. If $0<t\le t_*(r)$, then, since $s\mapsto s\log(e/s)$ is increasing on $(0,1]$ and $\log\log(e/r)\le\log(e/r)$,
    \[
        t\log\frac et\le\frac{c_2C_*r^2}{\log(e/r)}\left(\log\frac{e}{r^2}+\log\log\frac er+\log\frac{1}{c_2C_*}\right)\le c_2C_*\left(3+\log\frac{1}{c_2C_*}\right)r^2.
    \]
    Thus, if $C_*$ is so small that $c_2C_*(3+\log(1/(c_2C_*)))C_{19}^2\le1$, then $r\ge C_{19}\sqrt{t\log(e/t)}$, and the third bound in \eqref{UHK-short-time} gives the third bound in \eqref{UHK-short-2}.
    If $t_*(r)\le t\le C_{22}\phi(r)$, then $r\ge C_{18}\sqrt t$ because $\phi(r)\le r^2$. Moreover, by \eqref{tstar-small} and $r\ge\sqrt t\ge t$,
    \[\frac{r^2}{t}\le\frac{c_2}{C_*}\log\frac er\le\frac{c_2}{C_*}\log\frac et.\]
    Thus, the second bound in \eqref{UHK-short-2} follows from \eqref{UHK-short-time-M_0} with $M_0:=C_{19}\vee(c_2/C_*)^{1/2}$.

Suppose that $r\ge r_0$.
Choose $\varepsilon\in(0,1)$ such that $C_{19}^2\,\varepsilon\log(e/\varepsilon)\le r_0^2$.
If $r\ge C_{19}$ or $0<t\le\varepsilon$, then $r\ge C_{19}\sqrt{t\log(e/t)}$, and \eqref{UHK-short-time} gives $p(t,x,y)\le C_{16}t/(r^d\phi_j(r))$.
If $r_0\le r<C_{19}$ and $\varepsilon<t<1$, then \eqref{on-diag} gives
    \[ p(t,x,y)\le c_3t^{-d/2} = c_3\frac{r^d\phi_j(r)}{t^{1+d/2}} \frac{t}{r^d\phi_j(r)}
    \le\frac{c_3C_{19}^d\phi_j(C_{19})}{\varepsilon^{1+d/2}} \frac{t}{r^d\phi_j(r)}. \]
    Thus, the third bound in \eqref{UHK-short-2} holds. Moreover, by \eqref{eq:t-star-comparison}, \eqref{phi-scaling} and \eqref{phij-large},
    \[ \inf_{s\ge r_0}t_*(s)>0, \quad \lim_{s\to\infty}t_*(s)=\infty. \]
    Thus, if $t_*(r)\le t\le C_{22}\phi(r)$, then $r^2/t$ is bounded above by a constant which is independent of $t$ and $r$.
    The second bound in \eqref{UHK-short-2} therefore follows from \eqref{on-diag}.
\end{proof}

\begin{remark} \label{rmk1}
    We make some comments on Theorem \ref{Th-UHK-short-time} and Corollary \ref{cor:UHK-short}.
    \begin{enumerate}
        \item[(i)] Davies' method was used in \cite{CK1} for symmetric diffusions with stable-like jumps.
        Here we consider the general large-scale indices $0<\beta_1\le \beta_2<\infty$, which means that the jump part is not restricted to the stable-like case.
        Theorem \ref{prop:pure-jump} treats the case without diffusion separately.

        \item[(ii)] Since $\phi^{-1}(t)\asymp\sqrt t$ for $0<t<1$, the estimate \eqref{UHK-short-2} is the restriction of \eqref{UHK-global} to $0<t<1$.

        \item[(iii)] The estimate \eqref{UHK-short-2} is consistent with the short-time estimate in \cite[Theorem 5.1]{CK1}.
        Indeed, for small times, the diffusion part always dominates the near-diagonal behavior, and this gives the Gaussian-type short-time estimate.
        The jump part only contributes the far off-diagonal term.
        Therefore, no further distinction according to the large-scale indices $\beta_1$ and $\beta_2$ is needed in the short-time case.
    \end{enumerate}
\end{remark}

\subsection{Large-Time Off-Diagonal Heat Kernel Upper Bounds}
For $t\ge 1$, the proof of the off-diagonal upper bounds is motivated by Davies' argument for Markov chains with infinite range jumps in \cite[Proposition 3.3]{CZH}.
New difficulties occur in the present setting.
First, the strongly local part of the Dirichlet form contributes an additional term to $\Lambda_\lambda(\psi)^2$, and this term has to be balanced with the jump contribution in Davies' argument.
Second, we only assume the general large-scale indices $0<\beta_1\le \beta_2<\infty$.
In this range, Davies' method gives an exponential factor of the form $\exp\left(-c_1|x-y|^2/(\phi_{jc}^{-1}(t))^2\right)$.
Third, \cite[Assumption (H)]{CZH} is not imposed in the present setting.
Instead, we prove it as a consequence of the scaling properties of $\phi_j$ and $\phi_{jc}$; see Lemma \ref{lem:CZH-assumption} below.

Recall that $H$ is defined in \eqref{definition-H}, and set
\[
    M(r):=\frac{r}{H(r)},\quad r>0.
\]

\begin{lemma}\label{lem:CZH-assumption}
    For every $l>0$ and $r_0>0$, there exist constants $C_{26}\in(0,1)$, depending only on $l$, and $C_{27}>0$ such that for all $r\ge r_0$ and $0<k\le C_{26}$,
    \begin{align}\label{lem:CZH-assumption0}
        \int_0^{k r} \exp\left(l\frac{s}{M(r)}\right)
        \frac{s}{\phi_j(s)}\,\d s \le C_{27}\frac{M(r)^2}{\phi_{jc}(M(r))}.
    \end{align}

\end{lemma}

\begin{proof}
    Let $l>0$ and $r_0>0$ and set $C_{26}:=1/(2(1+l))$. Since the left-hand side of \eqref{lem:CZH-assumption0} is non-decreasing in $k$, it suffices to take $k=C_{26}$, so that $lk<1$. Recall that $I(r)=\int_0^r s/\phi_j(s)\,\d s$, so that $u^2/\phi_{jc}(u)=2I(u)$ for $u>0$.
    We first note that $\lim_{r\to\infty}M(r)=\infty$.
    Indeed, by \eqref{phij-large} and the monotonicity of $\phi_{jc}$,
    \[ \frac{\phi_j(r)}{\phi_{jc}(r)} \le \frac{\phi_j(r)}{\phi_{jc}(1)} \le c_1r^{\beta_2},\quad r\ge1. \]
    Hence, $H(r)\le c_2\log(er)$ and $M(r)\ge r/(c_2\log(er))$ for $r\ge1$.
    In particular, there exists $R_0\ge r_0\vee1$ such that $M(r)\ge 1$ for all $r\ge R_0$.

    Let $r\ge R_0$, and write $M=M(r)$ and $H=H(r)$. Since
    \begin{align*}
        \int_0^M \exp\left(l\frac{s}{M}\right) \frac{s}{\phi_j(s)}\,\d s
        \le e^l I(M) = \frac{e^l}{2}\frac{M^2}{\phi_{jc}(M)},
    \end{align*}
    \eqref{lem:CZH-assumption0} holds if $kr\le M$.
    Next, we assume that $kr>M$; that is, $kH>1$.
    It remains to estimate the integral over $[M,k r]$. By \eqref{phij-large}, for $1\le M\le s$,
    \begin{align} \label{large-scale-lower-scaling-phij}
        \frac{s}{\phi_j(s)} \le c_3\frac{M}{\phi_j(M)} \left(\frac{s}{M}\right)^{1-\beta_1}.
    \end{align}
    Therefore, since $r=MH$ and $k<1$,
    \begin{align*}
        \int_M^{k r} \exp\left(l\frac{s}{M}\right) \frac{s}{\phi_j(s)}\,\d s
        &\le c_3\frac{M^2}{\phi_j(M)}\int_1^{k H} e^{l u}u^{1-\beta_1}\,\d u
        \le c_3\frac{M^2}{\phi_j(M)}e^{lkH}\int_1^H u^{1-\beta_1}\,\d u\\
        &\le c_4\frac{M^2}{\phi_j(M)} e^{l k H}(1+\log H)H^{(2-\beta_1)^+}.
    \end{align*}

    We claim that
    \begin{align} \label{claim-H}
        e^{l k H}(1+\log H)H^{(2-\beta_1)^+} \le c_5\frac{\phi_j(M)}{\phi_{jc}(M)}.
    \end{align}
    By \eqref{large-scale-lower-scaling-phij},
    \begin{align*}
        I(r)-I(M) = \int_M^r \frac{s}{\phi_j(s)}\,\d s
        \le c_3\frac{M^2}{\phi_j(M)} \int_1^H u^{1-\beta_1}\,\d u
        \le c_6 I(M)(1+\log H)H^{(2-\beta_1)^+},
    \end{align*}
    where in the second inequality we used
    $M^2/\phi_j(M) \le M^2/\phi_{jc}(M) =2 I(M)$.
    Thus $I(r)\le c_7I(M)(1+\log H)H^{(2-\beta_1)^+}$.
    On the other hand, by \eqref{phij-large},
    $\phi_j(r)/\phi_j(M)
    \le c_8H^{\beta_2}$.
    Using $ \phi_{jc}(u)=u^2/(2I(u))$, we obtain
    \begin{align*}
        \frac{\phi_j(r)/\phi_{jc}(r)}{\phi_j(M)/\phi_{jc}(M)}
        = \frac{I(r)}{I(M)} \frac{\phi_j(r)}{\phi_j(M)} \frac{M^2}{r^2}
        \le c_9(1+\log H)H^{\beta_2-2+(2-\beta_1)^+}.
    \end{align*}
    Since $\phi_j(r)/\phi_{jc}(r)=e^H/4$, $lk<1$ and $H\ge\log4$, it follows that
    \begin{align*}
        \frac{e^{lkH}(1+\log H)H^{(2-\beta_1)^+}} {\phi_j(M)/\phi_{jc}(M)}
        \le 4c_9 e^{-(1-lk)H} (1+\log H)^2H^{\beta_2-2+2(2-\beta_1)^+}
        \le c_5.
    \end{align*}
    This proves \eqref{claim-H}, and hence \eqref{lem:CZH-assumption0} holds for all $r\ge R_0$.

    For $r_0\le r\le R_0$, the positive continuous function $M$ has a positive minimum $m_0$ on $[r_0,R_0]$.
    The left-hand side of \eqref{lem:CZH-assumption0} is then at most $e^{lkR_0/m_0}I(kR_0)$, while $M(r)^2/\phi_{jc}(M(r))=2I(M(r))\ge2I(m_0)>0$.
    Increasing $C_{27}$ if necessary, we obtain \eqref{lem:CZH-assumption0} for all $r\ge r_0$.
\end{proof}

\begin{theorem}\label{Th-UHK-long-time}
    There exist positive constants $C_{28},C_{29},C_{30}$ and $C_{31}$ such that for every $x,y\in\R^d\setminus\N$ and $t\in[1,\infty)$,
    \begin{align}\label{large-time-scale-upper}
        p(t,x,y)\le\begin{cases}
            C_{28}(\phi_{jc}^{-1}(t))^{-d},
            & C_{30}\phi_{jc}(|x-y|)\le t, \\[0.6em]
            C_{28}(\phi_{jc}^{-1}(t))^{-d}
            \exp\left(-\dfrac{C_{29}|x-y|^2}{(\phi_{jc}^{-1}(t))^2}\right),
            & \widetilde t_*(|x-y|)\le t\le C_{30}\phi_{jc}(|x-y|), \\[0.9em]
            \dfrac{C_{28}t}{|x-y|^d\phi_j(|x-y|)},
            & 1\le t\le \widetilde t_*(|x-y|),
        \end{cases}
    \end{align}
    where
    \[ \widetilde t_*(r):=C_{31}\,r\,\bar\phi_{jc}(M(r))=C_{31}H(r)\phi_{jc}(M(r))\quad\text{for }r>0, \qquad \widetilde t_*(0):=0. \]
\end{theorem}

\begin{proof}
    Recall that $A$ satisfies \eqref{u-c}, that $J$ satisfies \eqref{jump-kernel}, and that $\phi_j$ satisfies \eqref{phij-small} and \eqref{phij-large}.
    Let $t\ge1$ and $x,y\in\R^d\setminus\N$, and write $r=|x-y|$.
    By \eqref{on-diag},
    $p(t,x,y)\le c_1(\phi_{jc}^{-1}(t))^{-d}$.
    This proves the first estimate in \eqref{large-time-scale-upper} for every $C_{30}>0$, and we take $C_{30}:=1$.
    It remains to consider $r>0$ with $1\le t\le \widetilde t_*(r)$ or $\widetilde t_*(r)\le t\le \phi_{jc}(r)$.
    Throughout the proof, $C_{31}\in(0,1)$ is a small constant which is fixed in the first case below.
Applying the proof of Lemma~\ref{rmk:t-star-comparison} to $\phi_{jc}$ and $H$ and using Lemma~\ref{lem:local-quadratic-comparison} give
\[
 \widetilde t_*(r)\le c_2C_{31}\frac{\phi_{jc}(r)}{H(r)}
 \le \phi_{jc}(r),
\]
where $c_2\ge1$ is independent of $C_{31}$ and we impose $c_2C_{31}\le\log 4$ in addition to the restrictions below.

    Let $\lambda\in\mathbb Q_+$.
    By \eqref{form-comparison}, the Nash-type inequality \eqref{nash1}, \cite[Theorem 1.2]{CKKW2021} and $\phi^{-1}(t)\ge\phi_{jc}^{-1}(t)$, there exist constants $c_3,c_4,c_5>0$, independent of $\lambda$, such that
    \begin{align} \label{large-davies0}
        p^{(\lambda)}(t,x,y) \le c_3(\phi_{jc}^{-1}(t))^{-d}
        \exp\left\{\frac{c_4 t}{\phi_j(\lambda)} - |\psi(x)-\psi(y)|
        + c_5t\Lambda_\lambda(\psi)^2 \right\}
    \end{align}
    for every Lipschitz function $\psi$ that is constant off a compact set, where $\Lambda_\lambda(\psi)$ is defined in \eqref{Lambda}.
    Take $\psi(z):=\sC_1\bigl(|z-x|\wedge r\bigr)$ with $\sC_1>0$, and choose $\lambda\in\mathbb Q_+\cap[c_6r/2,c_6r]$, where $c_6\in(0,1)$ is a small constant chosen below.
    By \eqref{Meyer1},
    \begin{align*}
        \Lambda_\lambda(\psi)^2 \le c_7 \sC_1^2\left(1 + \int_0^{c_6r} e^{2\sC_1s}\frac{s}{\phi_j(s)}\,\d s\right).
    \end{align*}
    Since $\phi_{jc}$ is increasing and $M(r)\le r$,
    \begin{equation}\label{tilde-tstar-phij}
        \widetilde t_*(r)=C_{31}H(r)\phi_{jc}(M(r))\le C_{31}H(r)\phi_{jc}(r) =4C_{31}H(r)e^{-H(r)}\phi_j(r)\le c_8C_{31}\phi_j(r),
    \end{equation}
    where $c_8\ge1$ is independent of $C_{31}$.
    Since also $\phi_{jc}\le \phi_j$, we have $t\le c_8\phi_j(r)$ in both cases.
    Hence, by \eqref{phij-scaling} and $\lambda\ge c_6r/2$, the quantity $t/\phi_j(\lambda)$ is bounded above by a constant depending on $c_6$.
    Therefore,
    \begin{equation} \label{large-davies1}
        p^{(\lambda)}(t,x,y)
        \le c_9(\phi_{jc}^{-1}(t))^{-d}
        \exp\left\{\sC_1r\left(-1+c_{10}\frac{t\sC_1}{r}
        +c_{10}\frac{t\sC_1}{r}\int_0^{c_6r} e^{2\sC_1s}\frac{s}{\phi_j(s)}\,\d s\right)\right\},
    \end{equation}
    where $c_9$ depends on $c_6$, and $c_{10}$ is independent of $c_6$ and $C_{31}$.
    Moreover, since $t\ge1$, we have $\phi_j(r)\ge1/c_8$, and so $r\ge r_1:=\phi_j^{-1}(1/c_8)$.
    Since $M$ is positive and continuous on $[r_1,\infty)$ with $\lim_{s\to\infty}M(s)=\infty$, we have $m_1:=\inf_{s\ge r_1}M(s)>0$.
  We now consider the two cases separately.

(1) {\it Case: $1\le t\le \widetilde t_*(r)$.}\,\, Let
    \[ \sC_1:=\frac{c_{11}}{r}\log\frac{c_{12}\phi_j(r)}{t}, \]
    where $c_{11}>0$ satisfies
    \begin{align} \label{K1}
        \frac{c_{11}}{2}-\frac{d}{\beta_1}\ge 1,
    \end{align}
    and $c_{12}:=e^2c_8$. By \eqref{tilde-tstar-phij} and $C_{31}<1$,
    \begin{align}\label{g4}
        t\le\widetilde t_*(r)\le \frac{c_{12}\phi_j(r)}{e^2}.
    \end{align}
    Set $L_*:=\log\bigl(c_{12}\phi_j(r)/\widetilde t_*(r)\bigr)$. Then
    \begin{equation}\label{lem1}\begin{split}
            L_*
            &= \log\frac{c_{12}}{C_{31}H(r)}
            +\log\frac{\phi_j(r)}{\phi_{jc}(r)}
            +\log\frac{\phi_{jc}(r)}{\phi_{jc}(M(r))}
            \le \log\frac1{C_{31}}+c_{13}H(r),
    \end{split}\end{equation}
    where the inequality follows from $H(r)\ge\log4$, the definition of $H(r)$ and the fact that $\phi_{jc}(r)/\phi_{jc}(M(r))\le H(r)^2$.
    Since the function $u\mapsto u\log\left(c_{12}\phi_j(r)/u\right)$ is increasing on $(0,c_{12}\phi_j(r)/e]$ and $r=M(r)H(r)$,
    \begin{align*}
        c_{10} \frac{t\sC_1}{r}
        &= c_{10} \frac{c_{11}}{r^2}t\log\frac{c_{12}\phi_j(r)}{t} \le c_{10}\frac{c_{11}}{r^2}\widetilde t_*(r)L_*
        = c_{10} c_{11}C_{31}\frac{\phi_{jc}(M(r))}{M(r)^2H(r)} L_* \\
        &\le c_{14} c_{11}C_{31} \left( 1+ \log\frac{1}{C_{31}} \right)\frac{\phi_{jc}(M(r))}{M(r)^2} \le c_{15} c_{11}C_{31}\left( 1+ \log\frac{1}{C_{31}} \right).
    \end{align*}
    Here the second inequality follows from \eqref{lem1}, and the last one follows from $\phi_{jc}(M(r))/M(r)^2=1/(2I(M(r)))\le1/(2I(m_1))$.

    Let $c_6\in(0,1)$ be so small that $c_6\le 1/(4c_{11})$ and that Lemma \ref{lem:CZH-assumption} holds with $r_0=r_1$ and $k=c_6$, both for $l=2c_{13}c_{11}$ and for $l=2$.
    For every $s\in(0,c_6 r]$, we have $1-2c_{11}s/r\ge1/2$, and so the function
    \[ u\mapsto u^{1-2c_{11}s/r}\log\frac{c_{12}\phi_j(r)}{u} \]
    is non-decreasing on $(0,c_{12}\phi_j(r)/e^2]$. Therefore, by \eqref{g4} and \eqref{lem1},
    \begin{align*}
        &c_{10} \frac{t\sC_1}{r}\int_0^{c_6r} e^{2\sC_1s}\frac{s}{\phi_j(s)}\,\d s \\
        &= \frac{c_{10} c_{11}}{r^2}
        \int_0^{c_6r}
        \bigl(c_{12}\phi_j(r)\bigr)^{2c_{11}s/r}\,t^{1-2c_{11}s/r}\left(\log\frac{c_{12}\phi_j(r)}{t}\right)\, \frac{s}{\phi_j(s)}\,\d s \\
        &\le \frac{c_{10} c_{11}\widetilde t_*(r)L_*}{r^2}
        \int_0^{c_6r}
        \exp\left\{\frac{2c_{11}s}{r}L_*\right\}
        \frac{s}{\phi_j(s)}\,\d s \\
        &\le c_{14}c_{11}C_{31}\left(1+\log\frac{1}{C_{31}}\right)
        \frac{\phi_{jc}(M(r))}{M(r)^2}
        \int_0^{c_6 r}
        C_{31}^{-2c_{11}s/r}
        \exp\left\{\frac{2c_{13}c_{11}s}{M(r)}\right\}
        \frac{s}{\phi_j(s)}\,\d s \\
        &\le c_{16}c_{11}C_{31}^{1/2}
        \left(1+\log\frac{1}{C_{31}}\right).
    \end{align*}
    Here in the last inequality we used $C_{31}^{-2c_{11}s/r}\le C_{31}^{-2c_{11}c_6}\le C_{31}^{-1/2}$ for $s\le c_6r$, and Lemma \ref{lem:CZH-assumption} with $l=2c_{13}c_{11}$.
    Since the constants $c_{11}$, $c_{15}$ and $c_{16}$ are independent of $C_{31}$, we can choose $C_{31}\in(0,1)$ so small that
    \[\max \left\{c_{15}c_{11}C_{31}\left(1+\log(1/C_{31})\right),\, c_{16}c_{11}C_{31}^{1/2}\left(1+\log(1/C_{31})\right)\right\}\le \frac14.\]
    Then, by \eqref{large-davies1},
    \begin{align*}
        p^{(\lambda)}(t,x,y)
        &\le c_9\left(\phi_{jc}^{-1}(t)\right)^{-d} \exp\left\{-\frac{\sC_1r}{2}\right\} =c_9\left(\phi_{jc}^{-1}(t)\right)^{-d}
        \left(\frac{t}{c_{12}\phi_j(r)}\right)^{c_{11}/2}.
    \end{align*}
    We now convert the estimate above into the desired jump-type bound.
    Since $\phi_{jc}\le\phi_j$, we have $\phi_{jc}^{-1}(t) \ge \phi_j^{-1}(t)$.
Put $s=\phi_j^{-1}(t)$ and $b=1\wedge\phi_j^{-1}(1)>0$. Since $1\le t\le\widetilde t_*(r)\le\phi_{jc}(r)\le\phi_j(r)$, we have $b\le s\le r$.
By \eqref{phij-large} and $(r\vee1)/(s\vee1)\ge br/s$,
\begin{align*}
	\frac{\phi_j(r)}t
	&\ge\frac{\phi_j(b)}{\phi_j(1)}
	\frac{\phi_j(r\vee1)}{\phi_j(s\vee1)}
	\ge c_{17}\left(\frac rs\right)^{\beta_1}.
\end{align*}
    Therefore,
    \begin{align*}
        p^{(\lambda)}(t,x,y)
        &\le c_9 r^{-d} \left(\frac{r}{\phi_j^{-1}(t)}\right)^d
        \left(\frac{t}{c_{12}\phi_j(r)}\right)^{c_{11}/2} \le c_{18} r^{-d} \left(\frac{t}{\phi_j(r)}\right)^{c_{11}/2-d/\beta_1}\le \frac{c_{19}t}{r^d\phi_j(r)},
    \end{align*}
    where the last inequality follows from \eqref{K1} and $t\le c_{12}\phi_j(r)$.
    Combining this with \eqref{mayer1} and \eqref{lambda-doubling}, we get the third estimate in \eqref{large-time-scale-upper}.

(2) {\it Case: $\widetilde t_*(r)\le t\le \phi_{jc}(r)$.}\,\,
    Since $u\mapsto u^2/\phi_{jc}(u)$ is non-decreasing and $M(r)\le r$, we have
    $\widetilde t_*(r)=C_{31}H(r)\phi_{jc}(M(r))\ge C_{31}\phi_{jc}(r)/H(r)$.
    Hence,
    \begin{equation}\label{large-time-case2}
        1\le\frac{\phi_{jc}(r)}t\le\frac{H(r)}{C_{31}}.
    \end{equation}
    By Lemma \ref{lem:phase-comparison}, applied to $\phi_{jc}$ and $H$ with $a=C_{31}$, there exists a constant $c_{20}\ge1$ such that
    \begin{equation}\label{large-time-phase-comparison}
        \frac{\phi_{jc}(r)}t\le\frac{r^2}{(\phi_{jc}^{-1}(t))^2}\le c_{20}\frac{\phi_{jc}(r)}t.
    \end{equation}
    Next, we choose
    \[\sC_1:=\frac{c_{21}r}{(\phi_{jc}^{-1}(t))^2},\]
    where $c_{21}\in(0,1)$ is a small constant chosen below. Since $u\mapsto\phi_{jc}(u)/u^2$ is non-increasing and $\phi_{jc}^{-1}(t)\ge\phi_{jc}^{-1}(1)$,
    \begin{align*}
        c_{10}\frac{t\sC_1}{r}
        =c_{10}c_{21}\frac{\phi_{jc}(\phi_{jc}^{-1}(t))}{(\phi_{jc}^{-1}(t))^2}
        \le \frac{c_{10}c_{21}}{(\phi_{jc}^{-1}(1))^2}.
    \end{align*}
    By \eqref{large-time-case2} and \eqref{large-time-phase-comparison}, we have
    \[\sC_1M(r)=\frac{c_{21}r^2}{H(r)(\phi_{jc}^{-1}(t))^2}\le\frac{c_{21}c_{20}\phi_{jc}(r)}{tH(r)}\le\frac{c_{21}c_{20}}{C_{31}},\qquad
    \frac{t\sC_1}{r}=\frac{c_{21}t}{(\phi_{jc}^{-1}(t))^2}\le c_{20}c_{21}\frac{\phi_{jc}(r)}{r^2}.\]
    Therefore, if $c_{21}\le C_{31}/c_{20}$, then
    \begin{align*}
        c_{10}\frac{t\sC_1}{r}\int_0^{c_6r} e^{2\sC_1s}\frac{s}{\phi_j(s)}\,\d s
        &\le c_{10}c_{20}c_{21}\frac{\phi_{jc}(r)}{r^2}\int_0^{c_6r}\exp\left\{\frac{2s}{M(r)}\right\}\frac{s}{\phi_j(s)}\,\d s\\
        &\le c_{22}c_{21}\frac{\phi_{jc}(r)}{r^2}\cdot\frac{M(r)^2}{\phi_{jc}(M(r))}\le c_{22}c_{21},
    \end{align*}
    where the second inequality follows from Lemma \ref{lem:CZH-assumption} with $l=2$, and in the last inequality we used again the fact that $u\mapsto u^2/\phi_{jc}(u)$ is non-decreasing.
    We now fix $c_{21}\in(0,1\wedge(C_{31}/c_{20})]$ so small that
    $\max\{c_{10}(\phi_{jc}^{-1}(1))^{-2},c_{22}\}c_{21}\le 1/4$.
    Then, by \eqref{large-davies1}, \eqref{mayer1} and \eqref{lambda-doubling},
    \begin{align*}
        p(t,x,y)
        &\le c_9\left(\phi_{jc}^{-1}(t)\right)^{-d}\exp\left\{-\frac{c_{21}}{2}\frac{r^2}{(\phi_{jc}^{-1}(t))^2}\right\}+\frac{c_{23}t}{r^d\phi_j(r)}.
    \end{align*}
    Finally, since $t\le\phi_{jc}(r)$, we have $\phi_{jc}^{-1}(t)\le r$, and so
    \begin{align}\label{middle-jump-absorb}
        \frac{t}{r^d\phi_j(r)}
        \le r^{-d}\frac{\phi_{jc}(r)}{\phi_j(r)}
        =4r^{-d}e^{-H(r)}
        \le4\left(\phi_{jc}^{-1}(t)\right)^{-d}\exp\left\{-\frac{C_{31}}{c_{20}}\frac{r^2}{(\phi_{jc}^{-1}(t))^2}\right\}.
    \end{align}
    Here in the last inequality we used
    $H(r)\ge C_{31}\phi_{jc}(r)/t\ge C_{31}r^2/(c_{20}(\phi_{jc}^{-1}(t))^2)$,
    which follows from \eqref{large-time-case2} and \eqref{large-time-phase-comparison}. Combining the last two displays, we obtain the second estimate in \eqref{large-time-scale-upper}.
    The proof is complete.
\end{proof}

\begin{remark}\label{rmk:long-time-regimes}
    We explain Theorem \ref{Th-UHK-long-time} in two typical large-scale regimes. Below, we write $r=|x-y|$.
    \begin{enumerate}
        \item[(i)] Suppose that $0<\beta_1\le\beta_2<2$. Then
        \[ \int_0^r \frac{s}{\phi_j(s)}\,\d s\asymp \frac{r^2}{\phi_j(r)},\quad r\ge1, \]
        and so
        \[ \phi_{jc}(r)\asymp \phi_j(r),\quad r\ge1. \]
        Consequently,
        \[ H(r)\asymp1,\quad M(r)\asymp r,\quad \widetilde t_*(r)=C_{31}r\bar\phi_{jc}(M(r))\asymp\phi_{jc}(r)\asymp\phi_j(r), \quad r\ge1. \]
        Therefore, \eqref{large-time-scale-upper} reduces to
        \[
        p(t,x,y)\le c_1\left(\left(\phi_j^{-1}(t)\right)^{-d}\wedge \frac{t}{r^d\phi_j(r)}\right),\quad t\ge1,~x,y\in\R^d\setminus\N,
        \]
        which is the same as that in \cite[Theorem 5.1]{CK1} for stable-like Dirichlet forms.

        Moreover, the middle regime in \eqref{large-time-scale-upper}, whenever it is non-empty, lies in the region $t\asymp\phi_{jc}(r)$. Hence, $\phi_{jc}^{-1}(t)\asymp r$, and
        \[ \exp\left(-c_2\frac{r^2}{(\phi_{jc}^{-1}(t))^2}\right)\asymp1. \]
        Thus, the middle estimate is absorbed into the near-diagonal estimate. Note that, since $t\asymp\phi_{jc}(r)\asymp\phi_j(r)$ in this regime, we also have
        \[ \left(\phi_{jc}^{-1}(t)\right)^{-d}\asymp r^{-d}\asymp \frac{t}{r^d\phi_j(r)}. \]

        \item[(ii)]
        Suppose that $1<\beta_1\le\beta_2<\infty$.
        Then the upper bounds in Theorem \ref{Th-UHK-long-time} have the same three-regime form as those in \cite[Proposition 3.3]{CZH}.
        Indeed, in the middle regime $\widetilde t_*(r)\le t\le C_{30}\phi_{jc}(r)$, by \eqref{large-time-case2}, we have
        \[1\le\frac{\phi_{jc}(r)}t\le\frac{H(r)}{C_{31}}.\]
        When $H(r)$ is sufficiently large, Lemma \ref{lem:local-quadratic-comparison}, applied to $\phi_{jc}$ with $\nu=\phi_{jc}(r)/t$, gives
        \[\phi_{jc}\left(\frac{tr}{\phi_{jc}(r)}\right)\asymp\frac{t^2}{\phi_{jc}(r)}.\]
        When $H(r)$ is bounded, the same comparison follows from weak scaling, since $\phi_{jc}(r)/t\asymp1$. Dividing both sides by $tr/\phi_{jc}(r)$, we obtain
        \[\bar\phi_{jc}\left(\frac{tr}{\phi_{jc}(r)}\right)\asymp\frac tr.\]
        Since $tr/\phi_{jc}(r)\ge C_{31}M(r)$, $\lim_{r\to\infty}M(r)=\infty$ and $\lim_{s\to\infty}\bar\phi_{jc}(s)=\infty$, we have $t/r\ge1$ for all sufficiently large $r$.
        By Proposition \ref{prop:phijc-scaling}(3), $\bar\phi_{jc}$ has a positive lower scaling index on $[1,\infty)$.
        Define
        \[ \bar\phi_{jc}^{*}(r):=1+\int_1^r \frac{\phi_{jc}(s)}{s^2}\,\d s,\qquad r\ge1. \]
        The function $ \bar\phi_{jc}^{*}(r)$ is continuous and strictly increasing, and it is comparable to $\bar\phi_{jc}(r)=\phi_{jc}(r)/r$ on $[1,\infty)$. Indeed, by \eqref{phijc-large-scaling} with $\gamma_1\in(1,\beta_1\wedge2)$, there exists a constant $c_3>0$ such that $\bar\phi_{jc}(r)\ge c_3$ and $\int_1^r\phi_{jc}(s)s^{-2}\,\d s\le c_3^{-1}\bar\phi_{jc}(r)$ for all $r\ge1$. Conversely, for $r\ge2$, since $\phi_{jc}(s)\ge\phi_{jc}(r)/4$ for $s\in[r/2,r]$, we have $\bar\phi_{jc}^{*}(r)\ge\int_{r/2}^r\phi_{jc}(s)s^{-2}\,\d s\ge\bar\phi_{jc}(r)/8$, and both functions are bounded above and below by positive constants on $[1,2]$. Denote by $\bar\phi_{jc}^{-1}$ the inverse of $\bar\phi_{jc}^{*}$ on $[1,\infty)$.
        Since $\bar\phi_{jc}^{*}$ satisfies a weak lower scaling condition with index $\gamma_1-1>0$ on $[1,\infty)$ by \eqref{phijc-large-scaling}, we obtain
        $\bar\phi_{jc}^{-1}(t/r)\asymp tr/\phi_{jc}(r)$ for all sufficiently large $r$ and all $t$ in the middle regime.
        Together with \eqref{large-time-phase-comparison}, this gives
        \[\frac{r}{\bar\phi_{jc}^{-1}(t/r)}\asymp\frac{\phi_{jc}(r)}t\asymp\frac{r^2}{(\phi_{jc}^{-1}(t))^2}.\]
        Thus, the two middle-regime upper bounds are equivalent up to changing the positive constants in the exponents.
        Hence, in this regime, the diffusion term in \eqref{eq:pure-jump-revised1} has the same form as that in \cite[Theorem 1.4(2)]{BKKL}.
        \end{enumerate}
\end{remark}

\subsection{Proof of Theorem \ref{UHK}}
We first prove Theorem \ref{UHK} by combining the short-time and large-time estimates with a common choice of constants.
Then we establish a rough off-diagonal upper bound, which is used for the exit time estimates in the next section.

\begin{proof}[Proof of Theorem $\ref{UHK}$]
    Let $C_{28},C_{29},C_{30},C_{31}$ be the constants in Theorem \ref{Th-UHK-long-time}, let $C_{22}$ and $C_{23}$ be the constants in Corollary \ref{cor:UHK-short}, and let $C_{15}$ be the constant in Lemma \ref{rmk:t-star-comparison}.
    Choose $c_1\in(0,1\wedge C_{22}\wedge C_{30}]$.
    Let $t>0$ and $x,y\in\R^d\setminus\N$.
    The case $x=y$ follows from \eqref{on-diag}, so we assume that $x\ne y$, and we write $r=|x-y|$.
    Recall that $H_\phi(r)\ge H(r)\ge\log4$. By \eqref{eq:t-star-comparison}, $\phi\le\phi_{jc}$ and \eqref{phijc-global-scaling},
    \begin{align*}
        \frac{t_*(r)}{C_*} \le C_{15}\frac{\phi(r)}{H_\phi(r)}
        \le C_{15}\frac{\phi_{jc}(r)}{H(r)}
        \le C_{15} H(r)\phi_{jc}\left(\frac r{H(r)}\right)
        = C_{15}\frac{\widetilde t_*(r)}{C_{31}}.
    \end{align*}
    Let $C_1:=C_{23}\wedge\bigl((C_{31}\wedge(c_1\log4))/C_{15}\bigr)$, let $C_*\in(0,C_1]$ be arbitrary, so that $C_{15}C_*\le C_{31}\wedge(c_1\log4)$, and let $C_{24},C_{25}$ be the corresponding constants in Corollary \ref{cor:UHK-short}. Then
    \[ t_*(r)\le\widetilde t_*(r), \quad t_*(r)\le c_1\phi(r). \]

    By \eqref{on-diag}, there exists a constant $c_2>0$ so that
    \[ p(t,x,y)\le c_2(\phi^{-1}(t))^{-d}, \quad c_1\phi(|x-y|)\le t. \]
    This gives the first bound in \eqref{UHK-global}. By \eqref{phijc-and-order-2}, \eqref{phi-scaling} and the definition $\phi(r)=r^2\wedge\phi_{jc}(r)$, there exists a constant $c_3\ge1$ so that
    \[
        \sqrt t\le\phi^{-1}(t)\le c_3\sqrt t,\quad 0<t<1; \qquad
        \phi_{jc}^{-1}(t)\le\phi^{-1}(t) \le c_3\phi_{jc}^{-1}(t),\quad t\ge1.
    \]
    For $0<t<1$ with $t_*(r)\le t\le c_1\phi(r)$, we have $t\le C_{22}\phi(r)$. Thus, \eqref{UHK-short-2} gives
    \begin{align*}
        p(t,x,y) \le C_{24}t^{-d/2}\exp\left(-\frac{C_{25}r^2}{t}\right) \le c_3^dC_{24}(\phi^{-1}(t))^{-d}
        \exp\left(-\frac{C_{25}r^2}{(\phi^{-1}(t))^2}\right).
    \end{align*}
    For $0<t<1$ with $t\le t_*(r)$, \eqref{UHK-short-2} gives
    \[ p(t,x,y)\le\frac{C_{24}t}{r^d\phi_j(r)}. \]
    For $t\ge1$ with $t\le t_*(r)$, since $t_*(r)\le\widetilde t_*(r)$, \eqref{large-time-scale-upper} gives
    \[ p(t,x,y)\le\frac{C_{28}t}{r^d\phi_j(r)}. \]
    For $t\ge1$ with $\widetilde t_*(r)\le t\le c_1\phi(r)$, we have $t\le C_{30}\phi_{jc}(r)$. Hence, \eqref{large-time-scale-upper} gives
    \begin{align*}
        p(t,x,y) \le C_{28}(\phi_{jc}^{-1}(t))^{-d} \exp\left(-\frac{C_{29}r^2}{(\phi_{jc}^{-1}(t))^2}\right)
        \le c_3^dC_{28}(\phi^{-1}(t))^{-d} \exp\left(-\frac{C_{29}r^2}{(\phi^{-1}(t))^2}\right).
    \end{align*}

    It remains to consider the case that $t\ge1$, $t_*(r)\le t<\widetilde t_*(r)$, and
    $t\le c_1\phi(r)$.
    By \eqref{eq:t-star-comparison}, we have $t\ge t_*(r)\ge C_*\phi(r)/H_\phi(r)$.
    Since also $t\le\phi(r)$, Lemma \ref{lem:phase-comparison} with $a=C_*$ gives a constant $c_4\ge1$ such that
    \[
        \frac{r^2}{(\phi^{-1}(t))^2} \le c_4\frac{\phi(r)}t \le\frac{c_4}{C_*}H_\phi(r).
    \]
    Moreover, since $t\le c_1\phi(r)\le\phi(r)$, we have $\phi^{-1}(t)\le r$. Thus, by \eqref{large-time-scale-upper},
    \begin{align*}
        p(t,x,y)
        &\le\frac{C_{28}t}{r^d\phi_j(r)} = 4C_{28}\frac{t}{\phi(r)}r^{-d}\exp(-H_\phi(r))\\
        &\le4C_{28}c_1(\phi^{-1}(t))^{-d}\exp(-H_\phi(r))\\
        &\le4C_{28}c_1(\phi^{-1}(t))^{-d} \exp\left(-\frac{C_*r^2}{c_4(\phi^{-1}(t))^2}\right).
    \end{align*}
    Combining all the estimates above, we obtain \eqref{UHK-global} with the constants
    \[\max\{c_2,c_3^dC_{24},c_3^dC_{28},4C_{28}c_1\},\qquad \min\{C_{25},C_{29},C_*/c_4\}\qquad\text{and}\qquad c_1\]
    in place of $C_3$, $C_4$ and $C_2$, respectively. This completes the proof.
\end{proof}

Although Theorems \ref{Th-UHK-short-time} and \ref{Th-UHK-long-time} provide sharper heat kernel upper bounds, the following rough off-diagonal upper bound is convenient for the exit time estimates in the next section. For the corresponding estimate for pure-jump processes, see \cite[Theorem 3.8, (3.7)]{BKKL}.

\begin{proposition}\label{prop:rough-off-diagonal}
    There exist constants $C_{32}\in(0,1)$ and $C_{33}>0$ such that for every $x,y\in\R^d\setminus\N$ and $t>0$ with $t\le C_{32}\phi(|x-y|)$,
    \begin{align}\label{rough-off-diagonal}
        p(t,x,y)\le \frac{C_{33}t}{|x-y|^d\phi(|x-y|)}.
    \end{align}
\end{proposition}

\begin{proof}
    Recall that $J$ satisfies \eqref{jump-kernel} and that $\phi_j$ satisfies \eqref{phij-small} and \eqref{phij-large}.
    Let $x,y\in\R^d\setminus\N$, write $r=|x-y|$, and let $0<t\le C_{32}\phi(r)$, where $C_{32}\in(0,1)$ is a constant chosen below.
    Fix $\gamma_1\in(0,\beta_1\wedge2)$. By \eqref{phi-scaling}, there exists a constant $c_1>0$ such that
    \begin{align}\label{rough-phi-scaling}
        \frac{\phi(R)}{\phi(\rho)}\ge c_1\left(\frac{R}{\rho}\right)^{\gamma_1},\quad 0<\rho\le R.
    \end{align}
    Let $c_2>0$ and $c_3\in(0,1)$ be constants such that
    \begin{align}\label{rough-K1}
        \frac{c_2}{2}-\frac{d}{\gamma_1}\ge1
    \end{align}
    and
    \begin{align}\label{rough-k1}
        2c_2c_3\le\frac14.
    \end{align}
    Choose $\lambda\in\mathbb Q_+\cap[c_3r/2,c_3r]$, and define
    \[ L:=\log\frac{\phi(r)}{t}>0,\qquad \sC_1:=\frac{c_2L}{r},\qquad \psi(z):=\sC_1\bigl(|z-x|\wedge r\bigr),\quad z\in\R^d. \]
    By following the argument leading to \eqref{large-davies0}, and using \cite[Theorem 1.2]{CKKW2021} with \eqref{on-diag} in its general form as well as \eqref{Meyer1}, we can get that there exist constants $c_4,c_5,c_6>0$ such that
    \begin{align}\label{rough-davies1}
        p^{(\lambda)}(t,x,y)\le c_4\left(\phi^{-1}(t)\right)^{-d}
        \exp\left\{\frac{c_5t}{\phi_j(\lambda)}-\sC_1r+c_6t\sC_1^2+c_6t\sC_1^2e^{2\sC_1\lambda}\frac{\lambda^2}{\phi_{jc}(\lambda)}\right\}.
    \end{align}

    We now estimate the exponent in \eqref{rough-davies1}. Since $\phi(r)\le r^2$, we have
    \begin{align} \label{ts1}
        t\sC_1^2 =\frac{c_2^2t}{r^2}L^2 \le c_2^2\frac{t}{\phi(r)}L^2.
    \end{align}
    Since $\lambda\le c_3r$, we have $e^{2\sC_1\lambda}\le(\phi(r)/t)^{2c_2c_3}$. Hence, by \eqref{lambda-doubling}, $\phi\le\phi_{jc}$, \eqref{rough-k1} and $t<\phi(r)$,
    \begin{equation}\label{davies1}
        t\sC_1^2e^{2\sC_1\lambda} \frac{\lambda^2}{\phi_{jc}(\lambda)}
        \le 4c_2^2 \frac{t}{\phi_{jc}(r)} \left(\frac{\phi(r)}{t}\right)^{2c_2c_3} L^2
        \le 4c_2^2\left(\frac{t}{\phi(r)}\right)^{3/4} L^2.
    \end{equation}
    Moreover, by \eqref{lambda-doubling} and $\phi\le\phi_j$,
    \begin{align}\label{rough-perturbation-term}
        \frac{t}{\lambda^d\phi_j(\lambda)} \le \frac{c_7t}{r^d\phi(r)},\qquad \frac{t}{\phi_j(\lambda)} \le \frac{c_7t}{\phi(r)}.
    \end{align}
    Note that
    \[\lim_{u\to\infty}\left(\frac{1}{u\log u}+\frac{\log u}{u}+\frac{\log u}{u^{3/4}}\right)=0.\]
    Hence, by \eqref{ts1}--\eqref{rough-perturbation-term} applied with $u=\phi(r)/t\ge1/C_{32}$, we can choose $C_{32}\in(0,1)$ so small that
    \begin{align*}
        \frac{c_5t}{\phi_j(\lambda)} + c_6t\sC_1^2 +c_6t\sC_1^2e^{2\sC_1\lambda}\frac{\lambda^2}{\phi_{jc}(\lambda)}
        \le\frac{c_2}{2}L.
    \end{align*}
    Thus, by \eqref{rough-davies1},
    \begin{align}\label{rough-truncated-bound}
        p^{(\lambda)}(t,x,y)
        \le c_4\left(\phi^{-1}(t)\right)^{-d} \exp\left\{-c_2L+\frac{c_2}{2}L\right\}
        =c_4\left(\phi^{-1}(t)\right)^{-d}\left(\frac{t}{\phi(r)}\right)^{c_2/2}.
    \end{align}
    Since $t<\phi(r)$, we have $\phi^{-1}(t)<r$. By \eqref{rough-phi-scaling},
    \[ \frac{\phi(r)}{t}=\frac{\phi(r)}{\phi(\phi^{-1}(t))}\ge c_1\left(\frac{r}{\phi^{-1}(t)}\right)^{\gamma_1}, \]
    and hence $\left(\phi^{-1}(t)\right)^{-d}\le c_8r^{-d} \left(\phi(r)/t\right)^{d/\gamma_1}$.
    Combining this with \eqref{rough-truncated-bound} and \eqref{rough-K1}, we arrive at
    \begin{align*}
        p^{(\lambda)}(t,x,y)\le c_9r^{-d}\left(\frac{t}{\phi(r)}\right)^{c_2/2-d/\gamma_1}\le \frac{c_9t}{r^d\phi(r)}.
    \end{align*}
    Finally, \eqref{rough-off-diagonal} follows from this estimate, \eqref{mayer1} and \eqref{rough-perturbation-term}.
\end{proof}

\section{Heat Kernel Lower Bounds} \label{Heat-kernel-lower-bound-estimates}

In this section, we establish the following lower bound for $p(t,x,y)$.
\begin{theorem}\label{LHK}
    For every $C_*>0$, there exist constants $C_1,C_2>0$ and $C_3\ge1$ such that, with $t_*$ defined by \eqref{definition-tstar}, for every
    $x,y\in\R^d\setminus\N$ and $t>0$,
    \begin{align}\label{LHK-global}
        p(t,x,y)
        &\ge
        \begin{cases}
            C_1\left(\phi^{-1}(t)\right)^{-d},
            & C_3\phi(|x-y|)\le t, \\[1mm]
            C_1\left(\phi^{-1}(t)\right)^{-d}
            \exp\left(-\dfrac{C_2|x-y|^2}{(\phi^{-1}(t))^2}\right),
            & t_*(|x-y|)\le t\le C_3\phi(|x-y|), \\[3mm]
            C_1\dfrac{t}{|x-y|^d\phi_j(|x-y|)},
            & 0<t\le t_*(|x-y|).
        \end{cases}
    \end{align}
\end{theorem}

We briefly present the main steps in the proof of Theorem \ref{LHK}.
The key step is to establish near-diagonal lower bounds for the associated Dirichlet heat kernel.
For this, we first show exit time estimates and then prove a weighted Poincar\'e inequality involving both the diffusion and jump parts in Proposition \ref{prop:mixed-weighted-poincare}.
We will consider the scaled approximating processes and apply a standard argument based on the weighted Poincar\'e inequality, which yields near-diagonal lower bounds for the approximating Dirichlet heat kernels.
The corresponding heat kernel lower bounds for the process $X$ follow by the Mosco convergence.
Finally, the polynomial lower bounds follow from the L\'evy system formula and the exit time estimates, while the exponential lower bounds are obtained by a chaining argument.

The following L\'evy system formula is taken from \cite[Lemma 4.2]{CK1} and \cite[Appendix A]{CK}.
We first check that the factor $\frac12$ in \eqref{DF0} is consistent with this formula.
Let $N(x,\d y)$ be the L\'evy kernel of $X$ corresponding to the additive functional $s\mapsto s$.
By \cite[pp.~98--99]{Kuwae}, it is related to the Beurling--Deny jumping measure $\frac12J(x,y)\,\d x\,\d y$ of $(\mathcal E,\mathcal F)$ by
\[ \tfrac12 N(x,\d y)\,\d x=\tfrac12 J(x,y)\,\d x\,\d y. \]
Hence $N(x,\d y)=J(x,y)\,\d y$ for every $x$ outside a Lebesgue null set $E_0$. For $x\in\R^d\setminus\N$ and $t>0$,
\[ \mathbb E_x\left[\int_0^t\mathbf 1_{E_0}(X_s)\,\d s\right] =\int_0^t\int_{E_0} p(s,x,z)\,\d z\,\d s=0. \]
Thus we may take $N(x,\d y)=J(x,y)\,\d y$ for every $x\in\R^d$ without changing the L\'evy system.

\begin{lemma}\label{lem:levy-system}
    Let $f$ be a non-negative measurable function on $[0,\infty)\times\R^d\times\R^d$ such that $f(s,y,y)=0$ for all $s\ge0$ and $y\in\R^d$.
    Then, for all $x\in\R^d\setminus\N$ and every stopping time $T$ with respect to the filtration $\{\mathcal M_t\}_{t\ge0}$ of $X$,
    \begin{align}\label{eq:levy-system}
        \mathbb E_x\left[\sum_{0<s\le T}f(s,X_{s-},X_s)\right]
        =\mathbb E_x\left[\int_0^T\int_{\R^d}f(s,X_s,y)J(X_s,y)\,\d y\,\d s\right].
    \end{align}
\end{lemma}

\subsection{Exit Time Estimates}

Proposition \ref{prop:rough-off-diagonal} yields the following tail estimate. For the passage from the heat kernel upper bound to the exit time estimate we follow the proof of \cite[Proposition 6.2]{CK1}. See also \cite[Lemma 3.9]{BKKL} for pure-jump processes.

\begin{lemma}\label{lem:single-tail}
    There exists a constant $C_4>0$ so that for every $x\in\R^d\setminus\N$ and $t,r>0$,
    \begin{equation}\label{eq:single-tail}
        \mathbb P_x\left(|X_t-x|\ge r\right)\le \frac{C_4t}{\phi(r)}.
    \end{equation}
\end{lemma}

\begin{proof}
    Let $x\in\R^d\setminus\N$ and $t,r>0$. Let $c_1\in(0,1)$ denote the constant $C_{32}$ in Proposition \ref{prop:rough-off-diagonal}. If $t>c_1\phi(r)$, then
    \[ \mathbb P_x\left(|X_t-x|\ge r\right)\le 1 \le \frac{t}{c_1\phi(r)}, \]
    and so \eqref{eq:single-tail} holds. It remains to consider the case $t\le c_1\phi(r)$. For every $y\in B(x,r)^c$, $t\le c_1\phi(r)\le c_1\phi(|x-y|)$.
    Therefore, by Proposition \ref{prop:rough-off-diagonal} and the conservativeness of the process $X$ (see Lemma \ref{lem:X-conservative}),
    \begin{align*}
        \mathbb P_x\left(|X_t-x|\ge r\right)
        &=\int_{B(x,r)^c}p(t,x,y)\,\d y\le c_2t\int_{B(x,r)^c}\frac{1}{|x-y|^d\phi(|x-y|)}\,\d y\\
&\le c_3t\int_r^\infty\frac{1}{u\phi(u)}\,\d u.
    \end{align*}
    Fix $\gamma_1\in(0,\beta_1\wedge2)$. By \eqref{phi-scaling}, for every $u\ge r>0$, $ \phi(u)\ge c_4\phi(r)\left(u/r\right)^{\gamma_1}$.
    Consequently,
    \begin{align*}
        \int_r^\infty\frac{1}{u\phi(u)}\,\d u
        &\le \frac{c_5}{\phi(r)} \int_r^\infty\left(\frac{r}{u}\right)^{\gamma_1}\frac{1}{u}\,\d u=\frac{c_5}{\phi(r)}\int_1^\infty v^{-1-\gamma_1}\,\d v \le\frac{c_6}{\phi(r)}.
    \end{align*}
    This proves \eqref{eq:single-tail}.
\end{proof}

With the aid of Lemma \ref{lem:single-tail}, we now present exit time estimates. For $D\subset\R^d$, let $\tau_D:=\inf\{t>0:X_t\notin D\}$
denote the exit time of the process $X$ from $D$.

\begin{lemma}\label{exit-time}
    For any $A>0$ and $0<B<1$, there exists a constant
    $C_5=C_5(A,B)\in(0,1/2)$ so that for every $r>0$ and
    $x\in\R^d\setminus\N$,
    \begin{equation}\label{eq:exit-probability}
        \mathbb P_x\left(\tau_{B(x,Ar)}\le C_5\phi(r)\right)
        = \mathbb P_x\left(\sup_{s\le C_5\phi(r)}|X_s-x|\ge Ar\right) \le B.
    \end{equation}
    Consequently, there exists a constant $C_6>0$ so that for every
    $r>0$ and $x\in\R^d\setminus\N$,
    \begin{equation}\label{eq:exit-mean}
        \mathbb E_x\tau_{B(x,r)}\ge C_6\phi(r).
    \end{equation}
\end{lemma}

\begin{proof}
    Let $A>0$, $0<B<1$ and $x\in\R^d\setminus\N$. By Lemma \ref{lem:single-tail}, there exists a constant $c_1>0$ such that
    \begin{equation}\label{eq:single-tail-recall}
        \mathbb P_z\left(|X_s-z|\ge \rho\right) \le\frac{c_1s}{\phi(\rho)},\quad z\in\R^d\setminus\N,\ s,\rho>0.
    \end{equation}
    Let $r,t>0$ and write $\tau:=\tau_{B(x,r)}$.
Define $\tau_n=\tau_{B(x,(1-1/n)r)}$ for $n\ge2$ and $\tau_\infty:=\lim_{n\to\infty}\tau_n\le\tau$.
On $\{\tau_\infty<\infty\}$, the quasi-left continuity of the Hunt process $X$ gives
\[
 |X_{\tau_\infty}-x|=\lim_{n\to\infty}|X_{\tau_n}-x|\ge r,\qquad \tau_\infty=\tau.
\]
Consequently, almost surely,
\[
 \left\{\sup_{0\le s\le t}|X_s-x|\ge r\right\}
 =\bigcap_{n\ge2}\{\tau_n\le t\}=\{\tau\le t\}.
\]
For $0<\rho<r/2$, applying \cite[Lemma 3.8]{BBCK} to the conservative process $X$ and using \eqref{eq:single-tail-recall}, we obtain
\[
 \mathbb P_x\left(\sup_{s\le t}|X_s-x|>2\rho\right)
 \le 2\sup_{z\notin\N}\sup_{0<s\le t}
       \mathbb P_z(|X_s-z|>\rho)
 \le \frac{2c_1t}{\phi(\rho)} .
\]
Since $\{\sup_{s\le t}|X_s-x|>2\rho\}\downarrow
\{\sup_{s\le t}|X_s-x|\ge r\}$ as $\rho\uparrow r/2$, the continuity of $\phi$ and \eqref{phi-scaling} give
\begin{equation}\label{eq:sup-tail}
 \mathbb P_x\left(\sup_{s\le t}|X_s-x|\ge r\right)
 \le\frac{2c_1t}{\phi(r/2)}\le\frac{c_2t}{\phi(r)} .
\end{equation}

    Now let $\kappa>0$. Replacing $t$ by $\kappa\phi(r)$ and $r$ by $Ar$ in \eqref{eq:sup-tail}, we obtain
    \begin{equation*}
        \mathbb P_x\left(\sup_{s\le\kappa\phi(r)}|X_s-x|\ge Ar\right) \le c_2\kappa\frac{\phi(r)}{\phi(Ar)}.
    \end{equation*}
By \eqref{phi-scaling}, $\phi(Ar)\ge c_3\phi(r)$ for $r>0$, with $c_3=1\wedge A^2$.
    Therefore,
    \[ \mathbb P_x\left( \sup_{s\le\kappa\phi(r)}|X_s-x|\ge Ar \right) \le\frac{c_2\kappa}{c_3}. \]
    Choosing $\kappa=C_5(A,B):=\frac14\wedge\frac{Bc_3}{2c_2}$,
    we obtain
    \[ \mathbb P_x\left(\tau_{B(x,Ar)}\le\kappa\phi(r)\right) = \mathbb P_x\left( \sup_{s\le\kappa\phi(r)}|X_s-x|\ge Ar \right) \le B. \]
    This proves \eqref{eq:exit-probability}.

    Finally, taking $A=1$ and $B=1/2$ and $\kappa=C_5(1,1/2)$ in \eqref{eq:exit-probability}, we have
    \[ \mathbb P_x\left( \tau_{B(x,r)}>\kappa\phi(r) \right)\ge\frac12. \]
    Consequently,
    \begin{align*}
        \mathbb E_x\tau_{B(x,r)} \ge\kappa\phi(r) \mathbb P_x\left(
        \tau_{B(x,r)}>\kappa\phi(r) \right) \ge\frac{\kappa}{2}\phi(r).
    \end{align*}
    This proves \eqref{eq:exit-mean} with $C_6=\kappa/2$. The proof is complete.
\end{proof}

\subsection{Lower Bounds for the Dirichlet Heat Kernel}
    The key step in the proof of Theorem \ref{LHK} is a near-diagonal lower bound for the Dirichlet heat kernel, which is stated in Proposition \ref{near-diag-LHK} below.
    We first fix the version of the Dirichlet heat kernel that is used throughout this subsection.

For an open set $D\subset\R^d$, recall that $\tau_D$ is the exit time of $X$ from $D$, and let $P_s^Df(x):=\mathbb E_x[f(X_s);s<\tau_D]$, for $s>0$ and $x\in D\setminus\N$,
be the transition semigroup of $X^D$, which is the process $X$ killed upon leaving $D$.
We shall use a single exceptional set for all balls, including balls whose centers depend on the starting point. We therefore construct the killed kernels for all open sets $D$ from the given process $X$. For the corresponding domain monotonicity result in the strongly local case, see \cite[Theorem 2.12(a),(b)]{GT}. The argument below also allows jumps.

Write $D_*:=D\setminus\N$. By \cite[Theorems 4.4.2 and 4.4.3]{FOT}, $\{P_s^D\}_{s>0}$ is the symmetric semigroup of the part form on $L^2(D;\d x)$. For every $s>0$, $x\in D_*$ and Borel set $A\subset D$,
\begin{equation}\label{domination}
     P_s^D\mathbf 1_A(x)=\mathbb P_x(X_s\in A,\ s<\tau_D) \le\int_Ap(s,x,z)\,\d z.
\end{equation}
By the measurability of the transition kernel of $X^D$ and the Lebesgue differentiation theorem, we may choose a density $k^D(s,x,y)$ which is jointly measurable in $(s,x,y)$.
More explicitly, for $s>0$, $x\in D_*$ and $y\in D$, take
\[
 k^D(s,x,y):=\liminf_{n\to\infty}
 \frac{P_s^D\mathbf 1_{D\cap B(y,1/n)}(x)}{|B(y,1/n)|}
\]
with infinite values replaced by zero, and set $ k^D(s,x,y)$ to zero for $x\in D\cap\N$.
The joint measurability of $k^D$ follows from that of
\[
P_s^D\mathbf 1_{D\cap B(y,1/n)}(x)
=\int_D\mathbf 1_{\{|z-y|<1/n\}}P_s^D(x,\d z).
\]
For each fixed $s>0$ and $x\in D_*$, by \eqref{domination} and the Radon--Nikodym theorem, $P_s^D(x,\cdot)$ has a density $h_{s,x}$ with respect to Lebesgue measure on $D$. Thus, by the Lebesgue differentiation theorem, for almost every $y\in D$,
\[
k^D(s,x,y)=\lim_{n\to\infty}\frac{1}{|B(y,1/n)|}
\int_{D\cap B(y,1/n)}h_{s,x}(z)\,\d z=h_{s,x}(y).
\]
Consequently, for every bounded non-negative Borel function $f$ on $D$,
\begin{equation}\label{PsD}
P_s^Df(x)=\int_D k^D(s,x,y)f(y)\,\d y,\qquad s>0,\quad x\in D_*.
\end{equation}
For each $s,x$ as above, $0\le k^D(s,x,z)\le p(s,x,z)$ for almost every $z\in D$. Hence
\[
 \int_D k^D(s,x,z)^2\,\d z
 \le\int_{\R^d}p(s,x,z)p(s,z,x)\,\d z
 =p(2s,x,x)\le c_4\big(\phi^{-1}(2s)\big)^{-d},
\]
where $c_4$ is the constant in \eqref{on-diag}. We can therefore define
\begin{equation}\label{def-pD}
 p^D(s,x,y):=\int_D k^D(s/2,x,z)k^D(s/2,y,z)\,\d z,
 \quad s>0,\quad x,y\in D_* .
\end{equation}
Extend $p^D$ by zero on $D^2\setminus D_*^2$. Clearly, $p^D(s,x,y)=p^D(s,y,x)$ for all $s>0$ and $x,y\in D$. For fixed $s>0$, the symmetry of $P_s^D$ gives $k^D(s,y,z)=k^D(s,z,y)$ for almost every $(y,z)\in D^2$. For every $x\in D_*$ and every bounded Borel function $f\ge0$ on $D$, by the Tonelli theorem, \eqref{PsD}, the symmetry of $k^D$ and the Markov property, we have
\begin{align*}
 \int_D p^D(s,x,y)f(y)\,\d y
 &=\int_D k^D(s/2,x,z)\left(\int_D k^D(s/2,y,z)f(y)\,\d y\right)\d z\\
 &=\int_D k^D(s/2,x,z)P_{s/2}^Df(z)\,\d z \\
 &=P_{s/2}^D(P_{s/2}^Df)(x)=P_s^Df(x).
\end{align*}
Thus $p^D(s,x,\cdot)=k^D(s,x,\cdot)$ in $L^2(D;\d x)$ for every $x\in D_*$.

Put $k_s^x=k^D(s,x,\cdot)$ and let $\langle\cdot,\cdot\rangle_D$ denote the inner product in $L^2(D;\d x)$. For $s,t>0$, $x\in D_*$ and any bounded Borel function $f\in L^2(D;\d x)$,
\[
 \langle k_{s+t}^x,f\rangle_D=P_s^D(P_t^Df)(x)
 =\langle k_s^x,P_t^Df\rangle_D=\langle P_t^Dk_s^x,f\rangle_D .
\]
Consequently $k_{s+t}^x=P_t^Dk_s^x$ in $L^2(D;\d x)$. For $0<s<t$ and $x,y\in D_*$, we have
\begin{align*}
 \int_D p^D(s,x,z)p^D(t,z,y)\,\d z
 &=\langle k_s^x,k_t^y\rangle_D
 =\langle k_s^x,P_{(t-s)/2}^D k_{(s+t)/2}^y\rangle_D\\
 &=\langle k_{(s+t)/2}^x,k_{(s+t)/2}^y\rangle_D
 =p^D(s+t,x,y).
\end{align*}
The case $s=t$ follows directly from \eqref{def-pD}, and the case $s>t$ follows by symmetry. This identity is the Chapman--Kolmogorov equation for $p^D$, and it holds for all $s,t>0$ and $x,y\in D_*$. In particular, the time split in \eqref{def-pD} is arbitrary.

If $D_1\subset D_2$ are open sets, then $\tau_{D_1}\le\tau_{D_2}$. Extending $k^{D_1}$ and $k^{D_2}$ by zero off their domains, we obtain, for each $x\in D_1\setminus\N$,
\[
 0\le k^{D_1}(s/2,x,z)\le k^{D_2}(s/2,x,z)\le p(s/2,x,z)
\quad\text{for a.e. }z\in\R^d .
\]
For fixed $x,y\in D_1\setminus\N$, these inequalities for $x$ and for $y$ hold on a common set of full measure in $z$. Multiplying them and integrating in $z$, we obtain from \eqref{def-pD} and the Chapman--Kolmogorov equation for $p(s,x,y)$ that
\begin{equation}\label{domain-monotonicity}
 p^{D_1}(s,x,y)\le p^{D_2}(s,x,y)\le p(s,x,y),
 \qquad s>0,\quad x,y\in D_1\setminus\N.
\end{equation}

\begin{proposition} \label{near-diag-LHK}
    There exist constants $C_7>0$ and $C_8\in(0,1/2)$ so that for every $t>0$ and $x_0\in\R^d$,
    \begin{align}\label{eq:killed-near-diagonal-lower}
        p^{B(x_0,\phi^{-1}(t))}(t,x,y) \ge C_7\left(\phi^{-1}(t)\right)^{-d},
        \quad x,y\in B\left(x_0,\phi^{-1}(t)/2\right)\setminus\N
    \end{align}
    and
    \begin{align}\label{eq:near-diagonal-lower}
        p(t,x,y)\ge C_7\left(\phi^{-1}(t)\right)^{-d}, \quad |x-y|\le C_8\phi^{-1}(t),~x,y\in\R^d\setminus\N.
    \end{align}
\end{proposition}

The proof of Proposition \ref{near-diag-LHK} is given at the end of Subsection \ref{subsec:NDL}.
It follows an approach from \cite[Section 4]{BBCK} and \cite[Section 3]{CKiK1} (see also \cite[Section 4]{CKiK2}), which is based on weighted Poincar\'e inequalities.
Such an approach has also been used in \cite{CK1} to establish short-time heat kernel lower bound estimates for symmetric diffusions with symmetric $\alpha$-stable-like jumps.
However, in our setting, some new difficulties arise due to the general jumps.

The argument is organized as follows.
In Subsection \ref{subsec:approx}, we approximate $X$ by processes $Z^\delta$, $\delta\in(0,1)$, whose jump kernels are stable-like at distances less than $\delta$, and show that their heat kernels are jointly continuous.
For $0<\delta<1/16$ and $r>16\delta$, we also establish joint continuity of the Dirichlet heat kernel of $Z^\delta$ in $B(0,r)$ and derive a lower bound that implies its strict positivity (see Lemma \ref{lem:stable-killed-lower}).
This regularity is needed in order to differentiate the entropy-type functional in Lemma \ref{prop:entropy-identity}.
In Subsection \ref{subsec:poincare}, we establish this differentiation formula and the weighted Poincar\'e inequality of Proposition \ref{prop:mixed-weighted-poincare}.
In Subsection \ref{subsec:NDL}, we combine these results to obtain near-diagonal lower bounds for the Dirichlet heat kernels of $Z^\delta$ with constants independent of $\delta$; see Proposition \ref{prop:near-diagonal-lower}.
We then let $\delta$ tend to zero along a sequence, using the Mosco convergence, and obtain Proposition \ref{near-diag-LHK}.

\subsection{Approximating Processes}\label{subsec:approx}
Motivated by the approximation procedure used in \cite[pp.~568--569]{CK1}, we construct a sequence of approximating Dirichlet forms as follows.
Let $W:=(W_t)_{t\ge0}$ be the symmetric diffusion associated with the strongly local part $\mathcal E^{(c)}$ of the Dirichlet form $\mathcal E$.
Let $\tilde\eta:=\{\tilde\eta_t\}_{t\ge 0}$ be an $\alpha_2/2$-stable subordinator independent of $W$, that is, a non-decreasing L\'evy process with $\mathbb E\bigl[e^{-u\tilde\eta_t}\bigr]=e^{-tu^{\alpha_2/2}}$ for $u,t\ge0$, and define $\eta_t := t + c_1\tilde\eta_t$ for $t\ge0$,
where $c_1>0$ is a large constant to be chosen later.
Define the subordinated process $Y$ by $Y_t:=W_{\eta_t}$ for $t\ge0$.
Then $Y$ is a symmetric strong Markov process, whose strongly local form is $\mathcal E^{(c)}$, since the drift of $\eta$ is one.
Its jump kernel is obtained by integrating the transition density of $W$ against the L\'evy measure of $c_1\tilde\eta$.
See \cite[Theorem 2.1]{Okura} for the last two properties.
According to \eqref{u-c}, the heat kernel of $W$ satisfies the two-sided Gaussian estimates of Aronson \cite{Ar}.
It follows that the jump kernel of $Y$ is of the form $\varkappa(x,y)/|x-y|^{d+\alpha_2}$, where $\varkappa(x,y)$ is a symmetric measurable function satisfying $\varkappa(x,y)\asymp c_1^{\alpha_2/2}$, by \cite[(43) and proof of Corollary 6.2]{BoSS}; see also \cite[proof of Theorem 2]{St}.
Hence, in view of \eqref{jump-kernel} and \eqref{phij-small}, we choose $c_1>0$ sufficiently large so that
\begin{align}\label{r3}
    J(x,y)\le \frac{\varkappa(x,y)}{|x-y|^{d+\alpha_2}}, \quad 0<|x-y|\le 1.
\end{align}
The diffusion matrix in the Dirichlet form
associated with $Y$ is $A$, and its jump kernel is comparable to $|x-y|^{-d-\alpha_2}$
for all $x,y \in \R^d$.
Thus $Y$ satisfies the hypotheses of \cite[Theorem 1.4]{CK1} with jump scale $r^{\alpha_2}$.
Hence, $Y$ has a jointly continuous transition density $p^Y(t,x,y)$, and there exist constants $c_2,c_3,c_4,c_5>0$ such that, for all $t>0$ and $x,y\in\R^d$,
\begin{align*}
    &c_2\left[\left(t^{-d/2}\wedge t^{-d/\alpha_2}\right)\wedge\left(t^{-d/2}\exp\left(-\frac{c_3|x-y|^2}{t}\right)+\frac{t}{|x-y|^{d+\alpha_2}}\right)\right] \le p^Y(t,x,y) \\
    & \quad \le c_4 \left[\left(t^{-d/2}\wedge t^{-d/\alpha_2}\right)\wedge\left(t^{-d/2}\exp\left(-\frac{c_5|x-y|^2}{t}\right)+\frac{t}{|x-y|^{d+\alpha_2}}\right)\right].
\end{align*}

For $\delta\in(0,1)$, set
\begin{equation*}
  J_\delta(x,y)=
    \begin{cases}
       J(x,y), & |x-y|\ge \delta,\\[4pt] \dfrac{\varkappa(x,y)}{|x-y|^{d+\alpha_2}}, & |x-y|<\delta.
    \end{cases}
\end{equation*}
Let $(\mathcal E^\delta,\mathcal F^\delta)$ be the regular Dirichlet form defined by replacing $J$ with $J_\delta$ in the definition of $(\mathcal E,\mathcal F)$. More precisely,
\[ \mathcal E^\delta(f,g) = \mathcal E^{(c)}(f,g) + \frac{1}{2}\iint_{\R^d\times\R^d\setminus\mathrm{diag}} (f(x)-f(y))(g(x)-g(y))J_\delta(x,y)\,\d x\,\d y, \quad f,g\in\mathcal F^\delta, \]
where $\mathcal F^\delta=\overline{C_c^1(\R^d)}^{\,\mathcal E_1^\delta}$ and $\mathcal E_1^\delta(f,g)=\mathcal E^\delta(f,g) + \int_{\R^d} f(x)g(x)\,\d x$.
Let $Z^\delta:=(Z^\delta_t)_{t\ge0}$ be the symmetric Hunt process associated with $(\mathcal E^\delta,\mathcal F^\delta)$.
We denote by $\mathbb P_x^\delta$ the law of $Z^\delta$ starting from $x$, which is a probability measure on the path space, and by $\mathbb E_x^\delta$ the corresponding expectation.
We first note that $J(x,y) \le J_\delta(x,y)$. Indeed, if $|x-y|\ge \delta$, then $ J_\delta(x,y)=J(x,y) $.
If $0<|x-y|<\delta$, then, by $\delta\in(0,1)$, we have $|x-y|<1$. Hence \eqref{r3} gives
\[ J(x,y) \le \frac{\varkappa(x,y)}{|x-y|^{d+\alpha_2}} = J_\delta(x,y). \]
Therefore,
\begin{align}\label{J-and-Jdelta}
    J(x,y)\le J_\delta(x,y), \quad \mathcal E(f,f) \le \mathcal E^\delta(f,f), \quad f\in\mathcal F^\delta\subset\mathcal F.
\end{align}
Let $J^Y(x,y):=\varkappa(x,y)/|x-y|^{d+\alpha_2}$ denote the jump kernel of $Y$.
The kernel $J_\delta-J^Y$ vanishes on $\{(x,y)\in \R^{2d}: |x-y|<\delta\}$, is bounded, and satisfies $\sup_{x\in\R^d}\int_{\R^d}|J_\delta(x,y)-J^Y(x,y)|\,\d y<\infty$.
Hence $Z^\delta$ can be constructed from $Y$ by Meyer's construction, that is, by removing and adding jumps of size at least $\delta$; see \cite[Remark 3.4 and Remark 3.5]{BBCK} and \cite[Lemma 3.1]{BarGK} for details.
Consequently, $Z^\delta$ can be modified to start from every point in $\R^d$, and it is conservative.

We now verify that the full and killed kernels of $Z^\delta$ admit jointly continuous versions in the ranges specified below. We use the small-jump comparison of \cite[pp.~568--569, (3.3)]{CK1}. The estimates below keep track of the dependence on $\delta$ and apply throughout the range $0<\beta_1\le\beta_2<\infty$ in \eqref{phij-large}.

Write $T^\delta_t$ for the semigroup of $Z^\delta$. For $V=Y$ or $Z^\delta$, let
\[
 K_Y(x,z)=J^Y(x,z)\mathbf 1_{\{|x-z|\ge\delta\}},\qquad
 K_{Z^\delta}(x,z)=J_\delta(x,z)\mathbf 1_{\{|x-z|\ge\delta\}},
 \qquad b_V=\sup_x\int_{\R^d}K_V(x,z)\,\d z .
\]
The common process $\bar Y$ obtained by removing these jumps has jump kernel $J^Y(x,z)\mathbf 1_{\{|x-z|<\delta\}}$. By \eqref{jump-kernel}, \eqref{r12} and the estimate for $J^Y$,
\[
 c_6(\delta):=b_Y+b_{Z^\delta}<\infty,\qquad
 \|K_Y\|_\infty+\|K_{Z^\delta}\|_\infty<\infty .
\]
By the definition of $J_\delta$, \eqref{r3} and \eqref{r12},
\[
 J_\delta(x,z)\le J^Y(x,z)\,\,\hbox{ for }\,\,0<|x-z|<1,\qquad
 \sup_x\int_{|x-z|\ge1} J_\delta(x,z)\,\d z<\infty .
\]
If $|x_0-y_0|=s\in(0,1)$, $x\in B(x_0,s/16)$ and $z\in B(y_0,s/16)$, then
$7s/8\le|x-z|\le9s/8$. Hence, by \eqref{jump-kernel}, there exists a constant $c>0$ such that
\[
 \inf_{|x_0-y_0|=s}\ \inf_{x\in B(x_0,s/16)}
 \int_{B(y_0,s/16)} J(x,z)\,\d z
 \ge \frac{|B(0,s/16)|}{c(9s/8)^d\phi_j(9s/8)}>0.
\]
Since $J_\delta\ge J$, the same lower bound holds for $J_\delta$. Together with \eqref{u-c}, these are the hypotheses of \cite[Theorem 1.2]{CK1}, with $J_\delta/2$ in the convention of \cite[(1.5)]{CK1}. We use the jointly continuous transition density $q^\delta(t,x,y)$ of the process starting from every point, as in \cite[p.~569, after (3.3)]{CK1}.
By \eqref{J-and-Jdelta}, the Nash inequality \eqref{nash1} holds for $\mathcal E^\delta$ with the same constant. As in Subsection \ref{subsec:on-diag-UHK}, \cite[Theorem 1.2]{CKKW2021} gives
\[
 \|T^\delta_t\|_{1\to\infty}\le c_7(\phi^{-1}(t))^{-d},
 \qquad t>0
\]
with $c_7$ independent of $\delta$. By continuity, $q^\delta(t,x,y)\le c_7(\phi^{-1}(t))^{-d}$ for all $x,y\in\R^d$. Since $Z^\delta$ is conservative, Scheff\'e's lemma gives, for $t>0$,
\[
\lim_{y\to x}\|T^\delta_t(x,\cdot)-T^\delta_t(y,\cdot)\|_{\rm TV}
=\lim_{y\to x}\int_{\R^d}|q^\delta(t,x,z)-q^\delta(t,y,z)|\,\d z=0,
\]
where $\|\nu\|_{\rm TV}:=\sup_{|f|\le1}|\nu(f)|$.

We now compare $q^\delta$ with $p^Y$.
Let $\bar p(t,x,y)$ be a density of $\bar Y$, which exists by the diffusion Nash bound \eqref{nash-diffusion} and \cite[Theorem 3.1]{BBCK}. By \cite[Lemma 3.1(a)--(c)]{BarGK}, for $V=Y$ or $Z^\delta$ and each $t>0$,
\[
e^{-b_Vt}\bar p(t,x,y)\le p^V(t,x,y)
\le\bar p(t,x,y)+t\|K_V\|_\infty
\quad\text{for almost every }(x,y)\in\R^d\times\R^d,
\]
where $p^{Z^\delta}(t,x,y)=q^\delta(t,x,y)$. Eliminating $\bar p(t,x,y)$ and using continuity of $p^Y(t,x,y)$ and $q^\delta(t,x,y)$ yield, for every $x,y\in\R^d$,
\begin{align}\label{e:heatadd}
 e^{-b_{Z^\delta}t}\big(p^Y(t,x,y)-t\|K_Y\|_\infty\big)
 &\le q^\delta(t,x,y)\le e^{b_Yt}p^Y(t,x,y)+t\|K_{Z^\delta}\|_\infty .
\end{align}
By the estimate for $p^Y(t,x,y)$ given above, we have
\[ \lim_{\varepsilon\downarrow0}\,\inf\left\{\frac{p^Y(t,x,y)}{t}:\ 0<t\le\varepsilon,\ x,y\in\R^d,\ |x-y|\le\varepsilon\right\}=\infty. \]
Indeed, for $|x-y|\le\sqrt t$ this follows from the Gaussian term, and for $|x-y|>\sqrt t$ it follows from the term $t/|x-y|^{d+\alpha_2}$ and the on-diagonal term. Thus, as in \cite[(3.3)]{CK1}, there exist constants
$t_0,r_0\in(0,1)$ and $c_8>1$, depending on $\delta$, such that
\begin{align}\label{q-delta-HK}
 c_8^{-1}p^Y(t,x,y)\le q^\delta(t,x,y)\le c_8\,p^Y(t,x,y),
 \qquad 0<t\le t_0,\quad |x-y|\le r_0 .
\end{align}
On the other hand, by \eqref{e:heatadd}, with $c_9=e^{c_6(\delta)}+\|K_{Z^\delta}\|_\infty$, it holds that
\begin{align}\label{q-delta-upper}
 q^\delta(t,x,y)\le c_9\big(p^Y(t,x,y)+t\big),\qquad 0<t\le1,\quad x,y\in\R^d .
\end{align}

For $r>0$, set $B_r:=B(0,r)$ and $B:=B_1$. Write $\tau_{B_r}^\delta$ for the first exit time of $Z^\delta$ from $B_r$. For the process $Z^{\delta,B_r}$ killed on leaving $B_r$, denote the part form, the semigroup and its symmetric kernel \eqref{def-pD} by
$(\mathcal E^{\delta,B_r},\mathcal F^{\delta,B_r})$, $P_t^{\delta,B_r}$ and $q^{\delta,B_r}$, respectively.

Fix $0<\delta<1/16$, $t>0$ and a compact set $K\subset B_r$. Put $a=\operatorname{dist}(K,B_r^c)>0$.
To estimate the exit probability uniformly in $x\in K$, we use Proposition~\ref{lem:exit-time-delta}, whose proof uses only the full kernel. For every $\varepsilon\in(0,1)$, let $\kappa=C_4(1,\varepsilon,\delta)$ be as in Proposition~\ref{lem:exit-time-delta}. Then, for $0<s\le\kappa\phi(a)$,
\[
 \sup_{x\in K}\mathbb P_x^\delta(\tau_{B_r}^\delta\le s)
 \le\sup_{x\in K}\mathbb P_x^\delta
 \Big(\sup_{0\le s_1\le\kappa\phi(a)}|Z_{s_1}^\delta-x|\ge a\Big)
 \le\varepsilon .
\]
For $0<s<t\wedge\kappa\phi(a)$ and $|f|\le1$ on $B_r$, let $g$ be the zero extension of $P_{t-s}^{\delta,B_r}f$. Then $|g|\le1$,
\[ |P_t^{\delta,B_r}f(x)-T^\delta_sg(x)|
 =\big|\mathbb E_x^\delta[g(Z_s^\delta)\mathbf 1_{\{\tau_{B_r}^\delta\le s\}}]\big|
 \le\mathbb P_x^\delta(\tau_{B_r}^\delta\le s)\le\varepsilon, \qquad x\in K,\]
and
\begin{align*}
 \|P_t^{\delta,B_r}(x,\cdot)-P_t^{\delta,B_r}(y,\cdot)\|_{\rm TV}
 \le 2\varepsilon+\|T^\delta_s(x,\cdot)-T^\delta_s(y,\cdot)\|_{\rm TV},
 \qquad x,y\in K .
\end{align*}
By the total variation continuity of $T_s^\delta$, letting first $y\to x$ in $K$ and then $\varepsilon\downarrow0$ in the above inequality, we obtain that $x\mapsto P_t^{\delta,B_r}(x,\cdot)$ is continuous in total variation on $K$.
Since $K$ is arbitrary, it follows from \eqref{domain-monotonicity} applied to $Z^\delta$ that
\[
\lim_{y\to x}\int_{B_r}\!|q^{\delta,B_r}(t,x,z)-q^{\delta,B_r}(t,y,z)|^2\,\d z
\le 2c_7(\phi^{-1}(t))^{-d}\lim_{y\to x}\|P_t^{\delta,B_r}(x,\cdot)-P_t^{\delta,B_r}(y,\cdot)\|_{\rm TV}=0.
\]
For $0<2s_0<t$, the identity
\[
 q^{\delta,B_r}(t,x,y)=
 \big\langle q^{\delta,B_r}(s_0,x,\cdot),
 P_{t-2s_0}^{\delta,B_r}q^{\delta,B_r}(s_0,y,\cdot)\big\rangle_{L^2(B_r;\d x)}
\]
and the strong continuity of $P_s^{\delta,B_r}$ on $L^2(B_r;\d x)$ now give the joint continuity on $(0,\infty)\times B_r\times B_r$. The same argument applies to any translate of $B_r$.

To obtain near-diagonal lower bounds for $q^{\delta,B_r}(t,x,y)$, we adapt the proof of \cite[Theorem 3.4]{CKiK1}.
See also \cite[Lemmas 4.1, 4.5--4.7]{BBCK}, \cite[Proposition 3.3--Theorem 3.5]{CK1} and \cite[Section 4]{CKiK2}.
The arguments below can be traced back to Fabes and Stroock's simplified version of Nash's approach to heat kernel lower bounds for diffusion processes; see \cite{FS} for details.
In the present setting, the non-local part requires additional calculations.
Moreover, since the jump kernel is no longer restricted to the stable-like case, some new difficulties occur.

\begin{lemma}\label{lem:stable-killed-lower}
    Let $0<\delta<1/16$ and $0<t_1<t_2<\infty$. For every $r>16\delta$, there exists a constant $C_9=C_9(\delta,r,t_1,t_2)>0$ so that
    \begin{equation}\label{pre1}
      q^{\delta,B_r}(t,x,y)\ge C_9\phi(r-|x|)\phi(r-|y|), \quad t\in[t_1,t_2],~x,y\in B_r.
    \end{equation}
\end{lemma}

\begin{proof}
For $16\delta<R\le1$, $0<s_1<s_2$ and $z\in\R^d$, apply \cite[Lemma 3.4]{CK1} with $\beta=\alpha_2$ to the coefficients $A(z+\cdot)$ and $J(z+\cdot,z+\cdot)$. In the convention of \cite[(1.5), (3.1)]{CK1}, the two jump densities are $J/2$ and $J^Y/2$, so their approximation has density $J_\delta/2$. This gives, for $s\in[s_1,s_2]$ and $u,v\in B(z,R)$,
\[ q^{\delta,B(z,R)}(s,u,v)\ge c_1(R-|u-z|)^2(R-|v-z|)^2. \]
Here the constant $c_1=c_1(\delta,R,s_1,s_2)>0$ is independent of $z$.
We note that \cite[Lemma 3.4]{CK1} is proved under the standing assumptions of \cite[Section 3]{CK1}, namely the uniform ellipticity \cite[(1.2)]{CK1} on $A$ and the conditions \cite[(1.3), (1.4) and (1.11)]{CK1} on the jump kernel.
For $J$, these conditions are an upper bound of order $|x-y|^{-d-\alpha_2}$ for $|x-y|\le1$, the integrability condition that $\sup_{x\in\R^d}\int_{\R^d}(1\wedge|x-y|^2)J(x,y)\,\d y<\infty$, and the positivity of the jump mass between two balls of radius $s/16$ whose centers are at distance $s\in(0,1)$.
The first two were verified in the proof of Lemma \ref{lem:X-conservative}, and the third follows from the lower bound in \eqref{jump-kernel}.
Thus they restrict only the small jumps and the total mass of the large jumps, and no scaling condition on $\phi_j$ at infinity is needed.
They are also invariant under translations, which gives the independence of $z$.
For $16\delta<r\le1$, taking $z=0$ and $R=r$ and using $\phi(u)\le u^2$ for every $u>0$, we obtain \eqref{pre1}.

For $r>1$ and $x,y\in B_r$, let $n$ be the smallest integer such that $n\ge4r$ and put
\[
 z_i=(1-r^{-1})\big((1-i/n)x+(i/n)y\big),\qquad
 D_i=B(z_i,1),\qquad 0\le i\le n .
\]
Then $|z_i|<r-1$, $D_i\subset B_r$ and $|z_i-z_{i-1}|\le2(r-1)/n<1/2$. In particular,
\[
 E_i:=B\big((z_{i-1}+z_i)/2,1/4\big)
 \subset B(z_{i-1},1/2)\cap B(z_i,1/2),\qquad 1\le i\le n .
\]
Set $x_0=x$, $x_{n+1}=y$, $s=t/(n+1)$ and $c_2=c_1(\delta,1,t_1/(n+1),t_2/(n+1))$.
Since $1-|x-z_0|=(r-|x|)/r$ and $1-|y-z_n|=(r-|y|)/r$, the semigroup property and \eqref{domain-monotonicity} give
\begin{align*}
 q^{\delta,B_r}(t,x,y)
 &\ge \int_{E_1\times\cdots\times E_n} \prod_{i=0}^n q^{\delta,D_i}(s,x_i,x_{i+1})\,\d x_1\cdots\d x_n\\
 &\ge c_2^{n+1}2^{-4n}|B(0,1/4)|^n \frac{(r-|x|)^2(r-|y|)^2}{r^4}\\
 &\ge C_9\phi(r-|x|)\phi(r-|y|),
\end{align*}
where $C_9=c_2^{n+1}2^{-4n}|B(0,1/4)|^n r^{-4}$ is independent of $t,x,y$. The proof is complete.
\end{proof}

\subsection{An Entropy Identity and Weighted Poincar\'e Inequalities}\label{subsec:poincare}
We first introduce the weight function which is used both in the entropy argument and in the weighted Poincar\'e inequality. The choice of the weight is as in \cite[p.~568, before Proposition 3.2]{CK1}.

Fix $x_0\in\R^d$ and let $a_1=12/(2-\alpha_2)$. For $r>0$, define
\begin{equation}\label{e:PHI--} \Psi_r(x):=C_{10}r^{-d} \left[\left(1-r^{-1}|x-x_0|\right)\vee0\right]^{a_1},\quad x\in \R^d, \end{equation}
where $C_{10}$ is the normalizing constant (independent of $x_0$ and $r$) so that $\int_{\R^d}\Psi_r(x)\,\d x=1$.

\begin{lemma}\label{prop:entropy-identity}
    Let $0<\delta<1/16$ and take $x_0=0$ in \eqref{e:PHI--}.
    For every $r>16\delta$, $t>0$ and $y_0\in B_r$,
    \begin{align} \label{3.7(1)}
        q^{\delta,B_r}(t,\cdot,y_0), \quad
        \frac{\Psi_r(\cdot)}{q^{\delta,B_r}(t,\cdot,y_0)}
        \in \mathcal F^{\delta,B_r}.
    \end{align}
    Moreover, define $\overline{\mathcal H}(t):=\int_{B_r}\Psi_r(x)\log q^{\delta,B_r}(t,x,y_0)\,\d x $. Then, for every $t>0$,
    \begin{align}\label{3.7(2)}
    \overline{\mathcal H}'(t) = -\mathcal E^{\delta,B_r}
    \left( q^{\delta,B_r}(t,\cdot,y_0), \frac{\Psi_r(\cdot)}{q^{\delta,B_r}(t,\cdot,y_0)} \right).
    \end{align}
\end{lemma}

\begin{proof}
    Let $0<\delta<1/16$, $r>16\delta$, $t>0$ and $y_0\in B_r$.
For $16\delta<r\le1$ the assertions follow from \cite[Proposition 3.3]{CK1} with $\beta=\alpha_2$, whose hypotheses on the jump kernel are again \cite[(1.3), (1.4) and (1.11)]{CK1} and so they involve no condition on the large jumps beyond integrability. For $r>1$ we adapt the proof of \cite[Proposition 3.3]{CK1} and \cite[Lemmas 4.5--4.7]{BBCK}, using \eqref{pre1} on $B_r$.
    All constants below may depend on $\delta$, $r$, $t$ and $y_0$.

We first prove that $q^{\delta,B_r}(t,\cdot,y_0)\in\mathcal F^{\delta,B_r}$. By \eqref{J-and-Jdelta} and \eqref{nash1},
    the Nash-type inequality holds for $(\mathcal E^\delta, \mathcal F^\delta)$. Thus,
    \begin{align*}
        q^{\delta,B_r}(t,x,y)\le q^\delta(t,x,y)
        \le c_1 (\phi^{-1}(t) )^{-d}, \quad t>0,~ x,y\in B_r.
    \end{align*}
    Hence, by the semigroup property and the symmetry,
    \begin{align} \label{c13}
        \int_{B_r}\int_{B_r}q^{\delta,B_r}(t,x,y)^2\,\d x\,\d y
        = \int_{B_r}q^{\delta,B_r}(2t,x,x)\,\d x < \infty, \quad t>0.
    \end{align}
For the fixed point $y_0$, the identity $\int_{B_r} q^{\delta,B_r}(t/2,x,y_0)^2\,\d x=q^{\delta,B_r}(t,y_0,y_0)<\infty$ shows that the function $q^{\delta,B_r}(t/2,\cdot,y_0)$ belongs to $L^2(B_r;\d x)$. Since
    \[ q^{\delta,B_r}(t,\cdot,y_0) = P_{t/2}^{\delta,B_r}q^{\delta,B_r}(t/2,\cdot,y_0), \]
    the standard semigroup theory for symmetric Dirichlet forms gives $q^{\delta,B_r}(t,\cdot,y_0)\in\mathcal F^{\delta,B_r}$; see, for example, \cite[Lemma 1.3.3(i)]{FOT}.

    We next establish a time derivative estimate which will be used in the proof of \eqref{3.7(2)}.
    By \eqref{c13}, the symmetric semigroup $P_t^{\delta,B_r}$ is a Hilbert--Schmidt operator on $L^2(B_r;\d x)$.
    Therefore, it has the spectral representation (see, e.g., \cite[Section VII.6]{BasRF} and \cite[Lemma 2.1]{DS})
    \[ q^{\delta,B_r}(t,x,y)=\sum_{n=1}^\infty e^{-\lambda_n t}\psi_n(x)\psi_n(y),
    \quad t>0,~ x,y\in B_r, \]
    where $\{\lambda_n\}_{n\ge1}$ are the eigenvalues associated with $(\mathcal E^{\delta,B_r},\mathcal F^{\delta,B_r})$, and $\{\psi_n\}_{n\ge1}$ are the corresponding eigenfunctions, which form an orthonormal basis of $L^2(B_r;\d x)$.
    We choose the continuous versions given by the semigroup.
    The pointwise expansion follows by applying Parseval's identity to $q^{\delta,B_r}(t/2,x,\cdot)$ and $q^{\delta,B_r}(t/2,y,\cdot)$, and $\sum_n e^{-s_0\lambda_n}<\infty$ for every $s_0>0$ by \eqref{c13} at time $s_0/2$.
    We claim that the series in
    \begin{align} \label{c9}
        \frac{\partial}{\partial t}q^{\delta,B_r}(t,x,y) = -\sum_{n=1}^\infty \lambda_n e^{-\lambda_n t}\psi_n(x)\psi_n(y)
    \end{align}
    converges absolutely and uniformly on every compact subset of $(0,\infty)\times B_r\times B_r$, so that the identity \eqref{c9} holds.
    Indeed, fix $\varepsilon_0\in(0,1/2)$.
    For every $n\ge1$, the eigenfunction $\psi_n$ satisfies
    \[ \psi_n(x) = e^{\lambda_n\varepsilon_0} \int_{B_r}q^{\delta,B_r}(\varepsilon_0,x,z)\psi_n(z)\,\d z,\quad x\in B_r. \]
    Therefore, the Cauchy--Schwarz inequality and the Chapman--Kolmogorov equation give us that for all $x\in B_r$,
    \begin{align*}
        |\psi_n(x)|
        &\le e^{\lambda_n\varepsilon_0} \left(\int_{B_r}q^{\delta,B_r}(\varepsilon_0,x,z)^2\,\d z\right)^{1/2} \left(\int_{B_r}\psi_n(z)^2\,\d z\right)^{1/2} \\
        &=e^{\lambda_n\varepsilon_0} q^{\delta,B_r}(2\varepsilon_0,x,x)^{1/2}
        \le c_2 (\phi^{-1}(\varepsilon_0))^{-d/2} e^{\lambda_n\varepsilon_0} \le c_3e^{\lambda_n\varepsilon_0},
    \end{align*}
    where $c_3:=c_3(\varepsilon_0)$ is a positive constant. Hence, for $t\in[3\varepsilon_0,1/{\varepsilon_0}]$ and $x,y \in B_r$,
    \begin{align*}
        \lambda_n e^{-\lambda_n t}|\psi_n(x)||\psi_n(y)|
        &\le c_4\lambda_n e^{-\lambda_n(t-2\varepsilon_0)}
        \le c_4\lambda_n e^{-\lambda_n t/6},
    \end{align*}
and so
    \begin{align*}
        \sum_{n=1}^\infty \lambda_n e^{-\lambda_n t} |\psi_n(x)||\psi_n(y)|
        &\le c_4\sum_{n=1}^\infty\lambda_n e^{-\lambda_n t/6}
        \le c_4\sum_{n=1}^\infty\lambda_n e^{-\lambda_n\varepsilon_0/2}\le c_5\sum_{n=1}^\infty e^{-\lambda_n\varepsilon_0/4} <\infty.
    \end{align*}
    That is, the series in \eqref{c9} converges absolutely and uniformly for $t\in[3\varepsilon_0,1/{\varepsilon_0}]$ and $x,y\in B_r$.
    Since every compact interval $[s_1,s_2]\subset(0,\infty)$ is contained in $[3\varepsilon_0,1/\varepsilon_0]$ for some sufficiently small $\varepsilon_0$, the claim follows.
    Now, by the fact $\lambda e^{-\lambda t/2}\le c_6/t$ for all $\lambda,t>0$, we obtain that for all $t>0$, $x,y\in B_r$,
    \begin{equation} \label{q'}\begin{split}
        \left|\frac{\partial}{\partial t}q^{\delta,B_r}(t,x,y)\right|
        &\le \sum_{n=1}^\infty \lambda_n e^{-\lambda_n t/2}e^{-\lambda_n t/2}|\psi_n(x)||\psi_n(y)| \\
        &\le \frac{c_6}{t}
        \sum_{n=1}^\infty e^{-\lambda_n t/2}|\psi_n(x)||\psi_n(y)| \\
        &\le \frac{c_6}{t}
        \left(\sum_{n=1}^\infty e^{-\lambda_n t/2}\psi_n(x)^2\right)^{1/2}
        \left(\sum_{n=1}^\infty e^{-\lambda_n t/2}\psi_n(y)^2\right)^{1/2} \\
        &= \frac{c_6}{t} q^{\delta,B_r}(t/2,x,x)^{1/2} \, q^{\delta,B_r}(t/2,y,y)^{1/2} \\
        &\le c_7 t^{-1}(\phi^{-1}(t/2))^{-d}
         \le c_8 t^{-1}(\phi^{-1}(t))^{-d}.
    \end{split}\end{equation}

    For $s>0$ and $x\in B_r$, set \[ u_s(x):=q^{\delta,B_r}(s,x,y_0),\quad h_s(x):=\frac{\Psi_r(x)}{u_s(x)}. \]
    We next prove that $h_t(\cdot) \in \mathcal F^{\delta,B_r}$.
    Choose $\varepsilon\in(0,1)$ such that $[t/2,3t/2]\subset [\varepsilon,\varepsilon^{-1}]$. By Lemma \ref{lem:stable-killed-lower}, there exist $c_9,c_{10}>0$ such that
    \[ u_t(x) \ge c_9 \phi(r-|x|)\phi(r-|y_0|) \ge c_{10} \phi(r-|x|), \quad t\in[\varepsilon,\varepsilon^{-1}],~x\in B_r, \]
    where the last inequality holds because $y_0\in B_r$ is fixed. Recall that
    \[ \Psi_r(x)=C_{10}r^{-d} \left[\left(1-r^{-1}|x|\right)\vee0\right]^{a_1}, \quad a_1=\frac{12}{2-\alpha_2}. \]
    Choose
    \[ \frac{2-\alpha_2}{6} =\frac{2}{a_1} < \theta <\left(1-\frac{\alpha_2}{2}\right)\wedge \frac12. \]
    We claim that there exist constants $c_{11},c_{12}>0$ so that for all $x\in B_r$ and $t\in[\varepsilon,\varepsilon^{-1}]$,
      \begin{align} \label{r1}
        \frac{\Psi_r(x)^\theta}{u_t(x)} \le c_{11}\frac{(r-|x|)^{\theta a_1}}{\phi(r-|x|)} \le c_{12}.
    \end{align}
    Indeed, if $0<r-|x|\le 1$, then $\phi(r-|x|)\asymp (r-|x|)^2$. Hence, by $\theta a_1>2$,
    \[ \frac{(r-|x|)^{\theta a_1}}{\phi(r-|x|)} \le c_{13} (r-|x|)^{\theta a_1-2} \le c_{14}; \]
    if $1\le r-|x|\le r$, then
    \begin{align*}
        \frac{(r-|x|)^{\theta a_1}}{\phi(r-|x|)} \le c_{15}\frac{r^{\theta a_1}}{\phi(1)} \le c_{16}.
    \end{align*}
    Consequently, \eqref{r1} holds. Moreover, since $\theta<1$, we have
    \[ h_t(x)= \frac{\Psi_r(x)^\theta}{u_t(x)}\Psi_r(x)^{1-\theta} \le c_{17}\Psi_r(x)^{1-\theta}, \quad x\in B_r. \]
    This bound also shows that $\lim_{|x|\to r}h_t(x)=0$. We extend $h_t$ by zero to $B_r^c$.
By \cite[Proposition 1.1]{CK1} applied to $J_\delta/2$ and the bounds in Lemma~\ref{Z-domain},
\[
 \mathcal F^\delta=W^{1,2}(\R^d),\qquad
 \mathcal E^\delta_1(f,f)\asymp \|f\|_{W^{1,2}(\R^d)}^2.
\]
By \cite[Theorem 4.4.3]{FOT}, the part domain is the closure of $\mathcal F^\delta\cap C_c(B_r)$. Each such function can be mollified within $B_r$ in the $W^{1,2}$ norm. Thus
$\mathcal F^{\delta,B_r}=W^{1,2}_0(B_r)$, with functions extended by zero.

    On compact subsets of $B_r$ the denominator $u_t$ is bounded below by a positive constant, so the Sobolev chain rule gives $h_t\in W^{1,2}_{\mathrm{loc}}(B_r)$.
It therefore suffices to verify zero trace and square integrability of the weak gradient. By \eqref{u-c},
    \begin{align*}
        \mathcal E^{\delta,(c)}(h_t,h_t)
        :&= \frac12\int_{B_r}\nabla h_t(x)\cdot A(x)\nabla h_t(x)\,\d x \le c_{18}\int_{B_r}|\nabla h_t(x)|^2\,\d x \\
        &\le c_{19}\int_{B_r} \left( \frac{|\nabla\Psi_r(x)|^2}{u_t(x)^2} + \left(\frac{\Psi_r(x)}{u_t(x)^2}\right)^2|\nabla u_t(x)|^2 \right)\,\d x \\
        &\le c_{20}\int_{B_r} \frac{\Psi_r(x)^{2\theta}}{u_t(x)^2}\Psi_r(x)^{1-2\theta}\,\d x + c_{20}\int_{B_r}\left(\frac{\Psi_r(x)^{2\theta}}{u_t(x)^2}\right)^2\Psi_r(x)^{2-4\theta}|\nabla u_t(x)|^2\,\d x \\
        &\le c_{21} + c_{22}\int_{B_r}|\nabla u_t(x)|^2\,\d x < \infty.
        \end{align*}
        Here in the third inequality we used $|\nabla\Psi_r(\cdot)|^2\le c_{23}\Psi_r(\cdot)$ (thanks to $a_1>2$); the fourth inequality follows from \eqref{r1} and $\theta<1/2$; in the last inequality we used the fact that $u_t(\cdot)=q^{\delta,B_r}(t,\cdot,y_0)\in\mathcal F^{\delta,B_r}$.
In particular, $h_t\in W^{1,2}(B_r)\cap C(\overline{B_r})$ and $h_t|_{\partial B_r}=0$. Hence $h_t\in W^{1,2}_0(B_r)=\mathcal F^{\delta,B_r}$ by the trace theorem. The estimate in Lemma~\ref{Z-domain} already controls the full jump integral, including the contribution from $B_r\times B_r^c$. This proves \eqref{3.7(1)}.

It remains to prove \eqref{3.7(2)}.
By spectral calculus, $u_t=P^{\delta,B_r}_{t/2}u_{t/2}$ is in the generator domain and $s\mapsto u_s$ is differentiable in $L^2(B_r;\d x)$ at $t>0$.
Thus its two-sided difference quotient paired with $h_t$ converges to the generator pairing.
In particular,
    \begin{equation}\label{r5}\begin{split}
        -\mathcal E^{\delta,B_r}(u_t(\cdot),h_t(\cdot))
        &= \lim_{\tau\downarrow0} \frac{1}{\tau} \left\langle P_\tau^{\delta,B_r}u_t(\cdot)-u_t(\cdot),h_t(\cdot)\right\rangle_{L^2(B_r;\d x)} \\
        &= \lim_{\tau\to0} \frac{1}{\tau} \int_{B_r} \left(u_{t+\tau}(x)-u_t(x)\right) \frac{\Psi_r(x)}{u_t(x)}\,\d x \\
        &= \lim_{\tau\to0} \frac{1}{\tau} \int_{B_r} \Psi_r(x) \left(\frac{u_{t+\tau}(x)}{u_t(x)}-1\right)\,\d x.
    \end{split}\end{equation}
For $0<|\tau|<t/2$, \eqref{pre1}, \eqref{q'} and the mean value theorem give
\begin{align*}
 &\Psi_r(x)\left|\frac{\log u_{t+\tau}(x)-\log u_t(x)}{\tau}\right|
 +\frac{\Psi_r(x)}{u_t(x)}
 \left|\frac{u_{t+\tau}(x)-u_t(x)}{\tau}\right| \\
 & \le \frac{2\Psi_r(x)\sup_{t/2\le s\le3t/2}|\partial_s u_s(x)|} {\inf_{t/2\le s\le3t/2}u_s(x)}
 \le c_{24}\frac{\Psi_r(x)}{\phi(r-|x|)} .
\end{align*}
The last function is integrable on $B_r$, since it is of order $(r-|x|)^{a_1-2}$ near the boundary. The upper bound for $u_s$ and \eqref{pre1} also give
$\Psi_r(x)|\log u_s(x)|\le c_{25}\Psi_r(x)(1+|\log(r-|x|)|)$ on the same time interval.
By the dominated convergence theorem and \eqref{r5},
\[
 \overline{\mathcal H}'(t)
 =\int_{B_r}\frac{\Psi_r(x)}{u_t(x)}
   \left.\partial_s u_s(x)\right|_{s=t}\,\d x
 =-\mathcal E^{\delta,B_r}(u_t,h_t).
\] The proof is complete.
\end{proof}

We now turn to Poincar\'e inequalities for the jump part of the Dirichlet form.
The following weak Poincar\'e inequality was proved in \cite[Proposition 3.2]{BKKL}: there exists a constant $c_1>0$ such that for $x_0\in\R^d$, $r>0$ and every bounded measurable function $f$,
\begin{align*}
    \frac{c_1}{r^d\phi_{jc}(r)} \int_{B(x_0,r)}\int_{B(x_0,r)}
    \left(f(y)-f(x)\right)^2\,\d y\,\d x \le \int_{B(x_0,3r)}\int_{B(x_0,3r)}
    \left(f(y)-f(x)\right)^2J(x,y)\,\d y\,\d x.
\end{align*}
The inequality above is sufficient to yield the Nash-type inequality.
However, the enlargement of the ball on the right-hand side prevents us from directly deducing the weighted Poincar\'e inequality that we need.
For this reason, we prove the following stronger Poincar\'e inequality.

\begin{lemma}\label{prop:same-ball-poincare}
    There exists a constant $C_{11}>0$ such that for every bounded measurable function $f$, $x_0\in\R^d$ and $r>0$,
    \begin{equation}\label{eq:same-ball-poincare}
    \begin{split}&\frac{C_{11}}{r^d\phi_{jc}(r)}
        \int_{B(x_0,r)}\int_{B(x_0,r)}
        \left(f(y)-f(x)\right)^2\,\d y\,\d x \\
         &\le \int_{B(x_0,r)}\int_{B(x_0,r)}
        \left(f(y)-f(x)\right)^2J(x,y)\,\d y\,\d x.
    \end{split}\end{equation}
    Consequently, there exists a constant $C_{12}>0$ such that
    \begin{align}\label{eq:same-ball-poincare-mean}
        \int_{B(x_0,r)} \left(f(x)-f_{B(x_0,r)}\right)^2\,\d x
        \le C_{12}\phi_{jc}(r) \int_{B(x_0,r)}\int_{B(x_0,r)}
        \left(f(y)-f(x)\right)^2J(x,y)\,\d y\,\d x,
    \end{align}
    where $f_{B(x_0,r)}=\dfrac{1}{|B(x_0,r)|}\displaystyle\int_{B(x_0,r)}f(x)\,\d x$.
\end{lemma}

\begin{proof}
We will adapt the proof of \cite[Proposition 3.2]{BKKL}. In the definition of $h(s)$ we require both endpoints to lie in $B(x_0,r)$. Convexity then allows the intermediate point in \eqref{r13} to stay in the same ball.
Let $f$ be a bounded measurable function on $\R^d$, $x_0\in\R^d$ and $r>0$. Recall that $J$ satisfies \eqref{jump-kernel} and that $\phi_j$ is increasing. For $0<s<2r$, define
    \begin{align*}
        h(s):=s^{-d}\int_{\{|z|=s\}}\int_{\{x\in B(x_0,r),\,x+z\in B(x_0,r)\}}\left(f(x+z)-f(x)\right)^2\,\d x\,\sigma(\d z),
    \end{align*}
    where $\sigma$ denotes surface measure on the sphere. Letting $z=s\xi$, we have
    \begin{align*}
        h(s)=\int_{\{|\xi|=1\}}\int_{\{x\in B(x_0,r),\,x+s\xi\in B(x_0,r)\}}\frac{\left(f(x+s\xi)-f(x)\right)^2}{s}\,\d x\,\sigma(\d\xi).
    \end{align*}
Set $h(0)=h(2r)=0$.
    We first show that $h$ is subadditive; that is,
    $h(s_1+s_2)\le h(s_1)+h(s_2)$ for all $s_1,s_2>0$ with $s_1+s_2<2r$.
    Let $s_1,s_2>0$, and set $s:=s_1+s_2<2r$.
    Note that, if $x,x+s\xi\in B(x_0,r)$, then, due to the fact that $B(x_0,r)$ is convex,
    \begin{align} \label{r13}
        x+s_2\xi=\frac{s_1}{s}x+\frac{s_2}{s}(x+s\xi)\in B(x_0,r).
    \end{align}
    By the inequality
    \[ \frac{(a+b)^2}{s_1+s_2}\le\frac{a^2}{s_1}+\frac{b^2}{s_2},\quad a,b\in\R, \]
    we obtain
    \begin{align*}
        h(s)
        &\le\int_{\{|\xi|=1\}}\int_{\{x\in B(x_0,r),\,x+s\xi\in B(x_0,r)\}}\frac{\left(f(x+s\xi)-f(x+s_2\xi)\right)^2}{s_1}\,\d x\,\sigma(\d\xi)\\
        &\quad+\int_{\{|\xi|=1\}}\int_{\{x\in B(x_0,r),\,x+s\xi\in B(x_0,r)\}}\frac{\left(f(x+s_2\xi)-f(x)\right)^2}{s_2}\,\d x\,\sigma(\d\xi).
    \end{align*}
    For the first integral on the right-hand side, let $y=x+s_2\xi$. Then, thanks to \eqref{r13}, $y\in B(x_0,r)$ and $y+s_1\xi=x+s\xi\in B(x_0,r)$. Hence,
    \begin{align*}
        &\int_{\{|\xi|=1\}}\int_{\{x\in B(x_0,r),\,x+s\xi\in B(x_0,r)\}}\frac{\left(f(x+s\xi)-f(x+s_2\xi)\right)^2}{s_1}\,\d x\,\sigma(\d\xi)\\
        &\le\int_{\{|\xi|=1\}}\int_{\{y\in B(x_0,r),\,y+s_1\xi\in B(x_0,r)\}}\frac{\left(f(y+s_1\xi)-f(y)\right)^2}{s_1}\,\d y\,\sigma(\d\xi)=h(s_1).
    \end{align*}
On the other hand, by \eqref{r13}, \[\{x\in B(x_0,r),\,x+s\xi\in B(x_0,r)\}\subset\{x\in B(x_0,r),\,x+s_2\xi\in B(x_0,r)\}.\] Then, for the second integral, \begin{align*}
        &\int_{\{|\xi|=1\}}\int_{\{x\in B(x_0,r),\,x+s\xi\in B(x_0,r)\}}\frac{\left(f(x+s_2\xi)-f(x)\right)^2}{s_2}\,\d x\,\sigma(\d\xi)\\
        &\le\int_{\{|\xi|=1\}}\int_{\{x\in B(x_0,r),\,x+s_2\xi\in B(x_0,r)\}}\frac{\left(f(x+s_2\xi)-f(x)\right)^2}{s_2}\,\d x\,\sigma(\d\xi)=h(s_2).
    \end{align*}
    Therefore,
    \begin{align}\label{eq:h-subadditive}
        h(s_1+s_2)\le h(s_1)+h(s_2).
    \end{align}

    By the change of variables $z=y-x$,
    \begin{align*}
        &\int_{B(x_0,r)}\int_{B(x_0,r)}\left(f(y)-f(x)\right)^2\,\d y\,\d x \\
        &=\int_{B(x_0,r)}\int_{\{z:\,x+z\in B(x_0,r)\}}\left(f(x+z)-f(x)\right)^2\,\d z\,\d x \\
        &=\int_{\{|z|<2r\}} \int_{\{x\in B(x_0,r):\,x+z\in B(x_0,r)\}} \left(f(x+z)-f(x)\right)^2\,\d x\,\d z\\
        &=\int_0^{2r}\int_{\{|z|=s\}}\int_{\{x\in B(x_0,r),\,x+z\in B(x_0,r)\}}\left(f(x+z)-f(x)\right)^2\,\d x\,\sigma(\d z)\,\d s =\int_0^{2r}s^dh(s)\,\d s.
    \end{align*}
    Thus, there exists a constant $c_1>0$ so that
    \begin{equation}\label{eq:left-h-estimate}\begin{split}
        &\frac{1}{r^d\phi_{jc}(r)}\int_{B(x_0,r)}\int_{B(x_0,r)}\left(f(y)-f(x)\right)^2\,\d y\,\d x \le\frac{2^d}{\phi_{jc}(r)}\int_0^{2r}h(s)\,\d s
        \le\frac{c_1}{\phi_{jc}(2r)}\int_0^{2r}h(s)\,\d s.
    \end{split}\end{equation}

    Furthermore, define
    \[ g(s):=\frac1{\phi_j(s)}-\frac1{\phi_{jc}(2r)},\quad 0<s\le2r. \]
    Then, $g$ is continuous and non-increasing. Moreover,
    \begin{align*}
        \int_0^{2r}sg(s)\,\d s
        &=\int_0^{2r}\frac{s}{\phi_j(s)}\,\d s-\frac1{\phi_{jc}(2r)}\int_0^{2r}s\,\d s=\int_0^{2r}\frac{s}{\phi_j(s)}\,\d s-\frac{(2r)^2}{2\phi_{jc}(2r)}=0.
    \end{align*} We may assume that the right-hand side of \eqref{eq:same-ball-poincare} is finite.
    The polar-coordinate calculation in \eqref{r14} below then gives $\int_0^{2r}h(s)/\phi_j(s)\,\d s<\infty$, which also implies $h,hg\in L^1((0,2r);\d s)$.
    Thus, by \cite[Lemma 3.1]{BKKL} and \eqref{eq:h-subadditive},
    \begin{align}\label{eq:h-lemma-application}
        \frac1{\phi_{jc}(2r)}\int_0^{2r}h(s)\,\d s\le\int_0^{2r}\frac{h(s)}{\phi_j(s)}\,\d s.
    \end{align}
    Using again the change of variables $z=y-x$ and the polar-coordinate formula, we have
    \begin{equation} \label{r14}\begin{split}
        \int_0^{2r}\frac{h(s)}{\phi_j(s)}\,\d s
        &=\int_0^{2r}\frac1{s^d\phi_j(s)}\int_{\{|z|=s\}}\int_{\{x\in B(x_0,r),\,x+z\in B(x_0,r)\}}\left(f(x+z)-f(x)\right)^2\,\d x\,\sigma(\d z)\,\d s \\
        &=\int_{B(x_0,r)}\int_{B(x_0,r)}\frac{\left(f(x)-f(y)\right)^2}{|x-y|^d\phi_j(|x-y|)}\,\d y\,\d x \\
        &\le c_2\int_{B(x_0,r)}\int_{B(x_0,r)}\left(f(y)-f(x)\right)^2J(x,y)\,\d y\,\d x.
    \end{split}\end{equation}
Putting \eqref{eq:left-h-estimate}, \eqref{eq:h-lemma-application} and \eqref{r14} together, we arrive at \eqref{eq:same-ball-poincare}.

Finally, since
    \[ \int_{B(x_0,r)}\int_{B(x_0,r)}\left(f(y)-f(x)\right)^2\,\d y\,\d x =2|B(x_0,r)|\int_{B(x_0,r)}\left(f(x)-f_{B(x_0,r)}\right)^2\,\d x \]
    and $|B(x_0,r)|=|B(0,1)|r^d$, \eqref{eq:same-ball-poincare-mean} follows.
\end{proof}

In the following proposition we establish a weighted Poincar\'e inequality which contains both diffusion and jump parts, with the scale $\phi(r)=r^2\wedge\phi_{jc}(r)$.
This inequality is one of the main contributions of this paper and plays a key role in the proof of the heat kernel lower bounds.
\begin{proposition}\label{prop:mixed-weighted-poincare}
    Let $\Psi_r$ be defined in \eqref{e:PHI--}. There exists a constant $C_{13}>0$ such that for every $x_0\in\R^d$, $r>0$ and $f\in C_b^\infty(\R^d)$,
    \begin{equation}\label{eq:mixed-weighted-poincare-original} \begin{split}
        &\int_{B(x_0,r)}\left(f(x)-f_{\Psi_r}\right)^2\Psi_r(x)\,\d x \\
        &\le C_{13}\phi(r)\int_{B(x_0,r)}|\nabla f(x)|^2\Psi_r(x)\,\d x\\
        &\quad+C_{13}\phi(r)\int_{B(x_0,r)}\int_{B(x_0,r)}\left(f(x)-f(y)\right)^2\left(\Psi_r(x)\wedge\Psi_r(y)\right)J(x,y)\,\d y\,\d x,
    \end{split}\end{equation}
    where $f_{\Psi_r}:=\displaystyle\int_{B(x_0,r)}f(x)\Psi_r(x)\,\d x$.
\end{proposition}

\begin{proof}
    Let $x_0\in\R^d$, $r>0$ and $f\in C_b^\infty(\R^d)$.
    Since the assumptions \eqref{u-c} and \eqref{jump-kernel} are invariant under translations, we may and do assume that $x_0=0$.
    Set \[\Psi(x):=\Psi_1(x)=C_{10}\left[(1-|x|)\vee0\right]^{a_1},\quad x\in\R^d,\] where $a_1=12/(2-\alpha_2)$.
    Then $\Psi_r(rx)=r^{-d}\Psi(x)$ and $\int_B\Psi(x)\,\d x=1$.
    Consider $B_s$ for $s\in(1/2,1]$. Set $\tilde{f}_r(x):=f(rx)$, and notice that
    \[ (\tilde{f}_r)_{B_s}
    =\frac{1}{|B_s|}\int_{B_s}f(rx)\,\d x
    =\frac{1}{|B_{rs}|}\int_{B_{rs}}f(z_1)\,\d z_1
    =f_{B_{rs}}. \]
    Applying Lemma \ref{prop:same-ball-poincare} to $f$ on $B_{rs}$, we obtain
    \begin{align*}
        \int_{B_s}\left(\tilde{f}_r(x)-(\tilde{f}_r)_{B_s}\right)^2\,\d x
        &=r^{-d}\int_{B_{rs}}\left(f(z_1)-f_{B_{rs}}\right)^2\,\d z_1\\
        &\le c_1r^{-d}\phi_{jc}(rs)\int_{B_{rs}}\int_{B_{rs}}\left(f(z_1)-f(z_2)\right)^2J(z_1,z_2)\,\d z_2\,\d z_1\\
        &=c_1r^d\phi_{jc}(rs)\int_{B_s}\int_{B_s}\left(\tilde{f}_r(x)-\tilde{f}_r(y)\right)^2J(rx,ry)\,\d y\,\d x\\
        &\le c_1r^d\phi_{jc}(r)\int_{B_s}\int_{B_s}\left(\tilde{f}_r(x)-\tilde{f}_r(y)\right)^2J(rx,ry)\,\d y\,\d x,
    \end{align*}
    where in the second equality we used $z_1=rx$ and $z_2=ry$, and the last inequality follows from the fact that $\phi_{jc}$ is non-decreasing and $s\le1$.
The same estimate holds with any $u\in L^2(\R^d;\d x)$ in place of $\tilde f_r$. Indeed, apply the preceding change of variables to $f(z)=u_n(z/r)$, where $u_n=(-n)\vee(u\wedge n)$. For every $s\in(1/2,1]$,
\[
\lim_{n\to\infty}\|u_n-(u_n)_{B_s}-(u-u_{B_s})\|_{L^2(B_s;\d x)}
\le \lim_{n\to\infty}\|u_n-u\|_{L^2(B_s;\d x)}=0
\]
and
\[ |u_n(x)-u_n(y)|^2\le|u(x)-u(y)|^2 . \]
Passing to the limit on the left and bounding the right by the integral for $u$ gives \cite[(8)]{DK} with $p=2$ and the same constant $c_1r^d\phi_{jc}(r)$.

    Note that the inequality above holds uniformly for every $s\in(1/2,1]$, and that $\Psi$ is radial and non-increasing with $\int_B\Psi(x)\,\d x=1$. Applying \cite[Proposition 4]{DK} to $\tilde{f}_r\mathbf 1_B\in L^2(\R^d;\d x)$ with $k(x,y)=J(rx,ry)$ gives
    \begin{align*}
        \int_B\left(\tilde{f}_r(x)-(\tilde{f}_r)_\Psi\right)^2\Psi(x)\,\d x
        \le c_2r^d\phi_{jc}(r)\int_B\int_B\left(\tilde{f}_r(x)-\tilde{f}_r(y)\right)^2\left(\Psi(x)\wedge\Psi(y)\right)J(rx,ry)\,\d y\,\d x.
    \end{align*}

    By the definition of $\Psi_r$, we have
    \[ (\tilde{f}_r)_\Psi
    =\int_Bf(rx)\Psi(x)\,\d x
    =\int_{B_r}f(z_1)\Psi_r(z_1)\,\d z_1
    =f_{\Psi_r}. \]
    Changing variables $z_1=rx$ and $z_2=ry$ once again, and using $\Psi(x)=r^d\Psi_r(z_1)$ and $\Psi(y)=r^d\Psi_r(z_2)$, we obtain
    \begin{align*}
        \int_{B_r}\left(f(z_1)-f_{\Psi_r}\right)^2\Psi_r(z_1)\,\d z_1
        &=\int_B\left(\tilde{f}_r(x)-(\tilde{f}_r)_\Psi\right)^2\Psi(x)\,\d x\\
        &\le c_2r^d\phi_{jc}(r)\int_B\int_B\left(\tilde{f}_r(x)-\tilde{f}_r(y)\right)^2\left(\Psi(x)\wedge\Psi(y)\right)J(rx,ry)\,\d y\,\d x\\
        &=c_2\phi_{jc}(r)\int_{B_r}\!\int_{B_r}\left(f(z_1)-f(z_2)\right)^2\left(\Psi_r(z_1)\wedge\Psi_r(z_2)\right)J(z_1,z_2)\,\d z_2\,\d z_1.
    \end{align*}
    Equivalently, for all $r>0$,
    \begin{equation}\label{eq:weighted-jump-poincare} \begin{split}
        &\frac{\phi(r)}{\phi_{jc}(r)}\int_{B_r}\left(f(x)-f_{\Psi_r}\right)^2\Psi_r(x)\,\d x \\
        &\le c_2\phi(r)\int_{B_r}\int_{B_r}\left(f(x)-f(y)\right)^2 \left(\Psi_r(x)\wedge\Psi_r(y)\right)J(x,y)\,\d y\,\d x.
    \end{split}\end{equation}

    On the other hand, the following weighted Poincar\'e inequality holds for the local part of $(\mathcal E,\mathcal F)$ (by the scaling property and \cite[Corollary 3, (7)]{DK}): there is a constant $c_3>0$ so that for all $r>0$ and $f\in C_b^\infty(\R^d)$,
    \[ \int_{B_r}\left(f(x)-f_{\Psi_r}\right)^2\Psi_r(x)\,\d x
    \le c_3r^2 \int_{B_r}|\nabla f(x)|^2\Psi_r(x)\,\d x. \]
    That is, for all $r>0$,
    \begin{align}\label{eq:weighted-local-poincare}
        \frac{\phi(r)}{r^2}\int_{B_r}\left(f(x)-f_{\Psi_r}\right)^2\Psi_r(x)\,\d x
        \le c_3{\phi(r)}\int_{B_r}|\nabla f(x)|^2\Psi_r(x)\,\d x.
    \end{align}
    Since $\phi(r)=r^2\wedge\phi_{jc}(r)$, we have
    \[ \frac{\phi(r)}{r^2}+\frac{\phi(r)}{\phi_{jc}(r)}\ge1,\quad r>0. \]
    This along with \eqref{eq:weighted-jump-poincare} and \eqref{eq:weighted-local-poincare} yields that
    \begin{align*}
        \int_{B_r}\left(f(x)-f_{\Psi_r}\right)^2\Psi_r(x)\,\d x
        &\le c_4\phi(r)\int_{B_r}|\nabla f(x)|^2\Psi_r(x)\,\d x\\
        &\quad+c_4\phi(r)\int_{B_r}\int_{B_r}\left(f(x)-f(y)\right)^2\left(\Psi_r(x)\wedge\Psi_r(y)\right)J(x,y)\,\d y\,\d x.
    \end{align*}
    Here $c_4>0$ is independent of $x_0$, $r$ and $f$.
\end{proof}

\subsection{Near-Diagonal Lower Bounds}\label{subsec:NDL}
We now apply the weighted Poincar\'e inequality above to the scaled approximating processes and obtain a near-diagonal lower bound with constants independent of $\delta$.
\begin{proposition}\label{prop:near-diagonal-lower}
    There exist constants $C_{14}>0$ and $C_{15}\in(0,1/2)$ such that for every
    $x_0\in\R^d$, $r>0$, $0<\delta<\frac{1}{16}\wedge C_{15}r$ and $s\in[\phi(r)/2,\phi(r)]$,
    \begin{align}\label{eq:killed-near-diagonal-delta}
        q^{\delta,B(x_0,r)}(s,x,y)
        \ge C_{14}r^{-d},
        \quad x,y\in B\left(x_0,r/2\right).
    \end{align}
    Consequently, for every $t>0$ and
    $0<\delta<\frac1{16}\wedge C_{15}\phi^{-1}(t)$,
    \begin{align}\label{eq:near-diagonal-delta}
        q^\delta(t,x,y)
        \ge C_{14}\left(\phi^{-1}(t)\right)^{-d},
        \quad |x-y|\le C_{15}\phi^{-1}(t).
    \end{align}
\end{proposition}

\begin{proof}
    We adapt the entropy argument in the proof of \cite[Theorem 3.5]{CK1} to the time scale $\phi(r)$.
    Let $x_0\in\R^d$. Fix $r>0$ and $0<\delta<\frac1{16}\wedge C_{15}r$, where
    $C_{15}:=\tfrac12\left(\tfrac1{16}\wedge\tfrac{C_2}{8}\right)$. Here $C_1,C_2,C_3$ are the constants in Proposition \ref{lem:uniform-rough-off-diagonal}; see \eqref{eq:q-delta-rough-upper} below.
    By translation invariance of the assumptions, we may and do assume that $x_0=0$. Set
    \begin{align}\label{eq:RE} Z_t^{\delta,(r)}:=r^{-1}Z_{\phi(r)t}^{\delta},\quad t\ge0. \end{align}
    A change of variables shows that the Dirichlet form associated with $Z^{\delta,(r)}:=(Z^{\delta,(r)}_t)_{t\ge0}$ is given by
    \begin{align*}
        \mathcal E^{\delta,(r)}(f,g)
        &=\mathcal E^{\delta,(r),(c)}(f,g) + \mathcal E^{\delta,(r),(j)}(f,g)\\
        &:=\!\frac{\phi(r)}{2r^2}\int_{\R^d}\!\nabla f(x)\cdot a^{(r)}(x)\nabla g(x)\,\d x +\frac12\int_{\R^d}\int_{\R^d} (f(x)\!-\!f(y))(g(x)\!-\!g(y))J_\delta^{(r)}(x,y)\,\d y\,\d x,
    \end{align*} where \[ a^{(r)}(x):=A(rx),\quad J_\delta^{(r)}(x,y):=r^d\phi(r)J_\delta(rx,ry). \]
    We denote by $\mathbb P_x^{\delta,(r)}$ the law of $Z^{\delta,(r)}$ starting from $x$. Furthermore, the transition density of the subprocess of $Z^{\delta,(r)}$ killed on leaving $B$ is given by
    \begin{align}\label{eq:scaled-killed-kernel}
        q_r^{\delta,B}(t,x,y):=r^dq^{\delta,B_r}\left(\phi(r)t,rx,ry\right),
        \quad t>0,~ x,y\in B.
    \end{align}
    Let $\mathcal E^{\delta,(r),B}$ denote the corresponding killed Dirichlet form on $B$, and $\mathcal E^{\delta,(r),B,(c)}$ and $\mathcal E^{\delta,(r),B,(j)}$ denote its strongly local part and the non-local energy of the zero extensions, respectively.
    The latter includes the killing term from jumps out of $B$.

Let $f\in C_b^\infty(\R^d)$, and write $f_\Psi=\int_Bf(x)\Psi(x)\,\d x$.
    Set $f_r(\cdot)=f(\cdot/r)$, and notice that $(f_r)_{\Psi_r}=f_\Psi$. Applying Proposition \ref{prop:mixed-weighted-poincare} to $f_r(\cdot)$ on $B_r$, and using $J\le J_\delta$, we obtain
    \begin{align}\label{eq:mixed-weighted-poincare}
        \int_B\left(f(x)-f_\Psi\right)^2\Psi(x)\,\d x
        &=\int_{B_r}\left(f_r(z_1)-(f_r)_{\Psi_r}\right)^2\Psi_r(z_1)\,\d z_1\notag\\
        &\le c_1\phi(r)\int_{B_r}|\nabla f_r(z_1)|^2\Psi_r(z_1)\,\d z_1\notag\\
        &\quad+c_1\phi(r)\int_{B_r}\int_{B_r}\left(f_r(z_1)-f_r(z_2)\right)^2\left(\Psi_r(z_1)\wedge\Psi_r(z_2)\right)J_\delta(z_1,z_2)\,\d z_2\,\d z_1\notag\\
        &=c_1\frac{\phi(r)}{r^2}\int_B|\nabla f(x)|^2\Psi(x)\,\d x\notag\\
        &\quad+c_1\int_B\int_B(f(x)-f(y))^2\left(\Psi(x)\wedge\Psi(y)\right)J_\delta^{(r)}(x,y)\,\d y\,\d x,
    \end{align}
    where in the last equality we used $z_1=rx$, $z_2=ry$, $\Psi_r(rx)=r^{-d}\Psi(x)$ and $J_\delta^{(r)}(x,y)=r^d\phi(r)J_\delta(rx,ry)$. Here $c_1>0$ is independent of $r$ and $\delta$.

    Fix $z_0\in B_{1/2}$. For $x\in B$ and $t>0$, define
    \begin{gather*}
        u(t,x):=q_r^{\delta,B}(t,x,z_0),\quad v(t,x):=\frac{u(t,x)}{\Psi(x)^{1/2}},\quad \mathcal H(t):=\int_B\Psi(x)\log u(t,x)\,\d x,\\
        \mathcal G(t):=\int_B\Psi(x)\log v(t,x)\,\d x
        =\mathcal H(t)-\frac12\int_B\Psi(x)\log\Psi(x)\,\d x.
    \end{gather*}
    Since $r>16\delta$, Lemma \ref{prop:entropy-identity} and \eqref{eq:scaled-killed-kernel} give
    \begin{align}\label{eq:G-derivative-scaled}
        \mathcal G'(t) =-\mathcal E^{\delta,(r),B} \left(u(t,\cdot),\frac{\Psi}{u(t,\cdot)}\right) =:-(J_1+J_2),\quad t>0,
    \end{align}
    where
    \[ J_1:= \mathcal E^{\delta,(r),B,(c)} \left(u(t,\cdot),\frac{\Psi}{u(t,\cdot)}\right), \quad
    J_2:= \mathcal E^{\delta,(r),B,(j)} \left(u(t,\cdot),\frac{\Psi}{u(t,\cdot)}\right). \]
    Indeed, let
    \[ \overline{\mathcal H}(t)=\int_{B_r}\Psi_r(x) \log q^{\delta,B_r}(t,x,rz_0)\,\d x,\quad t>0. \]
    Since $r>16\delta$, Lemma \ref{prop:entropy-identity} with $y_0=rz_0$ gives
    \begin{align}\label{eq:unscaled-entropy-identity}
        \overline{\mathcal H}'(t) =-\mathcal E^{\delta,B_r}\left( q^{\delta,B_r}(t,\cdot,rz_0), \frac{\Psi_r(\cdot)} {q^{\delta,B_r}(t,\cdot,rz_0)} \right).
    \end{align}
    By \eqref{eq:scaled-killed-kernel},
    \[ u(t,x)=r^dq^{\delta,B_r}\left(\phi(r)t,rx,rz_0\right), \quad \Psi(x)=r^d\Psi_r(rx), \]
    and the change of variables $z=rx$, we have
    \begin{align*}
        \mathcal H(t)
        &=\int_B\Psi(x)\log u(t,x)\,\d x\\
        &=\int_{B_r}\Psi_r(z) \log\left(r^dq^{\delta,B_r} \left(\phi(r)t,z,rz_0\right)\right)\,\d z=d\log r+\overline{\mathcal H}\left(\phi(r)t\right),
    \end{align*}
    where we used $\int_{B_r}\Psi_r(z)\,\d z=1$. Hence,
    \begin{align}\label{eq:G'-and-tilde-H'}
        \mathcal G'(t) = \mathcal H'(t) = \phi(r)\overline{\mathcal H}'(\phi(r)t).
    \end{align}
    On the other hand, a direct change of variables gives
    \begin{align*}
        \mathcal E^{\delta,(r),B} \left(u(t,\cdot),\frac{\Psi(\cdot)}{u(t,\cdot)}\right) =\phi(r)\mathcal E^{\delta,B_r} \left(q^{\delta,B_r}\left(\phi(r)t,\cdot,rz_0\right), \frac{\Psi_r(\cdot)}{q^{\delta,B_r} \left(\phi(r)t,\cdot,rz_0\right)}\right).
    \end{align*}
With the aid of this, \eqref{eq:unscaled-entropy-identity} and \eqref{eq:G'-and-tilde-H'}, it holds that
    \begin{align*}
        \mathcal G'(t) =-\mathcal E^{\delta,(r),B} \left(u(t,\cdot),\frac{\Psi(\cdot)}{u(t,\cdot)}\right),
    \end{align*}
    which proves \eqref{eq:G-derivative-scaled}.

For fixed $t,r,\delta,z_0$, \eqref{pre1}, \eqref{eq:scaled-killed-kernel} and $\phi(rh)\ge h^2\phi(r)$ for $0<h\le1$ give $u(t,x)\ge b(1-|x|)^2$ for some $b>0$.
Thus, by the local Sobolev chain rule, we have
\[
 \int_B\Psi|\nabla\log u|^2\,\d x
 \le \frac{C_{10}}{b^2}\int_B(1-|x|)^{a_1-4}|\nabla u|^2\,\d x<\infty.
\]
Also $\int_B|\nabla\Psi|^2/\Psi\,\d x<\infty$, so the mixed gradient term below is absolutely integrable.
For $J_1$ we use the calculation in \cite[proof of Theorem 3.5, (3.14) and the following estimate]{CK1}. In our normalization the prefactor is $\phi(r)/(2r^2)$. Applying
\[
 2\nabla\log u\cdot a^{(r)}\nabla\Psi
 \le\Psi\,\nabla\log u\cdot a^{(r)}\nabla\log u
 +\Psi^{-1}\nabla\Psi\cdot a^{(r)}\nabla\Psi
\]
and \eqref{u-c} gives
    \begin{align*}
        J_1 &\le\frac{\phi(r)}{4r^2} \int_B\frac{\nabla\Psi(x)\cdot a^{(r)}(x)\nabla\Psi(x)}{\Psi(x)}\,\d x-\frac{\phi(r)}{4r^2} \int_B\Psi(x)\nabla\log u(t,x)\cdot a^{(r)}(x)
        \nabla\log u(t,x)\,\d x\\
        &\le c_2\frac{\phi(r)}{r^2} \int_B\frac{|\nabla\Psi(x)|^2}{\Psi(x)}\,\d x
        -c_3\frac{\phi(r)}{r^2} \int_B\Psi(x)|\nabla\log u(t,x)|^2\,\d x.
    \end{align*}
    Note that, for almost every $x\in B$, since $a_1>2$ and $0<1-|x|\le1$,
    \begin{align}\label{eq:Psi-gradient-bound}
        \frac{|\nabla\Psi(x)|^2}{\Psi(x)} = C_{10} a_1^2(1-|x|)^{a_1-2} \le C_{10} a_1^2 \le c_4.
    \end{align}
With the aid of this and $\phi(r)\le r^2$, we have
    \begin{align}\label{eq:J1-log-u-2}
        J_1\le c_5-c_3\frac{\phi(r)}{r^2}\int_B|\nabla\log u(t,x)|^2\Psi(x)\,\d x.
    \end{align}
    According to the definition of $v(t,x)$,
    \[\nabla\log u(t,x)=\nabla\log v(t,x)+\frac12\frac{\nabla\Psi(x)}{\Psi(x)}.\]
    Using $|a+b|^2\ge\frac12|a|^2-|b|^2$, we have
    \begin{align*}
        |\nabla\log u(t,x)|^2\Psi(x)
        &\ge\frac12|\nabla\log v(t,x)|^2\Psi(x)
        -\frac14\frac{|\nabla\Psi(x)|^2}{\Psi(x)}.
    \end{align*}
    Combining this with \eqref{eq:J1-log-u-2}, and using again
    \eqref{eq:Psi-gradient-bound} and $\phi(r)/r^2\le1$, we conclude that
    \begin{align}\label{eq:J1-coercivity}
        J_1
        \le c_6-c_7\frac{\phi(r)}{r^2}
        \int_B|\nabla\log v(t,x)|^2\Psi(x)\,\d x.
    \end{align}

    We next estimate the jump part. Since $J_\delta^{(r)}$ is symmetric,
    \begin{equation} \label{eq:J2-decomposition}\begin{split}
            J_2&= \mathcal E^{\delta,(r),B,(j)} \left(u(t,\cdot),\frac{\Psi(\cdot)}{u(t,\cdot)}\right) \\
            &= \frac{1}{2}\int_B\int_B\left(u(t,x)-u(t,y)\right) \left(\frac{\Psi(x)}{u(t,x)}-\frac{\Psi(y)}{u(t,y)}\right) J_\delta^{(r)}(x,y)\,\d y\,\d x\\
            &\quad+\int_B\Psi(x)\int_{B^c} J_\delta^{(r)}(x,y)\,\d y\,\d x.
    \end{split}\end{equation}
 By the inequality following \cite[(4.15)]{BBCK}, as used in \cite[proof of Theorem 3.5, p.~575]{CK1}, with $v(t,x)=u(t,x)/\Psi(x)^{1/2}$, we obtain
    \begin{align*}
        &\left(u(t,x)-u(t,y)\right) \left(\frac{\Psi(x)}{u(t,x)} -\frac{\Psi(y)}{u(t,y)}\right)\\
        &\le\left(\Psi(x)^{1/2}-\Psi(y)^{1/2}\right)^2- \left(\Psi(x)\wedge\Psi(y)\right)\left(\log v(t,x)-\log v(t,y)\right)^2.
    \end{align*}

    Substituting this into \eqref{eq:J2-decomposition} gives
    \begin{equation}\label{eq:J2-preliminary}\begin{split}
            J_2 &\le \mathcal E^{\delta,(r),B,(j)}
            \left(\Psi^{1/2}(\cdot),\Psi^{1/2}(\cdot)\right) \\
            &\quad- \frac12 \int_B\int_B \left(\Psi(x)\wedge\Psi(y)\right)\left(\log v(t,x)-\log v(t,y)\right)^2 J_\delta^{(r)}(x,y)\,\d y\,\d x.
    \end{split}\end{equation}
    We now prove that there exists some $c_8>0$ which is independent of $r$ and $\delta$ so that
    \begin{align}\label{eq:Psi-energy-bound}
        \mathcal E^{\delta,(r),B,(j)} \left(\Psi^{1/2}(\cdot),\Psi^{1/2}(\cdot)\right)\le c_8.
    \end{align}
    Indeed, since $\Psi(x)=C_{10}(1-|x|)^{a_1}$ on $B$ and $a_1\ge2$, the function $\Psi^{1/2}$ is Lipschitz on $B$; that is,
    \[ (\Psi(x)^{1/2}-\Psi(y)^{1/2} )^2
    \le c_9|x-y|^2,\quad x,y\in B.\]
    According to the definition of $J_\delta$ and $J_\delta^{(r)}(x,y)=r^d\phi(r)J_\delta(rx,ry)$,
    \begin{align}\label{eq:scaled-J-delta-upper}
        J_\delta^{(r)}(x,y)\le c_{10}\phi(r) \left(\frac{\mathbf 1_{\{r|x-y|\ge\delta\}}}{|x-y|^d\phi_j(r|x-y|)}+\frac{r^{-\alpha_2}\mathbf 1_{\{r|x-y|<\delta\}}}{|x-y|^{d+\alpha_2}}\right).
    \end{align}
    Consequently,
    \begin{align} \label{eq:Psi-energy-I1-I4}
        \mathcal E^{\delta,(r),B,(j)} \left(\Psi^{1/2}(\cdot),\Psi^{1/2}(\cdot)\right)
        &=\frac12\int_B\int_B \left(\Psi(x)^{1/2}-\Psi(y)^{1/2}\right)^2 J_\delta^{(r)}(x,y)\,\d y\,\d x\notag\\
        &\quad+\int_B\Psi(x)\int_{B^c} J_\delta^{(r)}(x,y)\,\d y\,\d x\notag\\
        &\le c_{11}(I_1+I_2+I_3+I_4),
    \end{align}
    where
    \begin{align*}
        I_1&:=\phi(r)\int_B
        \int_{\{y\in B:\,r|x-y|\ge\delta\}}
        \frac{|x-y|^2}{|x-y|^d\phi_j(r|x-y|)}\,\d y\,\d x,\\
        I_2&:=\phi(r)r^{-\alpha_2}\int_B \int_{\{y\in B:\,r|x-y|<\delta\}}|x-y|^{2-d-\alpha_2}\,\d y\,\d x,\\
        I_3&:=\phi(r)\int_B\Psi(x)\int_{\{y\in B^c:\,r|x-y|\ge\delta\}} \frac{1}{|x-y|^d\phi_j(r|x-y|)}\,\d y\,\d x,\\
        I_4&:=\phi(r)r^{-\alpha_2}\int_B\Psi(x)\int_{\{y\in B^c:\,r|x-y|<\delta\}}\frac{1}{|x-y|^{d+\alpha_2}}\,\d y\,\d x.
    \end{align*}

    First, we estimate $I_1$. Letting $h=y-x$ and noting that $|h|\le2$ when $x,y\in B$, we have
    \begin{align*}
        I_1 &=\phi(r)\int_B \int_{\{y\in B:\,r|x-y|\ge\delta\}} \frac{|x-y|^2}{|x-y|^d\phi_j(r|x-y|)}\,\d y\,\d x\\
        &\le\phi(r)\int_B \int_{\{h:\,\delta/r\le|h|\le2\}} \frac{|h|^2}{|h|^d\phi_j(r|h|)}\,\d h\,\d x\\
        &\le c_{12}\phi(r)\int_B\int_{\delta/r}^2 \frac{\rho}{\phi_j(r\rho)}\,\d\rho\,\d x\le c_{13}\phi(r)\int_0^2 \frac{\rho}{\phi_j(r\rho)}\,\d\rho\\
        &=\frac{c_{13}\phi(r)}{r^2}\int_0^{2r}\frac{s}{\phi_j(s)}\,\d s
        =\frac{2c_{13}\phi(r)}{\phi_{jc}(2r)} \le 2c_{13}.
    \end{align*}

    To estimate $I_2$, letting again $h=y-x$ and recalling that $\alpha_2<2$, we have
    \begin{align*}
        I_2 &=\phi(r)r^{-\alpha_2}\int_B \int_{\{y\in B:\,r|x-y|<\delta\}}|x-y|^{2-d-\alpha_2}\,\d y\,\d x\\
        &\le\frac{\phi(r)}{r^{\alpha_2}} \int_B\int_{\{h:\,|h|\le2,\, |h|<\delta/r\}} |h|^{2-d-\alpha_2}\,\d h\,\d x\\
        &\le\frac{\phi(r)}{r^{\alpha_2}} \int_B\int_{\{|h|<\delta/r\}} |h|^{2-d-\alpha_2}\,\d h\,\d x\le c_{14}\frac{\phi(r)}{r^{\alpha_2}} \int_0^{\delta/r} \rho^{2-d-\alpha_2}\rho^{d-1}\,\d\rho\\
        &=c_{14}\frac{\phi(r)}{r^{\alpha_2}} \int_0^{\delta/r}\rho^{1-\alpha_2}\,\d\rho=\frac{c_{14}}{2-\alpha_2} \frac{\phi(r)}{r^{\alpha_2}} \left(\frac{\delta}{r}\right)^{2-\alpha_2}=\frac{c_{14}}{2-\alpha_2} \frac{\phi(r)}{r^2}\delta^{2-\alpha_2} \le c_{15},
    \end{align*}
    where we used $\phi(r)\le r^2$, $\delta<1$ and $\alpha_2<2$ in the last inequality.

    To calculate $I_3$, we first recall that \eqref{r12} gives, for every $a>0$,
    \begin{align}\label{eq:phi-j-tail-integral}
        \int_a^\infty\frac{1}{s\phi_j(s)}\,\d s \le\frac{c_{16}}{\phi_j(a)}.
    \end{align}
    For $I_3$, since $x\in B$ and $y\in B^c$ imply $|x-y|\ge1-|x|$, by taking $h=y-x$, we have
    \begin{align*}
        I_3 &=\phi(r)\int_B\Psi(x) \int_{\{y\in B^c:\,r|x-y|\ge\delta\}} \frac{1}{|x-y|^d\phi_j(r|x-y|)}\,\d y\,\d x\\
        &\le\phi(r)\int_B\Psi(x) \int_{\{h:\,|h|\ge 1-|x|,\, r|h|\ge\delta\}} \frac{1}{|h|^d\phi_j(r|h|)}\,\d h\,\d x\\
        &\le c_{17}\phi(r)\int_B\Psi(x) \int_{1-|x|}^\infty \frac{1}{\rho\phi_j(r\rho)}\,\d\rho\,\d x=c_{17}\phi(r)\int_B\Psi(x) \int_{r(1-|x|)}^\infty \frac{1}{s\phi_j(s)}\,\d s\,\d x\\
        &\le c_{18}\phi(r)\int_B \frac{(1-|x|)^{a_1}} {\phi_j(r(1-|x|))}\,\d x\le c_{19}\phi(r)\int_0^1 \frac{(1-u)^{a_1}u^{d-1}} {\phi_j(r(1-u))}\,\d u\le c_{19}\phi(r)\int_0^1 \frac{v^{a_1}}{\phi_j(rv)}\,\d v\\
        &=\frac{c_{19}\phi(r)}{r^{a_1+1}} \int_0^r\frac{w^{a_1}}{\phi_j(w)}\,\d w\le\frac{c_{19}\phi(r)}{r^{a_1+1}} r^{a_1-1}\int_0^r\frac{w}{\phi_j(w)}\,\d w\\
        &=\frac{c_{19}\phi(r)}{r^2} \int_0^r\frac{w}{\phi_j(w)}\,\d w =\frac{c_{19}\phi(r)}{2\phi_{jc}(r)} \le c_{20}.
    \end{align*}
    Here, in the third inequality we used the definition of $\Psi(x)=C_{10}(1-|x|)^{a_1}$ and \eqref{eq:phi-j-tail-integral}; the fifth inequality follows from $u^{d-1}\le1$ and a change of variables $v=1-u$;
    in the sixth inequality we used $a_1\ge1$, so $w^{a_1}\le r^{a_1-1}w$ for $0<w\le r$; and the last inequality follows from $\phi(r)\le\phi_{jc}(r)$.

    For $I_4$, since $x\in B$, $y\in B^c$ and
    $r|x-y|<\delta$, we have $ 1-|x|\le|x-y|<\delta/r $, and so the integration region below is empty unless $1-|x|<\delta/r$. Hence,
    \begin{align*}
        I_4&=\phi(r)r^{-\alpha_2}\int_B\Psi(x)\int_{\{y\in B^c:\,r|x-y|<\delta\}}\frac{1}{|x-y|^{d+\alpha_2}}\,\d y\,\d x\\
        &\le\frac{\phi(r)}{r^{\alpha_2}}\int_B\Psi(x)\int_{\{h:\,|h|\ge 1-|x|,\, |h|<\delta/r\}} |h|^{-d-\alpha_2}\,\d h\,\d x\\
        &\le c_{21}\frac{\phi(r)}{r^{\alpha_2}} \int_B \Psi(x) \mathbf 1_{\{1-|x|<\delta/r\}}\int_{1-|x|}^{\delta/r} \rho^{-1-\alpha_2}\,\d\rho\,\d x\\
        &\le c_{22}\frac{\phi(r)}{r^{\alpha_2}} \int_B(1-|x|)^{a_1} \mathbf 1_{\{1-|x|<\delta/r\}}\int_{1-|x|}^{\infty} \rho^{-1-\alpha_2}\,\d\rho\,\d x\\
        &\le c_{23}\frac{\phi(r)}{r^{\alpha_2}} \int_B(1-|x|)^{a_1-\alpha_2} \mathbf 1_{\{1-|x|<\delta/r\}}\,\d x\le c_{24}\frac{\phi(r)}{r^{\alpha_2}} \int_0^1(1-u)^{a_1-\alpha_2}u^{d-1} \mathbf 1_{\{1-u<\delta/r\}}\,\d u\\
        &\le c_{24}\frac{\phi(r)}{r^{\alpha_2}} \int_0^{1\wedge(\delta/r)}
        v^{a_1-\alpha_2}\,\d v=\frac{c_{24}}{a_1-\alpha_2+1} \frac{\phi(r)}{r^{\alpha_2}} \left(1\wedge\frac{\delta}{r}\right)^{a_1-\alpha_2+1} \le c_{25}.
    \end{align*}
    Here in the last inequality, if $0<r\le1$, then, using $\phi(r)\le r^2$,
    $1\wedge(\delta/r)\le1$, $\alpha_2<2$ and $a_1\ge1$, we have
    \[ \frac{\phi(r)}{r^{\alpha_2}} \left(1\wedge\frac{\delta}{r}\right)^{a_1-\alpha_2+1} \le r^{2-\alpha_2}\le1;
    \]
    if $r>1$, then $\delta<1$ implies $1\wedge(\delta/r)\le r^{-1}$, and so, using again $\phi(r)\le r^2$, $\alpha_2<2$ and $a_1\ge1$, we have
    \[ \frac{\phi(r)}{r^{\alpha_2}} \left(1\wedge\frac{\delta}{r}\right)^{a_1-\alpha_2+1} \le r^{2-\alpha_2}r^{-a_1+\alpha_2-1} =r^{1-a_1}\le1. \]
    Consequently, \eqref{eq:Psi-energy-bound} holds.

    Finally, combining \eqref{eq:J2-preliminary} with \eqref{eq:Psi-energy-bound}, we conclude that
    \begin{align*}
        J_2 &\le c_{26} -\frac12\int_B\int_B \left(\Psi(x)\wedge\Psi(y)\right) \left(\log v(t,x)-\log v(t,y)\right)^2 J_\delta^{(r)}(x,y)\,\d y\,\d x.
    \end{align*}
    This along with \eqref{eq:J1-coercivity} yields
    \begin{align*}
        \mathcal G'(t) &=-(J_1+J_2)\\
        &\ge-c_{27}+c_{28}\frac{\phi(r)}{r^2} \int_B|\nabla\log v(t,x)|^2\Psi(x)\,\d x\\
        &\quad+ c_{28}\int_B\int_B \left(\log v(t,x)-\log v(t,y)\right)^2 \left(\Psi(x)\wedge\Psi(y)\right) J_\delta^{(r)}(x,y)\,\d y\,\d x.
    \end{align*}
To apply \eqref{eq:mixed-weighted-poincare}, set $w=\log v(t,\cdot)$ and $w_n=(-n)\vee(w\wedge n)$. For fixed $t,r,\delta,z_0$, \eqref{pre1} and the upper bound on $u$ give
    \[
      c_{29}(1-|x|)^2\le u(t,x)\le c_{30},\qquad x\in B.
    \]
    In particular $|w(x)|\le c_{31}(1+|\log(1-|x|)|)$, so $w\in L^2(B;\Psi\,\d x)$.
    Since $a_1/2>2$, $v(t,x)\to\infty$ uniformly as $|x|\to1$.
    Hence $w_n$ equals $n$ in a boundary layer and $w_n-n\in W^{1,2}_0(B)$ by the local Sobolev chain rule.
  We approximate this difference by compactly supported smooth functions in $W^{1,2}(B)$ and add $n$ back.
    Both energies converge for fixed $r,\delta$ by the boundedness of $\Psi$ and the translation estimate of Lemma \ref{Z-domain} applied after rescaling.
    The constants in \eqref{eq:mixed-weighted-poincare} are unchanged.
    Finally $w_n\to w$ in $L^2(B;\Psi\,\d x)$, and truncation decreases both the gradient and the jump differences.
    Thus \eqref{eq:mixed-weighted-poincare} holds for $w$.
    Recalling that $\mathcal G(t)=\int_B w\Psi\,\d x$, we obtain
    \begin{align}\label{eq:G-variance}
        \mathcal G'(t) \ge -c_{32}+c_{33}\int_B \left(\log v(t,x)-\mathcal G(t)\right)^2 \Psi(x)\,\d x.
    \end{align}
    Here $c_{32}=c_{27}$ and $c_{33}=c_{28}/c_1$, with $c_1$ from \eqref{eq:mixed-weighted-poincare}. The bounds involving $c_{29},c_{30},c_{31}$ are used only for the approximation. Hence $c_{32},c_{33}$ are independent of $r,\delta,t,z_0$.

    Since \[ \log u(t,x)=\log v(t,x)+\frac12\log\Psi(x) \]
    and \[ \mathcal H(t)=\mathcal G(t)+\frac12\int_B\Psi(y)\log\Psi(y)\,\d y, \]
    we have
    \begin{align*}
        \log u(t,x)-\mathcal H(t) =\log v(t,x)-\mathcal G(t) + \frac12 \left(\log\Psi(x)-\int_B\Psi(y)\log\Psi(y)\,\d y \right).
    \end{align*}
    Therefore,
    \begin{align*}
        \int_B\left(\log u(t,x)-\mathcal H(t)\right)^2 \Psi(x)\,\d x
        &\le2\int_B \left(\log v(t,x)-\mathcal G(t)\right)^2 \Psi(x)\,\d x\\
        &\quad+\frac12\int_B \left( \log\Psi(x)-\int_B\Psi(y)\log\Psi(y)\,\d y \right)^2\Psi(x)\,\d x.
    \end{align*}
    On the other hand, recall that $\int_B\Psi(x)\,\d x=1$ and $\Psi(x)=C_{10}(1-|x|)^{a_1}$ on $B$. Thus
    \begin{align*}
        &\int_B\left(\log\Psi(x)-\int_B\Psi(y)\log\Psi(y)\,\d y\right)^2\Psi(x)\,\d x\\
        &=\int_B|\log\Psi(x)|^2\Psi(x)\,\d x -\left(\int_B\Psi(x)\log\Psi(x)\,\d x\right)^2\\
        &\le\int_B|\log\Psi(x)|^2\Psi(x)\,\d x\le c_{34} \int_0^1 \left(1+|\log(1-s)|^2\right) (1-s)^{a_1} s^{d-1}\,\d s\\
        &\le c_{34}\int_0^1 \left(1+|\log(1-s)|^2\right)(1-s)^{a_1} \,\d s<\infty.
    \end{align*}
    Moreover, $\mathcal G'(t)=\mathcal H'(t)$. In summary, \eqref{eq:G-variance} implies that
    \begin{align}\label{eq:H-variance}
        \mathcal H'(t) \ge-c_{35}+c_{36}\int_B \left(\log u(t,x)-\mathcal H(t)\right)^2 \Psi(x)\,\d x,\quad t>0.
    \end{align}

By Proposition \ref{lem:uniform-rough-off-diagonal}, we have, for $0<\delta<1$ and $x,y\in\R^d$ satisfying $\delta\le C_2|x-y|$,
    \begin{align}\label{eq:q-delta-rough-upper}
        q^\delta(t,x,y)\le\frac{C_3t}{|x-y|^d\phi(|x-y|)}, \quad 0<t\le C_1\phi(|x-y|).
    \end{align}
    Recall that $0<\delta<\frac1{16}\wedge C_{15}r$, where $C_{15}\in\left(0,\frac1{16}\wedge\frac{C_2}{8}\right)$.
    In particular, $r>16\delta$ and $\delta\le C_2r/8$.
    Choose $c_{37} =64$ so that $\phi(r)/\phi(r/8)\le c_{37}$ for all $r>0$.
    Fix $x\in\R^d$ and $0<t\le C_1/c_{37}$.
    If $|z-rx|\ge r/8$, then $\delta\le C_2r/8\le C_2|z-rx|$, and so
    \[ t\phi(r)\le\frac{C_1}{c_{37}}\phi(r)\le C_1\phi(r/8)\le C_1\phi(|z-rx|).\]
    Fix $\gamma_1\in(0,\beta_1\wedge2)$. Then, for all $x\in\R^d$ and $0<t\le C_1/c_{37}$, by \eqref{eq:RE}, \eqref{eq:q-delta-rough-upper} and \eqref{phi-scaling},
    \begin{align*}
        \mathbb P_x^{\delta,(r)} \left(\left|Z_t^{\delta,(r)}-x\right|\ge\frac18\right)
        &=\mathbb P_{rx}^{\delta} \left(\left|Z_{t\phi(r)}^\delta-rx\right|\ge\frac r8\right)\\
        &=\int_{\{z\in\R^d:\,|z-rx|\ge r/8\}}
        q^\delta\left(t\phi(r),rx,z\right)\,\d z\\
        &\le C_3t\phi(r) \int_{\{z\in\R^d:\,|z-rx|\ge r/8\}} \frac{1}{|z-rx|^d\phi(|z-rx|)}\,\d z\\
        &\le c_{38}t\phi(r)\int_{r/8}^{\infty} \frac{1}{s\phi(s)}\,\d s\le c_{39}t\frac{\phi(r)}{\phi(r/8)} \int_{r/8}^{\infty} \left(\frac{r}{8s}\right)^{\gamma_1}\frac{\d s}{s}\\
        &=c_{39}t\frac{\phi(r)}{\phi(r/8)} \int_1^\infty u^{-1-\gamma_1}\,\d u \le c_{40}t.
    \end{align*}
    Choose $t_0\in(0,1/4)$ sufficiently small so that $2t_0\le C_1/c_{37}$ and $2c_{40}t_0\le1/8$. It follows that for every $x\in\R^d$ and $0<t\le2t_0$,
    \begin{align*}
        \mathbb P_x^{\delta,(r)} \left(\left|Z_t^{\delta,(r)}-x\right|\ge\frac18\right) \le\frac18.
    \end{align*}
 For the endpoint in the maximal estimate we use the stopping time in the proof of \cite[Lemma 3.8]{BBCK} with the open ball. Let $\tau$ be the exit time of $Z^{\delta,(r)}$ from $B(x,1/4)$. As in Lemma~\ref{exit-time}, quasi-left continuity identifies the event below with $\{\tau\le t_0\}$. On $\{\tau\le t_0\}$,
\[
 \max\big\{|Z_{2t_0}^{\delta,(r)}-x|,\,
 |Z_{2t_0}^{\delta,(r)}-Z_\tau^{\delta,(r)}|\big\}
 \ge \tfrac12 |Z_\tau^{\delta,(r)}-x|\ge1/8 .
\]
The strong Markov property at $\tau$ and the preceding bound give $1/8+1/8=1/4$, that is,
    \begin{align}\label{eq:scaled-maximal-exit}
        \mathbb P_x^{\delta,(r)} \left(\sup_{0\le s\le t_0} \left|Z_s^{\delta,(r)}-x\right|\ge\frac14\right) \le\frac14, \quad x\in\R^d.
    \end{align}
    Hence, for $z_0\in B_{1/2}$ and $0<t\le t_0$, by the symmetry of $q_r^{\delta,B}(t,x,y)$,
    \begin{equation}\label{eq:mass-lower}\begin{split}
            \int_{B_{3/4}}u(t,x)\,\d x
            &=\int_{B_{3/4}}q_r^{\delta,B}(t,z_0,x)\,\d x=\mathbb P_{z_0}^{\delta,(r)}\left(Z_t^{\delta,(r)}\in B_{3/4},\ t<\tau_B^{\delta,(r)}\right)\\
            &\ge\mathbb P_{z_0}^{\delta,(r)}
            \left(\sup_{0\le s\le t_0} \left|Z_s^{\delta,(r)}-z_0\right|<\frac14\right) \ge\frac34,
    \end{split}\end{equation}
    where $\tau_B^{\delta,(r)}:= \inf\left\{s>0:Z_s^{\delta,(r)}\notin B\right\}$.

    Recall that the Nash-type inequality for $\mathcal E$ also holds for $\mathcal E^\delta$, and we have
    \[ q^\delta(t,x,y)\le c_{41}\left(\phi^{-1}(t)\right)^{-d}, \quad t>0,x,y\in \R^d. \]
    Fix $\varepsilon\in(0,t_0]$.
    By \eqref{phi-scaling}, for every $t\in[\varepsilon/4,t_0]$, $\phi^{-1}\left(t\phi(r)\right)\ge c_{42}(\varepsilon)r$.
    Therefore, for all $t\in[\varepsilon/4,t_0]$ and $x\in B$,
    \begin{align}\label{eq:u-upper}
        u(t,x) =q_r^{\delta,B}(t,x,z_0) \le r^dq^\delta\left(t\phi(r),rx,rz_0\right)\le c_{41}r^d\left(\phi^{-1}\left(t\phi(r)\right)\right)^{-d} \le c_{43}(\varepsilon).
    \end{align}
    Choose $K>0$ sufficiently large so that $|B_{3/4}|e^{-K}\le 1/4$,
    and define \[D_t:=\left\{x\in B_{3/4}:u(t,x)\ge e^{-K}\right\}.\]
    For $t\in[\varepsilon/4,t_0]$, by \eqref{eq:mass-lower} and \eqref{eq:u-upper},
    \begin{align*}
        \frac34 &\le\int_{B_{3/4}}u(t,x)\,\d x
        =\int_{D_t}u(t,x)\,\d x+\int_{B_{3/4}\setminus D_t}u(t,x)\,\d x\\
        &\le c_{43}(\varepsilon)|D_t|+|B_{3/4}|e^{-K}\le c_{43}(\varepsilon)|D_t|+\frac14.
    \end{align*}
    Thus,
    \begin{align}\label{eq:Dt-measure}
        |D_t|\ge c_{44}(\varepsilon)>0, \quad t\in[\varepsilon/4,t_0].
    \end{align}

    By Jensen's inequality and $\int_Bu(t,x)\,\d x\le1$,
    \begin{align}\label{eq:H-upper}
        \mathcal H(t) &=\int_B\Psi(x)\log u(t,x)\,\d x \le\log\int_Bu(t,x)\Psi(x)\,\d x\notag\\
        &\le\log\left(\|\Psi\|_\infty\int_Bu(t,x)\,\d x\right) \le\log\|\Psi\|_\infty=:H_\Psi.
    \end{align}
    Let $x\in D_t$, so that $\log u(t,x)\ge-K$.
    If $\mathcal H(t)\le-2K$, then $\log u(t,x)-\mathcal H(t)\ge-K-\mathcal H(t)\ge|\mathcal H(t)|/2$.
    If $\mathcal H(t)>-2K$, then \eqref{eq:H-upper} gives $|\mathcal H(t)|\le2K\vee H_\Psi$.
    In both cases,
    \begin{align}\label{eq:pointwise-H}
        \left(\log u(t,x)-\mathcal H(t)\right)^2 \ge\frac14\mathcal H(t)^2- \left(K\vee |H_\Psi|\right)^2, \quad x\in D_t.
    \end{align}
    Since $\Psi$ is bounded below by a positive constant on $B_{3/4}$, it follows from \eqref{eq:H-variance}, \eqref{eq:Dt-measure} and \eqref{eq:pointwise-H} that
    \begin{align}\label{eq:H-Riccati}
        \mathcal H'(t)\ge c_{45}(\varepsilon)\mathcal H(t)^2-c_{46}(\varepsilon),
        \quad t\in[\varepsilon/4,t_0].
    \end{align}

    Choose $c_{47}(\varepsilon)>0$ sufficiently large so that $c_{47}(\varepsilon)\ge 4c_{46}(\varepsilon)$ and $c_{45}(\varepsilon)c_{47}(\varepsilon)^2 \ge 8c_{46}(\varepsilon)$.
    Take $t_2\in[\varepsilon/2,t_0]$.
    Suppose that $\mathcal H(t_2)<-c_{47}(\varepsilon)$. By \eqref{eq:H-Riccati}, and since $t_2 \le t_0 <1/2$,
    \begin{align*}
        \mathcal H(t_2)-\mathcal H(t)=\int_t^{t_2}\mathcal H'(s)\,\d s \ge-c_{46}(\varepsilon)(t_2-t) \ge -2c_{46}(\varepsilon), \quad t\in[\varepsilon/4,t_2].
    \end{align*}
    Since $c_{47}(\varepsilon)\ge 4c_{46}(\varepsilon)$,
    \[ \mathcal H(t)\le \mathcal H(t_2)+2c_{46}(\varepsilon)\le -\frac12c_{47}(\varepsilon), \quad t\in[\varepsilon/4,t_2]. \]
    This along with the choice of $c_{47}(\varepsilon)$ yields
    \begin{align*}
        c_{45}(\varepsilon)\mathcal H(t)^2-c_{46}(\varepsilon) \ge\frac12c_{45}(\varepsilon)\mathcal H(t)^2.
    \end{align*}
    Hence, by \eqref{eq:H-Riccati},
    \[ \frac{\mathcal H'(t)}{\mathcal H(t)^2}\ge\frac12c_{45}(\varepsilon), \quad t\in[\varepsilon/4,t_2]. \]
    That is,
    \[\left(\frac1{\mathcal H(t)}\right)' =-\frac{\mathcal H'(t)}{\mathcal H(t)^2} \le-\frac12c_{45}(\varepsilon), \quad t\in[\varepsilon/4,t_2].\]
    Integrating over $[\varepsilon/4,t_2]$ and using
    $t_2\ge\varepsilon/2$, we obtain
    \begin{align*}
        \frac1{\mathcal H(t_2)}-\frac1{\mathcal H(\varepsilon/4)} \le-\frac12c_{45}(\varepsilon) \left(t_2-\frac{\varepsilon}{4}\right) \le-\frac{c_{45}(\varepsilon)\varepsilon}{8}.
    \end{align*}
    Due to $\mathcal H(\varepsilon/4)<-c_{47}(\varepsilon)/2<0$, it follows that $ 1/\mathcal H(t_2) \le -c_{45}(\varepsilon)\varepsilon/8 $, and therefore $\mathcal H(t_2)\ge -8/(c_{45}(\varepsilon)\varepsilon)$.
    Hence, we can get that either $\mathcal H(t_2)\ge-c_{47}(\varepsilon)$ or $\mathcal H(t_2)\ge-{8}/(c_{45}(\varepsilon)\varepsilon)$.
    Thus, there exists $c_{48}(\varepsilon)>0$ so that
    \begin{align*}
        \mathcal H(t)=\int_B\Psi(x)\log q_r^{\delta,B}(t,x,z_0)\,\d x\ge-c_{48}(\varepsilon), \quad t\in[\varepsilon/2,t_0].
    \end{align*}

    For $x,y\in B_{1/2}$ and $t\in[\varepsilon/2,t_0]$, by the Chapman--Kolmogorov equation and the symmetry,
    \begin{align*}
        q_r^{\delta,B}(2t,x,y) &=\int_Bq_r^{\delta,B}(t,x,z) q_r^{\delta,B}(t,z,y)\,\d z\\
        &\ge\frac1{\|\Psi\|_\infty} \int_Bq_r^{\delta,B}(t,x,z) q_r^{\delta,B}(t,z,y)\Psi(z)\,\d z.
    \end{align*}
    Hence, Jensen's inequality gives that for any $x,y\in B_{1/2}$ and $t\in[\varepsilon/2,t_0]$
    \begin{align*}
        \log q_r^{\delta,B}(2t,x,y) &\ge\int_B \Psi(z) \log\left( q_r^{\delta,B}(t,x,z)q_r^{\delta,B}(t,z,y) \right)\,\d z -\log\|\Psi\|_\infty\\
        &=\int_B\Psi(z)\log q_r^{\delta,B}(t,z,x)\,\d z +\int_B\Psi(z)\log q_r^{\delta,B}(t,z,y)\,\d z -\log\|\Psi\|_\infty\\
        &\ge-2c_{48}(\varepsilon)-\log\|\Psi\|_\infty.
    \end{align*}
    Consequently,
    \begin{align}\label{eq:q-scaled-short-interval}
        q_r^{\delta,B}(s,x,y)\ge c_{49}(\varepsilon), \quad s\in[\varepsilon,2t_0],~ x,y\in B_{1/2}.
    \end{align}

    Take $\varepsilon=t_0$ in \eqref{eq:q-scaled-short-interval}.
    Let $s\in[1/2,1]$, and let $n$ be the smallest integer such that $n\ge s/(2t_0)$.
    Since $2t_0<1/2\le s$, we have $t_0\le s/n\le2t_0$ and $n\le1+1/(2t_0)$.
    Using \eqref{eq:q-scaled-short-interval} and the Chapman--Kolmogorov equation $n-1$ times, we obtain, for $x,y\in B_{1/2}$, with $z_0:=x$ and $z_n:=y$,
    \begin{align*}
        q_r^{\delta,B}(s,x,y) &\ge\int_{B_{1/2}}\cdots\int_{B_{1/2}} \prod_{i=1}^nq_r^{\delta,B}\left(\frac s{n},z_{i-1},z_i\right) \,\d z_1\cdots\d z_{n-1}\\
        &\ge (c_{49}(t_0))^n |B_{1/2}|^{n-1} \ge c_{50}.
    \end{align*}
    The constant $c_{50}$ is independent of $r$, $\delta$, $x$, $y$ and $s$. By \eqref{eq:scaled-killed-kernel}, replacing the scaled variables $x,y$ by $x/r,y/r$, we obtain
    \begin{align}\label{eq:scale-back}
        q^{\delta,B_r}\left(\phi(r)s,x,y\right) \ge c_{50}r^{-d}, \quad s\in[1/2,1],\ x,y\in B_{r/2}.
    \end{align}
    This proves \eqref{eq:killed-near-diagonal-delta} with $C_{14}=c_{50}$.
    Finally, note that $C_{15}<1/2$. Let $t>0$, $0<\delta<\frac1{16}\wedge C_{15}\phi^{-1}(t)$ and $x,y\in\R^d$ with $|x-y|\le C_{15}\phi^{-1}(t)$. Then $x,y\in B\left(x,\phi^{-1}(t)/2\right)$.
    Hence, by \eqref{eq:killed-near-diagonal-delta} with $x_0=x$, $r=\phi^{-1}(t)$ and $s=t$,
    \begin{align*}
        q^\delta(t,x,y) \ge q^{\delta,B(x,\phi^{-1}(t))}(t,x,y) \ge c_{50}\left(\phi^{-1}(t)\right)^{-d}.
    \end{align*}
    The proof is complete.
\end{proof}

\begin{remark}
    When $\beta_1>2$, the proof above can be simplified.
    In this case, \eqref{beta1>2-large-scaling} implies $\phi_{jc}(r)\asymp r^2$ for $r\ge1$, and hence $\phi(r)\asymp r^2$ for $r\ge1$.
    Combining this with the small-scale behavior $\phi(r)\asymp r^2$ for $0<r\le1$, we obtain
    $\phi(r)/r^2\asymp1$ for $r>0$.
    Consequently, the estimate for the diffusion part in \eqref{eq:J1-log-u-2} reduces to
    \begin{align*}
        J_1\le c_1-c_2\int_B|\nabla\log u(t,x)|^2\Psi(x)\,\d x.
    \end{align*}
    On the other hand, by neglecting the non-positive term in \eqref{eq:J2-preliminary},
    \begin{align*}
        J_2 &\le \mathcal E^{\delta,(r),B,(j)} \left(\Psi^{1/2},\Psi^{1/2}\right)\\
        &\quad-\frac12\int_B\int_B \left(\Psi(x)\wedge\Psi(y)\right) \left(\log v(t,x)-\log v(t,y)\right)^2 J_\delta^{(r)}(x,y)\,\d y\,\d x\\
        &\le \mathcal E^{\delta,(r),B,(j)} \left(\Psi^{1/2},\Psi^{1/2}\right) \le c_3.
    \end{align*}
    Therefore, it suffices to consider the classical weighted Poincar\'e inequality
    \begin{align*}
        \int_B\left(f(x)-f_\Psi\right)^2\Psi(x)\,\d x
        \le c_4\int_B|\nabla f(x)|^2\Psi(x)\,\d x.
    \end{align*} The application to $\log u$ follows by applying this bound to $\log(u+\varepsilon)$, using Sobolev approximation on $B$, and letting $\varepsilon\downarrow0$.
    The gradient is dominated by $|\nabla\log u|$ and the logarithm by $c_5(1+|\log(1-|x|)|)$ for $0<\varepsilon\le1$.
    Applying this inequality to $f(\cdot)=\log u(t,\cdot)$ and combining the estimates for $J_1$ and $J_2$ above, we recover \eqref{eq:H-variance}, i.e.,
    \begin{align*}
        \mathcal H'(t) = -(J_1+J_2) \ge -c_6+c_7\int_B \left(\log u(t,x)-\mathcal H(t)\right)^2 \Psi(x)\,\d x,\quad t>0.
    \end{align*}
    Thus, in this case, the jump contribution need only be uniformly bounded above, and the weighted Poincar\'e inequality involving the jump part is no longer required.
\end{remark}

\begin{proof}[Proof of Proposition $\ref{near-diag-LHK}$]
    Recall that $C_{15}$ is the constant in Proposition \ref{prop:near-diagonal-lower}, and that $k^D$ and $p^D$ are the kernels in \eqref{PsD} and \eqref{def-pD}, respectively.

Throughout the proof, we work with the properly exceptional set $\N$ of $X$. The proof consists of three parts.
We first show that the killed semigroups of the approximating processes converge to that of $X$. For the approximation and the passage to the limit in the lower bound, we follow the proofs of \cite[Theorem 3.1]{CK1} and \cite[Theorem 1.3]{BBCK}.
We then pass to the limit in the lower bound of Proposition \ref{prop:near-diagonal-lower}, which yields a lower bound for the killed semigroup of $X$ almost everywhere.
Finally, we use the killed semigroup once more to obtain the lower bound for every starting point in the smaller ball outside $\N$.

Fix an arbitrary ball $D=B(x_*,\rho)$ and put $D_0=B(x_*,\rho/2)$.
    Let $s\in[\phi(\rho)/2,\phi(\rho)]$, and let $\{\delta_n\}_{n\ge1}$ be a strictly decreasing sequence with $\lim_{n\to\infty}\delta_n=0$ and $0<\delta_n<\frac{1}{16}\wedge C_{15}\rho$ for every $n\ge1$.
 We claim that, as $n\to\infty$, the forms $\mathcal E^{\delta_n}$ converge to $\mathcal E$ in the sense of Mosco, and that the same is true for their parts on $D$.
    For the full forms the common domain is $W^{1,2}(\R^d)$, and for the part forms it is $W^{1,2}_0(D)$, with functions extended by zero.
    The lower condition for Mosco convergence follows from \eqref{J-and-Jdelta} and weak lower semicontinuity of the closed limiting form.
    For the upper condition, we take the constant recovery sequence.
    Indeed, for every function in the corresponding domain, the translation estimate in Lemma \ref{Z-domain} gives
    \[
    0\le \mathcal E^{\delta_n}(f,f)-\mathcal E(f,f)
    \le c_1\|\nabla f\|_2^2\int_0^{\delta_n}u^{1-\alpha_2}\,\d u,
    \]
and the right-hand side converges to zero as $n\to\infty$.
    This proves Mosco convergence for both the full and the part forms. By \cite[Proposition 2.2]{BBCK}, for every $f\in L^2(D;\d x)$,
    \[ \lim_{n\to\infty}\left\|P_s^{\delta_n,D}f - P_s^Df\right\|_{L^2(D;\d x)}=0. \]
    Let $f$ and $g$ be arbitrary bounded non-negative Borel functions supported in
    $B\left( x_*,\rho/2 \right)$. According to Proposition \ref{prop:near-diagonal-lower},
    \begin{align*}
        \left\langle P_s^{\delta_n,D}f,g\right\rangle_{L^2(D;\d x)}
        &= \int_{B(x_*,\rho/2)} \int_{B(x_*,\rho/2)} q^{\delta_n,D}(s,x,y) f(y)g(x)\,\d y\,\d x\\
        &\ge c_2\rho^{-d} \left(\int_{B(x_*,\rho/2)}f(y)\,\d y \right) \left(\int_{B(x_*,\rho/2)}g(x)\,\d x \right),
    \end{align*}
    where $c_2>0$ is independent of $n$, $s$, $x_*$ and $\rho$. Taking the limit as $n\to\infty$, we obtain the same lower bound for $\left\langle P_s^Df,g\right\rangle_{L^2(D;\d x)}$.

We next turn this bound into a pointwise one.
Let $f$ be as above. By testing with arbitrary $g$, we obtain
    \[
       P_s^D f\ge c_2\rho^{-d}\int_{D_0}f(z)\,\d z
          \quad\text{a.e. on }D_0.
    \]
    If $\phi(\rho)/2<s\le\phi(\rho)$ and $0<s_0<s-\phi(\rho)/2$, apply this bound at $s-s_0$. For each $x\in D_0\setminus\N$, the identity $P_{s_0}^D(x,\d z)=k^D(s_0,x,z)\,\d z$ gives
    \[
    P_s^D f(x)=P_{s_0}^D(P_{s-s_0}^D f)(x)
    \ge c_2\rho^{-d}\mathbb P_x(s_0<\tau_D,\,X_{s_0}\in D_0)
                    \int_{D_0} f(z)\,\d z.
    \]
    The probability tends to one as $s_0\downarrow0$ by right continuity. At $s=\phi(\rho)/2$ the bound follows by continuity in $s$, since for $0<s_1<s$,
    $P_s^D f(x)=\langle k^D(s_1,x,\cdot),P_{s-s_1}^D f\rangle_{L^2(D;\d x)}$
    and $k^D(s_1,x,\cdot)$ belongs to $L^2(D;\d x)$. Testing with indicators now gives, for each $x\in D_0\setminus\N$ and $s\in[\phi(\rho)/2,\phi(\rho)]$,
    \begin{equation}\label{ball-density-lower}
        k^D(s,x,z)\ge c_2\rho^{-d}\quad\text{for almost every }z\in B(x_*,\rho/2).
    \end{equation}

We take $\rho=\phi^{-1}(t)$ and $x_*=x_0$.
We apply \eqref{ball-density-lower} at $s=t/2$ separately to $x$ and $y$ in $D_0\setminus\N$.
The two full-measure sets of terminal points have a full-measure intersection.
Thus \eqref{def-pD} gives
    \[
       p^D(t,x,y)\ge \int_{D_0}k^D(t/2,x,z)k^D(t/2,y,z)\,\d z
       \ge c_2^2\rho^{-2d}|D_0|=c_3\rho^{-d}.
    \]
    This proves \eqref{eq:killed-near-diagonal-lower} for every ball without an exceptional set depending on the ball.

    Finally, let $t>0$ and $x,y\in\R^d\setminus\N$ with $|x-y|\le C_8\phi^{-1}(t)$, where $C_8\in(0,1/2)$.
    Then $x,y\in B\left(x,\phi^{-1}(t)/2\right)$.
    Consequently, by \eqref{domain-monotonicity} and \eqref{eq:killed-near-diagonal-lower} with $x_0=x$,
    \[ p(t,x,y) \ge p^{B(x,\phi^{-1}(t))}(t,x,y) \ge c_3\left(\phi^{-1}(t)\right)^{-d}. \]
We may therefore take $C_7=c_3$ and $C_8=1/4$. The proof is complete.
\end{proof}

\subsection{Proof of Theorem \ref{LHK}}

\begin{proof}[Proof of Theorem~$\ref{LHK}$]
    Let $C_*>0$ be arbitrary, and let $t_*$ be defined by \eqref{definition-tstar}. Let $t>0$ and $x,y\in\R^d\setminus\N$, and write $r=|x-y|$. Recall that $J$ satisfies \eqref{jump-kernel}.

    (1)
    By Proposition \ref{near-diag-LHK}, there exist constants $c_1>0$ and $\delta_0\in(0,1/2)$ such that, if $r\le\delta_0\phi^{-1}(t)$, then
    \begin{align}\label{eq:NDL-full}
        p(t,x,y)\ge c_1\left(\phi^{-1}(t)\right)^{-d}.
    \end{align}

    (2) We prove that there exists a constant $c_2>0$ such that, if $r\ge\delta_0\phi^{-1}(t)$, then
    \begin{align} \label{eq:polynomial-off-diagonal-lower}
        p(t,x,y)\ge c_2\frac{t}{r^d\phi_j(r)}.
    \end{align}
    For this, we adapt the proof of \cite[Proposition 4.6, (4.21)]{BKKL}, using Lemma~\ref{exit-time} at the scale $\phi$.
    By \eqref{phi-scaling}, we can choose $\delta_1\in(0,\delta_0)$ small enough so that
    \begin{align}\label{eq:delta-inverse-comparison}
        \delta_0\phi^{-1}(t/2)\ge\delta_1\phi^{-1}(t), \quad t>0.
    \end{align}
    Applying Lemma \ref{exit-time} with $A=2\delta_1/3$, $B=1/2$ and with $\phi^{-1}(t)$ in place of $r$, we may take $\kappa=C_5(2\delta_1/3,1/2)\in(0,1/2)$ so that, for every $z\in\R^d\setminus\N$ and $t>0$,
    \begin{align}\label{eq:exit-polynomial-lower}
        \mathbb P_z\left(\tau_{B(z,2\delta_1\phi^{-1}(t)/3)}\le \kappa t\right)\le\frac12.
    \end{align}
    Since $\kappa<1/2$, it follows from \eqref{eq:delta-inverse-comparison} that
    \begin{align}\label{eq:target-ball-inclusion}
        \delta_0\phi^{-1}((1-\kappa)t)\ge\delta_0\phi^{-1}(t/2)\ge\delta_1\phi^{-1}(t).
    \end{align}
    Suppose that $r\ge\delta_0\phi^{-1}(t)$. Set
    \[D:=B\left(x,\tfrac{2\delta_1}{3}\phi^{-1}(t)\right),\qquad U:=B\left(y,\tfrac{\delta_1}{3}\phi^{-1}(t)\right),\qquad \sigma:=\inf\{s>0:X_s\in U\}.\]
    Since $r>\delta_1\phi^{-1}(t)$, the closures of $D$ and $U$ are disjoint.
    On $\{\sigma<\infty\}$, right continuity gives $X_\sigma\in\overline U$, which suffices because the displacement bound in the next display is strict.
    According to \eqref{eq:exit-polynomial-lower}, \eqref{eq:target-ball-inclusion} and the strong Markov property of the process $X$,
    \begin{align*}
        \mathbb P_x\left( X_{\kappa t}\in B\left(y,\delta_0\phi^{-1}((1-\kappa)t)\right) \right)
        &\ge \mathbb P_x\left( X_{\kappa t}\in B\left(y,\delta_1\phi^{-1}(t)\right)\right)\\
        &\ge \mathbb P_x\left( \sigma\le \kappa t,\ \sup_{\sigma\le s\le \kappa t}|X_s-X_\sigma| < \frac{2\delta_1}{3}\phi^{-1}(t) \right)\\
        &\ge \mathbb E_x\left[ \mathbf 1_{\{\sigma\le \kappa t\}} \mathbb P_{X_\sigma}\left( \tau_{B(X_0,2\delta_1\phi^{-1}(t)/3)}>\kappa t \right) \right]\\
        &\ge \frac12\mathbb P_x(\sigma\le \kappa t)
        \ge \frac12 \mathbb P_x\left(X_{\kappa t\wedge\tau_D} \in U \right).
    \end{align*}
    Here in the last inequality we used the fact that, on the event $\{\tau_D>\kappa t\}$, we have $X_{\kappa t}\in D$ and hence $X_{\kappa t}\notin U$.

    We next estimate the probability on the right-hand side of the inequality above.
    Since the closures of $D$ and $U$ are disjoint, the process $X$ can enter $U$ at time $\tau_D$ only by a jump.
    Hence, by Lemma \ref{lem:levy-system} applied to $f(s,z,z_1)=\mathbf 1_{\overline D}(z)\mathbf 1_U(z_1)$ and $T=\kappa t\wedge\tau_D$,
    \begin{align*}
        \mathbb P_x\left( X_{\kappa t\wedge\tau_D} \in U \right)
        &= \mathbb E_x\left[ \sum_{0<s\le\kappa t\wedge\tau_D} \mathbf 1_{\{X_{s-}\in\overline D,\ X_s \in U\}}\right]
        = \mathbb E_x\left[ \int_0^{\kappa t\wedge\tau_D}
        \int_U J(X_s,z_1)\,\d z_1\,\d s \right] \\
        &\ge \frac{c_3}{r^d\phi_j(r)} \left|U\right| \mathbb E_x\left[ \kappa t\wedge\tau_D \right]\\
        &\ge \frac{c_4\left(\phi^{-1}(t)\right)^d} {r^d\phi_j(r)} \kappa t \, \mathbb P_x\left( \tau_D \ge \kappa t \right) \ge c_5\frac{t\left(\phi^{-1}(t)\right)^d} {r^d\phi_j(r)}.
    \end{align*} The closure accounts for a possible left limit on the boundary. In the time integral $X_s\in D$ for $s<\tau_D$, and the endpoint has zero Lebesgue measure.
    Here, in the first inequality we used \eqref{jump-kernel}, \eqref{phij-scaling} and the fact that, for all $s< \tau_D$ and $z_1\in U$,
    \begin{align*}
        |X_s-z_1|
        &\le |X_s-x|+r+|y-z_1|\\
        &\le \frac{2\delta_1}{3}\phi^{-1}(t)
        +r
        +\frac{\delta_1}{3}\phi^{-1}(t)=r+\delta_1\phi^{-1}(t) \le 2r;
    \end{align*}
    and the last inequality follows from \eqref{eq:exit-polynomial-lower}. Consequently,
    \begin{align}\label{eq:target-ball-probability}
        \mathbb P_x\left( X_{\kappa t}\in B\left(y,\delta_0\phi^{-1}((1-\kappa)t)\right) \right) \ge c_6\frac{t\left(\phi^{-1}(t)\right)^d} {r^d\phi_j(r)}.
    \end{align}

    Finally, by the Chapman--Kolmogorov equation, \eqref{eq:NDL-full} and \eqref{eq:target-ball-probability}, for any $t>0$ and $x,y\in\R^d\setminus\N$ satisfying $ r\ge\delta_0\phi^{-1}(t) $,
    \begin{align*}
        p(t,x,y)
        &=\int_{\R^d}p(\kappa t,x,z)p((1-\kappa)t,z,y)\,\d z\\
        &\ge \int_{B(y,\delta_0\phi^{-1}((1-\kappa)t))} p(\kappa t,x,z)p((1-\kappa)t,z,y)\,\d z\\
        &\ge \inf_{z\in B(y,\delta_0\phi^{-1}((1-\kappa)t))\setminus\N} p((1-\kappa)t,z,y)\times \int_{B(y,\delta_0\phi^{-1}((1-\kappa)t))}
        p(\kappa t,x,z)\,\d z\\
        &\ge c_7\left(\phi^{-1}((1-\kappa)t)\right)^{-d} \mathbb P_x\left( X_{\kappa t}\in B\left(y,\delta_0\phi^{-1}((1-\kappa)t)\right) \right)\\
        &\ge c_8\left(\phi^{-1}(t)\right)^{-d} \frac{t\left(\phi^{-1}(t)\right)^d} {r^d\phi_j(r)}=c_8\frac{t}{r^d\phi_j(r)}.
    \end{align*}
    That is, \eqref{eq:polynomial-off-diagonal-lower} holds.

(3) We prove that there exist constants $c_9,c_{10}>0$ such that
    \begin{align}\label{eq:exponential-middle-lower}
        p(t,x,y)\ge c_9\left(\phi^{-1}(t)\right)^{-d}\exp\left(-\frac{c_{10}r^2}{(\phi^{-1}(t))^2}\right), \quad t\ge t_*(r).
    \end{align}
    If $r\le\delta_0\phi^{-1}(t)$, then \eqref{eq:exponential-middle-lower} follows immediately from \eqref{eq:NDL-full}.
    We therefore assume that $r>\delta_0\phi^{-1}(t)$ and $t\ge t_*(r)$. We use the chaining argument in the proof of \cite[Proposition 4.7]{BKKL}. Here Lemma~\ref{lem:local-quadratic-comparison} allows us to take $l\asymp 1\vee(\phi(r)/t)$ when $H_\phi(r)$ is sufficiently large.
    By \eqref{eq:t-star-comparison},
    \begin{align}\label{eq:lower-middle-time-comparison}
        \frac{\phi(r)}t\le\frac1{C_*}H_\phi(r).
    \end{align}

    Fix $c_{11}\ge\max\{8/\delta_0,64/\delta_0^2,2\}$, and let $l$ be the largest integer which is not larger than
    $c_{11}\left(1\vee(\phi(r)/t)\right)$.
    Then $l\ge2$ and
    \begin{align}\label{eq:exponential-number-balls}
        \frac{c_{11}}2\left(1\vee\frac{\phi(r)}t\right)\le l\le(c_{11}+1)\left(1\vee\frac{\phi(r)}t\right).
    \end{align}
    Since $H_\phi(r)\ge\log4>1$, \eqref{eq:lower-middle-time-comparison} and \eqref{eq:exponential-number-balls} give
    \[1\le\frac{\delta_0l}{4}\le l\le(c_{11}+1)(1\vee C_*^{-1})H_\phi(r).\]
    By Lemma \ref{lem:local-quadratic-comparison}, with $K=(c_{11}+1)(1\vee C_*^{-1})$ and $m=1$, there exists $h_0>\log4$ so that whenever $H_\phi(r)\ge h_0$,
    \[\phi\left(\frac{4r}{\delta_0l}\right)\le\frac{32\phi(r)}{\delta_0^2l^2}\le\frac tl,\]
    where the last inequality follows from the choice of $c_{11}$ and \eqref{eq:exponential-number-balls}. Consequently,
    \begin{align}\label{eq:intermediate-near-diagonal-step}
        \frac{r}{l}\le\frac{\delta_0}{4}\phi^{-1}\left(\frac tl\right).
    \end{align}

    Let $s:=t/l$.
    Choose equally spaced points $x=x_0,x_1,\ldots,x_l=y$ on the line segment joining $x$ and $y$.
    For $i=1,\ldots,l-1$, let $B_i:=B(x_i,\delta_0\phi^{-1}(s)/8)$.
    For $z_i\in B_i\setminus\N$, with $z_0=x$ and $z_l=y$, it follows from \eqref{eq:intermediate-near-diagonal-step} that
    \begin{align*}
        |z_i-z_{i-1}|
        &\le |z_i-x_i|+|x_i-x_{i-1}|+|x_{i-1}-z_{i-1}|\\
        &\le\frac{\delta_0}{8}\phi^{-1}(s)+\frac{r}{l}+\frac{\delta_0}{8}\phi^{-1}(s)\le \frac{\delta_0}{2}\phi^{-1}(s).
    \end{align*}
    Hence, \eqref{eq:NDL-full} gives
    \[p(s,z_{i-1},z_i)\ge c_1\left(\phi^{-1}(s)\right)^{-d}, \quad i=1,\ldots,l.\]
    This along with the Chapman--Kolmogorov equation yields that
    \begin{align*}
        p(t,x,y)
        &\ge\int_{B_{l-1}}\cdots\int_{B_1}\prod_{i=1}^l p(s,z_{i-1},z_i)\,\d z_1\cdots\d z_{l-1}\\
        &\ge\left(c_1\left(\phi^{-1}(s)\right)^{-d}\right)^l\cdot\prod_{i=1}^{l-1}|B_i|\ge c_{12}\left(\phi^{-1}(s)\right)^{-d}\exp(-c_{13}l)\\
        &\ge c_{14}\left(\phi^{-1}(t)\right)^{-d}\exp\left(-c_{15}\left(1\vee\frac{\phi(r)}t\right)\right),
    \end{align*}
    where we used $\phi^{-1}(s)\le\phi^{-1}(t)$ and \eqref{eq:exponential-number-balls}.
    If $r\ge\phi^{-1}(t)$, then \eqref{phi-scaling} gives
    \[1\le\frac{\phi(r)}t=\frac{\phi(r)}{\phi(\phi^{-1}(t))}\le\frac{r^2}{(\phi^{-1}(t))^2}.\]
    If $\delta_0\phi^{-1}(t)<r<\phi^{-1}(t)$, then $\phi(r)/t<1$ and
    \[1\le\frac{r^2}{\delta_0^2(\phi^{-1}(t))^2}.\]
    Therefore, in either case,
    \[p(t,x,y)\ge c_{14}\left(\phi^{-1}(t)\right)^{-d}\exp\left(-\frac{c_{15}r^2}{\delta_0^2(\phi^{-1}(t))^2}\right).\]
    This proves \eqref{eq:exponential-middle-lower} when $H_\phi(r)\ge h_0$.

    It remains to consider the case $H_\phi(r)<h_0$. Fix $\gamma_1\in(0,\beta_1\wedge2)$. By \eqref{phi-scaling}, there exists a constant $c_{16}>0$ so that
    \[\frac{r}{\phi^{-1}(t)}\le c_{16}\left(1\vee\frac{\phi(r)}t\right)^{1/\gamma_1}\le c_{16}\left(1\vee\frac{h_0}{C_*}\right)^{1/\gamma_1}=:c_{17}.\]
    Here the first inequality follows from the lower scaling inequality when $r\ge\phi^{-1}(t)$, and is immediate when $r<\phi^{-1}(t)$; the second inequality follows from \eqref{eq:lower-middle-time-comparison}.
    Thus,
    \begin{align*}
        \frac{t}{r^d\phi_j(r)}
        &=\left(\phi^{-1}(t)\right)^{-d}\left(\frac{\phi^{-1}(t)}{r}\right)^d\frac{t}{\phi(r)}\frac{\phi(r)}{\phi_j(r)}\ge4c_{17}^{-d}\frac{C_*}{h_0}e^{-h_0}\left(\phi^{-1}(t)\right)^{-d}.
    \end{align*}
    Since $r>\delta_0\phi^{-1}(t)$, \eqref{eq:polynomial-off-diagonal-lower} gives
    \[p(t,x,y)\ge c_{18}\left(\phi^{-1}(t)\right)^{-d},\]
    which also implies \eqref{eq:exponential-middle-lower}. After adjusting the constants, \eqref{eq:exponential-middle-lower} holds whenever $t\ge t_*(r)$.

(4) We prove \eqref{LHK-global}.
    Since $u\mapsto u^2/\phi(u)$ is non-decreasing, we have
    $\phi(r/\delta_0)\le\delta_0^{-2}\phi(r)$.
    Let $C_{15}$ be the constant in Lemma \ref{rmk:t-star-comparison}, and set $C_3:=\delta_0^{-2}\vee(C_{15}C_*/\log4)$.
    By \eqref{eq:t-star-comparison} and $H_\phi\ge\log4$, we have $t_*(r)\le C_3\phi(r)$ for all $r>0$.
    Since $C_3\ge\delta_0^{-2}$, $t\ge C_3\phi(r)$ implies $r\le\delta_0\phi^{-1}(t)$.
        Hence the first estimate in \eqref{LHK-global} follows from \eqref{eq:NDL-full}. The second estimate follows directly from \eqref{eq:exponential-middle-lower}.

    It remains to prove the third estimate.
    Suppose that $0<t\le t_*(r)$.
    If $r\ge\delta_0\phi^{-1}(t)$, then the desired estimate follows from \eqref{eq:polynomial-off-diagonal-lower}.
    We therefore assume that $r<\delta_0\phi^{-1}(t)$.
    Since $\phi$ is increasing and $H_\phi(r)>1$,
    \[t\le t_*(r)\le C_*\phi(r)H_\phi(r).\]
    Fix $\gamma_1\in(0,\beta_1\wedge2)$. By \eqref{phi-scaling}, there exists a constant $c_{19}>0$ so that
    \[\frac{\phi^{-1}(t)}{r}\le c_{19}\left(\frac t{\phi(r)}\right)^{1/\gamma_1}.\]
    Consequently,
    \begin{align*}
        \frac{t(\phi^{-1}(t))^d}{r^d\phi_j(r)}
        &=\left(\frac{\phi^{-1}(t)}{r}\right)^d\frac t{\phi(r)}\frac{\phi(r)}{\phi_j(r)}\le c_{19}^d\left(\frac t{\phi(r)}\right)^{1+d/\gamma_1}\frac{\phi(r)}{\phi_j(r)}\\
        &\le4c_{19}^d C_*^{1+d/\gamma_1}\left(H_\phi(r)\right)^{1+d/\gamma_1}\exp\left(-H_\phi(r)\right)
        \le c_{20},
    \end{align*}
    where in the last inequality we used the fact that
    \[\sup_{u\ge\log4}u^{1+d/\gamma_1}e^{-u}<\infty.\]
    Therefore, \eqref{eq:NDL-full} yields
    \[p(t,x,y)\ge c_1\left(\phi^{-1}(t)\right)^{-d}\ge c_{21}\frac{t}{r^d\phi_j(r)}.\]
    This proves the third estimate in \eqref{LHK-global}. The proof is complete.
\end{proof}

\begin{remark}\label{rmk:why-weighted-poincare}
    We briefly explain why in the present setting we establish heat kernel lower bounds via the weighted Poincar\'e inequalities rather than other approaches.

    One possible approach is to first prove an on-diagonal lower bound
    $p(t,x,x)\ge c_1\left(\phi^{-1}(t)\right)^{-d}$, then derive a near-diagonal lower bound, and finally obtain
      a full off-diagonal lower bound using the L\'evy system formula, the semigroup property and a chaining argument.
      This strategy works well in several pure-jump settings (see, e.g., the proof of \cite[Proposition 5.4]{CKW-Mem}).
    In our setting, the on-diagonal part can be obtained from Lemma \ref{exit-time} and the conservativeness of the process $X$.
    However, a standard approach to get a near-diagonal lower bound is to combine the on-diagonal lower bound with the H\"older continuity of the heat kernel (see, e.g., \cite[Lemma 5.6]{CKW-Mem}).
    The difficulty here is that it usually requires that the scaling function of the jump kernel is the same as the scaling function of the associated process.
    However, in the present diffusion-jump setting, the jump kernel is expressed by $\phi_j$, while the scale function of the process $X$ is $\phi(r)=\phi_c(r)\wedge \phi_{jc}(r)$.
    Thus, this approach does not apply directly.
    Another possible method is to use the stability theory.
    This method is powerful, and has been used in related works (see \cite{CZH,CKW}).
      However, these results do not directly yield the full off-diagonal lower bound in Theorem \ref{LHK}.
    We will study the stability theory of our model in metric measure spaces in a separate paper.

    For these reasons, we instead prove the heat kernel lower bounds by an analytic method, by applying the weighted Poincar\'e inequality.
    More precisely, we establish a weighted Poincar\'e inequality adapted to the diffusion-jump setting (see
    Proposition \ref{prop:mixed-weighted-poincare} and \eqref{eq:mixed-weighted-poincare}), which combines the contributions of the diffusion part and the jump part.
    With this inequality at hand, we can then follow the classical argument to get the near-diagonal lower bound.
    In this way, the classical approach is extended to the present diffusion-jump setting. A similar strategy was used in \cite{CK1} to obtain the short-time heat kernel lower bound for diffusions with stable-like jumps, while our result is valid for all times and covers stable-like jumps.
\end{remark}

\subsection{Proof of Theorem \ref{prop:pure-jump}}\label{subsec:proof-pure-jump}
\begin{proof}[Proof of Theorem $\ref{prop:pure-jump}$]
    We first verify the hypotheses of \cite[Theorem 1.2]{BKKL}.
    The jump kernel in \cite[(1.9)]{BKKL} corresponds to $J/2$ in our normalization. Combining \eqref{phij-small} and \eqref{phij-large} at $r=1$, we see that $\phi_j$ satisfies global weak scaling conditions with lower index $\alpha_1\wedge\beta_1$ and upper index $\alpha_2\vee\beta_2$, as well as the integrability condition $\int_0^1s/\phi_j(s)\,\d s<\infty$ thanks to $\alpha_2<2$.
    	According to \eqref{jump-kernel}, we have
    	\[\sup_x\left(\int_{0<|z|\le1}|z|^2J(x,x+z)\,\d z
    	+\int_{|z|>1}J(x,x+z)\,\d z\right)\le c_1 d\omega_d\left(\int_0^1\frac{s}{\phi_j(s)}\,\d s
    	+\int_1^\infty\frac{\d s}{s\phi_j(s)}\right)<\infty \] and
    	\[J(x+y,x+y+z)\le c_1^2 J(x,x+z),\quad |y|\le1,\ 0<|z|\le1, \]
    	where $c_1$ denotes the comparison constant in \eqref{jump-kernel}. Thus, \cite[Theorem 2.4]{SU} applies to the kernel $J(x,x+z)\,\d z$. Since $C_c^\infty(\R^d)\subset C_c^1(\R^d)$ and $\mathcal E^{(j)}(f,f)<\infty$ for all $f\in C_c^1(\R^d)$, we obtain, with $\mathcal E^{(j)}_1(f,f)=\mathcal E^{(j)}(f,f)+\|f\|_2^2$,
    	\[
    	\overline{C_c^1(\R^d)}^{\,\mathcal E^{(j)}_1}
    	=\{f\in L^2(\R^d;\d x):\mathcal E^{(j)}(f,f)<\infty\}.
    	\]
    The existence and joint continuity of $p_j(t,x,y)$ and the upper bound in \eqref{eq:pure-jump-revised1} follow from \cite[Theorem 1.2, (1.11)]{BKKL}.
    For the lower bound, by \cite[Theorem 1.2, (1.12)]{BKKL}, there exist constants $c_2>0$ and $\delta_0\in(0,1)$ so that for $r=|x-y|>0$,
    \begin{align}\label{pj-low}
    	p_j(t,x,y) \ge c_2(\phi_{jc}^{-1}(t))^{-d} \mathbf 1_{\{r\le\delta_0\phi_{jc}^{-1}(t)\}} +\frac{c_2t}{r^d\phi_j(r)} \mathbf 1_{\{r>\delta_0\phi_{jc}^{-1}(t)\}}.
    \end{align}
To see that the radius constant in \cite[(1.12)]{BKKL} may be decreased to $\delta_0\in(0,1)$, put $s=\phi_{jc}^{-1}(t)$. For $r\ge\delta_0s$, \eqref{phijc-global-scaling} gives
    	\[
    	\phi_j(r)\ge\phi_{jc}(\delta_0s)\ge\delta_0^2t
    	\quad \hbox{ and } \quad
    	\frac{t}{r^d\phi_j(r)}\le\delta_0^{-d-2}s^{-d}.
    	\]
    	Thus the original near-diagonal bound implies the required jump bound on the intervening annulus after decreasing $c_2$.
    The desired lower bound in \eqref{eq:pure-jump-revised1} follows immediately when $r\le\delta_0\phi_{jc}^{-1}(t)$. We therefore assume that $r>\delta_0\phi_{jc}^{-1}(t)$.

    Let $H$ be as defined in \eqref{definition-H}.
    Suppose first that $\phi_{jc}(r)/t\le H(r)$. Then \eqref{eq:lower-middle-time-comparison} holds with $\phi_{jc}$ and $H$ in place of $\phi$ and $H_\phi$, and with $C_*=1$.
    Since Lemma \ref{lem:local-quadratic-comparison} also holds for $\phi_{jc}$ and $H$, we can use \eqref{phijc-global-scaling} and follow the argument for the exponential lower bound in step (3) of the proof of Theorem \ref{LHK}, using \eqref{pj-low} in place of \eqref{eq:NDL-full} and \eqref{eq:polynomial-off-diagonal-lower}, to obtain
    \[
    p_j(t,x,y)\ge c_3(\phi_{jc}^{-1}(t))^{-d} \exp\left(-\frac{c_4r^2}{(\phi_{jc}^{-1}(t))^2}\right).
    \]
    It remains to consider the case $\phi_{jc}(r)/t>H(r)$. Since $H(r)\ge\log4>1$, we have $r>\phi_{jc}^{-1}(t)$. Therefore, by Proposition \ref{prop:phijc-scaling}(1),
    \[ H(r)<\frac{\phi_{jc}(r)}{t}\le\frac{r^2}{(\phi_{jc}^{-1}(t))^2}. \]
    Hence, using $\phi_j(r)=\phi_{jc}(r)e^{H(r)}/4$, we obtain
    \[
    \frac{(\phi_{jc}^{-1}(t))^{-d} \exp\left(-\dfrac{2r^2}{(\phi_{jc}^{-1}(t))^2}\right)}{t/(r^d\phi_j(r))}
    \le \frac14\left(\frac{r}{\phi_{jc}^{-1}(t)}\right)^{d+2}
    \exp\left(-\frac{r^2}{(\phi_{jc}^{-1}(t))^2}\right) \le c_5.
    \]
    Thus, in this case the Gaussian-type term is bounded above by a constant multiple of the jump term.
    Combining the two cases with \eqref{pj-low}, we obtain the lower bound in \eqref{eq:pure-jump-revised1}.
\end{proof}

The proofs of Theorem \ref{HK-main} and Corollary \ref{HK} are given in Subsection \ref{subsec:proof-HK}, after the joint continuity of the heat kernel has been established.

\section{Applications of Heat Kernel Estimates} \label{Applications-of-heat-kernel-estimates}

In this section, we apply the two-sided heat kernel estimates to establish the parabolic Harnack inequality and the H\"older regularity of parabolic functions.
The joint continuity of the heat kernel, the elliptic Harnack inequality and two-sided Green function estimates are also obtained.

\subsection{Parabolic Harnack Inequality and H\"older Continuity}
In this subsection, we establish the parabolic Harnack inequality and the H\"older continuity associated with the process $X$ at the effective space-time scale $\phi$.
Our arguments mainly follow the approach in \cite{CKW} with some necessary modifications.

We first introduce a space-time process $(Z_t)_{t\ge0}:=(V_t,X_t)_{t\ge0}$, where $V_s=V_0-s$.
The law of $Z:=(Z_t)_{t\ge0}$ starting from $(t,x)$
is denoted by $\mathbb P_{(t,x)}$, and $\mathbb E_{(t,x)}$ denotes the corresponding expectation.
For every Borel set $A\subset[0,\infty)\times\R^d$, define $\sigma_A:=\inf\{s>0:Z_s\in A\}$; for every Borel set $D\subset[0,\infty)\times\R^d$, define $\tau_D:=\inf\{s>0:Z_s\notin D\}$.
We say that a real-valued Borel measurable function $h$ on $[0,\infty)\times\R^d$ is parabolic (or caloric) on $D=(a,b)\times B(x_0,r)$ for the process $X$ if there exists a properly exceptional set $\N_h$ associated with the process $X$ so that,
for every relatively compact open subset $U$ of $D$ (written as $U\Subset D$),
\[ \mathbb E_{(t,x)}|h(Z_{\tau_U})|<\infty,\qquad h(t,x)=\mathbb E_{(t,x)}\left[h(Z_{\tau_U})\right] \]
for every $(t,x)\in U\cap\left([0,\infty)\times(\R^d\setminus\N_h)\right)$. See \cite[Definition 1.15(i)]{CKW-Adv}.
In each result below involving a fixed parabolic function $h$, we replace $\N$ by $\N\cup\N_h$ and continue to denote this set by $\N$.
We will also use the following consequence of this definition.
If $U\Subset D$, $(t,x)\in U$ with $x\notin\N_h$, and $\sigma$ is a stopping time with $\sigma\le\tau_U$, then $h(t,x)=\mathbb E_{(t,x)}[h(Z_\sigma)]$.
Indeed, since $\N_h$ is properly exceptional, almost surely the spatial coordinate of $Z$ never visits $\N_h$.
Hence, on $\{\sigma<\tau_U\}$, the strong Markov property and the defining identity in $U$ give $h(Z_\sigma)=\mathbb E_{(t,x)}[h(Z_{\tau_U})\mid\mathcal M_\sigma]$, and on $\{\sigma=\tau_U\}$ this equality is trivial.
Taking expectations yields the claim.
The same identity is used below for exit times from cylinders whose time interval is closed, since such an exit time is dominated by the exit time from a slightly larger relatively compact open cylinder.

\begin{lemma}\label{lem:space-time-hitting}
    For every $\delta\in(0,1]$, there exists a constant $C_1>0$ so that for every $r>0$, $x\in\R^d\setminus\N$, $t\ge\delta\phi(r)$, and every compact set
    $A\subset\left[t-\delta\phi(r),t-\delta\phi(r)/2\right]\times B\left(x,\phi^{-1}\left(\delta\phi(r)/2\right)/2\right)$,
    \begin{align}\label{eq:space-time-hitting}
        \mathbb P_{(t,x)}\left(\sigma_A<\tau_{[t-\delta\phi(r),t]\times B(x,r)}\right)\ge C_1\frac{m(A)}{r^d\phi(r)},
    \end{align}
    where $m$ denotes the Lebesgue measure on $\R^{d+1}$.
\end{lemma}

\begin{proof}
    Let $\delta\in(0,1]$, $r>0$, $x\in\R^d\setminus\N$ and $t\ge\delta\phi(r)$, and let $A$ be a compact set as in the statement.
    We adapt the occupation time argument of \cite[Lemma 4.9(i)]{CKiK2} (see also \cite[Lemma 3.7]{CKW}) to the time interval of length $\delta\phi(r)$.
    For $s\in[0,\infty)$, set $A_s:=\{y\in\R^d:(s,y)\in A\}$ and write $\tau_r:=\tau_{[t-\delta\phi(r),t]\times B(x,r)}=\delta\phi(r)\wedge\tau_{B(x,r)}$.
    Clearly,
    \[ \int_0^{\tau_r}\mathbf 1_A(t-s,X_s)\,\d s\le\delta\phi(r)\mathbf 1_{\{\sigma_A<\tau_r\}}. \]
    Indeed, if $\sigma_A\ge\tau_r$, then the integral on the left-hand side above is equal to zero; if $\sigma_A<\tau_r$, then it is bounded above by $\tau_r\le\delta\phi(r)$.
    Thus, for all $t\ge\delta\phi(r)$, $r>0$ and $x\in\R^d\setminus\N$,
    \begin{align*}
        \delta\phi(r)\mathbb P_{(t,x)}(\sigma_A<\tau_r)
        &\ge\mathbb E_{(t,x)}\left[\int_0^{\tau_r}\mathbf 1_A(t-s,X_s)\,\d s\right]=\mathbb E_{(t,x)}\left[\int_0^{\delta\phi(r)}\mathbf 1_{\{s<\tau_r\}}\mathbf 1_A(t-s,X_s)\,\d s\right]\\
        &=\int_0^{\delta\phi(r)}\mathbb P_{(t,x)}\left(s<\tau_r,\ (t-s,X_s)\in A\right)\,\d s\\
&=\int_{\delta\phi(r)/2}^{\delta\phi(r)}\mathbb P_x\left(s<\tau_{B(x,r)},\ X_s\in A_{t-s}\right)\,\d s\\
        &=\int_{\delta\phi(r)/2}^{\delta\phi(r)}\mathbb P_x\left(X_s^{B(x,r)}\in A_{t-s}\right)\,\d s=\int_{\delta\phi(r)/2}^{\delta\phi(r)}\int_{A_{t-s}}p^{B(x,r)}(s,x,y)\,\d y\,\d s.
    \end{align*}
    Here, in the fourth step we used the condition $A\subset\left[t-\delta\phi(r),t-\delta\phi(r)/2\right]\times B\left(x,\phi^{-1}\left(\delta\phi(r)/2\right)/2\right)$.
    Since $\delta\le1$, for $\delta\phi(r)/2\le s\le\delta\phi(r)$, we have $\phi^{-1}(\delta\phi(r)/2)\le\phi^{-1}(s)\le r$.
    Hence, for every $y\in A_{t-s}\setminus\N$, $y\in B(x,\phi^{-1}(\delta\phi(r)/2)/2)\subset B(x,\phi^{-1}(s)/2)$ and $B(x,\phi^{-1}(s))\subset B(x,r)$.
    Therefore, by Proposition \ref{near-diag-LHK},
    \begin{align*}
        p^{B(x,r)}(s,x,y) \ge p^{B(x,\phi^{-1}(s))}(s,x,y) \ge c_1\left(\phi^{-1}(s)\right)^{-d} \ge c_1r^{-d}.
    \end{align*}
    Consequently,
    \begin{align*}
        \delta\phi(r)\mathbb P_{(t,x)}\left(\sigma_A<\tau_r\right)
        \ge c_1r^{-d}\int_{\delta\phi(r)/2}^{\delta\phi(r)} |A_{t-s}| \,\d s
        =c_1r^{-d}m(A).
    \end{align*}
    Since $\delta\le1$, the desired assertion follows.
\end{proof}

\begin{lemma}\label{lem:exit-comparison}
    Let $\theta\ge1/2$ and $0<\delta<1/2$. Let $0<\delta_0<\delta$ and $0<\delta_1<\delta_2<\delta_3<\delta_4$ so that
    $(\delta_3-\delta_2)\phi(r)\ge\phi(\delta_0r)$ and $\delta_4\phi(r)\le\phi(\delta r)$ for $r>0$.
    For $x_0\in\R^d$, $t_0\ge0$ and $r>0$, set
    \[ Q_1:=(t_0,t_0+\delta_4\phi(r))\times B(x_0,\delta_0^2r),\qquad Q_2:=(t_0,t_0+\delta_4\phi(r))\times B(x_0,r), \]
    and
    \[ Q_3:=\left[t_0+\delta_1\phi(r),t_0+\delta_2\phi(r)\right] \times\left(B(x_0,\delta_0^2r/2)\setminus\N\right), \]
    \[ Q_4:=\left[t_0+\delta_3\phi(r),t_0+\delta_4\phi(r)\right] \times\left(B(x_0,\delta_0^2r/2)\setminus\N\right). \]
    Then there exists a constant $C_2>0$, independent of $x_0$, $t_0$ and $r$,
    such that, for every bounded non-negative Borel measurable function $f$ on $[0,\infty)\times\R^d$ vanishing outside $(t_0,\infty)\times B(x_0,(1+\theta)r)^c$,
    \begin{align}\label{eq:exit-comparison}
        \mathbb E_{(t_1,y_1)}\left[f(Z_{\tau_{Q_1}})\right]\le C_2\mathbb E_{(t_2,y_2)}\left[f(Z_{\tau_{Q_2}})\right]
    \end{align}
    holds for every $(t_1,y_1)\in Q_3$ and $(t_2,y_2)\in Q_4$.
\end{lemma}

\begin{proof}
    Let $x_0$, $t_0$, $r$, $f$, $(t_1,y_1)\in Q_3$ and $(t_2,y_2)\in Q_4$ be as in the statement.
  We adapt the proof of \cite[Lemma 5.3]{CKiK3} to the process with diffusion and jumps.
    Without loss of generality, we may and do assume that $t_0=0$.
For $(t_2,y_2)\in Q_4$ we have
$0<t_2-s<\delta_4\phi(r)$ whenever $0<s<t_2$. Since the infimum defining the exit time is over $s>0$,
\[
 \tau_{Q_2}=t_2\wedge\tau_{B(x_0,r)}
 \quad\mathbb P_{(t_2,y_2)}\text{-a.s.},
\]
including when $t_2=\delta_4\phi(r)$. The analogous identity holds for $Q_1$ and $(t_1,y_1)\in Q_3$.

    We note that, in the diffusion-jump setting, a continuous exit from $B(x_0,r)$ lands on $\partial B(x_0,r)\subset B(x_0,(1+\theta)r)$, where $f$ vanishes.
    Hence, only jumps with $X_{s-}\in\overline{B(x_0,r)}$ and $X_s\in B(x_0,(1+\theta)r)^c$ contribute to $f(Z_{\tau_{Q_2}})$, and we can apply Lemma \ref{lem:levy-system} to jumps from the closed ball.
    The same reasoning applies to the smaller ball in $Q_1$.
    Therefore, for any $(t_2,y_2)\in Q_4$,
    \begin{equation} \label{levy1}\begin{split}
        &\mathbb E_{(t_2,y_2)}\left[f(Z_{\tau_{Q_2}})\right]\\
        &=\mathbb E_{y_2}\left[
        f\left(t_2-(\tau_{B(x_0,r)}\wedge t_2),X_{\tau_{B(x_0,r)}\wedge t_2}\right)\right]\\
        &=\mathbb E_{y_2}\left[
        \int_0^{t_2}\mathbf 1_{\{s_0<\tau_{B(x_0,r)}\}}\,\d s_0
        \int_{B(x_0,(1+\theta)r)^c}f(t_2-s_0,x_1)J(X_{s_0},x_1)\,\d x_1\right]\\
        &=\int_0^{t_2}\d s_0\int_{B(x_0,(1+\theta)r)^c}
        f(t_2-s_0,x_1)\mathbb E_{y_2}\left[
        \mathbf 1_{\{s_0<\tau_{B(x_0,r)}\}}J(X_{s_0},x_1)\right]\d x_1\\
        &=\int_0^{t_2}\d s\int_{B(x_0,(1+\theta)r)^c}
        f(s,x_1)\mathbb E_{y_2}\left[
        \mathbf 1_{\{t_2-s<\tau_{B(x_0,r)}\}}J(X_{t_2-s},x_1)\right]\d x_1\\
        &=\int_0^{t_2}\d s\int_{B(x_0,(1+\theta)r)^c}f(s,x_1)\,\d x_1
        \int_{B(x_0,r)}p^{B(x_0,r)}(t_2-s,y_2,z)J(z,x_1)\,\d z \\
        &\ge\int_0^{t_1}\d s\int_{B(x_0,(1+\theta)r)^c}f(s,x_1)\,\d x_1
        \int_{B(x_0,\delta_0^2r)}p^{B(x_0,r)}(t_2-s,y_2,z)J(z,x_1)\,\d z.
    \end{split} \end{equation} The indicators in the time integrals can be taken with a strict inequality at the exit time, since a single endpoint does not affect integration.
    Since for $s\in[0,t_1]$, $\phi(\delta_0r)\le t_2-t_1\le t_2-s\le t_2\le\phi(\delta r)$, we have $\delta_0r\le\phi^{-1}(t_2-s)\le\delta r<r$.
    Moreover, since $y_2\in B(x_0,\delta_0^2r/2)\setminus\N$ and $\delta_0<1$,
    $|y_2-x_0|<\delta_0^2r/2\le \delta_0r/2\le \phi^{-1}(t_2-s)/2$.
    On the other hand, for every $z\in B(x_0,\delta_0^2r)\setminus\N$, since $\delta_0\le1/2$, $|z-x_0|<\delta_0^2r\le\delta_0r/2\le\phi^{-1}(t_2-s)/2$.
    Furthermore, $B\left(x_0,\phi^{-1}(t_2-s)\right)\subset B(x_0,r)$.
    Thus, by \eqref{domain-monotonicity} and Proposition \ref{near-diag-LHK}, for every $s\in[0,t_1]$ and $z\in B(x_0,\delta_0^2r)\setminus\N$,
    \begin{align*}
        p^{B(x_0,r)}(t_2-s,y_2,z)\ge p^{B(x_0,\phi^{-1}(t_2-s))}(t_2-s,y_2,z)
        \ge c_1\left(\phi^{-1}(t_2-s)\right)^{-d} \ge c_1r^{-d}.
    \end{align*}
    Therefore, the right-hand side of \eqref{levy1} is greater than or equal to
    \begin{align*}
        c_1r^{-d}\int_0^{t_1}\d s\int_{B(x_0,(1+\theta)r)^c}f(s,x_1)\,\d x_1
        \int_{B(x_0,\delta_0^2r)}J(z,x_1)\,\d z.
    \end{align*}
    So the proof is complete once we can obtain that, for every $(t_1,y_1)\in Q_3$,
    \begin{align}\label{eq:exit-comparison-upper}
        \mathbb E_{(t_1,y_1)}\left[f(Z_{\tau_{Q_1}})\right]
        \le c_2r^{-d}\int_0^{t_1}\d s\int_{B(x_0,(1+\theta)r)^c}f(s,x_1)\,\d x_1
        \int_{B(x_0,\delta_0^2r)}J(z,x_1)\,\d z.
    \end{align}

    Similar to the argument above, by using Lemma \ref{lem:levy-system}, we have
    \begin{align*}
        \mathbb E_{(t_1,y_1)}\left[f(Z_{\tau_{Q_1}})\right]
        &=\int_0^{t_1}\d s\int_{B(x_0,(1+\theta)r)^c}f(s,x_1)\,\d x_1
        \int_{B(x_0,\delta_0^2r)} p^{B(x_0,\delta_0^2r)}(t_1-s,y_1,z)J(z,x_1)\,\d z\\
        &=\int_0^{t_1}\d s\int_{B(x_0,\delta_0^2r)} p^{B(x_0,\delta_0^2r)}(t_1-s,y_1,z)\,\d z \int_{B(x_0,(1+\theta)r)^c}f(s,x_1)J(z,x_1)\,\d x_1.
    \end{align*}
 For $0<s<t_1$,
    \begin{align*}
        &\int_{B(x_0,\delta_0^2r)}
        p^{B(x_0,\delta_0^2r)}(t_1-s,y_1,z)\,\d z
        \int_{B(x_0,(1+\theta)r)^c}f(s,x_1)J(z,x_1)\,\d x_1\\
        &=\int_{B(x_0,\delta_0^2r)\setminus B(x_0,3\delta_0^2r/4)}
        p^{B(x_0,\delta_0^2r)}(t_1-s,y_1,z)\,\d z
        \int_{B(x_0,(1+\theta)r)^c}f(s,x_1)J(z,x_1)\,\d x_1\\
        &\quad+\int_{B(x_0,3\delta_0^2r/4)}
        p^{B(x_0,\delta_0^2r)}(t_1-s,y_1,z)\,\d z
        \int_{B(x_0,(1+\theta)r)^c}f(s,x_1)J(z,x_1)\,\d x_1\\
        &=:I_1(s)+I_2(s).
    \end{align*}
    On the one hand, when $z\in\left(B(x_0,\delta_0^2r)\setminus B(x_0,3\delta_0^2r/4)\right)\setminus\N$, we have $\delta_0^2r/4\le |y_1-z|\le 3\delta_0^2r/2$.
    Let $C_{32}\in(0,1)$ be the constant in Proposition \ref{prop:rough-off-diagonal}.
    If $t_1-s\le C_{32}\phi(|y_1-z|)$, then
    \begin{align*}
        p^{B(x_0,\delta_0^2r)}(t_1-s,y_1,z)
        \le p(t_1-s,y_1,z)
        \le\frac{c_3(t_1-s)} {|y_1-z|^d\phi(|y_1-z|)} \le c_3|y_1-z|^{-d}.
    \end{align*}
    If $t_1-s>C_{32}\phi(|y_1-z|)$, then, by \eqref{phi-scaling}, there exists a constant $c_4\in(0,1)$, independent of $s$, $y_1$ and $z$, such that $\phi^{-1}(t_1-s)\ge\phi^{-1}\left(C_{32}\phi(|y_1-z|)\right)\ge c_4|y_1-z|$.
    Hence, by \eqref{domain-monotonicity} and \eqref{on-diag},
    \begin{align*}
        p^{B(x_0,\delta_0^2r)}(t_1-s,y_1,z) \le p(t_1-s,y_1,z)
        \le c_5\left(\phi^{-1}(t_1-s)\right)^{-d} \le c_6|y_1-z|^{-d}.
    \end{align*}
    Thus, in both cases,
    \[ p^{B(x_0,\delta_0^2r)}(t_1-s,y_1,z) \le c_7|y_1-z|^{-d} \le c_8r^{-d}, \]
    where the last inequality follows from $|y_1-z|\ge \delta_0^2r/4$.
    Hence,
    \begin{align*}
        I_1(s)
        &\le c_8r^{-d}\int_{B(x_0,\delta_0^2r)\setminus B(x_0,3\delta_0^2r/4)}\d z
        \int_{B(x_0,(1+\theta)r)^c}f(s,x_1)J(z,x_1)\,\d x_1\\
        &\le c_8r^{-d}\int_{B(x_0,(1+\theta)r)^c}f(s,x_1)\,\d x_1
        \int_{B(x_0,\delta_0^2r)}J(z,x_1)\,\d z.
    \end{align*}
    Therefore, $\int_0^{t_1}I_1(s)\,\d s$ is less than or equal to the right-hand side of \eqref{eq:exit-comparison-upper}, up to a constant multiple.
    On the other hand, let $z\in B(x_0,3\delta_0^2r/4)$ and $x_1\in B(x_0,(1+\theta)r)^c$. Since $\theta\ge1/2$ and $\delta_0\le1/2$,
    \begin{align*}
        |z-x_1| \ge |x_1-x_0|-|z-x_0| \ge (1+\theta)r-\frac{3\delta_0^2r}{4}
        \ge\frac{3r}{2}-\frac{3r}{16} = \frac{21r}{16}.
    \end{align*}
    For every $x_2\in B(z,\delta_0^2r/4)$, $|x_2-z|<\delta_0^2r/4\le r/16
    \le|z-x_1|/21$, and hence $\frac{20}{21}|z-x_1|\le |x_2-x_1|\le\frac{22}{21}|z-x_1|$.
    Therefore, by \eqref{jump-kernel}--\eqref{phij-large}, there exists a constant $c_9>0$ such that for $x_2\in B(z,\delta_0^2r/4)$, $J(z,x_1)\le c_9J(x_2,x_1)$.
    Integrating it over $B(z,\delta_0^2r/4)$ gives
    \begin{align*}
        J(z,x_1)\le c_{10}r^{-d}\int_{B(z,\delta_0^2r/4)}J(x_2,x_1)\,\d x_2
        \le c_{10}r^{-d}\int_{B(x_0,\delta_0^2r)}J(x_2,x_1)\,\d x_2.
    \end{align*}
    It follows that
    \begin{align*}
        \int_{B(x_0,(1+\theta)r)^c}f(s,x_1)J(z,x_1)\,\d x_1
        &\le c_{10}r^{-d} \int_{B(x_0,(1+\theta)r)^c}f(s,x_1) \left(\int_{B(x_0,\delta_0^2r)}J(x_2,x_1)\,\d x_2\right)\d x_1.
    \end{align*}
    Note that the right-hand side of the above inequality does not depend on $z$.
    Multiplying both sides by $p^{B(x_0,\delta_0^2r)}(t_1-s,y_1,z)$ and integrating over $z\in B(x_0,3\delta_0^2r/4)$ and then over $s\in[0,t_1]$, we obtain
    \begin{align*}
         \int_0^{t_1}I_2(s)\,\d s
        &\le c_{10}r^{-d}\int_0^{t_1}\d s \int_{B(x_0,(1+\theta)r)^c}f(s,x_1) \left(\int_{B(x_0,\delta_0^2r)}J(x_2,x_1)\,\d x_2\right)\d x_1\\ &\qquad\times\int_{B(x_0,3\delta_0^2r/4)} p^{B(x_0,\delta_0^2r)}(t_1-s,y_1,z)\,\d z\\
        &\le c_{10}r^{-d}\int_0^{t_1}\d s \int_{B(x_0,(1+\theta)r)^c}f(s,x_1)\,\d x_1 \int_{B(x_0,\delta_0^2r)}J(x_2,x_1)\,\d x_2.
    \end{align*}
    Here we used $\int_{B(x_0,\delta_0^2r)}p^{B(x_0,\delta_0^2r)}(t_1-s,y_1,z)\,\d z\le1$.
    Thus, $\int_0^{t_1}I_2(s)\,\d s$ is also less than or equal to the right-hand side of \eqref{eq:exit-comparison-upper}, up to a constant multiple.
    This proves \eqref{eq:exit-comparison-upper}, and the proof is complete.
\end{proof}

\begin{lemma}\label{lem:time-slice-hitting}
    Let $\delta\in(0,1)$ be such that $4\delta\phi(2r)\le\phi(r)$ for all $r>0$. Then there exists a constant $C_3>0$ so that for every $R>0$, $0<r\le\phi^{-1}(\delta\phi(R)/2)/4$, $x_0\in\R^d$,
    $0\le s<t$ with $\delta\phi(R)/2\le t-s\le4\delta\phi(2R)$,
        $x\in B\left(x_0,\phi^{-1}(\delta\phi(R)/2)/4\right) \setminus\N$ and $z\in B\left(x_0,\phi^{-1}(\delta\phi(R)/2)/2\right)\setminus\N$,
    \begin{align}\label{eq:time-slice-hitting}
        \mathbb P_{(t,z)}\left(\sigma_{U(s,x,r)}\le\tau_{[s,t]\times B(x_0,R)}\right)\ge C_3(r/R)^d,
    \end{align}
    where $U(s,x,r):=\{s\}\times B(x,r)$.
\end{lemma}

\begin{proof}
We use the time-slice argument in the proof of \cite[Lemma 2.6(ii), (2.16)]{CKiK3}. See also \cite[Lemma 4.9(ii)]{CKiK2}. Here the time interval ends at the prescribed hitting time, so we use $\le$ in \eqref{eq:time-slice-hitting}.
    Let $R$, $r$, $x_0$, $s$, $t$, $x$ and $z$ be as in the statement. Note that, under $\mathbb P_{(t,z)}$, the process $Z$ can hit
    $U(s,x,r)$ only at time $t-s$. Since
    $\tau_{[s,t]\times B(x_0,R)}=(t-s)\wedge\tau_{B(x_0,R)}$
    and $B(x,r)\subset B(x_0,R)$, by the right continuity of $X$, we have
    \[ \left\{\sigma_{U(s,x,r)} \le \tau_{[s,t]\times B(x_0,R)}\right\}
    =\left\{t-s<\tau_{B(x_0,R)},\ X_{t-s}\in B(x,r)\right\}. \]
    Hence, the left-hand side of \eqref{eq:time-slice-hitting} is equal to
    \begin{align}\label{eq:time-slice-kernel}
        \mathbb P_z\left(X_{t-s}^{B(x_0,R)}\in B(x,r)\right)
        =\int_{B(x,r)}p^{B(x_0,R)}(t-s,z,y)\,\d y.
    \end{align}
    Since $ \delta\phi(R)/2\le t-s\le4\delta\phi(2R)\le\phi(R) $, we have $ \phi^{-1}(\delta\phi(R)/2)\le\phi^{-1}(t-s)\le R $ and $B\left(x_0,\phi^{-1}(t-s)\right)\subset B(x_0,R)$.
    Moreover, by the assumptions on $r$, $x$ and $z$,
    \[ B(x,r)\cup\{z\} \subset B\left(x_0,\phi^{-1}(\delta\phi(R)/2)/2\right)
    \subset B\left(x_0,\phi^{-1}(t-s)/2\right). \]
    Therefore, for every $y\in B(x,r)\setminus\N\subset B(x_0,\phi^{-1}(t-s)/2)\setminus\N$, by \eqref{domain-monotonicity} and Proposition \ref{near-diag-LHK},
    \begin{align*}
        p^{B(x_0,R)}(t-s,z,y)
        &\ge p^{B(x_0,\phi^{-1}(t-s))}(t-s,z,y) \\
        &\ge c_1\left(\phi^{-1}(t-s)\right)^{-d} \ge c_1R^{-d}.
    \end{align*}
    This along with \eqref{eq:time-slice-kernel} yields that
    \begin{align*}
        \mathbb P_{(t,z)}\left(\sigma_{U(s,x,r)}\le\tau_{[s,t]\times B(x_0,R)}\right) \ge c_1R^{-d}|B(x,r)| \ge c_2(r/R)^d.
    \end{align*}
    This proves \eqref{eq:time-slice-hitting}.
\end{proof}

Having all the three lemmas above at hand, we can establish the following parabolic Harnack inequality. For a characterization with time levels $\phi(b_iR)$, see \cite[Definition 1.15 and Theorem 6.3]{CKW-Adv}. Here we prove the estimate for the equally spaced time levels specified below.

\begin{theorem}\label{thm:PHI}
    There exist constants $\delta\in(0,1)$, $C_4>1$ and $C_5\ge1$ so that for every $x_0\in\R^d$, $t_0\ge0$, $R>0$ and every non-negative function $h$ on $[0,\infty)\times\R^d$ that is parabolic on $Q:=(t_0,t_0+4\delta\phi(C_4R))\times B(x_0,C_4R)$, we have
    \begin{align}\label{eq:PHI-plus}
        \operatorname*{ess\,sup}_{(t,x)\in Q_-}h(t,x)
        \le C_5\operatorname*{ess\,inf}_{(t,x)\in Q_+}h(t,x),
    \end{align}
    where $Q_-:=[t_0+\delta\phi(C_4R),t_0+2\delta\phi(C_4R)]\times B(x_0,R)$ and
    $Q_+:=[t_0+3\delta\phi(C_4R),t_0+4\delta\phi(C_4R))\times B(x_0,R)$.
\end{theorem}

\begin{proof}
    Let $x_0\in\R^d$, $t_0\ge0$, $R>0$ and $h$ be as in the statement, where the constants $\delta$ and $C_4$ are chosen below.
    We follow the proof of \cite[Theorem 4.3]{CKW}; see also the proof of \cite[Proposition 4.3]{CK0} or \cite[Theorem 4.12]{CK}, whose idea is originally due to \cite[Theorem 3.1]{BaL}.
    Fix $\delta_*\in(0,1/2)$.
    By \eqref{phi-scaling}, we can choose $\delta\in(0,1)$ and $\delta_0\in(0,\delta_*)$ sufficiently small so that for all $r>0$,
    \[ \phi(\delta_0r)\le\delta\phi(r),\quad 4\delta\phi(r)\le\phi(\delta_*r),\quad 4\delta\phi(2r)\le\phi(r). \]
    Moreover, there exists $c_1\in(0,1/2)$ such that $\phi^{-1}\left(\delta\phi(r)/2\right)\ge2c_1r$ for all $r>0$.
    Choose $C_4>4$ sufficiently large and set $c_2:=C_4-2$ so that
    \begin{align}\label{choice-C}
        \phi^{-1}\left(\frac{\delta\phi(c_2 R)}{2}\right)\ge8R \quad \text{for all } R>0.
    \end{align}

    Let $C_1,C_2$ and $C_3$ be the constants in Lemmas~\ref{lem:space-time-hitting}, \ref{lem:exit-comparison} and \ref{lem:time-slice-hitting}, respectively. Use $\delta$ in the first and third lemmas. In Lemma~\ref{lem:exit-comparison} use $\delta_*$ in place of $\delta$, with $\delta_j=j\delta$ for $1\le j\le4$ and $\theta=1/2$. Recall that $\omega_d=|B(0,1)|$, and set
    \[
     c_3:=\frac14\wedge\left(\frac{C_1\delta\omega_dc_1^d}{2^{d+3}}\right), \quad \eta:=\frac{c_3}{3},\quad \xi:=\frac13\wedge\frac{\eta}{C_2}.
    \]
We translate time so that $t_0=0$ and put $L=\delta\phi(C_4R)$. Fix any $(t^*,y^*)\in Q_+$ with $y^*\notin\N$. It suffices to prove
    \[
      h(t,x)\le K h(t^*,y^*)\quad ((t,x)\in Q_-,\ x\notin\N)
    \]
    with $K$ independent of the points and of $h$. To reduce the proof to bounded functions, we choose $b$ with $t^*<b<4L$ and set
    \[
     W=(L/4,b)\times B(x_0,(C_4-1)R)\Subset Q.
    \]
    We define $h_n=h\wedge n$ off $W$ and $h_n(w)=\mathbb E_w[(h\wedge n)(Z_{\tau_W})]$ inside $W$ for starting points outside the exceptional set.
 We set it to zero at exceptional starting points in $W$.
    By the strong Markov property $h_n$ is bounded and parabolic in $W$, and $h_n\uparrow h$ in $W$ off the exceptional set by the mean-value identity.
    For $\varepsilon>0$, apply the argument below to
    \[
        \frac{h_n+\varepsilon}{h_n(t^*,y^*)+\varepsilon},
    \]
    denoted temporarily by $h$.
    Thus $h(t^*,y^*)=1$.
    All cylinders on which the mean-value identity is used have closure in $W$.
    The large time slabs stop at $t^*$ and have radius $c_2R$.
    The local cylinders have centers in $B(x_0,2R)$, radii at most $2r<R/4$, and times in $[L/2-\delta\phi(2r),2L+3\delta\phi(r)]\subset(L/4,3L)$ once $K$ is sufficiently large.
    This localization only requires parabolicity inside $W$.

    For $t\ge\delta\phi(r)$, set $Q^\downarrow(t,\delta,x,r):=[t-\delta\phi(r),t]\times B(x,r)$. Note that \[ m\left(Q^\downarrow(t,\delta,x,r)\right)=\delta\omega_dr^d\phi(r). \]
    We claim that there exists a constant $K\ge2$, independent of $R$, $x_0$ and $h$, such that $h(t,x)\le K$ for every $(t,x)\in Q_-$ with $x\notin\N$.
    Suppose this is not true.
    Then there exists $(t_1,x_1)\in Q_-$ with $x_1\notin\N$ such that $h(t_1,x_1)\ge K$.
    We will show that there exist a constant $\beta>0$ and a sequence $\{(t_k,x_k)\}_{k\ge1}$ of points in
    $[t_0+\delta\phi(C_4R)/2,t_0+2\delta\phi(C_4R)]\times B(x_0,2R)\subset Q$ such that $h(t_k,x_k)\ge(1+\beta)^{k-1}K$, which contradicts the assumption that the normalized function is bounded.
    Set \[ r:=RK^{-1/(2(d+2))}, \quad \varrho:=\frac{\delta_0^2r}{2}. \]
    We choose $K$ sufficiently large so that $r<R/8$ and $\phi(2r)<\phi(R)/8$.
    The lower bounds on $K$ imposed throughout the proof are structural.
    They can all be fixed before choosing $(t_1,x_1)$.

    By \eqref{phi-scaling}, $\phi(\varrho)/\phi(R) \ge \left(\varrho/R\right)^2$. Consequently,
    \begin{align}\label{eq:local-cylinder-volume-ratio}
        \frac{m\left(Q^\downarrow(t_1,\delta,x_1,\varrho)\right)}{R^d\phi(R)}
        =\delta\omega_d\left(\frac{\varrho}{R}\right)^d
        \frac{\phi(\varrho)}{\phi(R)}
        \ge\delta\omega_d\left(\frac{\varrho}{R}\right)^{d+2}
        =\delta\omega_d\left(\frac{\delta_0^2}{2}\right)^{d+2}K^{-1/2}.
    \end{align}
    Define $\tilde t:=t_1+\frac52\delta\phi(r)$ and $\tilde U:=\{\tilde t\}\times B(x_1,\varrho)$. Since $(t_1,x_1)\in Q_-$ and $(t^*,y^*)\in Q_+$, $t^*-t_1\ge\delta\phi(C_4R)$.
    Moreover, $\phi(r)\le\phi(R)/8\le\phi(C_4R)/8$, and hence
    \begin{align*}
        t^*-\tilde t = t^*-t_1-\frac52\delta\phi(r)
        \ge\delta\phi(C_4R)-\frac{5}{16}\delta\phi(C_4R) \ge \frac12\delta\phi(C_4R)\ge\frac12\delta\phi(c_2R).
    \end{align*}
    On the other hand, $t^*-\tilde t\le t^*\le4\delta\phi(C_4R)\le4\delta\phi(2c_2 R)$.
    Furthermore, by the choice of $c_2$ (see \eqref{choice-C}), we have
    \[ x_1\in B(x_0,R)\subset B\left(x_0,\frac14\phi^{-1}\left(\frac{\delta\phi(c_2 R)}2\right)\right),\]
    \[ y^*\in B(x_0,R) \subset B\left(x_0,\frac12\phi^{-1}\left(\frac{\delta\phi(c_2R)}2\right)\right), \]
    and
    \[ \varrho=\delta_0^2r/2 < R/64 < 2R \le\frac14\phi^{-1}\left(\frac{\delta\phi(c_2R)}2\right). \]
With the aid of the above estimates and Lemma \ref{lem:time-slice-hitting}, we obtain
    \begin{align}\label{eq:first-time-slice-probability}
        \mathbb P_{(t^*,y^*)}
        \left(\sigma_{\tilde U}
        \le\tau_{[\tilde t,t^*]\times B(x_0,c_2R)}\right)
        \ge C_3\left(\frac{\varrho}{C_4R}\right)^d.
    \end{align}
    If $h\ge\xi K$ on $\tilde U$ for spatial points outside $\N$, then the parabolicity and non-negativity of $h$, together with \eqref{eq:first-time-slice-probability}, would imply
    \begin{align*}
        1 &\ge h(t^*,y^*) =\mathbb E_{(t^*,y^*)}\left[h\left(Z_{\sigma_{\tilde U}\wedge\tau_{[\tilde t,t^*]\times B(x_0,c_2R)}}\right)\right]\\
        &\ge\mathbb E_{(t^*,y^*)}\left[h(Z_{\sigma_{\tilde U}});\,\sigma_{\tilde U}\le\tau_{[\tilde t,t^*]\times B(x_0,c_2R)}\right]\ge\xi K \cdot \mathbb P_{(t^*,y^*)}\left(\sigma_{\tilde U}\le\tau_{[\tilde t,t^*]\times B(x_0,c_2R)}\right)\\
        &\ge\xi KC_3\left(\frac{\varrho}{C_4R}\right)^d
        =\xi KC_3\left(\frac{\delta_0^2r}{2C_4R}\right)^d=\xi C_3\left(\frac{\delta_0^2}{2C_4}\right)^dK\left(\frac{r}{R}\right)^d
        =\xi C_3\left(\frac{\delta_0^2}{2C_4}\right)^dK^{1-d/(2(d+2))}\\
        &=\xi C_3\left(\frac{\delta_0^2}{2C_4}\right)^dK^{(d+4)/(2(d+2))} \ge2.
    \end{align*}
    Here in the last step we increase $K$ if necessary.
    This contradiction implies that there exists $y_1\in B(x_1,\varrho)\setminus\N$ so that
    \begin{align}\label{eq:small-value-on-later-slice}
        h(\tilde t,y_1)<\xi K.
    \end{align}

    We next show that
    \begin{align}\label{eq:PHI-exit-tail}
        \mathbb E_{(t_1,x_1)}\left[h(Z_{\tau_r}); \,X_{\tau_r}\notin B(x_1,3r/2)\right] \le\eta K,
    \end{align}
    where $\tau_r:=\tau_{(t_1-\delta\phi(r),\,t_1+3\delta\phi(r))\times B(x_1,\delta_0^2r)}$.
    We apply Lemma \ref{lem:exit-comparison} with $\delta_*$ in place of $\delta$, $t_0=t_1-\delta\phi(r)$, $\delta_j=j\delta,~ j=1,2,3,4$, and $\theta=1/2$.
    The normalized function is bounded, so we may use $f(s,z)=h(s,z)\mathbf 1_{\{s>t_1-\delta\phi(r)\}}\mathbf 1_{\{z\notin B(x_1,3r/2)\}}$.
    Omitting the bottom time slice has no effect on either far-exit expectation.
    Such an exit at the bottom time would require a jump of positive length at a fixed time, an event of probability zero by \eqref{eq:levy-system}.
    The point $(t_1,x_1)$ belongs to the corresponding set $Q_3=[t_1,\ t_1+\delta\phi(r)]
    \times\left(B\left(x_1,\delta_0^2r/2\right)\setminus\N\right)$, while $(\tilde t,y_1)$ belongs to the corresponding set $Q_4=[t_1+2\delta\phi(r),\ t_1+3\delta\phi(r)] \times\left(B\left(x_1,\delta_0^2r/2\right)\setminus\N\right)$.
    If \eqref{eq:PHI-exit-tail} is not true, then Lemma \ref{lem:exit-comparison} and \eqref{eq:small-value-on-later-slice} would give
    \begin{align*}
        \xi K &>h(\tilde t,y_1) = \mathbb E_{(\tilde t,y_1)}
        \left[h\left(Z_{\tau_{(t_1-\delta\phi(r),\,t_1+3\delta\phi(r))\times B(x_1,r)}}\right)\right]\\
        &\ge\mathbb E_{(\tilde t,y_1)}
        \left[h\left(Z_{\tau_{(t_1-\delta\phi(r),\,t_1+3\delta\phi(r))\times B(x_1,r)}}\right); \,X_{\tau_{(t_1-\delta\phi(r),\,t_1+3\delta\phi(r))
                \times B(x_1,r)}}\notin B(x_1,3r/2)\right]\\
        &\ge C_2^{-1}\mathbb E_{(t_1,x_1)} \left[h(Z_{\tau_r}); \,X_{\tau_r}\notin B(x_1,3r/2)\right]>C_2^{-1}\eta K \ge\xi K,
    \end{align*}
    which is a contradiction. This establishes \eqref{eq:PHI-exit-tail}.

    Define $U_1:=\{t_1\}\times B\left(x_1,c_1\varrho/4\right)$. By Lemma \ref{lem:time-slice-hitting},
    \begin{align}\label{eq:hit-U1}
        \mathbb P_{(t^*,y^*)}\left(\sigma_{U_1}\le\tau_{[t_1,t^*]\times B(x_0,c_2R)}\right)
        \ge C_3\left(\frac{c_1\varrho}{4C_4R}\right)^d.
    \end{align}
    Set
    \[
    \tilde A:= \left\{(s,y)\in\left[t_1-\delta\phi(\varrho),t_1-\frac12\delta\phi(\varrho)\right] \times B\left(x_1,\frac{c_1\varrho}{2}\right): h(s,y)\ge\xi K \right\}
    \]
    and let $A$ be any compact subset of $\tilde A$.
    For every $z\in B(x_1,c_1\varrho/4)$ and every $(s,y)\in A$, we have
    \begin{align*}
        |y-z| &\le|y-x_1|+|z-x_1|
        <\frac{c_1\varrho}{2}+\frac{c_1\varrho}{4} < c_1\varrho \le \frac12\phi^{-1} \left(\frac{\delta\phi(\varrho)}2\right).
    \end{align*}
    Therefore,
    \[A\subset \left[t_1-\delta\phi(\varrho),t_1-\frac12\delta\phi(\varrho)\right]
    \times B\left(z,\frac12\phi^{-1} \left(\frac{\delta\phi(\varrho)}2\right)\right). \]
    Thus, for every $z\in B(x_1,c_1\varrho/4)\setminus\N$, applying Lemma \ref{lem:space-time-hitting} with center $z$ and radius $\varrho$, we obtain
    \begin{align}\label{eq:hit-A-after-U1}
        \mathbb P_{(t_1,z)} \left(\sigma_A < \tau_{Q^\downarrow(t_1,\delta,z,\varrho)}\right)
        \ge C_1\frac{m(A)}{\varrho^d\phi(\varrho)}.
    \end{align}
    Therefore, by the strong Markov property, \eqref{eq:hit-U1}, \eqref{eq:hit-A-after-U1}, and the fact that $h\ge\xi K$ on $A$, we obtain
    \begin{align*}
        1 &\ge h(t^*,y^*) \ge \mathbb E_{(t^*,y^*)}\left[h(Z_{\sigma_{U_1}}); \,\sigma_{U_1}\le\tau_{[t_1,t^*]\times B(x_0,c_2R)}\right]\\
        &\ge \mathbb P_{(t^*,y^*)}\left(\sigma_{U_1}\le\tau_{[t_1,t^*]\times B(x_0,c_2R)}\right)\inf_{z\in B(x_1,c_1\varrho/4)\setminus\N}h(t_1,z)\\
        &\ge \mathbb P_{(t^*,y^*)}\left(\sigma_{U_1}\le\tau_{[t_1,t^*]\times B(x_0,c_2R)}\right)\inf_{z\in B(x_1,c_1\varrho/4)\setminus\N}
        \mathbb E_{(t_1,z)}\left[h(Z_{\sigma_A}); \,\sigma_A<\tau_{Q^\downarrow(t_1,\delta,z,\varrho)}\right]\\
        &\ge C_3\left(\frac{c_1\varrho}{4C_4R}\right)^d\xi KC_1\frac{m(A)}{\varrho^d\phi(\varrho)}
        =\frac{C_1C_3\xi c_1^d}{(4C_4)^d}K\frac{m(A)}{R^d\phi(\varrho)}.
    \end{align*}
    Here, the second and fourth inequalities follow from the parabolicity and non-negativity of $h$.
    Since $A$ is an arbitrary compact subset of $\tilde A$,
    \begin{align}\label{eq:large-set-measure}
        \frac{m(\tilde A)}{R^d\phi(R)} \le \frac{(4C_4)^d}{C_1C_3\xi c_1^dK}.
    \end{align}
    Combining \eqref{eq:large-set-measure} with \eqref{eq:local-cylinder-volume-ratio}, and increasing $K$ if necessary, we obtain
    \begin{align}\label{eq:large-set-small-proportion}
        \frac{m(\tilde A)}{m(Q^\downarrow(t_1,\delta,x_1,\varrho))}
        &\le \frac{(4C_4)^d}{C_1C_3\xi c_1^d\delta\omega_d} \left(\frac{2}{\delta_0^2}\right)^{d+2} K^{-1/2} \le \frac{c_1^d}{2^{d+3}}.
    \end{align}

    Let \[ D:=\left(\left[t_1-\delta\phi(\varrho),t_1-\frac12\delta\phi(\varrho)\right]
    \times B\left(x_1,\frac{c_1\varrho}{2}\right)\right)\setminus\tilde A, \]
    and $M:=\sup_{(s,y)\in Q^\downarrow(t_1,\delta,x_1,3r/2),\,y\notin\N}h(s,y)$.
    By \eqref{eq:large-set-small-proportion},
    \begin{align*}
        \frac{m(D)}{m(Q^\downarrow(t_1,\delta,x_1,\varrho))}
        &=\frac{c_1^d}{2^{d+1}}-\frac{m(\tilde A)}{m(Q^\downarrow(t_1,\delta,x_1,\varrho))}
        \ge \frac{c_1^d}{2^{d+1}}-\frac{c_1^d}{2^{d+3}}
        \ge \frac{c_1^d}{2^{d+2}}.
    \end{align*}
Let $D'$ be a compact subset of $D$ with $m(D')\ge m(D)/2$.
Since $D'$ is compact, we have $Z_{\sigma_{D'}}\in D'$ on the event $\{\sigma_{D'}<\infty\}$, and hence $h(Z_{\sigma_{D'}})<\xi K$ on this event.
Consequently, Lemma \ref{lem:space-time-hitting} and the definition of $c_3$ give
    \begin{align*}
        \mathbb P_{(t_1,x_1)} \left(\sigma_{D'}<\tau_{Q^\downarrow(t_1,\delta,x_1,\varrho)}\right)
        \ge C_1\frac{m(D)/2}{\varrho^d\phi(\varrho)}
        \ge \frac{C_1\delta\omega_dc_1^d}{2^{d+3}} \ge c_3.
    \end{align*}
    Since $Q^\downarrow(t_1,\delta,x_1,\varrho)\subset
    (t_1-\delta\phi(r),t_1+3\delta\phi(r))\times B(x_1,\delta_0^2r)$,
    we conclude that
    \begin{align}\label{eq:D-hit-before-tau-r}
        \mathbb P_{(t_1,x_1)}(\sigma_{D'}<\tau_r)\ge c_3.
    \end{align}
    By the parabolicity of $h$, the fact that $h<\xi K$ on $D'$ and \eqref{eq:PHI-exit-tail}, we have
    \begin{align*}
        K &\le h(t_1,x_1) = \mathbb E_{(t_1,x_1)} \left[h(Z_{\sigma_{D'}\wedge\tau_r})\right]\\
        &=\mathbb E_{(t_1,x_1)}\left[h(Z_{\sigma_{D'}});\,\sigma_{D'}<\tau_r\right] +\mathbb E_{(t_1,x_1)}\left[h(Z_{\tau_r}); \,\sigma_{D'}\ge\tau_r,\,
        X_{\tau_r}\notin B(x_1,3r/2)\right]\\
        &\quad+\mathbb E_{(t_1,x_1)}\left[h(Z_{\tau_r}); \,\sigma_{D'}\ge\tau_r,\,
        X_{\tau_r}\in B(x_1,3r/2)\right]\\
        &\le \xi K\mathbb P_{(t_1,x_1)}(\sigma_{D'}<\tau_r) +\eta K +M\mathbb P_{(t_1,x_1)}(\sigma_{D'}\ge\tau_r).
    \end{align*}
    The probability of $\{\sigma_{D'}\ge\tau_r\}$ is positive, since otherwise we would have $1\le\xi+\eta<1$. Therefore,
    \begin{align*}
        \frac{M}{K}
        &\ge\frac{1-\eta-\xi\mathbb P_{(t_1,x_1)}(\sigma_{D'}<\tau_r)}{\mathbb P_{(t_1,x_1)}(\sigma_{D'}\ge\tau_r)} \ge\frac{1-\eta-\xi c_3}{1-c_3}\ge\frac{1-c_3/3-c_3/3}{1-c_3} =\frac{1-2c_3/3}{1-c_3} =: 1+2\beta,
    \end{align*}
    where $\beta:=c_3/(6(1-c_3))>0$.
    Here, in the second inequality, we used \eqref{eq:D-hit-before-tau-r} and the fact that the function $s\mapsto(1-\eta-\xi s)/(1-s)$ is increasing on $[0,1)$ (thanks to $1-\eta-\xi>0$).
    Consequently, by the definition of $M$, there exists $(t_2,x_2)\in Q^\downarrow(t_1,\delta,x_1,2r)$ with $x_2\notin\N$ such that $h(t_2,x_2)\ge(1+\beta)K=:K_2$.
    In particular, $|x_2-x_1|\le2r$, $0\le t_1-t_2\le\delta\phi(2r)$.

     For the iteration it is enough that $L/2\le t_k\le2L$ and $x_k\in B(x_0,2R)\setminus\N$.
     Indeed, $t^*-t_k\ge L$ and \eqref{choice-C} ensures $B(x_0,2R)\subset B(x_0,\phi^{-1}(\delta\phi(c_2R)/2)/4)$.
     All time-slice and exit comparisons therefore continue to hold with $r_k\le r$.
     The summability conditions below are imposed on $K$ in advance, so these inclusions hold inductively at every step.
    Iterating the procedure above, we can find a sequence $\{(t_k,x_k)\}_{k\ge1}$ in $\left[\frac12\delta\phi(C_4R),2\delta\phi(C_4R)\right]\times B(x_0,2R)$
    in the following way. Applying the above argument with $(t_2,x_2)$ and $K_2$ in place of $(t_1,x_1)$ and $K$, respectively, we find a point
    $(t_3,x_3)\in Q^\downarrow(t_2,\delta,x_2,2r_2)$ with $x_3\notin\N$ so that
    \[ r_2=RK_2^{-1/(2(d+2))} = (1+\beta)^{-1/(2(d+2))}RK^{-1/(2(d+2))}, \]
    and \[ h(t_3,x_3)\ge(1+\beta)K_2=(1+\beta)^2K=:K_3. \]
    We continue this procedure to obtain a sequence $\{(t_k,x_k)\}_{k\ge1}$ with $x_k\notin\N$ for every $k\ge1$ such that
    $(t_{k+1},x_{k+1})\in Q^\downarrow(t_k,\delta,x_k,2r_k)$ with
    \[ K_k:=(1+\beta)^{k-1}K,\quad
    r_k:=RK_k^{-1/(2(d+2))} = (1+\beta)^{-(k-1)/(2(d+2))}RK^{-1/(2(d+2))}, \]
    and
    \[ h(t_{k+1},x_{k+1})\ge(1+\beta)^kK=K_{k+1}. \]
    Since $|x_{k+1}-x_k|\le2r_k$ and $0\le t_k-t_{k+1}\le\delta\phi(2r_k)$,
    the geometric decay of $r_k$ and \eqref{phi-scaling} allow us to choose $K$ sufficiently large, independently of $R$ and $h$, such that
    \[ 2\sum_{k=1}^{\infty}r_k\le R,\quad
    \delta\sum_{k=1}^{\infty}\phi(2r_k)\le\frac12\delta\phi(C_4R). \]
With the aid of this and the fact that $x_1\in B(x_0,R)$ and $t_1\in[\delta\phi(C_4R),2\delta\phi(C_4R)]$, we have
    \[ (t_k,x_k)\in \left[\frac12\delta\phi(C_4R),2\delta\phi(C_4R)\right]\times B(x_0,2R)
    \quad\hbox{for all }k\ge1. \]
    This is a contradiction, because $\lim_{k\to\infty}h(t_k,x_k)=\infty$, while the normalized function is bounded.
We have proved the bound $K$ on $Q_-$ outside $\N$ for the normalized function.
Undoing the normalization gives $h_n(t,x)+\varepsilon\le K(h_n(t^*,y^*)+\varepsilon)$.
Let $\varepsilon\downarrow0$ and then $n\to\infty$.
Taking the essential supremum on $Q_-$ and the essential infimum on $Q_+$ proves \eqref{eq:PHI-plus}, including when the latter infimum is zero.
\end{proof}

We next establish an interior H\"older estimate for bounded parabolic functions, and apply it to obtain a jointly continuous version of the heat kernel $p(t,x,y)$.

\begin{theorem}\label{thm:holder-continuity}
    For every $\delta\in(0,1)$, there exist constants $C_6=C_6(\delta)>0$ and $\kappa\in(0,1]$, where $\kappa$ is independent of $\delta$, such that for every $R>0$, $x_0\in\R^d$, $t_0\ge0$ and every bounded function $h$ on $[0,\infty)\times\R^d$ which is parabolic in $Q(t_0,x_0,\phi(R),R):=(t_0,t_0+\phi(R))\times B(x_0,R)$, after enlarging the properly exceptional set $\N$ if necessary (depending on $h$), we have
    \begin{align}\label{eq:holder-parabolic}
        |h(s,x)-h(t,y)|\le C_6\left(\frac{\phi^{-1}(|t-s|)+|x-y|}{R}\right)^\kappa\|h\|_{\infty,R}
    \end{align}
    for every $s,t\in(t_0+\phi(R)-\phi(\delta R),t_0+\phi(R))$ and $x,y\in B(x_0,\delta R)\setminus\N$, where
    \[ \|h\|_{\infty,R}:=\operatorname*{ess\,sup}_{(s_0,z)\in[t_0,t_0+\phi(R)] \times\R^d}|h(s_0,z)|. \]
    In particular, the heat kernel admits a jointly continuous version, still denoted by $p(t,x,y)$, and there exists a constant $C_7>0$ such that for every $t_0>0$, $s,t\in[t_0,\infty)$ and $x_1,x_2,y_1,y_2\in\R^d$,
    \begin{align}\label{eq:holder-heat-kernel}
        |p(s,x_1,y_1)-p(t,x_2,y_2)| \le C_7\left(\phi^{-1}(t_0)\right)^{-(d+\kappa)}\left(\phi^{-1}(|t-s|)+|x_1-x_2|+|y_1-y_2|\right)^\kappa.
    \end{align}
\end{theorem}

\begin{proof}
    Let $\delta\in(0,1)$, $R>0$, $x_0\in\R^d$ and $t_0\ge0$, and let $h$ be a bounded function which is parabolic in $Q:=Q(t_0,x_0,\phi(R),R)$.
We verify the hypotheses of \cite[Proposition 6.2]{CKW-Adv} for \eqref{eq:holder-parabolic}. Below, $\mathrm{J}_{\Phi,\le}$, $\mathrm{NDL}(\Phi)$ and $\mathrm{E}_\Phi$ denote the conditions with these names in \cite{CKW-Adv}.

To match the normalization in \cite{CKW-Adv}, put $a=\phi(1)$, $\widehat X_s=X_{as}$ and $\Phi(r)=\phi(r)/a$.
We denote by $\widehat{\mathbb E}_x$ the expectation with respect to the law of $\widehat X$ starting from $x$. For an open set $D\subset\R^d$, let $\widehat\tau_D$ be the first exit time of $\widehat X$ from $D$ and $\widehat p^D(t,x,y)$ the Dirichlet heat kernel of $\widehat X$ in $D$. Clearly, $X$ and $\widehat X$ have the same properly exceptional sets.

Take the auxiliary scales in \cite{CKW-Adv} to be
\[
 \Phi_j(r)=\Phi(r),\qquad
 \Phi_c(r)=\begin{cases}
 \Phi(r),&0\le r\le1,\\
 r^2,&r>1.
 \end{cases}
\]
By \eqref{phijc-and-order-2} and \eqref{phi-scaling},
\[
 r^2\le \Phi(r)\le a^{-1}r^2 \quad \hbox{when } 0<r\le1, \quad \hbox{ and } \quad
 \Phi(r)\le r^2\quad \hbox{when } r\ge1.
\]
Thus $\Phi_c\wedge\Phi_j=\Phi$ and, with $c_1=a^{-1}\ge1$,
\[
 c_1^{-1}(R/r)^2\le \Phi_c(R)/\Phi_c(r)\le c_1(R/r)^2,
 \qquad 0<r\le R .
\]
Together with \eqref{phi-scaling} this verifies \cite[(1.10)--(1.11)]{CKW-Adv}. Clearly
Lebesgue measure satisfies both volume doubling and reverse volume doubling.
By \eqref{jump-kernel} and $ a \Phi = \phi\le\phi_{jc}\le\phi_j$,
\[
 aJ(x,y)\le\frac{c_2}{|x-y|^d\Phi(|x-y|)},\qquad x\ne y .
\]
This gives $\mathrm{J}_{\Phi,\le}$, with the factor $1/2$ in \eqref{DF0} absorbed into the constant.
For $0<s\le\Phi(r/2)$, put $b=\Phi^{-1}(s)=\phi^{-1}(as)$. For $x,y\in B(x_0,b/2)\setminus\N$, \eqref{domain-monotonicity} and \eqref{eq:killed-near-diagonal-lower} yield
\[
 \widehat p^{B(x_0,r)}(s,x,y)=p^{B(x_0,r)}(as,x,y)
 \ge p^{B(x_0,b)}(as,x,y)\ge c_3 b^{-d}.
\]
This proves $\mathrm{NDL}(\Phi)$. Hence \cite[Proposition 4.1(ii)]{CKW-Adv} gives $\mathrm{E}_\Phi$, in particular
\[
 \widehat{\mathbb E}_x\widehat\tau_{B(x,r)}
 =a^{-1}\mathbb E_x\tau_{B(x,r)}\le c_4\Phi(r), \qquad r>0,\quad x\in\R^d\setminus\N.
\]
Write $\widehat h(s,x)=h(as,x)$ and $\widehat Z_v=(s-v,X_{av})$ when $\widehat Z_0=(s,x)$.
We denote by $\widehat{\mathbb E}_{(s,x)}$ the expectation with respect to the law of $\widehat Z$ starting from $(s,x)$ and by $\widehat\tau_U$ the first exit time of $\widehat Z$ from an open set $U\subset[0,\infty)\times\R^d$.
For $(s,x)\in U\Subset Q(t_0/a,x_0,\Phi(R),R)$, put $U_a=\{(av,z):(v,z)\in U\}$. Then $U_a\Subset Q(t_0,x_0,\phi(R),R)$ and, off the exceptional set for $h$,
\[
 a\widehat\tau_U=\tau_{U_a},\qquad
 \widehat{\mathbb E}_{(s,x)}\widehat h(\widehat Z_{\widehat\tau_U})
 =\mathbb E_{(as,x)}h(Z_{\tau_{U_a}})=h(as,x)=\widehat h(s,x).
\]
Thus $\widehat h$ is parabolic. Since
\[
 \Phi^{-1}(|t-s|/a)=\phi^{-1}(|t-s|),\qquad
 \operatorname*{ess\,sup}_{[t_0/a,t_0/a+\Phi(R)]\times\R^d}|\widehat h|
 =\|h\|_{\infty,R},
\]
\cite[Proposition 6.2]{CKW-Adv} gives \eqref{eq:holder-parabolic} off a properly exceptional set $\N_{Q,\delta}$ for the given cylinder $Q$ and $\delta$.

For fixed $h$, let $\mathcal O$ be the union of all open cylinders in which $h$ is parabolic.
For $(s,x)\in\mathcal O$, take $r>0$ sufficiently small and put $T=s+\phi(r/2)/2$. Then
\[
 (s,x)\in (T-\phi(r/2),T)\times B(x,r/2)
 \subset (T-\phi(r),T)\times B(x,r)\Subset\mathcal O ,
\]
where the outer cylinder lies in one of the cylinders on which $h$ is parabolic.
Choose a countable subcover of $\mathcal O$ by such inner cylinders and denote the corresponding outer cylinders by $Q_n$. The set
\[
 \widetilde{\N}_h=\N\cup\bigcup_{n\ge1}\N_{Q_n,1/2}
\]
is properly exceptional. On each inner cylinder \eqref{eq:holder-parabolic} implies continuity relative to $\mathcal O\cap([0,\infty)\times(\R^d\setminus\widetilde{\N}_h))$.

Now fix any $Q=Q(t_0,x_0,\phi(R),R)$ as in the theorem and $\delta\in(0,1)$. Put $D=B(x_0,\delta R)$.
For $x,y\in D\setminus\widetilde{\N}_h$ choose
\[
 x_n\in (D\cap B(x,1/n))\setminus(\widetilde{\N}_h\cup\N_{Q,\delta}),
 \qquad
 y_n\in (D\cap B(y,1/n))\setminus(\widetilde{\N}_h\cup\N_{Q,\delta}).
\]
Both sets have positive measure. For $s,t\in(t_0+\phi(R)-\phi(\delta R),t_0+\phi(R))$,
\begin{align*}
 |h(s,x)-h(t,y)|
 &=\lim_{n\to\infty}|h(s,x_n)-h(t,y_n)|\\
 &\le C_6\|h\|_{\infty,R}
 \lim_{n\to\infty}\left(\frac{\phi^{-1}(|t-s|)+|x_n-y_n|}{R}\right)^\kappa\\
 &= C_6\|h\|_{\infty,R}
 \left(\frac{\phi^{-1}(|t-s|)+|x-y|}{R}\right)^\kappa .
\end{align*}
Thus $\widetilde{\N}_h$ works for all $Q$ and $\delta$ simultaneously.

    We next prove \eqref{eq:holder-heat-kernel}.
    Fix $\delta=1/4$ and choose $\varepsilon\in(0,1/4)$ sufficiently small so that $\phi(\varepsilon r)\le\phi(r/4)/4$ for every $r>0$.
    For each fixed $t_0>0$, take $R>0$ such that $\phi(R)=t_0/2$.
    Then $R\asymp\phi^{-1}(t_0)$.
For the rest of the proof, let $\N$ be the properly exceptional set fixed in Subsection \ref{subsec:short-time-UHK}. For this argument, we extend $p(s_0,z,y)$ to be zero when $z\in\N$.
Fix $y\notin\N$ and put $s_1=t_0/4$.
Let $h_y(s_0,z)=p(s_0,z,y)$ for $s_0>s_1$ and zero otherwise.
It is bounded by \eqref{on-diag} and parabolic on $(s_1,\infty)\times\R^d$.
Indeed, if $(s_0,z)\in U\Subset(s_1,\infty)\times\R^d$ and $z\notin\N$, then $\tau_U<s_0-s_1$.
The strong Markov property and the semigroup identity give $h_y(s_0,z)=\mathbb E_z[p(s_1,X_{s_0-s_1},y)]=\mathbb E_{(s_0,z)}[h_y(Z_{\tau_U})]$.
    Let $s,t\in[t_0,\infty)$ and assume without loss of generality that $s\le t$. We first establish the following estimates for all $x_1,x_2\in\R^d\setminus\N$. Suppose first that
    \begin{align}\label{eq:holder-heat-close}
        \phi^{-1}(t-s)+|x_1-x_2|<\varepsilon R.
    \end{align}
    Then $t-s\le\phi(\varepsilon R)\le\phi(R/4)/4$ and $|x_1-x_2|<R/4$. Moreover,
    \begin{align*}
        s,t\in\left(t-\frac34\phi(R/4),\,t+\frac14\phi(R/4)\right).
    \end{align*}
    Since $t\ge t_0=2\phi(R)$, we also have $t+\phi(R/4)/4-\phi(R)>s_1$.
    Thus we may apply \eqref{eq:holder-parabolic} to $h_y$, with $t+\phi(R/4)/4-\phi(R)$, $x_2$, $R$ and $1/4$ in place of $t_0$, $x_0$, $R$ and $\delta$, respectively.
Although $\widetilde{\N}_{h_y}$ may depend on $y$, we have
\[ x_1,x_2\in D:=B(x_2,R/4),\qquad \R^d\setminus\N\subset\bigcup_{k\ge1}K_k^1. \]
Choose $k$ so large that $x_1,x_2,y\in K_k^1$. For $i=1,2$ and $n\ge1$, the support property in Subsection \ref{subsec:short-time-UHK} gives
\begin{align*}
 \big|(K_k^1\cap D\cap B(x_i,1/n))\setminus
  (\N\cup\widetilde{\N}_{h_y})\big|
 &=|F_k\cap G_k^1\cap D\cap B(x_i,1/n)|>0 .
\end{align*}
Choose $z_{i,n}$ in the set on the left. Then $\lim_{n\to\infty}z_{i,n}=x_i$ in $K_k^1\setminus\N$.
By separate continuity on this set and \eqref{eq:holder-parabolic} on the cylinder just chosen,
\begin{align*}
 |p(s,x_1,y)-p(t,x_2,y)|
 &=\lim_{n\to\infty}|h_y(s,z_{1,n})-h_y(t,z_{2,n})|\\
 &\le C_6(1/4)\|h_y\|_{\infty,R}
 \left(\frac{\phi^{-1}(|t-s|)+|x_1-x_2|}{R}\right)^\kappa .
\end{align*}
This holds for every $y\notin\N$ without enlarging $\N$.
    By the heat kernel upper bound,
    \begin{align*}
        \sup_{(s_0,z)\in[t+\phi(R/4)/4-\phi(R),\,t+\phi(R/4)/4]\times\R^d} p(s_0,z,y)
        \le c_5\left(\phi^{-1}(t_0)\right)^{-d}.
    \end{align*}
    Consequently,
    \begin{align}\label{eq:holder-heat-first-variable}
        |p(s,x_1,y)-p(t,x_2,y)|
        &\le c_{6} \left(\phi^{-1}(t_0)\right)^{-d}R^{-\kappa}
        \left(\phi^{-1}(|t-s|)+|x_1-x_2|\right)^\kappa\notag\\
        &\le c_{7} \left(\phi^{-1}(t_0)\right)^{-(d+\kappa)}
        \left(\phi^{-1}(|t-s|)+|x_1-x_2|\right)^\kappa.
    \end{align}
    If \eqref{eq:holder-heat-close} does not hold, then by the heat kernel upper bound,
    \begin{align*}
        |p(s,x_1,y)-p(t,x_2,y)| \le c_{8} \left(\phi^{-1}(t_0)\right)^{-d}
        \le c_{9} \left(\phi^{-1}(t_0)\right)^{-(d+\kappa)}
        \left(\phi^{-1}(|t-s|)+|x_1-x_2|\right)^\kappa.
    \end{align*}
    Hence \eqref{eq:holder-heat-first-variable} holds for every $s,t\in[t_0,\infty)$ and all $x_1,x_2\in\R^d\setminus\N$. By symmetry of $p(t,x,y)$ in $x$ and $y$,
    \begin{align*}
        |p(t,x_2,y_1)-p(t,x_2,y_2)|
        \le c_{10} \left(\phi^{-1}(t_0)\right)^{-(d+\kappa)}|y_1-y_2|^\kappa.
    \end{align*}
    Therefore, by the triangle inequality, for every $s,t\in[t_0,\infty)$ and all $x_1,x_2,y_1,y_2\in\R^d\setminus\N$,
    \begin{align*}
        |p(s,x_1,y_1)-p(t,x_2,y_2)|
        &\le |p(s,x_1,y_1)-p(t,x_2,y_1)|+|p(t,x_2,y_1)-p(t,x_2,y_2)|\\
        &\le c_{11} \left(\phi^{-1}(t_0)\right)^{-(d+\kappa)}
        \left(\phi^{-1}(|t-s|)+|x_1-x_2|+|y_1-y_2|\right)^\kappa.
    \end{align*}
Since $\R^d\setminus\N$ is dense, this uniform estimate extends the heat kernel $p(t,x,y)$ uniquely to all spatial points on each slab $[t_0,\infty)$.
These extensions agree on overlaps and give \eqref{eq:holder-heat-kernel}.
The extension agrees with the original kernel everywhere off $\N$ in both variables.
It replaces the temporary zero extension.
\end{proof}

\begin{remark}\label{rmk:holder}
    We make two comments on Theorem \ref{thm:holder-continuity}.
    \begin{enumerate}
        \item[(i)] Since the heat kernel $p(t,x,y)$ is H\"older continuous, the estimates derived in previous sections for $p(t,x,y)$ hold for every $x,y\in\R^d$.
        Moreover, the exceptional set $\N$ can be taken to be empty. That is, the process $X$ can be refined to start from every point in $\R^d$.
        Indeed, let $P_tf(x):=\int_{\R^d}p(t,x,y)f(y)\,\d y$ for all $x\in\R^d$, and let $C_\infty(\R^d)$ be the space of continuous functions on $\R^d$ vanishing at infinity, equipped with the supremum norm.
Let $c_1$ denote the constant $C_4$ in Lemma~\ref{lem:single-tail} and $c_2$ the constant in \eqref{on-diag}. Fix $t>0$ and take $x_n\notin\N$ with $x_n\to x$. For $R>2\sup_n|x_n|$, \eqref{eq:single-tail} gives
\[
 \sup_n\int_{|z|\ge R}p(t,x_n,z)\,\d z
 \le\frac{c_1t}{\phi(R/2)}.
\]
By \eqref{eq:holder-heat-kernel}, $p(t,x_n,\cdot)$ converges uniformly to $p(t,x,\cdot)$ on $B(0,R)$ as $n\to\infty$. Hence
\[
 1-\frac{c_1t}{\phi(R/2)}
 \le\lim_{n\to\infty}\int_{B(0,R)}p(t,x_n,z)\,\d z
 =\int_{B(0,R)}p(t,x,z)\,\d z\le1 .
\]
Letting $R\to\infty$ yields $\int_{\R^d}p(t,x,z)\,\d z=1$ for every $x\in\R^d$.
     On the other hand, for arbitrary $x_n\to x$, Scheff\'e's lemma now gives, for every bounded Borel function $f$,
\[
    \lim_{n\to\infty}|P_tf(x_n)-P_tf(x)|
    \le \|f\|_\infty\lim_{n\to\infty}\int_{\R^d}|p(t,x_n,z)-p(t,x,z)|\,\d z=0.
\]
This proves the strong Feller property.
For $s,t>0$ and $x,y\in\R^d$, choose $x_n,y_n\notin\N$ with $x_n\to x$ and $y_n\to y$.
By symmetry, \eqref{on-diag} and the preceding $L^1(\R^d;\d z)$ convergence,
\begin{align*}
	&\left|p(t+s,x_n,y_n)-\int_{\R^d}p(t,x,z)p(s,z,y)\,\d z\right|\\*
	&\le c_2(\phi^{-1}(s))^{-d}
	\int_{\R^d}|p(t,x_n,z)-p(t,x,z)|\,\d z\\*
	&\quad+c_2(\phi^{-1}(t))^{-d}
	\int_{\R^d}|p(s,y_n,z)-p(s,y,z)|\,\d z,
\end{align*}
where both terms on the right-hand side tend to zero as $n\to\infty$.
Since $p(t+s,x,y)$ is continuous in $(x,y)$,
the semigroup identity holds for all $x,y\in\R^d$.
We next show that $P_t$ maps $C_\infty(\R^d)$ into itself.
    By the continuity of $p(t,x,y)$, the tail estimate \eqref{eq:single-tail} holds for every $x\in\R^d$, with $\mathbb P_x(|X_t-x|\ge r)$ replaced by $\int_{B(x,r)^c}p(t,x,y)\,\d y$.
By Fatou's lemma and \eqref{eq:single-tail},
\[
 \int_{|z|\ge r}p(t,x,x+z)\,\d z
 \le\liminf_{n\to\infty}\int_{|z|\ge r}p(t,x_n,x_n+z)\,\d z
 \le\frac{c_1t}{\phi(r)}.
\]
For $f\in C_\infty(\R^d)$ it follows that
\begin{align*}
 |P_tf(x)|&\le \sup_{|z|\ge |x|/2}|f(z)|
 +\frac{c_1t\|f\|_\infty}{\phi(|x|/2)},\qquad x\ne0,\\
 \|P_tf-f\|_\infty&\le
 \sup_{|x-z|<r}|f(z)-f(x)|+\frac{2c_1t\|f\|_\infty}{\phi(r)}.
\end{align*}
The first inequality gives $\lim_{|x|\to\infty}P_tf(x)=0$.
Letting $t\downarrow0$ and then $r\downarrow0$ in the second inequality, we use the uniform continuity of $f$.
        Hence $\lim_{t\to0}\sup_{x\in\R^d}|P_tf(x)-f(x)|=0$ for every $f\in C_\infty(\R^d)$.
        Thus, $\{P_t\}_{t\ge0}$ is a Feller semigroup, and by \cite[Theorem A.2.2]{FOT} there is an associated Hunt process which starts from every point in $\R^d$ and has the same law as $X$ for every starting point in $\R^d\setminus\N$.

        \item[(ii)] Since $\phi(r)\asymp r^2$ for $0<r\le1$, Theorem \ref{thm:holder-continuity} implies that, for $0<R\le1$,
        \[ |h(s,x)-h(t,y)|
        \le c_3(\delta)\left(\frac{|t-s|^{1/2}+|x-y|}{R}\right)^\kappa
        \|h\|_{\infty,R}, \]
        under the same conditions on $h$, $s,t,x,y$ as in that theorem.
        This has the same form as the local H\"older estimate in \cite[Theorem 1.2]{CK1} and reflects the diffusive scaling at small scales.
        Theorem \ref{thm:holder-continuity} also applies to all $R>0$, with the space-time scaling described by $\phi$.
    \end{enumerate}
\end{remark}

The parabolic results above have the following elliptic counterparts.
We say that a Borel measurable function $h$ on $\R^d$ is harmonic in an open set $D\subset\R^d$ for the process $X$ if there exists a properly exceptional set $\N_h$ such that, for every relatively compact open subset $U$ of $D$ and every $x\in U\setminus\N_h$, we have $\mathbb E_x\left[|h(X_{\tau_U})|\right]<\infty$ and $h(x)=\mathbb E_x\left[h(X_{\tau_U})\right]$.
As for parabolic functions, we replace $\N$ by $\N\cup\N_h$.

\begin{corollary}\label{cor:EHI}
    Let $C_4$ and $C_5$ be the constants in Theorem $\ref{thm:PHI}$, and, for $\delta\in(0,1)$, let $C_6=C_6(\delta)$ and $\kappa$ be the constants in Theorem $\ref{thm:holder-continuity}$.
    Then the following statements hold for every $x_0\in\R^d$ and $R>0$.
    \begin{enumerate}
        \item[\textup{(i)}] If $h$ is a non-negative function on $\R^d$ which is harmonic in $B(x_0,C_4R)$, then
        \[\operatorname*{ess\,sup}_{x\in B(x_0,R)}h(x)\le C_5\operatorname*{ess\,inf}_{x\in B(x_0,R)}h(x).\]
        \item[\textup{(ii)}] If $h$ is a bounded function on $\R^d$ which is harmonic in $B(x_0,R)$, then, for every $\delta\in(0,1)$ and $x,y\in B(x_0,\delta R)\setminus\N$,
        \[|h(x)-h(y)|\le C_6\left(\frac{|x-y|}{R}\right)^\kappa \|h\|_\infty.\]
    \end{enumerate}
\end{corollary}

\begin{proof}
    Let $x_0\in\R^d$ and $\rho>0$, and let $h$ be a function which is harmonic in $B:=B(x_0,\rho)$ and is either non-negative or bounded.
    Define $\widetilde h(t,x):=h(x)$ for $(t,x)\in[0,\infty)\times\R^d$.
    We claim that $\widetilde h$ is parabolic on $(a,b)\times B$ for all $0\le a<b<\infty$.

    Let $U$ be a relatively compact open subset of $(a,b)\times B$, and let $(t,x)\in U$ with $x\notin\N$.
    Choose a relatively compact open subset $B'$ of $B$ such that $U\subset(a,b)\times B'$.
    Under $\mathbb P_{(t,x)}$, the space-time process is $Z_s=(t-s,X_s)$, and $\sigma:=\tau_U$ is a stopping time of $X$ with $\sigma\le\tau_{B'}$ and $\widetilde h(Z_\sigma)=h(X_\sigma)$.
    On $\{\sigma<\tau_{B'}\}$, harmonicity at $X_\sigma$ and the strong Markov property give the conditional expectation of $h(X_{\tau_{B'}})$.
    On $\{\sigma=\tau_{B'}\}$ the terminal value is already known.
    Thus in both cases
    \[
       h(X_\sigma)=\mathbb E_x[h(X_{\tau_{B'}})\mid\mathcal M_\sigma]
       \quad\mathbb P_x\text{-a.s.}
    \]
    Taking expectations gives
\[
      \mathbb E_{(t,x)}[\widetilde h(Z_\sigma)]
      =\mathbb E_x[h(X_\sigma)]=\mathbb E_x[h(X_{\tau_{B'}})]
      =h(x)=\widetilde h(t,x).
    \]
    This proves the claim.

    (i) Let $\rho=C_4R$ and $h\ge0$.
    By the claim, $\widetilde h$ is parabolic on $(0,4\delta\phi(C_4R))\times B(x_0,C_4R)$, where $\delta$ is the constant in Theorem \ref{thm:PHI}.
    Since $\widetilde h$ does not depend on the time variable, \eqref{eq:PHI-plus} with $t_0=0$ is the desired inequality.

    (ii) Let $\rho=R$, and let $h$ be bounded. By the claim, $\widetilde h$ is parabolic in $Q(0,x_0,\phi(R),R)$. The assertion follows from \eqref{eq:holder-parabolic} with $t_0=0$ and $s=t$, since
    $\|\widetilde h\|_{\infty,R}=\|h\|_\infty$.
\end{proof}

\subsection{Proofs of Theorem \ref{HK-main} and Corollary \ref{HK}}\label{subsec:proof-HK}

Recall the functions $p^{(c)}_a$ and $p^{(j)}$ defined in \eqref{hk-terms}. For $t>0$ and $r>0$, we write
\[u(t,r):=\frac{r^2}{(\phi^{-1}(t))^2},\qquad\text{so that}\qquad p^{(c)}_a(t,r)=(\phi^{-1}(t))^{-d}e^{-a\,u(t,r)}.\]
We first record two elementary comparisons between the jump term and the other two terms.

\begin{lemma}\label{lem:term-comparison}
    Let $t>0$ and $r>0$ satisfy $t\le\phi(r)$. Then
    \begin{equation}\label{jump-vs-on}
        p^{(j)}(t,r)\le4\,(\phi^{-1}(t))^{-d}\,e^{-H_\phi(r)}\le (\phi^{-1}(t))^{-d}.
    \end{equation}
    Moreover, for every $b>0$ and $a>b$, there exists a constant $C_8(a,b)>0$ such that, if in addition $t\le b\phi(r)/H_\phi(r)$, then
    \begin{equation}\label{exp-vs-jump}
        p^{(c)}_a(t,r)\le C_8(a,b)\,p^{(j)}(t,r).
    \end{equation}
\end{lemma}

\begin{proof}
    Let $t>0$ and $r>0$ satisfy $t\le\phi(r)$, and write $u=u(t,r)$.
    Then $\phi^{-1}(t)\le r$, and so $r^{-d}\le (\phi^{-1}(t))^{-d}$.
    Since $\phi_j(r)=\phi(r)e^{H_\phi(r)}/4$ and $H_\phi(r)\ge\log4$,
    \[p^{(j)}(t,r)=\frac{4t}{\phi(r)}\,r^{-d}e^{-H_\phi(r)}\le4\,(\phi^{-1}(t))^{-d}\,e^{-H_\phi(r)}\le (\phi^{-1}(t))^{-d}.\]
    Next, let $a>b>0$, and suppose in addition that $t\le b\phi(r)/H_\phi(r)$. By \eqref{phi-scaling}, $u\ge\phi(r)/t\ge H_\phi(r)/b$. Therefore,
    \[\frac{p^{(c)}_a(t,r)}{p^{(j)}(t,r)}=u^{d/2}\,\frac{\phi_j(r)}{t}\,e^{-au}=\frac14u^{d/2}\,\frac{\phi(r)}{t}\,e^{H_\phi(r)-au}\le\frac14u^{d/2+1}e^{-(a-b)u}\le C_8(a,b),\]
    where $C_8(a,b):=\frac14\sup_{v>0}v^{d/2+1}e^{-(a-b)v}<\infty$.
\end{proof}

We now present the proof of Theorem \ref{HK-main}, and then use it to derive Corollary \ref{HK}.

\begin{proof}[Proof of Theorem $\ref{HK-main}$]
    We use superscripts $U$ and $L$ to distinguish the constants in Theorems~\ref{UHK} and~\ref{LHK}, respectively. Let $C_1^U$ and $C_2^U$ be the constants in Theorem~\ref{UHK}, fix $C_*:=C_1^U$, and let $C_3^U$ and $C_4^U$ be the corresponding constants.
    Let $C_1^L$, $C_2^L$ and $C_3^L$ be the constants in Theorem \ref{LHK} associated with the same $C_*$.
    Recall that $t_*(r)\le C_2^U\phi(r)\le\phi(r)$ for all $r>0$, and that $C_3^L\ge1$.
    By Theorem \ref{thm:holder-continuity}, the heat kernel has a jointly continuous version on $(0,\infty)\times\R^d\times\R^d$, which we use from now on.

    Let $t>0$ and $x,y\in\R^d\setminus\N$ with $x\ne y$, and write $r=|x-y|$.

By \eqref{on-diag}, $p(t,x,y)\le c_1(\phi^{-1}(t))^{-d}$.
By Theorem \ref{UHK}, $p(t,x,y)\le C_3^Up^{(j)}(t,r)$ if $t\le t_*(r)$, and $p(t,x,y)\le C_3^Up^{(c)}_{C_4^U}(t,r)$ if $t_*(r)\le t\le C_2^U\phi(r)$.
If $t\ge C_2^U\phi(r)$, then, by \eqref{phi-scaling}, $u(t,r)\le c_2$ for a constant $c_2>0$, and hence $p(t,x,y)\le C_3^U(\phi^{-1}(t))^{-d}\le C_3^Ue^{C_4^Uc_2}p^{(c)}_{C_4^U}(t,r)$.
Consequently,
    \[p(t,x,y)\le c_3\left[(\phi^{-1}(t))^{-d}\wedge\left(p^{(c)}_{C_4^U}(t,r)+p^{(j)}(t,r)\right)\right].\]

By \eqref{eq:NDL-full} and \eqref{eq:polynomial-off-diagonal-lower}, there exist constants $\delta_0\in(0,1/2)$ and $c_4>0$ such that $p(t,x,y)\ge c_4(\phi^{-1}(t))^{-d}$ if $r\le\delta_0\phi^{-1}(t)$, and $p(t,x,y)\ge c_4p^{(j)}(t,r)$ if $r\ge\delta_0\phi^{-1}(t)$. Hence
    \begin{equation}\label{unified-lower-1}
        p(t,x,y)\ge c_4\left((\phi^{-1}(t))^{-d}\wedge p^{(j)}(t,r)\right).
    \end{equation}
    Let $C_{15}$ be the constant in Lemma \ref{rmk:t-star-comparison}. We next prove that, with $b:=C_{15}C_*$ and $a_0:=C_2^L\vee(b+1)$,
    \begin{equation}\label{unified-lower-2}
        p(t,x,y)\ge c_5\,p^{(c)}_{a_0}(t,r).
    \end{equation}
    If $t\ge C_3^L\phi(r)$, then Theorem \ref{LHK} gives $p(t,x,y)\ge C_1^L(\phi^{-1}(t))^{-d}\ge C_1^Lp^{(c)}_{a_0}(t,r)$.
    If $t_*(r)\le t\le C_3^L\phi(r)$, then Theorem \ref{LHK} gives $p(t,x,y)\ge C_1^Lp^{(c)}_{C_2^L}(t,r)\ge C_1^Lp^{(c)}_{a_0}(t,r)$.
    If $t\le t_*(r)$, then $t\le\phi(r)$ and, by \eqref{eq:t-star-comparison}, $t\le b\phi(r)/H_\phi(r)$.
    Hence, by Theorem \ref{LHK} and \eqref{exp-vs-jump},
    \[p(t,x,y)\ge C_1^Lp^{(j)}(t,r)\ge\frac{C_1^L}{C_8(b+1,b)}\,p^{(c)}_{b+1}(t,r)\ge\frac{C_1^L}{C_8(b+1,b)}\,p^{(c)}_{a_0}(t,r).\]
    This proves \eqref{unified-lower-2}. Since
    \[(\phi^{-1}(t))^{-d}\wedge\left(p^{(c)}_{a_0}(t,r)+p^{(j)}(t,r)\right)\le p^{(c)}_{a_0}(t,r)+\bigl((\phi^{-1}(t))^{-d}\wedge p^{(j)}(t,r)\bigr),\]
    the lower bound in \eqref{HK-unified} follows from \eqref{unified-lower-1} and \eqref{unified-lower-2}.

Let $t>0$ and $x,y\in\R^d$.
Since $\N$ has zero Lebesgue measure, there exists a sequence $\{v_n\}_{n\ge1}\subset\R^d$ with $\lim_{n\to\infty}v_n=0$ such that $x+v_n\notin\N$ and $y+v_n\notin\N$ for every $n\ge1$.
The bounds in \eqref{HK-unified} depend on the space variables only through $r=|x-y|=|(x+v_n)-(y+v_n)|$.
Hence, if $x\ne y$, the estimates for $p(t,x+v_n,y+v_n)$ and the continuity of the heat kernel yield \eqref{HK-unified} for $p(t,x,y)$.
If $x=y$, then both sides of \eqref{HK-unified} are multiples of $(\phi^{-1}(t))^{-d}$, and the assertion follows in the same way from \eqref{on-diag} and \eqref{eq:NDL-full}.
\end{proof}

\begin{proof}[Proof of Corollary $\ref{HK}$]
    Let $C_1,\ldots,C_4$ be the constants in Theorem~\ref{HK-main} and $C_{15}$ the constant in Lemma~\ref{rmk:t-star-comparison}. We choose the constant $C_6$ of Corollary~\ref{HK} at the end of the proof. Set
    \[C_5:=\frac{1}{C_{15}}\left(\log4\wedge\frac{C_4}2\right).\]
    Let $C_*\in(0,C_5]$ and set $b:=C_{15}C_*$, so that $b\le\log4$ and $b\le C_4/2$. By \eqref{eq:t-star-comparison} and $H_\phi\ge\log4$,
    \begin{equation}\label{tstar-b}
        C_*\frac{\phi(r)}{H_\phi(r)}\le t_*(r)\le b\frac{\phi(r)}{H_\phi(r)}\le\phi(r),\quad r>0.
    \end{equation}
    Let $t>0$ and $x,y\in\R^d$. The case $x=y$ is contained in Theorem \ref{HK-main}, so we assume that $x\ne y$, and we write $r=|x-y|$ and $u=u(t,r)$.

(1) {\it Case: $t\ge\phi(r)$.}\,\, Then $u\le1$, and so $e^{-a}(\phi^{-1}(t))^{-d}\le p^{(c)}_a(t,r)\le (\phi^{-1}(t))^{-d}$ for every $a>0$. Hence, by \eqref{HK-unified},
    \[C_1e^{-C_2}(\phi^{-1}(t))^{-d}\le p(t,x,y)\le C_3\,(\phi^{-1}(t))^{-d}.\]
    This proves the first estimate in \eqref{HK-global} for $t\ge\phi(r)$.

(2) {\it Case: $t_*(r)\le t\le\phi(r)$.}\,\,
Since $p^{(c)}_{C_2}(t,r)\le (\phi^{-1}(t))^{-d}$, the lower bound in \eqref{HK-unified} gives $p(t,x,y)\ge C_1p^{(c)}_{C_2}(t,r)$.
For the upper bound, note that $t\ge C_*\phi(r)/H_\phi(r)$ by \eqref{tstar-b}.
Hence, by Lemma \ref{lem:phase-comparison} with $a=C_*$, there exists a constant $c_1\ge1$ such that $u\le c_1\phi(r)/t\le(c_1/C_*)H_\phi(r)$.
Together with \eqref{jump-vs-on}, this gives
    \[p^{(j)}(t,r)\le4\,(\phi^{-1}(t))^{-d}\,e^{-H_\phi(r)}\le4\,p^{(c)}_{C_*/c_1}(t,r).\]
    Therefore, by \eqref{HK-unified}, $p(t,x,y)\le5C_3p^{(c)}_{C_8}(t,r)$ with $C_8:=C_4\wedge(C_*/c_1)$. We may take $C_7:=C_2\vee C_8$ in the lower bound.
    Together with the preceding case, this proves the first estimate in \eqref{HK-global} for all $t\ge t_*(r)$.

(3) {\it Case: $t\le t_*(r)$.}\,\, By \eqref{tstar-b}, we have $t\le\phi(r)$ and $t\le b\phi(r)/H_\phi(r)$. Write $c_2$ for the constant in \eqref{exp-vs-jump} with $a=C_4$. Since $C_4>b$, \eqref{exp-vs-jump} and \eqref{HK-unified} give
    \[p(t,x,y)\le C_3\left(p^{(c)}_{C_4}(t,r)+p^{(j)}(t,r)\right)\le C_3\left(c_2+1\right)p^{(j)}(t,r).\]
    On the other hand, by \eqref{jump-vs-on}, $(\phi^{-1}(t))^{-d}\wedge p^{(j)}(t,r)=p^{(j)}(t,r)$, and so the lower bound in \eqref{HK-unified} gives $p(t,x,y)\ge C_1p^{(j)}(t,r)$.
    This proves the second estimate in \eqref{HK-global}.
   We choose $C_6$ large enough to cover all three cases.
\end{proof}

\subsection{Two-Sided Green Function Estimates}

In this subsection, the dimension $d\ge1$ is arbitrary. Define the Green function of $X$ by
\[ G(x,y):=\int_0^\infty p(t,x,y)\,\d t\in(0,\infty], \quad x,y\in\R^d,~ x\ne y. \]

For $r>0$, set
\begin{equation}\label{green-profile}
    g_d(r):=\int_{\phi(r)}^\infty\left(\phi^{-1}(t)\right)^{-d}\,\d t\in(0,\infty].
\end{equation}
Since $(\phi^{-1}(t))^{-d}$ is bounded on $[\varepsilon,\infty)$ for every $\varepsilon>0$, the function $g_d$ is finite everywhere if and only if
\begin{equation}\label{transience-condition}
    \int_1^\infty\left(\phi^{-1}(t)\right)^{-d}\,\d t<\infty,
\end{equation}
and otherwise $g_d\equiv\infty$.

The following result is a consequence of the two-sided heat kernel estimates.

\begin{theorem}\label{thm:green-function}
    The following statements hold.
    \begin{enumerate}
        \item[\textup{(i)}] For every $d\ge1$, there exists a constant $C_9\ge1$ such that for every $x,y\in\R^d$ with $x\ne y$,
        \begin{align}\label{eq:green-general}
            C_9^{-1}g_d(|x-y|) \le G(x,y) \le C_9\,g_d(|x-y|).
        \end{align}
        In particular, $G(x,y)<\infty$ for all $x\ne y$ if \eqref{transience-condition} holds, and $G(x,y)=\infty$ for all $x\ne y$ otherwise.
        \item[\textup{(ii)}] If $d\ge3$, then there exists a constant $C_{10}\ge1$ such that for every $x,y\in\R^d$ with $x\ne y$,
        \begin{align}\label{eq:green-function}
            C_{10}^{-1}\frac{\phi(|x-y|)}{|x-y|^d} \le G(x,y) \le C_{10}\frac{\phi(|x-y|)}{|x-y|^d}.
        \end{align}
        Equivalently,
        \[ G(x,y)\asymp \frac{1}{|x-y|^{d-2}} \wedge \frac{\phi_{jc}(|x-y|)}{|x-y|^d}. \]
        \item[\textup{(iii)}] If $d\in\{1,2\}$ and $\beta_2<d$, then \eqref{transience-condition} holds, and
        \[G(x,y)\asymp\begin{cases}
            \dfrac{\phi_j(|x-y|)}{|x-y|^d}&\hbox{for }|x-y|>1,\\[3mm]
            \log\dfrac{e}{|x-y|}&\hbox{for }0<|x-y|\le1\hbox{ and }d=2,\\[3mm]
            1&\hbox{for }0<|x-y|\le1\hbox{ and }d=1.
        \end{cases}\]
        \item[\textup{(iv)}]
                If $d=1$ and $\beta_1\ge1$, or if $d=2$ and $\beta_1\ge2$,
            then \eqref{transience-condition} fails, and so $G(x,y)=\infty$ for all $x\ne y$.
    \end{enumerate}
\end{theorem}

\begin{proof}
We use the time decomposition in the proof of \cite[Corollary 1.3]{BKKL}, retaining the integral $g_d(r)$ in part~\textup{(i)}.
    Let $x,y\in\R^d$ with $x\ne y$, and write $r=|x-y|$.
    Recall that the heat kernel $p(t,x,y)$ is jointly continuous by Theorem \ref{thm:holder-continuity}, so that the estimates \eqref{on-diag}, \eqref{rough-off-diagonal} and \eqref{eq:near-diagonal-lower} hold for all points of $\R^d$.
    We shall repeatedly use the scaling relation \eqref{phi-scaling}.

    (i) We first prove the upper bound in \eqref{eq:green-general}. Let $C_{32}\in(0,1)$ be the constant in Proposition \ref{prop:rough-off-diagonal}. Then
    \begin{align}\label{eq:green-small-time}
        \int_0^{C_{32}\phi(r)}p(t,x,y)\,\d t &\le \frac{c_1}{r^d\phi(r)}\int_0^{C_{32}\phi(r)}t\,\d t \le c_2\frac{\phi(r)}{r^d}.
    \end{align}
    Next, note that \eqref{phi-scaling} implies that there exists $c_3>0$ such that $\phi^{-1}(C_{32}\phi(r))\ge c_3r$. Hence, by \eqref{on-diag},
    \begin{align}\label{eq:green-middle-time}
        \int_{C_{32}\phi(r)}^{\phi(r)}p(t,x,y)\,\d t &\le c_4\int_{C_{32}\phi(r)}^{\phi(r)}\left(\phi^{-1}(t)\right)^{-d}\,\d t \le c_5\frac{\phi(r)}{r^d}.
    \end{align}

    Moreover, by the on-diagonal upper bound,
    \begin{align}\label{eq:green-large-time}
        \int_{\phi(r)}^\infty p(t,x,y)\,\d t\le c_6\,g_d(r).
    \end{align}
    On the other hand, by \eqref{phi-scaling}, there exists a constant $c_7>1$ such that $\phi(c_7s)\ge2\phi(s)$ for all $s>0$. Hence $\phi^{-1}(t)\le c_7r$ for $\phi(r)\le t\le2\phi(r)$, and so
    \begin{align}\label{eq:green-profile-lower}
        g_d(r)\ge\int_{\phi(r)}^{2\phi(r)}\left(\phi^{-1}(t)\right)^{-d}\,\d t\ge c_7^{-d}\frac{\phi(r)}{r^d}.
    \end{align}
    Combining \eqref{eq:green-small-time}--\eqref{eq:green-profile-lower}, we obtain the upper bound in \eqref{eq:green-general}.

  By Proposition \ref{near-diag-LHK}, there exist constants $c_8>0$ and $\delta_0\in(0,1/2)$ such that $p(t,x,y)\ge c_8\left(\phi^{-1}(t)\right)^{-d}$ whenever $r\le\delta_0\phi^{-1}(t)$.
    By \eqref{phi-scaling}, $\phi(r/\delta_0)\le c_9\phi(r)$ with $c_9:=\delta_0^{-2}$.
    Therefore, if $t\ge c_9\phi(r)$, then $r\le\delta_0\phi^{-1}(t)$, and hence
    \begin{align}\label{eq:green-lower-1}
        G(x,y)\ge c_8\int_{c_9\phi(r)}^\infty\left(\phi^{-1}(t)\right)^{-d}\,\d t.
    \end{align}
    In particular, $G(x,y)=\infty$ if \eqref{transience-condition} fails.
    Suppose that \eqref{transience-condition} holds.
    By \eqref{phi-scaling} again, there exists a constant $c_{10}>1$ such that $\phi^{-1}(t)\le c_{10}r$ for $c_9\phi(r)\le t\le2c_9\phi(r)$.
    Hence, by \eqref{eq:green-lower-1}, $G(x,y)\ge c_{11}\phi(r)/r^d$.
    Since $\phi^{-1}(t)\ge r$ for $t\ge\phi(r)$, it follows from \eqref{eq:green-lower-1} that
    \[g_d(r)\le c_9\frac{\phi(r)}{r^d}+\int_{c_9\phi(r)}^\infty\left(\phi^{-1}(t)\right)^{-d}\,\d t\le\left(\frac{c_9}{c_{11}}+\frac1{c_8}\right)G(x,y).\]
    This proves the lower bound in \eqref{eq:green-general}.

    (ii) Let $d\ge3$. When $t\ge\phi(r)$, \eqref{phi-scaling} gives that
    \[ \frac{t}{\phi(r)}=\frac{\phi(\phi^{-1}(t))}{\phi(r)} \le\left(\frac{\phi^{-1}(t)}{r}\right)^2, \qquad\text{and therefore}\qquad \left(\phi^{-1}(t)\right)^{-d}\le r^{-d}\left(\frac{t}{\phi(r)}\right)^{-d/2}. \]
    Making the change of variables $u=t/\phi(r)$, we obtain
    \begin{align*}
        g_d(r)
        \le r^{-d}\int_{\phi(r)}^\infty\left(\frac{t}{\phi(r)}\right)^{-d/2}\,\d t
        =\frac{\phi(r)}{r^d}\int_1^\infty u^{-d/2}\,\d u \le c_{12}\frac{\phi(r)}{r^d},
    \end{align*}
    where the last integral is finite since $d\ge3$.
    Together with \eqref{eq:green-profile-lower} and \eqref{eq:green-general}, this yields \eqref{eq:green-function}.
    The equivalent form follows from $\phi(r)=r^2\wedge\phi_{jc}(r)$.

    (iii) Let $d\in\{1,2\}$ and $\beta_2<d$.
    Then $\beta_2<2$, and, by \eqref{beta<2-large-scaling} and \eqref{phijc-and-order-2}, $\phi(s)\asymp\phi_{jc}(s)\asymp\phi_j(s)$ for $s\ge1$.
    Hence, by \eqref{phij-large}, there exists a constant $c_{13}\ge1$ such that $\phi(R)/\phi(s)\le c_{13}(R/s)^{\beta_2}$ for $1\le s\le R$.
    Let $r\ge1$.
    For $t\ge\phi(r)$, this gives $\phi^{-1}(t)\ge r\left(t/(c_{13}\phi(r))\right)^{1/\beta_2}$, and therefore
    \[g_d(r)\le c_{14}\,r^{-d}\int_{\phi(r)}^\infty\left(\frac{t}{\phi(r)}\right)^{-d/\beta_2}\,\d t=c_{14}\frac{\phi(r)}{r^d}\int_1^\infty u^{-d/\beta_2}\,\d u\le c_{15}\frac{\phi(r)}{r^d},\]
    where the last integral is finite since $d>\beta_2$.
    In particular, \eqref{transience-condition} holds.
    Together with \eqref{eq:green-profile-lower}, we get $g_d(r)\asymp\phi(r)/r^d\asymp\phi_j(r)/r^d$ for $r\ge1$.
    Next, let $0<r\le1$. Then
    \[g_d(r)=\int_{\phi(r)}^{\phi(1)}\left(\phi^{-1}(t)\right)^{-d}\,\d t+g_d(1),\]
    where $0<g_d(1)<\infty$.
Since $\phi^{-1}(t)\asymp\sqrt t$ for $0<t\le\phi(1)$, we have
\begin{align*}
 g_1(r)&\asymp 1+\int_{\phi(r)}^{\phi(1)} t^{-1/2}\,\d t
 =1+2\left(\sqrt{\phi(1)}-\sqrt{\phi(r)}\right)\asymp1,\quad\beta_2<1,
\end{align*}
and
\[ g_2(r)\asymp 1+\int_{\phi(r)}^{\phi(1)}\frac{\d t}{t}
 =1+\log\frac{\phi(1)}{\phi(r)}\asymp\log(e/r),\quad\beta_2<2, \]
where the last comparison follows from \eqref{phi-scaling} with $R=1$.
    The assertion now follows from \eqref{eq:green-general}.

(iv) Suppose first that $d=1$ and $\beta_1>1$.
Fix $\gamma_1\in(1,\beta_1\wedge2)$.
By the lower bound in \eqref{phi-scaling}, there exists a constant $c_{16}>0$ such that $\phi(R)\ge c_{16}\,R^{\gamma_1}$ for $R\ge1$, and so $\phi^{-1}(t)\le c_{17}t^{1/\gamma_1}$ for $t\ge\phi(1)$.
Hence $(\phi^{-1}(t))^{-1}\ge c_{17}^{-1}t^{-1/\gamma_1}$ for $t\ge\phi(1)$, which is not integrable at infinity.
If $d=1$ and $\beta_1=1$, then by \eqref{beta1<2-large-scaling} with $r=1$, we have $\phi(R)=R^2\wedge\phi_{jc}(R)\ge c_{18}R$ for $R\ge1$, and hence $(\phi^{-1}(t))^{-1}\ge c_{18}/t$ for $t\ge\phi(1)$, which is again not integrable at infinity.

Suppose next that $d=2$ and $\beta_1\ge2$.
By \eqref{beta1=2-large-scaling} with $r=1$ if $\beta_1=2$, and by \eqref{beta1>2-large-scaling} if $\beta_1>2$, we have $\phi_{jc}(R)\ge c_{19}R^2/(1+\log R)$ for $R\ge1$. So, $\phi(R)=R^2\wedge\phi_{jc}(R)\ge c_{20}R^2/(1+\log R)$ for $R\ge1$.
On the other hand, for $R=\phi^{-1}(t)\ge1$, \eqref{phi-scaling} with $\gamma_1=1$ and the constant $C_{11}$ therein gives $R\le t/(C_{11}\phi(1))$, so $1+\log R\le 1+\log(t/(C_{11}\phi(1)))\le (2+|\log(C_{11}\phi(1))|)\log(e+t)$.
Consequently, $\phi^{-1}(t)\le c_{21}\sqrt{t\log(e+t)}$ for $t\ge\phi(1)$, and
\[\int_{\phi(1)}^\infty\left(\phi^{-1}(t)\right)^{-2}\,\d t\ge c_{21}^{-2}\int_{\phi(1)}^\infty\frac{\d t}{t\log(e+t)}=\infty.\]

In both cases, \eqref{transience-condition} fails, and the assertion follows from (i).
The proof is complete.
\end{proof}

\begin{remark}
    Theorem \ref{thm:green-function}(i) shows that the process $X$ is transient, in the sense that its Green function is finite off the diagonal, if and only if \eqref{transience-condition} holds.
    The same criterion holds in terms of occupation times.
    For every bounded Borel set $A$ of positive Lebesgue measure and every $x$, the contribution of $0<t<1$ to $\int_0^\infty P_t\mathbf 1_A(x)\,\d t$ is at most one.
    For $t\ge1$ the integrand is at most $C_3|A|(\phi^{-1}(t))^{-d}$ by \eqref{HK-unified}.
    Conversely, if \eqref{transience-condition} fails, the Tonelli theorem and part (i) give $\int_A G(x,y)\,\d y=\infty$ for every such $A$ and $x$. For instance, in dimensions $d=1$ and $d=2$, the diffusion alone is recurrent, but $X$ is transient as soon as the jumps are heavy enough, namely when $\beta_2<d$.
	For $d\ge3$, the process $X$ is always transient under \eqref{u-c}--\eqref{phij-large}. In this case, Theorem \ref{thm:green-function}(ii) yields the following explicit descriptions.
    \begin{enumerate}
    \item[(i)] Since $\phi(r)\asymp r^2$ for $0<r\le1$,
    \[ G(x,y)\asymp\frac{1}{|x-y|^{d-2}}, \quad 0<|x-y|\le1. \]
    Thus, the local behavior of the Green function is of Newtonian type.

    \item[(ii)] If $0<\beta_1\le\beta_2<2$, then $\phi_{jc}(r)\asymp\phi_j(r)$ for $r\ge1$, and hence
    \[ G(x,y)\asymp \frac{\phi_j(|x-y|)}{|x-y|^d}, \quad |x-y|\ge1. \]

    \item[(iii)] If $\beta_1=\beta_2=2$, then $\phi_{jc}(r)\asymp r^2/(1+\log r)$ for $r\ge1$,
    and so
    \[ G(x,y)\asymp \frac{1} {|x-y|^{d-2}(1+\log|x-y|)}, \quad |x-y|\ge1. \]

    \item[(iv)] If $\beta_1>2$, then $\phi_{jc}(r)\asymp r^2$ for $r\ge1$, and consequently
    \[ G(x,y)\asymp\frac{1}{|x-y|^{d-2}}, \quad |x-y|\ge1. \]
    \end{enumerate}

To further illustrate the effect of the jump term on transience, consider Example~\ref{ex:logarithmic} for the case that $d=1,2$. When $d=1$, since \eqref{phij-large} holds with $\beta_1=1$, it follows from Theorem \ref{thm:green-function}(iv) that $X$ is recurrent for every $\theta\in\R$. When $d=2$, the process $X$ is transient if and only if $\theta>0$. Indeed, by the estimate in Example \ref{ex:logarithmic}, we have
		\[
		\int_1^\infty(\phi^{-1}(t))^{-2}\,\d t
		\asymp\int_1^\infty\frac{\d t}{tL_\theta(t)}.
		\]
		When $\theta\le0$, we have $L_\theta(t)\le1+\log t$ for $t\ge1$, and so the last integral is infinite. When $\theta>0$, we have $L_\theta(t)\asymp(1+\log t)^{1+\theta}$ for $t\ge1$, and hence the last integral is finite.
		Thus, when $d=2$, the logarithmic correction gives rise to a phase transition between recurrence and transience at $\theta=0$.
\end{remark}

We conclude this section by giving several equivalent conditions for \eqref{eq:green-function} to hold when $d=2$ and $|x-y|\ge1$. In particular, we show that $G(x,y)\asymp\phi(r)/r^2$ for $r:=|x-y|\ge1$ if and only if the two transition curves $t=t_*(r)$ and $t=\phi(r)$ in Figure \ref{fig:heat-kernel-regimes} are of the same order at infinity.
	
	\begin{corollary}\label{cor:green-equivalence}
		Suppose that $d=2$. Let $C_5$ be the constant in Corollary $\ref{HK}$ and let $t_*$ be defined by \eqref{definition-tstar} with a fixed $C_*\in(0,C_5]$. Then the following statements are equivalent.
		\begin{enumerate}
			\item[\textup{(i)}] The upper bound in \eqref{phij-large} holds with some $\beta_2<2$.
			
			\item[\textup{(ii)}] $\phi_j(r)\asymp\phi(r)$ for $r\ge1$.
			
			\item[\textup{(iii)}] $t_*(r)\asymp\phi(r)$ for $r\ge1$.
			
			\item[\textup{(iv)}] For every $x,y\in\R^2$ with $r=|x-y|\ge1$,
			$G(x,y)\asymp{\phi(r)}/{r^2}$.
		\end{enumerate}
	\end{corollary}
	
	\begin{proof}
		By \eqref{beta<2-large-scaling} and \eqref{phijc-and-order-2}, (i) implies (ii). It then follows from Theorem \ref{thm:green-function}(iii) that (i) implies (iv). Since $H_\phi(r)=\log(4\phi_j(r)/\phi(r))\ge\log4$ for every $r>0$, Lemma \ref{rmk:t-star-comparison} yields the equivalence of (ii) and (iii).
		
		We next show that (ii) implies (i). See also the observation following \cite[Lemma 2.4]{BKKL}. Recall that in the proof of Proposition \ref{prop:phijc-scaling}, we set
		\[ I(r)=\int_0^r\frac{s}{\phi_j(s)}\,\d s,\quad r>0. \]
		It follows from \eqref{definition-phijc} and \eqref{definition-phi} that
		\[ \frac{r^2}{\phi(r)}=1\vee(2I(r)),\quad r>0. \]
		Since $I(r)\ge I(1)>0$ for $r\ge1$, by (ii) we have
		\[
		rI'(r)=\frac{r^2}{\phi_j(r)}\asymp\frac{r^2}{\phi(r)}\asymp I(r),\quad r\ge1.
		\]
		Hence there exists a constant $\varepsilon\in(0,1)$ such that $I'(r)/I(r)\ge\varepsilon/r$ for $r\ge1$. Therefore, for $1\le r\le R$,
		\[
		\log\frac{I(R)}{I(r)}=\int_r^R\frac{I'(s)}{I(s)}\,\d s
		\ge\varepsilon\int_r^R\frac{\d s}{s}=\varepsilon\log\frac Rr,
		\]
		and thus
		\[
		\frac{\phi_j(R)}{\phi_j(r)}
		\le c_1\left(\frac Rr\right)^2\frac{I(r)}{I(R)}
		\le c_1\left(\frac Rr\right)^{2-\varepsilon}.
		\]
		Consequently, the upper bound in \eqref{phij-large} holds with $\beta_2=2-\varepsilon$, which proves (i).
		
		It remains to show that (iv) implies (ii). Suppose that (iv) holds. Then, by \eqref{eq:green-general}, $g_2(r)\asymp\phi(r)/r^2$ for $r\ge1$. On the other hand, since $\phi_j$ is increasing, for $1\le r\le s$,
		\begin{align*}
			\frac{s^2}{\phi(s)}
			&=1\vee(2I(s))=1\vee\big(2I(r)+2(I(s)-I(r))\big)\\
			&\le (1\vee(2I(r)))+2(I(s)-I(r))\\
			&=\frac{r^2}{\phi(r)}+2\int_r^s\frac{u}{\phi_j(u)}\,\d u\\
			&\le\frac{r^2}{\phi(r)}+\frac{2}{\phi_j(r)}\int_r^s u\,\d u
			=\frac{r^2}{\phi(r)}+\frac{s^2-r^2}{\phi_j(r)}.
		\end{align*}
		Dividing both sides by $s^2$ and taking $s=\phi^{-1}(t)$, we get
		\[
		\frac1t\le\frac{r^2}{\phi(r)}\left(\phi^{-1}(t)\right)^{-2}
		+\frac1{\phi_j(r)},\quad t\ge\phi(r).
		\]
		Since $\phi(r)\le\phi_j(r)$, integrating the above inequality over $[\phi(r),\phi_j(r)]$ and using \eqref{green-profile}, we obtain
		\begin{align*}
			\log\frac{\phi_j(r)}{\phi(r)}
			\le\frac{r^2}{\phi(r)}\int_{\phi(r)}^{\phi_j(r)}
			\left(\phi^{-1}(t)\right)^{-2}\,\d t+1-\frac{\phi(r)}{\phi_j(r)}
			\le\frac{r^2}{\phi(r)}g_2(r)+1\le c_2.
		\end{align*}
		Therefore,
		\[ \phi(r)\le\phi_j(r)\le e^{c_2}\phi(r),\quad r\ge1. \]
		This proves (ii). The proof is complete.
	\end{proof}
	
	We note that the above proof shows that the equivalence of (i)--(iii) holds for every $d\ge1$. However, when $d=1$, these conditions do not even imply transience, as can be seen by taking $\phi_j(r)=r$ and applying Theorem \ref{thm:green-function}(iv). When $d\ge3$, \eqref{eq:green-function} always holds by Theorem \ref{thm:green-function}(ii), while (i)--(iii) may fail, as in Example \ref{ex:finite-second-moment}.

\appendix
\section{Auxiliary Results}
This appendix contains four auxiliary results which were used in the previous sections.
Proposition \ref{lem:uniform-rough-off-diagonal} gives a rough off-diagonal upper bound for the heat kernels of the approximating processes $Z^\delta$, with constants independent of $\delta$; and Proposition \ref{lem:exit-time-delta} gives an exit time estimate for $Z^\delta$.
Lemma \ref{lem:X-conservative} shows that $X$ is conservative, and Lemma \ref{Z-domain} identifies the domain $\mathcal F$ of the Dirichlet form.

\begin{proposition}\label{lem:uniform-rough-off-diagonal}
    There exist constants $C_1,C_2\in(0,1)$ and $C_3>0$ such that for every $0<\delta<1$, $t>0$ and $x,y\in\R^d$ satisfying $t\le C_1\phi(|x-y|)$ and $\delta\le C_2|x-y|$,
    \begin{align}\label{eq:uniform-rough-off-diagonal}
        q^\delta(t,x,y)\le\frac{C_3t}{|x-y|^d\phi(|x-y|)}.
    \end{align}
\end{proposition}

\begin{proof}
    Recall that $J_\delta(z,z_1)=J(z,z_1)$ when $|z-z_1|\ge\delta$, and that $J_\delta(z,z_1)\le c_1|z-z_1|^{-d-\alpha_2}$ when $|z-z_1|<\delta$, where $c_1$ is independent of $\delta\in(0,1)$.
    Let $x,y\in\R^d$, write $r=|x-y|$, and let $0<t\le C_1\phi(r)$ and $\delta\le C_2r$, where the constants $C_1$ and $C_2$ are chosen below.
    Fix $\gamma_1\in(0,\beta_1\wedge2)$, and let $c_2>0$ and $c_3\in(0,1)$ be as in \eqref{rough-K1} and \eqref{rough-k1}. Set $C_2:=c_3/2$ and $\lambda:=c_3r$, so that $\delta\le\lambda/2$. Let
    \[ L:=\log\frac{\phi(r)}{t}>0,\qquad \sC_1:=\frac{c_2L}{r},\qquad \psi(z):=\sC_1\bigl(|z-x|\wedge r\bigr),\quad z\in\R^d. \]
      Let $q^{\delta,(\lambda)}(t,x,y)$ be the heat kernel of the truncated Dirichlet form obtained from $(\mathcal E^\delta,\mathcal F^\delta)$ by replacing $J_\delta(z,z_1)$ with $J_\delta(z,z_1)\mathbf 1_{\{|z-z_1|\le\lambda\}}$.
    For $z,z_1\in \R^d$ with $|z-z_1|>\lambda$, we have $J_\delta(z,z_1)=J(z,z_1)$, and so \eqref{r12} and \eqref{form-comparison} remain valid for $\mathcal E^\delta$.
    Moreover, by \eqref{J-and-Jdelta}, the Nash-type inequality \eqref{nash1} remains valid for $\mathcal E^\delta$.
     For each fixed $\lambda\ge\delta$, we take the jointly continuous version of $q^{\delta,(\lambda)}$ given by \cite[Theorem 1.2]{CK1}.
    Indeed, the upper bounds in Subsection~\ref{subsec:approx} still hold after truncation. For $0<s<\delta/2$, $|x_1-x_2|=s$, $z\in B(x_1,s/16)$ and $z_1\in B(x_2,s/16)$,
    \[
      7s/8\le |z-z_1|\le 9s/8<\delta\le\lambda,\qquad
      J_\delta(z,z_1)\mathbf 1_{\{|z-z_1|\le\lambda\}}\asymp s^{-d-\alpha_2}.
    \]
    Thus \cite[(1.11)]{CK1} holds with $\delta_0=\delta/2$, with the factor $1/2$ in the jump kernel as in Subsection~\ref{subsec:approx}.
    For fixed $t,\lambda$ and $\psi$, the Davies estimate of \cite[Theorem 1.2]{CKKW2021} with $-|\psi(x_1)-\psi(x_2)|$ in the exponent and the comparison of \cite[Lemma 3.1(c)]{BarGK} hold for almost every $(x_1,x_2)$.
    Since $q^\delta$, $q^{\delta,(\lambda)}$ and $\psi$ are continuous, both inequalities hold for every $(x_1,x_2)$. We may therefore take $(x_1,x_2)=(x,y)$ and choose $\lambda$ and $\psi$ as above.
      By the arguments for \eqref{Meyer1} and \eqref{rough-davies1} with $J$ replaced by $J_\delta$, we obtain
    \begin{equation}\label{delta-rough-davies1}\begin{split}
       q^{\delta,(\lambda)}(t,x,y)
        \le c_4\left(\phi^{-1}(t)\right)^{-d}
        \exp\Bigg\{&\frac{c_5t}{\phi_j(\lambda)}-\sC_1r+c_6t\sC_1^2 +c_6t\sC_1^2e^{2\sC_1\lambda}\frac{\lambda^2}{\phi_{jc}(\lambda)}\\
        & + c_6t\sC_1^2e^{2\sC_1\delta}\delta^{2-\alpha_2}\Bigg\},
    \end{split}\end{equation}
    where the last term in the exponent is the contribution of the kernel $J_\delta(z,z_1)$ on $\{|z-z_1|<\delta\}$. Indeed, since $\alpha_2<2$,
    \[ \int_0^\delta e^{2\sC_1s}s^{1-\alpha_2}\,\d s
    \le\frac{1}{2-\alpha_2}e^{2\sC_1\delta}\delta^{2-\alpha_2}. \]
    The argument in \eqref{ts1}--\eqref{rough-perturbation-term} gives
    \begin{align*}
        \frac{c_5t}{\phi_j(\lambda)}+c_6t\sC_1^2 +c_6t\sC_1^2e^{2\sC_1\lambda}\frac{\lambda^2}{\phi_{jc}(\lambda)}
        \le c_7\frac{t}{\phi(r)}\left(1+L^2\right) + c_7\left(\frac{t}{\phi(r)}\right)^{3/4} L^2.
    \end{align*}
    It remains to estimate the additional term in \eqref{delta-rough-davies1}. Since $\delta\le\lambda=c_3r$, by \eqref{rough-k1},
    $e^{2\sC_1\delta}
        \le e^{2\sC_1\lambda}
        =\left(\phi(r)/t\right)^{2c_2c_3}
        \le\left(\phi(r)/t\right)^{1/4}$.
    Therefore, using $\delta<1$, $\alpha_2<2$ and $\phi(r)\le r^2$, we obtain
    \begin{align*}
        t\sC_1^2e^{2\sC_1\delta}\delta^{2-\alpha_2}
        &\le c_2^2\frac{t}{r^2}
        L^2
        \left(\frac{\phi(r)}{t}\right)^{1/4}\le c_2^2\left(\frac{t}{\phi(r)}\right)^{3/4}
        L^2.
    \end{align*}
    Since $t/\phi(r)\le C_1$, we can choose $C_1\in(0,1)$ so small that the sum of all the terms in the exponent in \eqref{delta-rough-davies1} other than $-\sC_1r=-c_2L$ is at most $c_2L/2$.
    Consequently, as in the proof of Proposition \ref{prop:rough-off-diagonal}, by \eqref{rough-phi-scaling} and \eqref{rough-K1},
    \begin{align*}
      q^{\delta,(\lambda)}(t,x,y)
        &\le c_4\left(\phi^{-1}(t)\right)^{-d}
        \left(\frac{t}{\phi(r)}\right)^{c_2/2} \le c_8r^{-d} \left(\frac{t}{\phi(r)}\right)^{c_2/2-d/\gamma_1} \le\frac{c_8t}{r^d\phi(r)}.
    \end{align*}
Finally, by \cite[Lemma 3.1(c)]{BarGK} and $\lambda\ge\delta$, for every $(x,y)$ under consideration,
\[
 q^\delta(t,x,y)\le q^{\delta,(\lambda)}(t,x,y)+\frac{c_9t}{\lambda^d\phi_j(\lambda)}\le \frac{c_{10}t}{r^d\phi(r)}.
\]
  This proves \eqref{eq:uniform-rough-off-diagonal} with $C_3=c_{10}$.
\end{proof}

\begin{proposition}\label{lem:exit-time-delta}
    Let $0<\delta<1/16$. For any $A>0$ and $0<B<1$, there exists a constant $C_4=C_4(A,B,\delta)\in(0,1/2)$ such that for every $x\in\R^d$ and $r>0$,
    \begin{equation}\label{eq:exit-time-delta}
        \mathbb P_x^\delta\left( \sup_{s\le C_4\phi(r)} |Z_s^\delta-x|\ge Ar \right)\le B.
    \end{equation}
\end{proposition}
\begin{proof}
    Let $0<\delta<1/16$, $A>0$ and $0<B<1$.
    According to the proof of Lemma \ref{exit-time}, which uses the Hunt property, \eqref{phi-scaling} and the tail estimate \eqref{eq:single-tail-recall}, we only need to verify that there exists a constant $c_1=c_1(\delta)>0$ such that for every $x\in\R^d$ and $t,r>0$,
    \begin{equation}\label{eq:single-tail-delta}
        \mathbb P_x^\delta\left(|Z_t^\delta-x|\ge r\right) \le \frac{c_1t}{\phi(r)}.
    \end{equation}
    Let $C_1$ and $C_2$ be the constants in Proposition \ref{lem:uniform-rough-off-diagonal}, and set $c_2:=C_1\wedge C_2^2$.
    As in the proof of Lemma \ref{lem:single-tail}, we only need to consider the case that $0<t\le c_2\phi(r)$.

    We first suppose that $r\ge\delta/C_2$. For every $y\in B(x,r)^c$, we have
    $\delta\le C_2|x-y|$ and $t\le c_2\phi(r)\le C_1\phi(|x-y|)$.
    Therefore, by Proposition \ref{lem:uniform-rough-off-diagonal} and \eqref{phi-scaling},
    \begin{align*}
        \mathbb P_x^\delta\left(|Z_t^\delta-x|\ge r\right) &=\int_{B(x,r)^c}q^\delta(t,x,y)\,\d y
        \le c_3t\int_{B(x,r)^c} \frac{\d y}{|x-y|^d\phi(|x-y|)}\le c_4t\int_r^\infty\frac{\d u}{u\phi(u)} \le\frac{c_5t}{\phi(r)}.
    \end{align*}
    We next suppose that $0<r<\delta/C_2$. Since $t\le c_2\phi(r)\le c_2\phi(\delta/C_2)$, the above estimate with $r$ replaced by $\delta/C_2$ gives
    \begin{align*}
        \int_{\{|x-y|\ge\delta/C_2\}}q^\delta(t,x,y)\,\d y \le\frac{c_5t}{\phi(\delta/C_2)}\le\frac{c_5t}{\phi(r)}.
    \end{align*}
    On the other hand, since $t\le c_2\phi(\delta/C_2)\le c_2(\delta/C_2)^2\le1$, the global bound \eqref{q-delta-upper} and the upper bound of $p^Y(t,x,y)$ yield
    \[ q^\delta(t,x,y) \le c_6\left( t^{-d/2}\exp\left(-\frac{|x-y|^2}{c_7t}\right) +\frac{t}{|x-y|^{d+\alpha_2}}+t \right),\quad y\in\R^d\setminus\{x\}. \]
    Note that \eqref{q-delta-HK} cannot be used here, because it is restricted to $|x-y|\le r_0$. Since $\delta<1/16$, we have $r<1/(16C_2)$ and hence $\phi(r)\asymp r^2$. For the Gaussian and jump terms we use the argument in the proof of \cite[Proposition 6.2]{CK1}.
    Therefore,
    \begin{align*}
        \int_{\{r\le|x-y|<\delta/C_2\}}q^\delta(t,x,y)\,\d y
        &\le \frac{c_6}{r^2}\int_{\R^d}\frac{|x-y|^2}{t^{d/2}}\exp\left(-\frac{|x-y|^2}{c_7t}\right)\,\d y+c_8t\int_r^{\delta/C_2}\frac{\d u}{u^{1+\alpha_2}}+c_8t\\
        &\le c_9t\left(\frac{1}{r^2}+\frac{1}{r^{\alpha_2}}+1\right)\le c_{10}\frac{t}{r^2} \le c_{11}\frac{t}{\phi(r)}.
    \end{align*}
    Combining the two estimates above, we obtain \eqref{eq:single-tail-delta}. The choice of $C_4=C_4(A,B,\delta)$ now follows as in the proof of Lemma~\ref{exit-time}, with \eqref{eq:single-tail-delta} in place of \eqref{eq:single-tail-recall}.
\end{proof}

\begin{lemma}\label{lem:X-conservative}
    The symmetric Hunt process $X$ associated with $(\mathcal E,\mathcal F)$ is conservative.
\end{lemma}

\begin{proof}
By \eqref{jump-kernel}, \eqref{phij-small} and \eqref{r12},
\begin{align*}
 J(x,y)&\le c_1|x-y|^{-d-\alpha_2},\qquad 0<|x-y|\le1,\end{align*}
and
\[
 \sup_{x\in\R^d}\int_{\R^d}(1\wedge|x-y|^2)J(x,y)\,\d y
 \le c_2\left(\int_0^1s^{1-\alpha_2}\,\d s+\frac1{\phi_j(1)}\right)<\infty.
\]
According to these two estimates and \eqref{u-c}, we can verify that \cite[(1.2)--(1.4)]{CK1} are satisfied, with $J/2$ in the convention of \cite[(1.5)]{CK1}. Thus, the conservativeness of $(\mathcal E,\mathcal F)$ follows from \cite[Theorem 2.2]{CK1}.
\end{proof}

\begin{lemma}\label{Z-domain}
    The domain $\mathcal F$ defined in \eqref{DF1} is characterized by
    \[ \mathcal F =\left\{f\in L^2(\R^d;\d x):\mathcal E(f,f)<\infty\right\} = W^{1,2}(\R^d). \]
\end{lemma}

\begin{proof}
The first domain identity follows from \cite[Proposition 1.1]{CK1} under the hypotheses verified in the proof of Lemma~\ref{lem:X-conservative}. On the other hand, for $f\in W^{1,2}(\R^d)$ and $z\in\R^d$, we have
\begin{equation}\label{translation estimate}
    \|f(\cdot+z)-f\|_2^2\le |z|^2\|\nabla f\|_2^2, \quad\|f(\cdot+z)-f\|_2^2\le4\|f\|_2^2.
\end{equation}
The upper bound of $J(x,y)$ therefore yields
\[
    \mathcal E^{(j)}(f,f)\le c_1\|\nabla f\|_2^2\int_0^1\frac{s}{\phi_j(s)}\,\d s + c_1\|f\|_2^2\int_1^\infty\frac{\d s}{s\phi_j(s)}<\infty,
\]
also thanks to the hypotheses verified in the proof of Lemma~\ref{lem:X-conservative}. Hence $W^{1,2}(\R^d)\subset\{f\in L^2(\R^d;\d x):\mathcal E(f,f)<\infty\}$. The converse inclusion follows from \eqref{u-c}, since $\mathcal E^{(c)}(f,f)<\infty$ implies $\nabla f\in L^2(\R^d;\d x)$. This yields the second domain identity.

Here, we note that the assertion still holds true for the approximating forms.
Indeed, for $0<\delta<1$, \eqref{J-and-Jdelta} and the definition of $J_\delta$ give $0\le J_\delta(x,y)-J(x,y)\le c_2|x-y|^{-d-\alpha_2}\mathbf 1_{\{|x-y|<\delta\}}$ for $x\ne y$.
Applying \eqref{translation estimate} again yields
\[
 0\le\mathcal E^\delta(f,f)-\mathcal E(f,f)
 \le c_3\|\nabla f\|_2^2\int_0^\delta s^{1-\alpha_2}\,\d s
 =\frac{c_3\delta^{2-\alpha_2}}{2-\alpha_2}\|\nabla f\|_2^2,
\]
where $c_3$ is independent of $\delta$.
\end{proof}

\bigskip

\noindent {\bf Acknowledgements.}\,\,
The research of Zhen-Qing Chen is partially supported by Simons Foundation grant 520542.
The research of Jian Wang is supported by the National Key R\&D Program of China (2022YFA1006003) and the National Natural Science Foundation of China (Nos.\ 12071076 and 12225104).

\bigskip

\noindent {\bf AI Usage Disclosure.}\,\,
The authors began working on this problem in June 2024. By July 2026, they had formulated the main theorems and essentially completed their proofs without generative AI assistance. During the preparation of this manuscript, the authors used ChatGPT-6.2 Astra and ChatGPT-6.3 Astra to check their own text and mathematical arguments for possible errors. They independently assessed the feedback, made revisions as appropriate and take full responsibility for the content of the article.

\end{document}